\documentclass[11pt,a4paper,reqno]{amsart}
\usepackage[margin=27mm]{geometry}
\usepackage[T1]{fontenc}
\usepackage[utf8]{inputenc}
\usepackage{csquotes}
\usepackage{lmodern,amsmath,amssymb,amsthm,bm,mathtools,mathrsfs,microtype,booktabs,enumitem,graphicx}
\usepackage{xcolor}
\usepackage[colorlinks=true,linkcolor=blue!50!black,urlcolor=blue!50!black,citecolor=blue!50!black]{hyperref}
\setlist{itemsep=2pt,topsep=4pt}
\numberwithin{equation}{section}
\allowdisplaybreaks[2]

\newtheorem{theorem}{Theorem}[section]
\newtheorem{proposition}[theorem]{Proposition}
\newtheorem{lemma}[theorem]{Lemma}
\newtheorem{corollary}[theorem]{Corollary}
\theoremstyle{definition}
\newtheorem{definition}[theorem]{Definition}
\newtheorem{example}[theorem]{Example}
\theoremstyle{remark}
\newtheorem{remark}[theorem]{Remark}

\newcommand{\T}{\mathbb T}
\newcommand{\R}{\mathbb R}
\newcommand{\Z}{\mathbb Z}
\newcommand{\dd}{\,\mathrm d}
\newcommand{\av}[1]{\langle #1\rangle}
\newcommand{\la}{\langle}
\newcommand{\ra}{\rangle}
\newcommand{\grad}{\nabla}
\newcommand{\Rea}{\operatorname{Re}}
\newcommand{\Per}{\mathcal P}
\newcommand{\Perd}{\mathcal P^*}
\newcommand{\area}{|\T^2|}
\newcommand{\Kmin}{k_{\min}}
\newcommand{\Fop}{\mathscr F}
\newcommand{\Lop}{\mathcal L_0}
\newcommand{\Hess}{\mathcal H}
\newcommand{\Mass}{\mathfrak m}
\newcommand{\Def}{\mathfrak b}
\newcommand{\Eff}{\mathfrak p}
\newcommand{\qf}{\mathfrak q}
\newcommand{\rate}{\mathsf a}
\newcommand{\II}{\mathrm{II}}
\newcommand{\Ared}{\mathscr A_{\mathrm{red}}}
\newcommand{\Zapp}{Z_{\mathrm{app}}}
\newcommand{\Qw}{\mathscr Q}
\newcommand{\fa}{\mathfrak a}
\newcommand{\fj}{\mathfrak j}
\newcommand{\ft}{\mathfrak t}
\newcommand{\X}[1]{\mathcal X^{#1}}
\newcommand{\E}[1]{\mathcal E^{#1}}
\newcommand{\n}[1]{\|#1\|}
\newcommand{\nrm}[2]{|#1|_{#2}}
\newcommand{\norm}[2][]{\|#2\|_{#1}}
\newcommand{\Op}{\mathcal O}
\newcommand{\Ew}{\mathscr E}
\newcommand{\Es}{\mathscr E}
\newcommand{\Ns}{\mathcal N_s}
\newcommand{\Cz}{\mathcal C_Z}
\newcommand{\Uu}{Y}
\newcommand{\curv}{\kappa}
\newcommand{\fr}{\bm{\mathfrak r}}
\newcommand{\Bo}{\mathrm{Bo}}
\newcommand{\Fr}{\mathrm{Fr}}
\newcommand{\Ber}{\mathscr B}
\newcommand{\Sf}{\mathscr S}
\newcommand{\disp}{\mathsf D}
\newcommand{\Zw}{Z_{\mathrm w}}
\newcommand{\muw}{\mu_{\mathrm w}}
\newcommand{\Qh}{\mathcal Q}
\newcommand{\Hh}{\mathcal H}
\newcommand{\Gext}{\mathcal G}
\newcommand{\Tt}{\mathcal T}
\newcommand{\Rc}{\mathcal R}
\newcommand{\Jr}{\mathcal J}
\newcommand{\df}{\mathfrak d}
\newcommand{\Dop}{\mathcal D}
\newcommand{\OO}{\mathcal O^{\Xi}}
\newcommand{\MM}{\mathcal M}
\newcommand{\LL}{\mathfrak L}
\newcommand{\cA}{\mathsf A}
\newcommand{\cB}{\mathsf B}
\newcommand{\cC}{\mathsf C}
\newcommand{\Ys}[1]{\mathcal Y^{#1}}
\newcommand{\Rs}[1]{\mathcal Z^{#1}}
\newcommand{\Ls}{\Lambda_\sharp}
\newcommand{\wn}[2]{\|#1\|_{[#2]}}

\title[Steady Euler flows with irrational invariant tori]{Three-dimensional steady Euler flows with irrational invariant tori: non-flat walls and water waves}

\author{Dag Nilsson}
\address{Department of Mathematics, Linnaeus University, 351 95 V\"axj\"o, Sweden}
\email{dag.nilsson@lnu.se}

\author{Erik Wahl\'en}
\address{Centre for Mathematical Sciences, Lund University, PO Box 118, 221 00 Lund, Sweden}
\email{erik.wahlen@math.lu.se}

\author{J\"org Weber}
\address{Faculty of Mathematics, University of Vienna, Oskar-Morgenstern-Platz 1, 1090 Vienna, Austria}
\email{joerg.weber@univie.ac.at}

\subjclass[2020]{35Q31 (primary), 76B03, 76B15, 76B47, 76W05, 35R35, 35B20, 37J40, 58C15}
\keywords{Steady Euler equations, vorticity, invariant tori, water waves, small divisors, Nash--Moser iteration, magnetohydrostatic equilibria}

\begin{document}

\begin{abstract}
We construct steady solutions of the three-dimensional incompressible Euler equations in a doubly
periodic slab near a monotone shear flow whose direction is Diophantine with
respect to the periods. The fluid domain is foliated by invariant tori on which
the flow is conjugate to a linear flow, and the vorticity is
nowhere parallel to the velocity. We treat two problems. In the first, the upper boundary is a non-flat wall
of small amplitude and prescribed shape, subject to an explicit
condition on the shear profile and the wall, which holds for every nonconstant wall if the profile
is convex. In the second, the upper
boundary is a free surface, and we obtain doubly periodic gravity-capillary water waves
which are genuinely three-dimensional and not symmetric with respect to any
vertical plane; their vorticity is not assumed to be small and is nowhere parallel to the velocity.
The linearised problems have small divisors, and the proofs combine an explicit formula for the second
variation of the energy with a Nash--Moser iteration. In the
magnetohydrostatic interpretation, the first result gives smooth equilibria with nonconstant pressure,
foliated by flux tori, in a periodic slab with a prescribed boundary without symmetry.
\end{abstract}

\maketitle

\section{Introduction}\label{sec:intro}

\subsection{Steady flows with invariant tori}\label{sec:introsetting}
The steady motion of an inviscid, incompressible fluid of constant density in a domain
\(\Omega\subset\R^3\) is described by the Euler equations
\begin{equation}\label{SE:eq:euler}
(\bm u\cdot\grad)\bm u+\grad p=0,\qquad \nabla\cdot \bm u=0\quad\text{in }\Omega,\qquad \bm u\cdot \bm n=0\quad\text{on }\partial\Omega,
\end{equation}
where \(\bm u\) is the velocity field, \(p\) the pressure and \(\bm n\) a normal to the boundary. In terms of
the vorticity \(\bm\omega=\nabla\times \bm u\) and the Bernoulli function \(H=\frac12|\bm u|^2+p\), the first equation
reads
\begin{equation}\label{eq:lamb}
\bm u\times\bm\omega=\grad H .
\end{equation}
Thus \(H\) is constant along the streamlines and along the vortex lines. In two dimensions this leads to
a semilinear elliptic equation for the stream function, and steady flows are abundant. In three
dimensions the situation is very different. If \(\grad H\ne0\), the level sets of \(H\) are surfaces
which are invariant under the flow. Arnold's structure theorem~\cite[Chapter~II]{ArnoldKhesin98}
asserts that, for an analytic flow in a bounded domain with analytic boundary whose velocity and vorticity are not
everywhere parallel (a flow whose vorticity is everywhere parallel to its velocity is called a Beltrami flow), an analytic set divides the domain into finitely many cells, each of which is fibred by invariant
tori or by invariant annuli, and that the flow on each of these tori is conjugate to a linear flow. This is a strong
restriction. The classical examples have a continuous symmetry, which reduces~\eqref{SE:eq:euler} to a
two-dimensional problem, and smooth flows of this type without a continuous symmetry have been found only recently.

Equation~\eqref{SE:eq:euler} also describes magnetohydrostatic equilibria: if \(\bm u\) is regarded as a
magnetic field \(\bm B\), then \((\nabla\times\bm B)\times\bm B=\grad P\) and \(\nabla\cdot\bm B=0\), with the plasma pressure
\(P=-H\). The invariant tori are then the flux surfaces of the equilibrium. In this setting
Grad~\cite{Grad67,Grad85} conjectured that smooth equilibria with nested toroidal flux surfaces and
nonconstant pressure which are not isolated, in the sense that there are nearby inequivalent equilibria, exist only
in the presence of a symmetry; see~\cite{ConstantinDrivasGinsberg21} for a precise formulation. Lortz~\cite{Lortz70} constructed
equilibria with a reflection symmetry, all of whose field lines are closed, and equilibria in
nonsymmetric toroidal domains with piecewise constant pressure, which are Beltrami fields in each region where the
pressure is constant and are non-smooth across the
surfaces where the pressure jumps, were obtained
in~\cite{BrunoLaurence96,EncisoLuquePeraltaSalas25}. The interplay between the symmetries of the domain
and those of the flow was studied in~\cite{ConstantinDrivasGinsberg21}. More recently, a construction of smooth solutions
without continuous symmetries in periodic cylinders is given in the preprint~\cite{DrivasElgindiGinsberg25}; there the
boundary can be prescribed within a class of domains with a reflection symmetry and a discrete rotational symmetry, and
the invariant surfaces are fibred by closed orbits. In several recent preprints,
smooth equilibria with nested flux tori and without continuous symmetries are constructed in solid tori in
\(\R^3\). G\'omez-Serrano, Liehr and Taylor~\cite{GomezSerranoLiehrTaylor26} obtain, by a Nash--Moser iteration,
equilibria whose symmetry group is a finite cyclic group and whose field vanishes on the magnetic axis. Explicit
analytic equilibria with discrete symmetries, which have closed field lines or magnetic shear, are given
in~\cite{Landreman26,IssanCitrinLandremanTracey26,IssanJoseLandremanCitrinTracey26}, and an analytic equilibrium with
trivial symmetry group and closed field lines in~\cite{deLacySato26}. Exact vacuum fields without continuous
symmetries whose field lines lie on nested tori, and for which the pressure is constant, are given
in~\cite{SenguptaEtAl26,Lopez26}. Enciso, Pe\~nafiel-Tom\'as and
Peralta-Salas~\cite{EncisoPenafielPeraltaSalas26} construct equilibria with trivial symmetry group in toroidal domains of
any knot type, for which the field vanishes nowhere and the flow on each regular torus is conjugate to a linear flow
with a prescribed positive slope, the same on all tori; a variant of their construction gives equilibria of finite
regularity whose slope varies from torus to torus. In these constructions in solid tori the domain is not prescribed: it
is obtained together with the solution. In~\cite{EncisoPenafielPeraltaSalas26}, moreover, the pressure as a function of
the flux label is not prescribed, no boundary condition is imposed on the displacement, and the linearised problem is
solved by a right inverse which involves no small divisors, so that the slope is arbitrary; in the present paper the
wall and the Bernoulli function are prescribed, and the linearised problem is a degenerate Dirichlet problem.
We also mention the smooth solutions without continuous Euclidean symmetries in bounded domains
of~\cite{Sato19}, the divergence-free fields of~\cite{SatoYamada23} which, together with their curl, are tangent to a
given family of tori, the structure theory of~\cite{SatoAbe26}, in which the steady Euler equations on a given
foliation by tori are reduced to a scalar equation by means of an elliptic problem on the leaves, as in
Section~\ref{sec:formulation} below, the steady compressible flows with an external potential or a mass source
of~\cite{SatoYamada25}, which are foliated by nested tori without continuous symmetries, and the
H\"older continuous steady flows with a prescribed topology of the streamlines in~\cite{EncisoPenafielPeraltaSalas25}.
In the opposite direction, according to the preprints~\cite{Zhang26,Li26}, a smooth equilibrium in a solid torus with
nested flux surfaces which admits an exact quasisymmetry is axisymmetric, as conjectured by Garren and Boozer.

\begin{figure}
\centering
\includegraphics[width=0.72\textwidth]{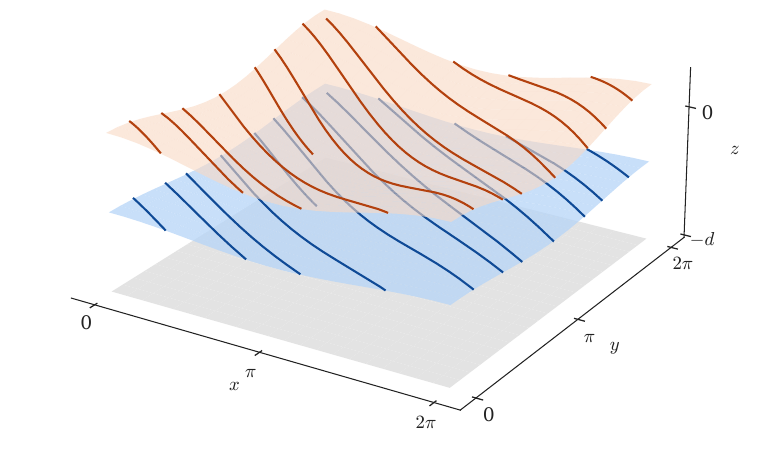}
\caption{The domain \(\Omega_\varepsilon\) and the flow, for the square lattice with the flow in the direction
\((1,-\rho)\), \(\rho=(\sqrt5-1)/2\), and \(U(z)=e^{-z/5}\), \(d=1\), \(b(x,y)=\cos x+\cos y\) and \(\varepsilon=0.1\), drawn from the
asymptotic expansion to order eight (Section~\ref{sec:intronumerics}). The picture shows the flat
bottom wall, one invariant torus in the interior of the fluid and the non-flat top wall, which is
itself an invariant torus, together with a segment of a streamline on each of the last two. By
Theorem~\ref{thm:main}, for small \(|\varepsilon|\) every streamline is dense in its torus. The vertical scale is
exaggerated.}\label{fig:domain}
\end{figure}

In this paper we approach the problem from a different direction, motivated by the theory of steady
water waves. We consider flows close to a given shear flow in a doubly periodic slab, and solve two problems. In the
first one, which we call the \emph{wall problem}, the domain is prescribed, and no symmetry is imposed: the upper boundary is a doubly periodic wall. Thus the
boundary is given in advance, as in a boundary value problem, and this is the main difference from the constructions in solid tori
described above; on the other hand, our domain is a periodic slab and not a solid torus in \(\R^3\). In the second
problem the upper boundary is a free surface, as in the water wave problem. Here we obtain three-dimensional steady
water waves on a shear flow. No smallness condition is imposed on the vorticity, which is nowhere parallel to the
velocity; to our knowledge, in the doubly periodic, genuinely three-dimensional steady water waves constructed so far the
vorticity is zero, small, or parallel to the velocity. Let \(\Per\subset\R^2\) be a lattice, that is, the set of all integer combinations of two linearly independent vectors, let
\(\T^2=\R^2/\Per\), let \(d>0\), let \(b\) be a smooth real function on
\(\T^2\), the profile of the non-flat boundary, and for a real parameter \(\varepsilon\) let
\begin{equation}\label{SE:eq:domain}
\Omega_\varepsilon=\bigl\{(x,y,z)\in\T^2\times\R:\ -d<z<\varepsilon b(x,y)\bigr\}.
\end{equation}
Thus the flows are periodic in the horizontal variables \((x,y)\), with the lattice of periods \(\Per\), the bottom wall is flat, and the
top wall is the graph of \(\varepsilon b\); see Figure~\ref{fig:domain}. The basic example is the square lattice
\(\Per=(2\pi\Z)^2\), for which the periods are \(2\pi\) in both horizontal directions. All our examples refer to it, but
the results hold for an arbitrary lattice. For \(\varepsilon=0\), every
velocity field of the form
\begin{equation}\label{SE:eq:shear}
\bm u_0(x,y,z)=\bigl(U(z),0,0\bigr),
\end{equation}
with constant pressure, solves~\eqref{SE:eq:euler}. The horizontal planes are invariant tori, and on
each of them the flow is linear, in the direction of the \(x\)-axis. For the square lattice it is convenient to turn
the flow instead of the lattice: in our examples we use the coordinates along the periods of \((2\pi\Z)^2\), in which
the shear flow has the direction \((1,-\rho)\) for some \(\rho\in\R\); a rotation by the angle \(\arctan\rho\) brings it
into the form~\eqref{SE:eq:shear}, with the lattice turned by the same angle. If \(U\) is positive and \(U'\) has no
zeros, the Bernoulli function \(\frac12U(z)^2\) has no critical points, and the picture is that of Arnold's
theorem. We show that, under suitable conditions on \(U\), \(\Per\) and \(b\), this picture persists
in \(\Omega_\varepsilon\) for all small \(\varepsilon\), with the same Bernoulli function and the same
linear flow on every torus, up to a factor (Theorem~\ref{thm:main}). We also show that the shear flow supports doubly periodic
gravity-capillary water waves with the same structure, in which the free surface is one of the invariant tori
(Theorem~\ref{thm:waves}). The reflection \(z\mapsto-z\) maps the wall problem to the one in which the non-flat wall is the lower
boundary \(z=-\varepsilon b(x,y)\) and the fluid flows over it. All statements about it carry over, with \(U(-z)\) in place of \(U(z)\).

\emph{Dimensionless variables.} Throughout the paper the variables are dimensionless. In physical terms, consider a
fluid of constant density \(\varrho\) whose motion is periodic in the horizontal variables with respect to the lattice
\(L\,\Per\), where \(L\) is a length, in
a layer of depth \(h\), and a shear flow with the velocity field \((U(z),0,0)\). We take \(L\) as the unit of
length, the speed \(V=U(0)\) of the shear flow at the level \(z=0\) as the unit of velocity, and \(\varrho V^2\) as
the unit of pressure, and put
\[
(\tilde x,\tilde y,\tilde z)=\frac{(x,y,z)}L,\qquad \tilde {\bm u}=\frac{\bm u}V,\qquad \tilde p=\frac p{\varrho V^2},\qquad
d=\frac hL,\qquad \tilde U(\tilde z)=\frac{U(L\tilde z)}V .
\]
We drop the tildes from now on. Then the equations~\eqref{SE:eq:euler} keep their form, the lattice of periods is \(\Per\), the shear flow
is~\eqref{SE:eq:shear}, and
\begin{equation}\label{eq:normalisation}
U(0)=1 .
\end{equation}
Thus the shear flow has unit speed at \(z=0\), and the amplitude of the wall is measured in units of \(L\). For the
square lattice the physical periods are \(2\pi L\) in both directions; in general \(L\) is any length which is
characteristic of the periods. Since the
Euler equations are invariant under changes of the units of length and velocity, in the wall problem the
normalisation~\eqref{eq:normalisation} is merely a convention: the problem is determined by \(\Per\), \(d\), \(b\) and the
function \(U\) up to a constant factor. In the water wave problem it fixes the meaning of the two dimensionless parameters which
measure gravity and surface tension; see Section~\ref{sec:introwaves}.

This is not a regular perturbation problem. Shear flows are far from isolated: \(U\) and the
direction of the flow can be changed arbitrarily, also as functions of \(z\), and correspondingly the
linearisation of~\eqref{SE:eq:euler} at \(\bm u_0\) is degenerate. If the direction of the flow is rational with respect to
the lattice, that is, parallel to a period (for the square lattice in the coordinates above, if \(\rho\) is rational), there are
resonances. In the related problem of doubly periodic water waves over a flat bottom, it was shown
in~\cite{SethVarholmWahlenWeber26} that, for symmetric waves which bifurcate from a non-uniform shear flow, the
surface, the pressure and the vertical velocity are necessarily two-dimensional to leading order, and the transverse
velocity vanishes to this order, because of an obstruction at second order in the
amplitude. On the other hand, Weitzner~\cite{Weitzner14} gave a formal power series solution of a
problem similar to ours, with a rational direction; its convergence is not known. For irrational directions the resonances are
replaced by small divisors. Three-dimensional steady flows with vorticity have been constructed by
perturbation methods in other situations: when the fluid enters and leaves the domain through the
boundary, with additional data prescribed on the part of the boundary where it
enters~\cite{Alber92,Molinet99,TangXin09,BuffoniWahlen19,Seth21,BuffoniSere25,AlonsoOranSanchezVelazquez26}
(see~\cite{AlonsoOranVelazquez22,AlonsoOranVelazquez24} for the two-dimensional problem), and for water waves over
Beltrami flows or with small vorticity~\cite{LokharuSethWahlen20,GrovesNilssonPasqualiWahlen24,SethVarholmWahlen24,HilderToWahlen26}.
In those problems no invariant tori with prescribed dynamics have to be found.

\subsection{The wall problem}\label{sec:introwallproblem}
We begin with the wall problem. In addition to the normalisation~\eqref{eq:normalisation}, we make the following
assumptions.
\begin{description}[leftmargin=12mm,labelwidth=10mm,style=sameline,font=\normalfont]
\item[(H1)] \(U\in C^\infty([-d,0])\), with \(U>0\) and \(U'<0\) on \([-d,0]\).
\item[(H2)] The direction of the shear flow is Diophantine with respect to the lattice: there are \(\gamma_D>0\) and
\(\tau_D\in[1,\frac32]\) such that
\begin{equation}\label{SE:eq:dio}
|k_1|\ge\gamma_D\,\av {\bm k}^{-\tau_D}\qquad\text{for all }\bm k\in\Perd\setminus\{\bm 0\},
\end{equation}
where \(k_1\) denotes the first component of \(\bm k=(k_1,k_2)\in\R^2\), \(\Perd=\{\bm k\in\R^2:\ \bm k\cdot\bm\lambda\in2\pi\Z\text{ for all }\bm\lambda\in\Per\}\) is the dual lattice, which consists of
the wave vectors of the functions on \(\T^2\), and \(\av {\bm k}=(1+|\bm k|^2)^{1/2}\).
\item[(H3)] \(b\in C^\infty(\T^2)\) is not constant, and \(\Qw(b)<1\), where \(\Qw(b)\) is the wall
quotient defined in~\eqref{eq:Qintro} below.
\end{description}
Thus~(H2) is a condition on the position of the lattice relative to the \(x\)-axis. Let \(\bm l,\bm l'\) be a basis
of \(\Perd\). Then~(H2) says that \(l_1'\ne0\) and that the number \(l_1/l_1'\) satisfies the
classical Diophantine condition with the exponent \(\tau_D\). If the lattice is turned by an angle \(\phi\), this number
is a nonconstant fractional linear function of \(\tan\phi\), so that almost every rotation of a given lattice
satisfies~(H2) for every \(\tau_D>1\). For the square lattice with the flow in the direction \((1,-\rho)\), as in our
examples, the wave vector \(\bm k\) with the coordinates \((m,n)\in\Z^2\) along the periods has
\(k_1=(m-\rho n)/(1+\rho^2)^{1/2}\), so that~(H2) is the classical condition on \(\rho\), which quadratic
irrationals satisfy with \(\tau_D=1\). In
particular, under~(H2) no period is parallel to the flow. To state~(H3), let \(\rate_U=-U'/U>0\), and let \(v_b\) be the solution of the linear
elliptic problem
\begin{equation}\label{eq:vbintro}
\nabla\cdot\bigl(U(z)^2\grad v_b\bigr)=0\quad\text{in }\T^2\times(-d,0),\qquad v_b|_{z=-d}=0,\qquad v_b|_{z=0}=b .
\end{equation}
The function \(\varepsilon v_b\) is the vertical displacement of the invariant tori to first order in
\(\varepsilon\). Put
\begin{equation}\label{eq:Qintro}
N_b(z)=\frac1{\area}\int_{\T^2}\bigl(\partial_xv_b(x,y,z)\bigr)^2\dd x\dd y,\qquad
\Qw(b)=\sup_{-d<z\le0}\frac{2\,\rate_U(z)\,N_b(z)}{N_b'(z)} .
\end{equation}
We show in Section~\ref{sec:wallcondition} that \(N_b\) and \(N_b'\) are positive on \((-d,0]\) and
that \(\Qw(b)\) is finite. Since \(\varepsilon U\partial_xv_b\) is the vertical velocity to first order, the
condition \(\Qw(b)<1\) says that the mean square of the first-order vertical velocity on the
horizontal planes, \(U^2N_b\), increases towards the top wall at a definite rate:
\((U^2N_b)'\ge c\,U^2N_b'\) for some \(c>0\). The condition is discussed further in
Section~\ref{sec:introwall}. It holds for every nonconstant \(b\) if, for instance, \(U\) is
convex.

Let
\begin{equation}\label{SE:eq:Bernoulli}
\psi_0(z)=\int_{-d}^zU(\zeta)\dd\zeta,\qquad s_*=\psi_0(0),\qquad
H(s)=\frac12\,U(Z_0(s))^2\quad(0\le s\le s_*),
\end{equation}
where \(Z_0\colon[0,s_*]\to[-d,0]\) is the inverse of \(\psi_0\). Then \(\psi_0\) is the flux
function of the shear flow, normalised to vanish at the bottom, and
\(\frac12|\bm u_0|^2=H(\psi_0)\). Note that \(H'(s)=U'(Z_0(s))<0\).

\begin{theorem}\label{thm:main}
Assume \textup{(H1)--(H3)}. There is \(\varepsilon_0>0\) such that, for every \(\varepsilon\) with
\(0<|\varepsilon|<\varepsilon_0\), the Euler equations~\eqref{SE:eq:euler} in the domain
\(\Omega_\varepsilon\) have a solution
\((\bm u_\varepsilon,p_\varepsilon)\in C^\infty(\overline{\Omega_\varepsilon})\) with the following
properties.
\begin{enumerate}[label=\textup{(\roman*)}]
\item \emph{Invariant tori.} There is a function
\(\psi_\varepsilon\in C^\infty(\overline{\Omega_\varepsilon})\) with
\(\bm u_\varepsilon\cdot\grad\psi_\varepsilon=0\), \(\partial_z\psi_\varepsilon>0\),
\(\psi_\varepsilon=0\) on the bottom wall and \(\psi_\varepsilon=s_*\) on the top wall. Thus the
level sets \(\{\psi_\varepsilon=s\}\), \(0\le s\le s_*\), are graphs over \(\T^2\) which are
invariant under the flow and fill \(\overline{\Omega_\varepsilon}\).
\item \emph{Clebsch representation.} There is a smooth function \(\alpha_\varepsilon\) on the covering
\(\{(x,y,z)\in\R^3:-d\le z\le\varepsilon b(x,y)\}\) of \(\overline{\Omega_\varepsilon}\) such that
\(\alpha_\varepsilon-y\) is periodic in \((x,y)\), and
\(\bm u_\varepsilon=\grad\alpha_\varepsilon\times\grad\psi_\varepsilon\).
\item \emph{Quasi-periodic motion.} On every torus \(\{\psi_\varepsilon=s\}\) there are smooth
coordinates \(\bm\theta\in\T^2=\R^2/\Per\), depending smoothly on \(s\), in which the flow is
\(\dot{\bm\theta}=(\nu_\varepsilon(s),0)\), with \(\nu_\varepsilon(s)>0\). In particular every
streamline is dense in its torus, and the flows on all the tori are conjugate to the same linear flow, up to a
change of the time scale.
\item \emph{Bernoulli function and vorticity.}
\(\frac12|\bm u_\varepsilon|^2+p_\varepsilon=H(\psi_\varepsilon)\), with \(H\) given
by~\eqref{SE:eq:Bernoulli}, and
\[
\bm u_\varepsilon\times(\nabla\times \bm u_\varepsilon)=H'(\psi_\varepsilon)\grad\psi_\varepsilon\ne0
\quad\text{in }\overline{\Omega_\varepsilon}.
\]
In particular the vorticity vanishes nowhere and is nowhere parallel to the velocity, and the
vortex lines lie on the same tori as the streamlines.
\item \emph{Closeness to the shear flow.} Extend \(U\) to a smooth positive function on \([-d,1]\).
For every integer \(m\ge0\) there is a \(C_m \ge 0\) such that
\[
\|\bm u_\varepsilon-\bm u_0\|_{C^m(\overline{\Omega_\varepsilon})}
+\|\psi_\varepsilon-\psi_0\|_{C^{m}(\overline{\Omega_\varepsilon})}\le C_m|\varepsilon|
\qquad\text{for }0<|\varepsilon|<\varepsilon_0 .
\]
\item \emph{Dependence on all variables.} Let \(z=Z_\varepsilon(x,y,s)\) be the equation of the torus
\(\{\psi_\varepsilon=s\}\). The vertical component of the velocity satisfies
\begin{equation}\label{eq:verticalvelocity}
u_{\varepsilon,z}\bigl(x,y,Z_\varepsilon(x,y,s)\bigr)
=\varepsilon\,U(z)\,\partial_xv_b(x,y,z)\big|_{z=Z_0(s)}+O(\varepsilon^2)
\end{equation}
as \(\varepsilon\to0\), uniformly in \((x,y,s)\); the leading term does not vanish identically. 
A horizontal translation leaves the flow invariant if and only if it leaves \(b\) invariant. For
\(\bm v\in\R^2\), we have \((\bm v\cdot\grad)\bm u_\varepsilon\equiv0\) in \(\Omega_\varepsilon\) if and only if \(\bm v\cdot\grad b\equiv0\).
In particular, if \(\bm v\cdot\grad b\not\equiv0\) for every \(\bm v\in\R^2\setminus\{\bm 0\}\), then the velocity depends on all
three variables, and the flow has no continuous Euclidean symmetry.
\end{enumerate}
Moreover, the function \(Z_\varepsilon\) is the unique solution, in a neighbourhood of an explicit
approximate solution, of a boundary value problem for a scalar equation on \(\T^2\times[0,s_*]\) (see
Propositions~\ref{prop:Ueps} and~\ref{prop:uniq}), and it has an asymptotic expansion in powers of
\(\varepsilon\) to every order: there are functions
\(v_j\in C^\infty(\T^2\times[0,s_*])\), \(j\ge2\), such that for all integers \(N\ge1\) and \(m\ge0\)
\[
\Bigl\|Z_\varepsilon-Z_0-\varepsilon v_b(\cdot,Z_0)-\sum_{j=2}^N\varepsilon^j v_j\Bigr\|_{C^m(\T^2\times[0,s_*])}
\le C_{N,m}|\varepsilon|^{N+1} 
\]
for \(0<|\varepsilon|<\varepsilon_0\).
\end{theorem}

We make some comments on the result.

\emph{Magnetohydrostatics.} In the interpretation described above, the theorem gives smooth
magnetohydrostatic equilibria in the prescribed domain \(\Omega_\varepsilon\), with a foliation by flux
tori, pressure \(-H(\psi_\varepsilon)\) with nowhere vanishing gradient, and the same irrational
rotational transform on every flux surface. In contrast to the equilibria
of~\cite{GomezSerranoLiehrTaylor26,Landreman26,deLacySato26,EncisoPenafielPeraltaSalas26}, the boundary is prescribed
here, within the class of small perturbations of a plane which satisfy~\textup{(H3)}. On the other hand, the domain
is a topological torus in the sense of~\cite{Weitzner14}, that is, a slab with periodic identifications, and not a
solid torus in \(\R^3\): there is no magnetic axis, and the flux surfaces are graphs over the horizontal torus. A version of Theorem~\ref{thm:main} which applies in the toroidal case will be presented by the authors in a companion paper.

\emph{The hypotheses.} The Diophantine condition is needed to straighten the flow on the tori at the states which occur in the proof, which are not solutions, and it
controls the small divisors in the linearised problem. The upper bound \(\tau_D\le\frac32\) allows us to work in a
scale of spaces in which one derivative across the tori is counted as five derivatives along them
(Section~\ref{sec:recovery}). For larger exponents this weight has to be increased; see Remark~\ref{rem:taurange}. A modified version of the proof still goes through in this case, but to simplify the notation and show the main ideas, we have only written it out in full under the condition $\tau_D\le \frac32$. The
sign condition in~(H1) means that the speed decreases towards the non-flat wall; equivalently, by
the reflection \(z\mapsto-z\), the non-flat wall is the one at which the fluid moves more slowly. It enters, together
with~(H3), in the positivity of the second variation of the energy functional of which our equation
is the Euler--Lagrange equation. Condition~(H3) is sufficient for this positivity. We show in
Proposition~\ref{prop:necessary} that the positivity fails if \(N_b'-2\rate_UN_b+2\rate_UG_b\) is negative at some height,
where \(G_b\ge0\) is given by~\eqref{eq:Jb}. If this quantity is positive on \((-d,0]\), the second variation is still
positive, in the weighted form which we use, and the theorems remain valid with this weaker condition in place of~(H3);
the proof is longer, and we only outline it (Remark~\ref{rem:weakerwall}). We do not know whether solutions exist when this weaker condition fails and \(b\) depends on both variables. The constant \(\varepsilon_0\) depends on \(\Per\), \(U\), \(d\) and \(b\), and we do not
estimate it.

\emph{Walls depending on one direction.} If \(b\) is a function of \(\bm k\cdot(x,y)\) for some
\(\bm k\in\Perd\), the flows of Theorem~\ref{thm:main} are invariant under translations in the direction
orthogonal to \(\bm k\). For such flows the velocity components along \(\bm k\) and \(\bm e_z\) have a stream function \(\Psi(\xi,z)\), where
\(\xi=\bm k\cdot(x,y)/|\bm k|\), the third component and the Bernoulli function are functions \(W(\Psi)\) and \(\tilde H(\Psi)\) of \(\Psi\), and
the Euler equations reduce to the elliptic equation
\(\Delta_{(\xi,z)}\Psi=\tilde H'(\Psi)-W(\Psi)W'(\Psi)\). Here \(\tilde H\) is determined by \(U\), and \(W\) by the direction of the flow on
the tori: on each streamline the mean of \(W/\partial_z\Psi\) over a period in \(\xi\) has the same value as for the shear flow.
This problem can be solved
by the implicit function theorem, provided that \(k_1\ne0\), without the Diophantine condition and without any
condition on \(\Qw(b)\). The content of the
theorem lies in the case where \(b\) is not of this form, that is, where the wave vectors \(\bm k\) with
\(\hat b_{\bm k}\ne0\) span \(\R^2\); then the flow has no continuous Euclidean symmetry, by~(vi).

\emph{Earlier results for non-flat walls.} Steady flows of an ideal fluid over a non-flat wall or bottom have been
studied in several settings. In two dimensions and for a fixed wall, Wirosoetisno and
Vanneste~\cite{WirosoetisnoVanneste05} showed that a parallel flow without stagnation points in a periodic channel
persists under small deformations of the walls, within the class of flows whose vorticity is a rearrangement of the
original one; see also~\cite{ConstantinDrivasGinsberg21}. For a density-stratified fluid in a two-dimensional channel
with a small localised obstacle on the bottom, Mielke~\cite{Mielke86} described all small steady flows for Froude
numbers near the critical one by means of a centre-manifold reduction; there the number of solutions depends on the
Froude number and the size of the obstacle. For irrotational flows with a free surface over a periodic bottom, the
two-dimensional theory goes back to Gerber, Moiseev and Krasovskii; see~\cite{HewgillReederShinbrot81,Shinbrot81}.
Shinbrot~\cite{Shinbrot80} treated doubly periodic bottoms which are nearly flat: with surface tension there is a
unique periodic flow for all but a sequence of Froude numbers, whereas without surface tension the exceptional Froude
numbers are dense. For rotational flows with a free surface over a small three-dimensional irregularity of the bottom
(an oblique ridge, or a hump in a channel with side walls), Freds{\o}e~\cite{Fredsoe74} solved the linearised problem by
Fourier transforms and compared the waves downstream of the irregularity with experiments.
Theorem~\ref{thm:main} concerns the nonlinear problem for a rotational flow and a doubly periodic
wall, without a free surface.

\subsection{The wall condition}\label{sec:introwall}
For a single Fourier mode, \(b(x,y)=\cos(\bm k\cdot(x,y))\) with \(\bm k\in\Perd\setminus\{\bm 0\}\), the function \(v_b\) is a product
\(h_k(z)\cos(\bm k\cdot(x,y))\), where \(k=|\bm k|\) and
\[
(U^2h_k')'=k^2U^2h_k,\qquad h_k(-d)=0,\qquad h_k(0)=1,
\]
and the quotient in~\eqref{eq:Qintro} is \(\rate_UT_k\) with \(T_k=h_k/h_k'\). For a general wall the
quotient is a convex combination of these functions. Since \(T_k\) decreases with \(k\), the lowest
frequencies are the critical ones. Let
\[
\Kmin=\min\{|\bm k|:\ \bm k\in\Perd\setminus\{\bm 0\}\}
\]
be the length of the shortest nonzero wave vector, so that \(\Kmin=1\) for the square lattice. The following statements are proved in
Section~\ref{sec:wallcondition}.

\begin{proposition}\label{prop:introwall}
Assume \textup{(H1)}, and suppose that \(k_1\ne0\) for every \(\bm k\in\Perd\setminus\{\bm 0\}\), that is, that no period is
parallel to the flow.
\begin{enumerate}[label=\textup{(\roman*)}]
\item \(\Qw(b)\le\max_{[-d,0]}\rate_UT_{\Kmin}\) for every nonconstant \(b\in C^\infty(\T^2)\), with equality for
\(b=\cos(\bm k\cdot(x,y))\), \(|\bm k|=\Kmin\).
\item If \(U''\ge-\Kmin^2\,U\) on \([-d,0]\), in particular if \(U\) is convex, then \(\Qw(b)<1\) for every nonconstant
\(b\in C^\infty(\T^2)\).
If \(\max\rate_U\cdot\tanh(\Kmin d)<\Kmin\), then again \(\Qw(b)<1\) for every nonconstant \(b\in C^\infty(\T^2)\).
\item If \(b\) is nonconstant and, for some \(k>0\), the Fourier coefficients \(\hat b_{\bm k}\) vanish for \(0<|\bm k|<k\), then
\(\Qw(b)\le k^{-1}\max\rate_U\). Hence, for every \(U\), the condition \(\Qw(b)<1\) holds for all
nonconstant walls with sufficiently short periods.
\end{enumerate}
\end{proposition}

\noindent Thus~(H3) holds for every such lattice, every depth and all nonconstant walls if the profile is convex, for
instance if the shear is exponential, \(U(z)=e^{-\rate z}\) with \(\rate>0\), or linear. On the other hand, it
can fail for steep shears; see Section~\ref{sec:exwall}. For a given profile, the condition is more restrictive for
lattices with long periods, for which \(\Kmin\) is small.

\subsection{Water waves}\label{sec:introwaves}
In the water wave problem the upper boundary is a free surface. For a function \(\eta>-d\) on \(\T^2\) let
\[
\Omega_\eta=\bigl\{(x,y,z)\in\T^2\times\R:\ -d<z<\eta(x,y)\bigr\},
\]
so that \(\Omega_\varepsilon=\Omega_{\varepsilon b}\) in~\eqref{SE:eq:domain}. The steady water wave problem, with gravity
and surface tension, is to find a surface \(\eta\), a velocity field \(\bm u\) and a pressure \(p\) such that, in the
dimensionless variables of Section~\ref{sec:introsetting},
\begin{equation}\label{eq:waterwaves}
\begin{gathered}
(\bm u\cdot\grad)\bm u+\grad p+\mathfrak g\,\bm e_z=0,\qquad\nabla\cdot \bm u=0\qquad\text{in }\Omega_\eta,\\
\bm u\cdot \bm n=0\quad\text{on }\{z=-d\}\text{ and on }\{z=\eta\},\qquad p=-\mathfrak s\curv(\eta)\quad\text{on }\{z=\eta\},
\end{gathered}
\end{equation}
where
\[
\curv(\eta)=\nabla\cdot\frac{\grad\eta}{\sqrt{1+|\grad\eta|^2}}
\]
is twice the mean curvature of the surface, the pressure is measured relative to the pressure of the atmosphere, and
\begin{equation}\label{eq:groups}
\mathfrak g=\frac{g L}{V^2},\qquad\mathfrak s=\frac{\sigma}{\varrho V^2L} .
\end{equation}
Here \(g\) is the acceleration due to gravity and \(\sigma\) is the coefficient of surface tension. The
equations describe waves of permanent form in a frame of reference which moves with the wave. We call \(\mathfrak g\) and \(\mathfrak s\) the \emph{gravity parameter} and the \emph{surface tension parameter}. The same scaling,
in which the periods set the unit of length and the speed of the stream the unit of velocity, is used by Reeder and
Shinbrot~\cite{ReederShinbrot81}, whose parameters are \(1/\mathfrak g\) and \((\mathfrak g/\mathfrak s)^{1/2}\) in our notation, and, without
surface tension, by Iooss and Plotnikov~\cite{IoossPlotnikov09}, whose parameter is \(\mathfrak g\). The parameters formed with the
depth \(h=dL\) of the shear flow, which are common for water of finite depth, are \(g h/V^2=d\,\mathfrak g\) and
\(\sigma/(\varrho V^2h)=\mathfrak s/d\); the first one is \(\Fr^{-2}\), where \(\Fr=V/(gh)^{1/2}\) is the Froude number, and
the second one is often called the Weber number. In the examples we use the Froude number
\(\Fr=(d\,\mathfrak g)^{-1/2}\) and the Bond number \(\Bo=\sigma/(\varrho g h^2)=\mathfrak s/(d^2\mathfrak g)\), in the
form which is common for water waves. Thus the problem is determined by the lattice \(\Per\), by \(d\) and
the function \(U\), and by the two numbers \(\mathfrak g\) and \(\mathfrak s\). For a given fluid, \(g\), \(\sigma\) and \(\varrho\)
are fixed, and \(\mathfrak g\) and \(\mathfrak s\) determine the scale and the speed: with the capillary length
\(\ell_c=(\sigma/(\varrho g))^{1/2}\),
\begin{equation}\label{eq:scales}
L=\ell_c\Bigl(\frac{\mathfrak g}{\mathfrak s}\Bigr)^{1/2},\qquad V=(g\ell_c)^{1/2}(\mathfrak g\mathfrak s)^{-1/4},\qquad h=dL .
\end{equation}
Hence varying \(\mathfrak g\) and \(\mathfrak s\) amounts to varying the speed of the stream and the size of the periodic cell, while the
shape of the lattice, the ratio of the depth to the periods and the shape of the profile stay fixed.
For all \(\mathfrak g\) and \(\mathfrak s\), the shear flow~\eqref{SE:eq:shear} with \(\eta=0\) and
\(p=-\mathfrak gz\) is a solution, and we look for waves of small amplitude on this flow, with \(\mathfrak g\) and \(\mathfrak s\) as bifurcation
parameters.

Doubly periodic waves have been studied extensively in the irrotational case. The first gravity-capillary waves,
constructed by Reeder and Shinbrot~\cite{ReederShinbrot81}, are symmetric with respect to reflections in two orthogonal
vertical planes, one of which contains the direction of propagation, and their periodic cell is a symmetric diamond;
waves of this kind were also obtained by Groves and Mielke~\cite{GrovesMielke01}. Waves for general lattices, which
need not have these symmetries, were constructed by Craig and Nicholls~\cite{CraigNicholls00} and by Groves and
Haragus~\cite{GrovesHaragus03}; see also Nilsson~\cite{Nilsson19}. Without surface tension the problem has small
divisors, and it was solved by Iooss and
Plotnikov by means of a Nash--Moser iteration, first for symmetric waves~\cite{IoossPlotnikov09} and then for
asymmetric ones~\cite{IoossPlotnikov11}. With vorticity, doubly periodic waves are known over Beltrami
flows~\cite{LokharuSethWahlen20,GrovesNilssonPasqualiWahlen24}, where global branches have also been
constructed~\cite{HilderToWahlen26}, and for small vorticity~\cite{SethVarholmWahlen24}. Over a Beltrami flow the
problem is not invariant under reflections in vertical planes, whereas the waves of~\cite{SethVarholmWahlen24} are
symmetric; symmetric waves over a non-uniform shear flow are subject to the obstruction
of~\cite{SethVarholmWahlenWeber26} mentioned above. The waves constructed below are perturbations of the shear
flow~\eqref{SE:eq:shear}, whose vorticity is not required to be small and is orthogonal to the velocity. They are
genuinely three-dimensional, and they are not symmetric with respect to any vertical plane.

Consider first the linearised problem. Let \(T_k=h_k/h_k'\) be as in Section~\ref{sec:introwall}, and for \(\bm k\in\Perd\) put
\begin{equation}\label{eq:N0intro}
N_0(\bm k)=\frac{k_1^2}{|\bm k|^2}\,\frac1{T_{|\bm k|}(0)}\quad(\bm k\ne\bm 0),\qquad
N_0(\bm 0)=\Bigl(\int_{-d}^0\frac{U(0)^2}{U(z)^2}\dd z\Bigr)^{-1} .
\end{equation}
For \(\bm k\ne\bm 0\) the first factor is the square of the cosine of the angle between the wave vector and the direction of the flow, and the second one
depends only on \(|\bm k|\) and on the function \(-U'/U\). The linearisation of~\eqref{eq:waterwaves} at the shear flow has a solution whose surface is \(\cos(\bm k\cdot(x,y))\), with \(\bm k\ne\bm 0\), if and only
if the \emph{dispersion relation} \(N_0(\bm k)=\mathfrak g+\mathfrak s|\bm k|^2\) holds; for a uniform stream this is the classical relation
\(k_1^2=(\mathfrak g+\mathfrak s|\bm k|^2)|\bm k|\tanh(|\bm k|d)\). We consider waves which are generated by two wave vectors, and
assume the following.
\begin{description}[leftmargin=12mm,labelwidth=10mm,style=sameline,font=\normalfont]
\item[(F1)] \(\bm k_1,\bm k_2\) form a basis of the dual lattice \(\Perd\), and there are \(\mathfrak g_0>0\) and \(\mathfrak s_0>0\) such that
\(\mathfrak g_0+\mathfrak s_0|\bm k_j|^2=N_0(\bm k_j)\), \(j=1,2\).
\item[(F2)] \(N_0(\bm k)\ne \mathfrak g_0+\mathfrak s_0|\bm k|^2\) for every \(\bm k\in\Perd\setminus\{\pm \bm k_1,\pm \bm k_2\}\), including \(\bm k=\bm 0\).
\item[(F3)] \(\beta\in\R\) is not an integer multiple of \(\frac\pi2\), and \(\Qw(b_\beta)<1\) for the function
\(b_\beta(x,y)=\cos\beta\cos(\bm k_1\cdot(x,y))+\sin\beta\cos(\bm k_2\cdot(x,y))\).
\end{description}
Thus \((\mathfrak g_0,\mathfrak s_0)\) are the values of the gravity and surface tension parameters at which the two waves with the wave vectors \(\bm k_1\) and \(\bm k_2\)
are both steady; we write \(\Fr_0=(d\,\mathfrak g_0)^{-1/2}\) and \(\Bo_0=\mathfrak s_0/(d^2\mathfrak g_0)\) for the corresponding Froude and Bond numbers.
These values are unique: since \(N_0(\bm k)\) depends on the direction of \(\bm k\) through \(k_1^2\), two linearly independent wave vectors of
the same length cannot satisfy the dispersion relation for the same \((\mathfrak g,\mathfrak s)\) under~\textup{(H2)}
(Lemma~\ref{lem:lengths}), so that \(|\bm k_1|\ne|\bm k_2|\). Condition~\textup{(F2)} says that there are no further resonances. For \(\bm k=\bm 0\) it refers to the problem in which the
Bernoulli function and the flux of the shear flow are kept fixed: a constant displacement of the surface is then a
solution of the linearised problem if and only if \(N_0(\bm 0)=\mathfrak g\), which is the condition for critical flow, whereas
in~\eqref{eq:waterwaves} itself the level of a flat surface is arbitrary. To first order the surface of the waves is \(\varepsilon b_\beta\), so that the two basic waves have the amplitudes
\[
(\varepsilon_1,\varepsilon_2)=\varepsilon\,(\cos\beta,\sin\beta).
\]
Thus \(|\varepsilon|\) is the size of this pair, the angle \(\beta\) gives its direction, and neither amplitude vanishes.
The second part of~\textup{(F3)} is the wall condition~\textup{(H3)} for the wall \(b_\beta\).

\begin{theorem}\label{thm:waves}
Assume \textup{(H1)}, \textup{(H2)} and \textup{(F1)--(F3)}. There is \(\varepsilon_0>0\) such that, for every
\(\varepsilon\) with \(0<|\varepsilon|<\varepsilon_0\), there are parameters \(\mathfrak g_\varepsilon>0\) and \(\mathfrak s_\varepsilon>0\), an even
function \(\eta_\varepsilon\in C^\infty(\T^2)\) and a solution
\((\bm u_\varepsilon,p_\varepsilon)\in C^\infty(\overline{\Omega_{\eta_\varepsilon}})\) of the water wave
problem~\eqref{eq:waterwaves} with \(\eta=\eta_\varepsilon\), \(\mathfrak g=\mathfrak g_\varepsilon\) and \(\mathfrak s=\mathfrak s_\varepsilon\), with the
following properties.
\begin{enumerate}[label=\textup{(\roman*)}]
\item \emph{The surface.} The components of \(\eta_\varepsilon\) along the two basic waves are prescribed,
\begin{equation}\label{eq:wavenormalisation}
\frac2{\area}\int_{\T^2}\eta_\varepsilon\cos(\bm k_1\cdot(x,y))\dd x\dd y=\varepsilon\cos\beta,\qquad
\frac2{\area}\int_{\T^2}\eta_\varepsilon\cos(\bm k_2\cdot(x,y))\dd x\dd y=\varepsilon\sin\beta,
\end{equation}
and \(\|\eta_\varepsilon-\varepsilon b_\beta\|_{C^m(\T^2)}\le C_m\varepsilon^2\) for every \(m\ge0\).
\item \emph{The parameters.} \(|(\mathfrak g_\varepsilon,\mathfrak s_\varepsilon)-(\mathfrak g_0,\mathfrak s_0)|\le C\varepsilon^2\), and \(\mathfrak g_\varepsilon\) and
\(\mathfrak s_\varepsilon\) are even functions of \(\varepsilon\).
\item \emph{The flow.} The statements \textup{(i)--(v)} of Theorem~\ref{thm:main} hold in \(\Omega_{\eta_\varepsilon}\),
with the free surface in place of the top wall and with \(\frac12|\bm u_\varepsilon|^2+p_\varepsilon+\mathfrak g_\varepsilon z=H(\psi_\varepsilon)\)
in~\textup{(iv)}. In particular, the fluid domain is filled by invariant tori on which the flow is conjugate to the linear flow
of Theorem~\ref{thm:main}\textup{(iii)}, the
surface is one of them, and the vorticity is nowhere zero and nowhere parallel to the velocity. The vertical velocity
satisfies~\eqref{eq:verticalvelocity} with \(b_\beta\) in place of \(b\).
\item \emph{Symmetries.} The wave is invariant under the rotation by the angle \(\pi\) about the \(z\)-axis combined with a
reversal of the flow:
\begin{equation}\label{eq:halfturn}
\bm u_\varepsilon(-x,-y,z)=\bigl(u_{\varepsilon,x},u_{\varepsilon,y},-u_{\varepsilon,z}\bigr)(x,y,z),\qquad
p_\varepsilon(-x,-y,z)=p_\varepsilon(x,y,z).
\end{equation}
There is no \(\bm v\in\R^2\setminus\{\bm 0\}\) with \((\bm v\cdot\grad)\bm u_\varepsilon\equiv0\) in \(\Omega_{\eta_\varepsilon}\), so
that the velocity depends on all three variables, and the wave has no continuous Euclidean symmetry.
\item \emph{Uniqueness and dependence on the amplitudes.} In the variables of Section~\ref{sec:formulation}, the wave
is the unique solution in a neighbourhood of an explicit approximate solution, among the even solutions
with~\eqref{eq:wavenormalisation}; see Proposition~\ref{prop:waveuniq}. It has an asymptotic expansion in powers of
\(\varepsilon\) to every order, and it depends continuously on \((\varepsilon,\beta)\); see
Proposition~\ref{it:prop:solution}.
\end{enumerate}
\end{theorem}

We make some comments on this result.

\emph{The parameters.} The two amplitudes \(\varepsilon_1=\varepsilon\cos\beta\) and \(\varepsilon_2=\varepsilon\sin\beta\), which are measured in units of
\(L\), are free, and the gravity and surface tension parameters, or equivalently the Froude and Bond numbers, are
determined by them. In the irrotational theory this role is usually played by the two components of
the velocity of the wave~\cite{CraigNicholls00}. Here the direction of the flow relative to the periods is fixed by the
Diophantine condition, and the remaining freedom is in the scale and in the speed of the stream, that
is, in \(\mathfrak g\) and \(\mathfrak s\). The number \(\varepsilon_0\) can be chosen uniformly for \(\beta\) in a compact set of
angles as in~\textup{(F3)} on which \(\Qw(b_\beta)\) is bounded away from one (Proposition~\ref{it:prop:solution}). Thus
the waves exist for all pairs of amplitudes \((\varepsilon_1,\varepsilon_2)\) of size less than \(\varepsilon_0\) in a closed
sector of such directions, which meets the two axes only at the origin; the directions in which one of the amplitudes
vanishes are excluded, as in~\cite{IoossPlotnikov11}.

\emph{The hypotheses.} For the waves the free surface takes the place of the prescribed wall. Thus~\textup{(H1)}
requires that the speed of the shear flow, in the frame of reference in which the wave is steady, decreases
strictly towards the surface. In particular the vorticity of the shear flow vanishes nowhere and has one sign, and
irrotational flows are excluded: the positivity on which the proof rests is proportional to \(-U'/U\), so that the
classical doubly periodic gravity-capillary waves on a uniform stream are not a limiting case of the theorem. We do
not know whether this restriction can be removed. Conditions~\textup{(F1)} and~\textup{(F2)} concern the function \(N_0\), which is determined by
the solutions \(h_k\) of a family of ordinary differential equations. They hold, for instance, for the square lattice with
the flow in the direction \((1,-\sqrt2)\), \(d=1\), \(\bm k_1=(1,-1)\), \(\bm k_2=(2,-3)\) and every profile \(U\) with
\(\frac7{50}\le-U'/U\le\frac{11}{50}\), a class which contains exponential profiles and a profile with constant
vorticity (Proposition~\ref{prop:band}). The last example does not contradict the non-existence results for
three-dimensional steady water waves with constant nonzero vorticity in~\cite{Wahlen14}: only the shear flow has
constant vorticity. The waves have the same Bernoulli function \(H\) as the shear flow, as a function of \(\psi\), and
their vorticity is not constant. For an arbitrary profile satisfying~\textup{(H1)} and almost every rotation of an arbitrary lattice they hold,
with suitable \(\bm k_1\) and \(\bm k_2\) (Proposition~\ref{prop:general}). In both cases \(\Qw(b_\beta)<1\) for every \(\beta\). We do not know whether~\textup{(F3)}
can be dispensed with. The two parameters act independently on the two basic waves because \(|\bm k_1|\ne|\bm k_2|\), and this is not an additional
assumption: it follows from~\textup{(H2)} (Lemma~\ref{lem:lengths}).

\emph{Symmetry.} In the irrotational theory, the simplest doubly periodic waves are symmetric with respect to
reflections in two orthogonal vertical planes, one of which contains the direction of
propagation~\cite{ReederShinbrot81,GrovesMielke01,IoossPlotnikov09}; see also~\cite{SethVarholmWahlen24} for small
nonzero vorticity. The waves of Theorem~\ref{thm:waves} have no such symmetry.
Indeed, suppose that the wave is invariant under a reflection in a vertical plane, possibly combined with a horizontal translation and a reversal of the velocity, and let \(S\) be the linear part of the reflection, which acts on \((x,y)\). Then \(S\)
maps the group \(\Per\) of periods of the wave to itself. Moreover, \(S\) maps the horizontal
velocity \((U(z),0)+O(\varepsilon)\) to itself, or its negative. Since only finitely many orthogonal maps preserve \(\Per\), it follows that
\(S\) maps the \(x\)-axis to itself for small \(|\varepsilon|\). Hence \(S\) is the reflection \((x,y)\mapsto(x,-y)\)
in the \(x\)-axis or, if the velocity is reversed, the reflection \((x,y)\mapsto(-x,y)\) in the \(y\)-axis. Since \(S\) is
orthogonal and preserves \(\Per\), it also preserves \(\Perd\), which contradicts \textup{(H2)}. This is consistent with the obstruction for symmetric waves
in~\cite{SethVarholmWahlenWeber26}. The symmetry~\eqref{eq:halfturn} comes from working with even functions; the
phases of the basic waves can always be removed by a translation.

\emph{Relation to the wall problem.} If the surface of a wave of Theorem~\ref{thm:waves} is replaced by a rigid wall,
the velocity field \(\bm u_\varepsilon\), with the pressure \(p_\varepsilon+\mathfrak g_\varepsilon z\), is a solution of the wall problem
under this wall, and in the variables of Section~\ref{sec:formulation} it is the unique minimiser of the reduced
functional among the nearby states with the same trace on the upper boundary (Remark~\ref{rem:saddle}). The new difficulty in the water wave
problem is that the second variation of the relevant functional, which is positive in the wall problem, is
indefinite when the surface is free.

\subsection{Examples}\label{sec:intronumerics}
\begin{figure}
\centering
\includegraphics[width=\textwidth]{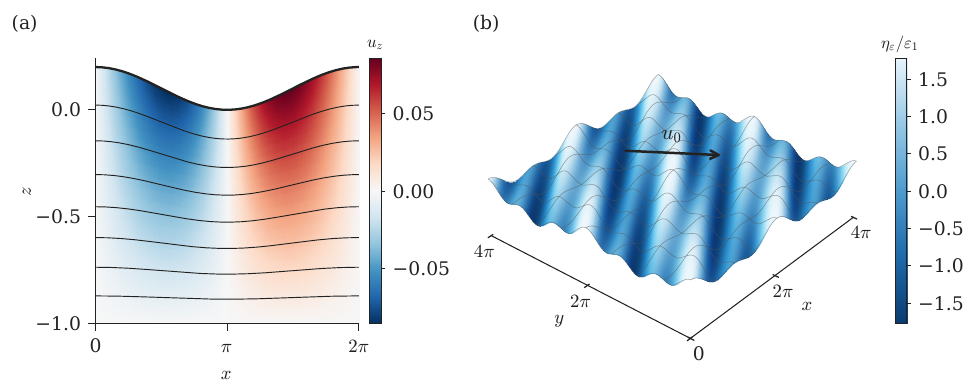}
\caption{The two examples in Section~\ref{sec:intronumerics}. (a) The wall problem: the vertical velocity
\(u_z\) and the intersections of nine invariant tori with the plane \(y=0\), for
\(\varepsilon=0.1\), drawn from the approximate solution \(\Zapp^{[8]}\). (b) The water wave: the surface elevation of the
approximate wave \(\Zw^{[7]}\) with the amplitudes \(\varepsilon_1=0.004\) and \(\varepsilon_2=0.0028\), divided by
\(\varepsilon_1\), over four cells of periods. The vertical scale is exaggerated, and the arrow shows the direction of the
shear flow.}\label{fig:example}
\end{figure}

For an exponential profile the terms of the asymptotic expansions of the height \(Z_\varepsilon\) of the invariant tori
can be computed in closed form, and we include two
examples in order to illustrate the theorems, both for the square lattice \(\Per=(2\pi\Z)^2\), in the coordinates of
Section~\ref{sec:introsetting} in which the flow has the direction \((1,-\rho)\). For the wall problem, let
\[
U(z)=e^{-z/5},\qquad d=1,\qquad\rho=\frac{\sqrt5-1}2,\qquad b(x,y)=\cos x+\cos y .
\]
Then (H1)--(H3) hold, with \(\tau_D=1\) and \(\Qw(b)=\max\rate_UT_1\approx0.131\). We computed the terms \(\varepsilon^jv_j\) of the
approximate solution~\eqref{eq:Zapp} with \(j\le8\): they are trigonometric polynomials in \((x,y)\) whose coefficients are finite sums of
powers of \(U(Z_0(s))\); see Appendix~\ref{app:numerics}. The flow for
\(\varepsilon=0.1\) is shown in Figures~\ref{fig:domain} and~\ref{fig:example}(a), and the coordinates
in which the flow on a torus is linear are shown in Figure~\ref{fig:coordinates}; all of them are drawn from the
approximate solution \(\Zapp^{[8]}\). For \(\varepsilon=0.1\) the size of the terms decreases from
\(0.2\) for \(j=1\) to \(10^{-6}\) for \(j=8\); see Figure~\ref{fig:terms} in Appendix~\ref{app:numerics}.

For the water waves we take the data of Proposition~\ref{prop:band} with the same profile,
\[
U(z)=e^{-z/5},\qquad d=1,\qquad\rho=\sqrt2,\qquad \bm k_1=(1,-1),\qquad \bm k_2=(2,-3).
\]
Then \(\mathfrak g_0\approx1.3759\) and \(\mathfrak s_0\approx0.1875\), that is, \(\Fr_0\approx0.853\) and \(\Bo_0\approx0.136\), and
\(\Qw(b_\beta)<1\) for every \(\beta\); see Example~\ref{ex:waves}. Figure~\ref{fig:example}(b) shows the surface of the
approximate wave \(\Zw^{[7]}\) of Proposition~\ref{it:prop:formal} with the amplitudes \(\varepsilon_1=0.004\) and \(\varepsilon_2=0.0028\); note that neither of the two crest patterns is aligned with the
flow. The first terms of the expansion of the parameters \((\mathfrak g_\varepsilon,\mathfrak s_\varepsilon)\) are given in
Appendix~\ref{app:numerics}.

We emphasise that the examples play no role in the proofs. The only computer-assisted steps are the
evaluations of explicit expressions in interval arithmetic in Proposition~\ref{prop:band}. The figures show approximate
solutions, that is, partial sums of the asymptotic expansions. By the theorems these differ from the solutions by a
term of the next order in \(\varepsilon\) when \(|\varepsilon|<\varepsilon_0\), but the examples say nothing about the
size of the constants \(\varepsilon_0\), and we do not claim that the amplitudes in the figures are below them.

\subsection{Strategy of the proof}
We now describe the main ideas, first for the wall problem.

\emph{Reduction to a scalar equation.} We write \(\bm u=\grad\alpha\times\grad\psi\) as in~(ii), where
\(\psi\) labels the invariant tori, and use \((x,y,\psi)\) as independent variables, as in the
semi-Lagrangian formulation of the two-dimensional water wave problem. There the stream function is used as the
vertical variable, and the unknown is the height of the
streamlines~\cite{DubreilJacotin34,ConstantinStrauss04}; see~\cite[Section~3.2]{HaziotHurStraussTolandWahlenWalshWheeler22}.
Here \(\psi\) takes the place of the stream function, and the second potential \(\alpha\) has no counterpart in two
dimensions. The unknowns are then the
height \(Z(\bm a,s)\), \(\bm a=(x,y)\), of the torus \(\{\psi=s\}\) and the function \(\alpha\) on a fixed domain, and
the wall enters only through the boundary condition \(Z=\varepsilon b\) at \(s=s_*\). The Euler
equations are the Euler--Lagrange equations of the functional
\(\int(\frac12|\bm u|^2+H(\psi))\) with respect to \(\alpha\) and \(\psi\). The equation for \(\alpha\) is a linear
elliptic equation on each torus, and we solve it once and for all. What remains is a single equation
\(\Fop(Z)=0\) with a Dirichlet condition, where \(\Fop\) is the gradient of a functional
\(\Ared\). Its linearisation at the shear flow is, on the Fourier mode in \((x,y)\) with the wave vector \(\bm k\ne\bm 0\),
\[
\hat\zeta_{\bm k}\longmapsto\frac{k_1^2}{|\bm k|^2}\Bigl(-\frac1U\bigl(U^2\hat\zeta_{\bm k}'\bigr)'+|\bm k|^2U\hat\zeta_{\bm k}\Bigr),
\]
in the variable \(z=Z_0(s)\). This is an elliptic operator multiplied by a factor which is not bounded
away from zero. By~(H2) the inverse exists, but it loses derivatives, and we therefore use a
Nash--Moser iteration.

\emph{The second variation.} The main difficulty is that the iteration requires the inverse of the
linearisation not only at the shear flow, but at all nearby states \(Z\), and with estimates. At
such a state the linearised operator differs from the one above by terms of size \(\varepsilon\),
which are not small compared with \(k_1^2\) when \(|\bm k|\) is large. The linearisation is
however symmetric, and our approach is to show that its quadratic form, the second variation of
\(\Ared\), is positive, with a lower bound which is sufficient to control the commutators. On each torus we introduce angles \(\bm\theta\) in which the flow is linear; this
is possible by a classical argument~\cite{Kolmogorov53,Sternberg57}, since the flow preserves an area
form and has a Diophantine rotation number. In the resulting coordinates \((\bm\theta,s)\), which are
analogous to the magnetic coordinates of plasma physics, the second variation at any state that
satisfies the equation for \(\alpha\) is given by an explicit formula
(Proposition~\ref{SE:prop:approxsquares}): it is the sum of three squares, minimised over an auxiliary function, and of a term
\(\int\Mass\,g^2\), where \(g\) is, up to the factor \(-|\grad\psi|\), the normal displacement of the tori and the
coefficient \(\Mass\) is
expressed through the second fundamental form of the tori and the components of the vorticity. It is important
that the formula holds at states that are not solutions, since these are the states that occur
in the iteration. At the shear flow \(\Mass=0\). At the states of interest \(\Mass\) is of size
\(\varepsilon\) and has no sign, but it is the derivative of a function along the flow, up to a
remainder whose mean over each torus is of size \(\varepsilon^2\) and can be computed: on the torus with the label
\(s\) it equals \(\varepsilon^2(2\rate_U/U)N_b'+O(|\varepsilon|^3s)\). The first term is positive by~(H1), and both terms vanish
at the flat wall \(s=0\), where \(N_b'\) has a simple zero. The oscillating part can
be absorbed by the squares, at a cost which is also of order \(\varepsilon^2\), and (H3) is the
condition that the balance is positive. The outcome is that the second variation controls
\(\varepsilon^2\int s\,g^2\) in addition to the squares (Theorem~\ref{SE:thm:coercivity}). The weight
\(s\) reflects the fact that \(\Mass\) vanishes at the flat wall.

\emph{Tame estimates and the iteration.} The coercivity estimate is the starting point for the
construction of an inverse of the linearised operator with tame estimates in a scale of Sobolev
spaces (Theorem~\ref{S4:thm:Hlin}). The squares control the solution in weak norms, with a loss of derivatives in the
angles which is due to the small divisors, but with constants which do not depend on \(\varepsilon\). Regularity in the
angles is obtained by commuting the equation with a Fourier multiplier; the commutators are not small, and they are
absorbed by interpolation. For this the multiplier is chosen to be constant near the frequencies at which the divisors
are small, and the resulting estimates are again uniform in \(\varepsilon\). Regularity in \(s\) is then recovered from the
equation, where each derivative
in \(s\) costs up to five derivatives in the angles because of the small divisors. Since the positivity of the second
variation is established only in a neighbourhood of the approximate solutions whose radius is of the order
\(\varepsilon^2\), the Nash--Moser iteration cannot be started
at the shear flow. As in the work of Iooss and Plotnikov on three-dimensional water
waves~\cite{IoossPlotnikov09}, we start it instead at an approximate solution, and we measure the increments in units of
\(\varepsilon^2\). Such approximate solutions exist to every order (Proposition~\ref{S6:prop:formal}); the one of the
second order suffices for the existence, and the higher orders give the asymptotic expansion. Finally, the positivity of the second
variation shows that \(\Ared\) is strictly convex near the approximate solutions, which gives
uniqueness, as in~\cite{BuffoniWahlen19, BuffoniSere25}.

\emph{Water waves.} In the same variables the water wave problem consists of the equation \(\Fop(Z)=0\) and a
nonlinear condition at \(s=s_*\), which states that the pressure on the free surface is balanced by the surface tension, and the solutions
are the critical points of the functional \(\Ared(Z)-\Sf(Z(\cdot,s_*))\), where \(\Sf\) is the potential energy of the surface due to
gravity and surface tension. Since the surface of the wave is, to first order, the wall \(\varepsilon b_\beta\), the results on the second
variation of \(\Ared\) apply, but only to variations which vanish on the surface. For variations of the surface itself,
the second variation of the full functional at the shear flow is the Fourier multiplier \(N_0(\bm k)-\mathfrak g_0-\mathfrak s_0|\bm k|^2\). It vanishes at the two
basic wave vectors, it is negative, of the order \(|\bm k|^2\), for large \(|\bm k|\), and it is positive at most at finitely many
wave vectors. In the linearised problem we split a variation, in the straight
angles of the current state, into a part vanishing on the surface and the extension of the surface variation defined
by the shear flow. In these variables the interaction between the two parts is of size \(\varepsilon\). Moreover, the second
variation of \(\Ared\) loses control only near the flat wall, at the rate of the weight \(s\) above, and there the extension of a
surface variation of high frequency is exponentially small. As a consequence the interaction is small in the energy norms,
the equation on the surface is a small perturbation of an invertible Fourier multiplier, and its signs play no role
(Section~\ref{sec:wavelinear}). The two basic waves are treated by a Lyapunov--Schmidt reduction, with \(\mathfrak g\) and \(\mathfrak s\) as
unknowns. The resulting tame inverse has the same structure as the one for the wall, and the same iteration applies.
Since the functional is not convex, uniqueness is proved differently, by an energy identity for the
difference of two solutions, in which the equation on the surface is tested with a reflection of the surface variation.

\subsection{Outline of the paper}
In Section~\ref{sec:formulation} we derive the equations in flux coordinates for both problems and introduce the
straight angles and the geometric coefficients. Section~\ref{sec:secondvariation} contains the formula
for the second variation and the conditional coercivity estimate. In Section~\ref{sec:shear} we study the
linearisations at the shear flow, formulate the dispersion relation and construct the approximate solutions. In Section~\ref{SE:sec:quadratic} we compute the
mean of \(\Mass\) to second order, analyse the wall condition and prove Proposition~\ref{prop:introwall}.
Sections~\ref{sec:scale} and~\ref{sec:linear} are devoted to the function spaces and to the inverse of the linearised
operator with Dirichlet conditions. Section~\ref{sec:NM} contains the iteration scheme, in a form which applies to both
problems, and the proof of Theorem~\ref{thm:main}. The linearised water wave problem is treated in
Section~\ref{sec:wavelinear}, and Theorem~\ref{thm:waves} is proved in Section~\ref{sec:waves}. Section~\ref{sec:examples} contains examples:
shear flows for which the wall condition holds or fails, and data for which \textup{(F1)--(F3)} hold. The computations for the examples are described in Appendix~\ref{app:numerics}.

\subsection*{Notation}
\emph{Vectors.} Points and vectors of the physical space \(\R^3\), of the horizontal plane \(\R^2\) and of the torus
\(\T^2\), and maps with values there, are written in bold type: the position \(\bm x=(x,y,z)\), the horizontal position
\(\bm a=(a_1,a_2)=(x,y)\), the velocity \(\bm u\), the wave vectors \(\bm k=(k_1,k_2)\), the unit vectors
\(\bm e_1,\bm e_2\) and the zero vector \(\bm 0\). We write \(k=|\bm k|\) for the length of a wave vector, and
\(\av{\bm k}=(1+|\bm k|^2)^{1/2}\).

\emph{Functions on the torus.} Functions on \(\T^2=\R^2/\Per\) are identified with functions on \(\R^2\) which are
periodic with respect to the lattice \(\Per\). We write \(\area\) for the area of a cell of periods, and
\(\av f\) denotes the mean of \(f\) over \(\T^2\); we write \(\av f_{\bm a}\) or \(\av f_{\bm\theta}\) when the
variable needs to be indicated. A bar on a coefficient, as in \(\bar M\), denotes its mean over \(\T^2\) at a fixed value of \(s\). The Fourier coefficients are
\(\hat f_{\bm k}=\av{fe^{-i\bm k\cdot\bm a}}\), where \(\bm k\) ranges over the dual lattice \(\Perd\); for a product or another compound expression the hat is placed over a bracket, as in \(\widehat{(fg)}_{\bm k}\). For the square
lattice \((2\pi\Z)^2\), \(\Perd=\Z^2\) and \(\area=4\pi^2\). We refer to the variables in \(\T^2\) as angles also when
the lattice is not the square one.

\emph{Derivatives.} For functions of the straight angles \(\bm\theta=(\theta_1,\theta_2)\) of
Section~\ref{SE:sec:straightening} we write \(\partial_1=\partial_{\theta_1}\) and \(\partial_2=\partial_{\theta_2}\);
derivatives with respect to other variables carry the variable as a subscript, as in \(\partial_{a_1}\) and
\(\partial_s\). A subscript \(s\) on a function also denotes its derivative with respect to \(s\), as in
\(Z_s=\partial_sZ\) and \(Z_{ss}=\partial_s^2Z\); likewise \(\psi_z=\partial_z\psi\) and \(\alpha_z=\partial_z\alpha\) for the functions
\(\psi\) and \(\alpha\) of Section~\ref{SE:sec:clebsch}. A prime denotes the derivative of a function of one variable, as in \(U'\). The gradient of a scalar function is \(\nabla\), with a subscript, as in \(\nabla_{\bm a}\), when the
variables need to be indicated. The divergence of a vector field \(\bm v\) is \(\nabla\cdot\bm v\), with the same
subscripts. The letter \(D\) denotes the derivative of a map: the Jacobian matrix of a map between
domains in Euclidean spaces, as in \(D\bm X\), and the Fr\'echet derivative of a map between function spaces, as in
\(D\Fop(Z)\). The values of a function \(f\) on \(\T^2\times I\), \(I=[0,s_*]\), at the two ends of \(I\) are written
\(f(\cdot,0)\) and \(f(\cdot,s_*)\).

\emph{Integrals and forms.} Integrals without indication of the domain are taken over \(\T^2\times I\) with respect to
the measure \(\mathrm d\bm\theta\dd s\). If \(\Qh(\cdot,\cdot)\) is a symmetric bilinear form, then \(\Qh[v]=\Qh(v,v)\) is the
corresponding quadratic form.

\emph{Expansions and indices.} The subscript \(0\) on a quantity which depends on the state marks its value at the shear flow. The coefficients
of an expansion in powers of \(\varepsilon\) carry the order as a superscript in round brackets,
\(F=F_0+\varepsilon F^{(1)}+\varepsilon^2F^{(2)}+\dotsb\); the term of order zero is the value at the shear flow. A
superscript in square brackets, as in \(\Zapp^{[N]}\), marks a partial sum of such an expansion. Other numerical
subscripts are indices.

\emph{Constants.} Generic positive constants, which may change from line to line, are denoted by \(c\) and \(C\), with
indices when needed.

\section{Flux coordinates and the reduced equation}\label{sec:formulation}

Both problems of the introduction concern flows in a domain
\[
\Omega_\eta=\bigl\{(x,y,z)\in\T^2\times\R:\ -d<z<\eta(x,y)\bigr\},
\]
where \(\eta>-d\) is a smooth function on \(\T^2=\R^2/\Per\): the given function \(\varepsilon b\) for the wall
problem, and the unknown surface elevation for the water waves. In this section we reformulate the
equations in \(\Omega_\eta\) as a single scalar equation on the fixed domain
\(\T^2\times I\), \(I=[0,s_*]\), together with a condition on \(\{s=s_*\}\), which is a Dirichlet
condition in the wall problem and a nonlinear boundary condition in the water wave problem. The unknown is the
height \(Z(\bm a,s)\) of the invariant surface with
flux label \(s\) above the horizontal position \(\bm a\in\T^2\). We also introduce the coordinates in
which the flow on each invariant surface is linear, and the coefficients that describe the geometry
of the surfaces in these coordinates. Throughout the section, \(U\) and \(\Per\) satisfy
\textup{(H1)} and \textup{(H2)}, although the Diophantine condition is only used in
Section~\ref{SE:sec:straightening}.
We write
\(\bm e_1=(1,0)\) and \(\bm e_2=(0,1)\) for the standard basis of \(\R^2\), and
\[
\mathsf R=\begin{pmatrix}0&1\\-1&0\end{pmatrix},
\]
so that \(\bm u_0=(U(z)\bm e_1,0)\) and \(\mathsf R\bm e_2=\bm e_1\).

\subsection{Clebsch potentials}\label{SE:sec:clebsch}
We look for the velocity field in the form
\begin{equation}\label{SE:eq:clebsch}
\bm u=\grad\alpha\times\grad\psi,\qquad \alpha=y+\alpha_{\rm per},
\end{equation}
where \(\psi\) and \(\alpha_{\rm per}\) are functions on \(\overline{\Omega_\eta}\), periodic
in \((x,y)\), with
\begin{equation}\label{SE:eq:gammabc}
\psi_z>0,\qquad \psi|_{z=-d}=0,\qquad \psi|_{z=\eta}=s_* .
\end{equation}
Such a field is divergence free and tangent to every level set of \(\psi\), in particular to both
boundary components. For the shear flow, \(\psi=\psi_0(z)=\int_{-d}^zU\) and \(\alpha=y\). 
The representation~\eqref{SE:eq:clebsch} generalises the stream function of planar flows. It goes back to
Euler~\cite[\S\S XLVI--LVI]{Euler1757}, who labelled the streamlines of a steady flow by two functions, wrote the
velocity as a multiple of the vector product of their gradients, and expressed the equations of motion through
the dependence of the Bernoulli function on these labels. Clebsch~\cite{Clebsch1857} derived the equations from
the variational principle below; see~\cite{GrimbergTassi21} for the history. The representation has been
rediscovered several times since~\cite{Yih57,GradRubin58,Keller96}, and it was used in the existence theory
of~\cite{BuffoniWahlen19, BuffoniSere25}.
The letters are those of magnetohydrostatics, where \(\psi\) denotes the flux label and the second potential,
which labels the field lines on a flux surface, is often denoted by \(\alpha\); see, for
instance,~\cite{Helander14}. If nothing depends on \(y\) and \(\alpha=y\), then \(\psi\) is the stream function of
the flow in the \((x,z)\)-plane.
The function \(\psi\) labels the invariant surfaces. The function
\(\alpha\) is multivalued on the torus, with fixed periods. If its restriction to a surface \(\{\psi=s\}\) has no critical
points, then its level sets wind around the surface in the direction of the \(x\)-axis; this is how the dynamics on
the tori are built into the ansatz. For the flows constructed here the restriction has no critical points, by the condition
\(1+\partial_{a_2}\chi>0\) of Proposition~\ref{prop:straightening}.

Let \(\bm\omega=\nabla\times \bm u\), and define the two residuals
\begin{equation}\label{SE:eq:residuals}
F_1=\grad\psi\cdot\bm\omega,\qquad
F_2=-\grad\alpha\cdot\bm\omega+H'(\psi).
\end{equation}
Expanding the triple product gives
\begin{equation}\label{SE:eq:forceidentity}
\bm u\times\bm\omega
=(\grad\alpha\cdot\bm\omega)\grad\psi-(\grad\psi\cdot\bm\omega)\grad\alpha
=(H'(\psi)-F_2)\grad\psi-F_1\grad\alpha .
\end{equation}
Hence, if \(F_1=F_2=0\), then \(\bm u\times\bm\omega=\grad H(\psi)\), which is the steady Euler equation
\((\bm u\cdot\grad)\bm u+\grad p=0\) with the pressure
\begin{equation}\label{SE:eq:pressure}
p=H(\psi)-\tfrac12|\bm u|^2.
\end{equation}
The equations \(F_1=F_2=0\) are the Euler--Lagrange equations of the functional of
Clebsch~\cite{Clebsch1857}, which in magnetohydrostatics is the variational principle of Grad and
Rubin~\cite{GradRubin58},
\begin{equation}\label{SE:eq:action}
\mathscr E(\alpha,\psi)
=\int_{\Omega_\eta}
\Bigl\{\tfrac12|\grad\alpha\times\grad\psi|^2
+H(\psi)\Bigr\}\dd x\dd y\dd z .
\end{equation}
More precisely, let \(\dot\alpha\) and \(\dot\psi\) be smooth and periodic in \((x,y)\), with
\(\dot\psi=0\) on both boundary components. The identity
\(\nabla\cdot(\bm v\times\bm w)=\bm w\cdot(\nabla\times\bm v)-\bm v\cdot(\nabla\times\bm w)\) and an integration by parts give
\begin{equation}\label{eq:firstvariation}
\frac{\dd}{\dd\tau}\mathscr E(\alpha+\tau\dot\alpha,\psi+\tau\dot\psi)\Big|_{\tau=0}
=\int_{\Omega_\eta}\bigl(F_1\,\dot\alpha+F_2\,\dot\psi\bigr)\dd x\dd y\dd z .
\end{equation}
There are no boundary terms: on the boundary \(\grad\psi\) is normal and \(\dot\psi\) vanishes.

\subsection{Flux coordinates}\label{SE:sec:graph}
Since \(\psi_z>0\), each level set \(\{\psi=s\}\) is a graph over \(\T^2\). We use
\(s\in I\) as the third coordinate and describe the surfaces by their height:
\begin{equation}\label{SE:eq:graphmap}
\bm X_Z(\bm a,s)
=(\bm a,Z(\bm a,s)),\qquad \bm a=(a_1,a_2)\in\T^2,\qquad \psi\circ \bm X_Z=s,
\qquad
Z_s>0.
\end{equation}
Here \(\bm a=(a_1,a_2)=(x,y)\) is the horizontal position; we use a separate letter because derivatives
with respect to \(\bm a\) are taken at fixed \(s\), and those with respect to \((x,y)\) at fixed \(z\).
The conditions~\eqref{SE:eq:gammabc} become
\begin{equation}\label{eq:Zbc}
Z(\bm a,0)=-d,\qquad
Z(\bm a,s_*)=\eta(\bm a).
\end{equation}
For the shear flow, \(Z=Z_0(s)\), the inverse of \(\psi_0\). In these coordinates the domain is
fixed, and the shape of the upper boundary has become a boundary value. Set
\[
\check\alpha=\alpha\circ \bm X_Z=a_2+\chi(\bm a,s),
\]
with \(\chi=\alpha_{\rm per} \circ \bm X_Z\) periodic. Since \(\grad\psi\circ \bm X_Z=Z_s^{-1}(-\grad_{\bm a}Z,1)\), a short computation gives
\begin{equation}\label{SE:eq:graphvelocity}
\begin{gathered}
\bm u\circ \bm X_Z=\frac1{Z_s}\bigl(\mathsf R\grad_{\bm a}\check\alpha,\ \grad_{\bm a}Z\cdot\mathsf R\grad_{\bm a}\check\alpha\bigr),\\
\mathfrak e:=\tfrac12|\bm u|^2\circ\bm X_Z=\frac{|\grad_{\bm a}\check\alpha|^2+(\grad_{\bm a}Z\cdot\mathsf R\grad_{\bm a}\check\alpha)^2}{2Z_s^2} .
\end{gathered}
\end{equation}
We call \(\mathfrak e\) the kinetic term. Since \(\mathrm dx\dd y\dd z=Z_s\dd \bm a\dd s\), the functional~\eqref{SE:eq:action} becomes
\begin{equation}\label{SE:eq:graphaction}
\begin{aligned}
\mathscr A(\check\alpha,Z)
&=\int_{\T^2\times I}
\Bigl\{\frac{|\grad_{\bm a}\check\alpha|^2+(\grad_{\bm a}Z\cdot\mathsf R\grad_{\bm a}\check\alpha)^2}{2Z_s}+H(s)Z_s\Bigr\}\dd \bm a\dd s\\
&=\int_{\T^2\times I}
\Bigl\{\tfrac12\grad_{\bm a}\check\alpha\cdot A_Z\grad_{\bm a}\check\alpha+H(s)Z_s\Bigr\}\dd \bm a\dd s,
\end{aligned}
\end{equation}
where
\begin{equation}\label{SE:eq:Ag}
A_Z=\frac{(1+|\grad_{\bm a}Z|^2)I_2-\grad_{\bm a}Z\otimes\grad_{\bm a}Z}{Z_s}.
\end{equation}
The second form follows from the identity \(|\bm v|^2|\bm p|^2-(\bm v\cdot \bm p)^2=(\bm p\cdot\mathsf R\bm v)^2\) for
\(\bm v,\bm p\in\R^2\). The matrix \(A_Z\) is symmetric and satisfies
\begin{equation}\label{eq:AZelliptic}
Z_s^{-1}|\bm v|^2\le \bm v\cdot A_Z\bm v\le Z_s^{-1}(1+|\grad_{\bm a}Z|^2)|\bm v|^2\qquad(\bm v\in\R^2).
\end{equation}
The variational derivatives of \(\mathscr A\) with respect to \(\check\alpha\) and \(Z\) are
\begin{align}
\delta_{\check\alpha}\mathscr A
&=-\nabla_{\bm a}\cdot(A_Z\grad_{\bm a}\check\alpha),\label{SE:eq:Epsi}\\
\delta_Z\mathscr A
&=\partial_s\mathfrak e
-\nabla_{\bm a}\cdot\Bigl(\frac{(\grad_{\bm a}Z\cdot\mathsf R\grad_{\bm a}\check\alpha)\,\mathsf R\grad_{\bm a}\check\alpha}{Z_s}\Bigr)-H'(s).
\label{SE:eq:EZ}
\end{align}
Here the variations of \(\check\alpha\) are periodic, and those of \(Z\) vanish at \(s=0\) and
\(s=s_*\).

\begin{lemma}\label{lem:residualtransform}
Let \(Z\) and \(\chi\) be smooth, with \(Z_s>0\) and \(Z(\cdot,0)=-d\). Then
\begin{equation}\label{eq:residualtransform}
\delta_{\check\alpha}\mathscr A=Z_s\,(F_1\circ \bm X_Z),\qquad
\delta_Z\mathscr A=-\check\alpha_s\,(F_1\circ \bm X_Z)-F_2\circ \bm X_Z .
\end{equation}
\end{lemma}

\begin{proof}
Let \(\check\alpha_\tau=\check\alpha+\tau\varphi\) and \(Z_\tau=Z+\tau\zeta\), with \(\zeta=0\) at
\(s=0,s_*\), and let \((\alpha_\tau,\psi_\tau)\) be the corresponding functions on
\(\overline{\Omega_\eta}\). Differentiating \(\psi_\tau(\bm a,Z_\tau(\bm a,s))=s\) and
\(\alpha_\tau(\bm a,Z_\tau(\bm a,s))=\check\alpha_\tau(\bm a,s)\) at \(\tau=0\), and using \(\psi_z=1/Z_s\) and
\(\alpha_z=\check\alpha_s/Z_s\) on the graph, we find
\begin{equation}\label{SE:eq:goodunknowns}
\dot\psi\circ \bm X_Z=-\frac\zeta {Z_s},\qquad
\dot\alpha\circ \bm X_Z=\varphi-\frac{\zeta}{Z_s}\,\check\alpha_s .
\end{equation}
Since \(\mathscr A(\check\alpha_\tau,Z_\tau)=\mathscr E(\alpha_\tau,\psi_\tau)\),
\eqref{eq:firstvariation} and the change of variables \(\mathrm dx\dd y\dd z=Z_s\dd \bm a\dd s\) give
\[
\int_{\T^2\times I}(\delta_{\check\alpha}\mathscr A\varphi+\delta_Z\mathscr A\zeta)\dd \bm a\dd s
=\int_{\T^2\times I}\Bigl\{Z_s(F_1\circ \bm X_Z)\,\varphi
-\bigl(\check\alpha_s(F_1\circ \bm X_Z)+F_2\circ \bm X_Z\bigr)\zeta\Bigr\}\dd \bm a\dd s
\]
for all such \(\varphi\) and \(\zeta\).
\end{proof}

\subsection{Elimination of the first equation}
For a given \(Z\), the equation \(\delta_{\check\alpha}\mathscr A=0\) is a linear elliptic equation for \(\chi\) on each
surface:
\begin{equation}\label{eq:leaf}
-\nabla_{\bm a}\cdot\bigl(A_Z\grad_{\bm a}\chi\bigr)=\nabla_{\bm a}\cdot\bigl(A_Z\bm e_2\bigr).
\end{equation}

\begin{lemma}[The leafwise equation]\label{lem:leaf}
Let \(Z\in C^\infty(\T^2\times I)\) with \(Z_s>0\). Then~\eqref{eq:leaf} has a unique solution
\(\chi=\chi[Z]\in C^\infty(\T^2\times I)\) with \(\av{\chi(\cdot,s)}_{\bm a}=0\) for every \(s\). The function
\(\check\alpha[Z]=a_2+\chi[Z]\) is the unique minimiser of
\(\mathscr A(\,\cdot\,,Z)\) among the functions of this form with \(\av\chi_{\bm a}=0\).
\end{lemma}

\begin{proof}
By~\eqref{eq:AZelliptic} and compactness, \(A_Z\) is uniformly elliptic on \(\T^2\times I\). For fixed
\(s\), the Lax--Milgram lemma and the Poincar\'e inequality on mean-zero functions give a unique weak
solution, which is smooth in \(\bm a\) by elliptic regularity. For every \(r\ge0\) the operator \(-\nabla_{\bm a}\cdot A_Z\grad_{\bm a}\) is an isomorphism from the functions of mean zero in
\(H^{r+2}(\T^2)\) onto those in \(H^r(\T^2)\), and it depends smoothly on \(s\), as does its inverse. Hence \(\chi\) is smooth on \(\T^2\times I\), and its \(s\)-derivatives solve the
equations obtained by differentiating~\eqref{eq:leaf} in \(s\). The same argument applies to a smooth
dependence of \(Z\) on further parameters. Finally,
\(\mathscr A(\,\cdot\,,Z)\) is a strictly convex quadratic functional of \(\grad_{\bm a}\chi\), and its
Euler--Lagrange equation is~\eqref{eq:leaf}.
\end{proof}

\noindent A \emph{constrained state} is a smooth function \(Z\) on \(\T^2\times I\) with \(Z_s>0\) and
\(Z(\cdot,0)=-d\), together with the potential \(\check\alpha[Z]\) of Lemma~\ref{lem:leaf}. No
condition is imposed at \(s=s_*\); we write
\[
\eta_Z=Z(\cdot,s_*)
\]
for the \emph{top trace} of \(Z\), and~\eqref{eq:Zbc} holds with \(\eta=\eta_Z\). By
Lemma~\ref{lem:residualtransform}, the corresponding fields on \(\Omega_\eta\) satisfy
\(F_1=0\). We define the \emph{reduced functional} and the \emph{reduced map}
\begin{equation}\label{SE:eq:reducedmap}
\Ared(Z)=\mathscr A(\check\alpha[Z],Z)=\min_{\chi}\mathscr A(a_2+\chi,Z),\qquad
\Fop(Z)
=\delta_Z\mathscr A(\check\alpha[Z],Z).
\end{equation}
Since \(\delta_{\check\alpha}\mathscr A(\check\alpha[Z],Z)=0\), the chain rule shows that
\(\Fop\) is the gradient of \(\Ared\):
\begin{equation}\label{eq:gradient}
\frac{\dd}{\dd\tau}\Ared(Z+\tau\zeta)\Big|_{\tau=0}=\int_{\T^2\times I}\Fop(Z)\,\zeta\dd \bm a\dd s
\qquad\text{for smooth }\zeta\text{ with }\zeta(\cdot,0)=\zeta(\cdot,s_*)=0,
\end{equation}
and at every constrained state
\begin{equation}\label{SE:eq:reducedresidual}
F_1=0,\qquad
\Fop(Z)=-F_2\circ \bm X_Z .
\end{equation}

\begin{proposition}[Reduction]\label{prop:reduction}
Let \(Z\) be a constrained state with \(\Fop(Z)=0\), and let \(\eta=\eta_Z\). Then \(\bm X_Z\) is a smooth
diffeomorphism from \(\T^2\times I\) onto \(\overline{\Omega_\eta}\). Put
\[
\psi=s\circ \bm X_Z^{-1},\qquad\alpha=\check\alpha[Z]\circ \bm X_Z^{-1},\qquad \bm u=\grad\alpha\times\grad\psi,\qquad
p=H(\psi)-\tfrac12|\bm u|^2 .
\]
Then \(\psi\), \(\bm u\) and \(p\) are smooth on \(\overline{\Omega_\eta}\) and satisfy~\eqref{SE:eq:euler}, and
\(\bm u\times(\nabla\times \bm u)=H'(\psi)\grad\psi\). The potential \(\alpha\) is a smooth function on the covering
\(\{(x,y,z)\in\R^3:-d\le z\le\eta(x,y)\}\) of \(\overline{\Omega_\eta}\) such that \(\alpha-y\) is periodic; thus
\(\grad\alpha\) is a smooth vector field on \(\overline{\Omega_\eta}\), but \(\alpha\) itself is not a function on
\(\overline{\Omega_\eta}\).
\end{proposition}

\begin{proof}
Since \(Z_s>0\), \(Z(\cdot,0)=-d\) and \(Z(\cdot,s_*)=\eta\), \(\bm X_Z\) is a diffeomorphism onto
\(\overline{\Omega_\eta}\). By~\eqref{SE:eq:reducedresidual}, \(F_1=F_2=0\), and the claims
follow from~\eqref{SE:eq:forceidentity} and the remarks after~\eqref{SE:eq:clebsch}.
\end{proof}

\noindent For the shear flow, \(Z=Z_0\), we have \(\grad_{\bm a}Z=\bm 0\), \(\chi=0\) and
\(Z_s=1/U(Z_0(s))\), so that \(\mathfrak e=\mathfrak e_0:=\frac12U(Z_0(s))^2\). By the choice~\eqref{SE:eq:Bernoulli}
of \(H\), \(\Fop(Z_0)=0\). The wall problem is thus to solve \(\Fop(Z)=0\) with
the Dirichlet condition \(\eta_Z=\varepsilon b\).
The advantage of working with \(\Fop\), instead of the pair \((\delta_{\check\alpha}\mathscr A,\delta_Z\mathscr A)\), is that the
equation \(\delta_{\check\alpha}\mathscr A=0\) on the invariant surfaces, that is, \(F_1=0\), holds exactly at every state that appears in the proof,
while the residual \(F_2\) of such a state need not vanish. This is used in an
essential way below: the identities of Section~\ref{sec:secondvariation} hold at every constrained
state for which the flow on the surfaces can be straightened as in Proposition~\ref{prop:straightening}, whether or not \(\Fop(Z)=0\).

\subsection{The free surface}\label{sec:freesurface}
In the water wave problem~\eqref{eq:waterwaves} the top trace is unknown, and the equations contain the gravity
and surface tension parameters \(\mathfrak g\) and \(\mathfrak s\) of~\eqref{eq:groups}. With the Bernoulli
function \(\frac12|\bm u|^2+p+\mathfrak gz\) in place of \(\frac12|\bm u|^2+p\), the equations in the interior are
unchanged: if \(F_1=F_2=0\), then \(\bm u\) solves the first equation in~\eqref{eq:waterwaves} with the
pressure
\[
p=H(\psi)-\tfrac12|\bm u|^2-\mathfrak gz .
\]
The condition \(p=-\mathfrak s\curv(\eta)\) on the surface \(\{\psi=s_*\}\) then reads
\(\frac12|\bm u|^2+\mathfrak g\eta-\mathfrak s\curv(\eta)=H(s_*)\). In flux coordinates
\(\frac12|\bm u|^2\circ \bm X_Z=\mathfrak e\), by~\eqref{SE:eq:graphvelocity}. We therefore define, for a
constrained state \(Z\) and parameters \(\mu=(\mathfrak g,\mathfrak s)\), the \emph{Bernoulli operator}
\begin{equation}\label{eq:Ber}
\Ber(Z;\mu)=\mathfrak e(\cdot,s_*)+\mathfrak g\,\eta_Z-\mathfrak s\curv(\eta_Z)-H(s_*),\qquad
\curv(\eta)=\nabla\cdot\left(\frac{\grad\eta}{\sqrt{1+|\grad\eta|^2}}\right),
\end{equation}
which is a function on \(\T^2\), and the functional
\begin{equation}\label{eq:Jfunctional}
\mathscr J_\mu(Z)=\Ared(Z)-\Sf_\mu(\eta_Z),\qquad
\Sf_\mu(\eta)=\int_{\T^2}\Bigl\{\frac{\mathfrak g}2\,\eta^2+\mathfrak s\bigl(\sqrt{1+|\grad\eta|^2}-1\bigr)\Bigr\}\dd \bm a .
\end{equation}

\begin{lemma}[First variation with a free top surface]\label{te:lem:first}
Let \(Z\) be a constrained state and let \(\zeta\) be smooth with \(\zeta(\cdot,0)=0\). Then
\begin{align*}
\frac{\dd}{\dd\tau}\Ared(Z+\tau\zeta)\Big|_{\tau=0}
&=\int_{\T^2\times I}\Fop(Z)\,\zeta\dd \bm a\dd s
+\int_{\T^2}\bigl(H(s_*)-\mathfrak e(\cdot,s_*)\bigr)\,\zeta(\cdot,s_*)\dd \bm a,\\
\frac{\dd}{\dd\tau}\mathscr J_\mu(Z+\tau\zeta)\Big|_{\tau=0}
&=\int_{\T^2\times I}\Fop(Z)\,\zeta\dd \bm a\dd s-\int_{\T^2}\Ber(Z;\mu)\,\zeta(\cdot,s_*)\dd \bm a .
\end{align*}
\end{lemma}

\begin{proof}
Since \(\delta_{\check\alpha}\mathscr A(\check\alpha[Z],Z)=0\), only the explicit dependence of \(\mathscr A\) on \(Z\) contributes. The
density in~\eqref{SE:eq:graphaction} depends on \(Z\) through \(\grad_{\bm a}Z\) and \(Z_s\). Its derivative with
respect to \(\grad_{\bm a}Z\) is \((\grad_{\bm a}Z\cdot\mathsf R\grad_{\bm a}\check\alpha)\,\mathsf R\grad_{\bm a}\check\alpha/Z_s\), and the integration by parts in \(\bm a\) produces no boundary terms. Its
derivative with respect to \(Z_s\) is \(H-\mathfrak e\), and an integration by parts in \(s\)
gives the boundary term at \(s=s_*\), since \(\zeta\) vanishes at \(s=0\). This is the first formula, by
the definition~\eqref{SE:eq:EZ} of \(\delta_Z\mathscr A\). The second one follows, because the derivative of \(\Sf_\mu\) at
\(\eta\) in the direction \(\phi\) is \(\int_{\T^2}(\mathfrak g\eta-\mathfrak s\curv(\eta))\phi\dd \bm a\).
\end{proof}

\begin{proposition}[Reduction for water waves]\label{prop:reductionwaves}
Let \(Z\) be a constrained state and \(\mu=(\mathfrak g,\mathfrak s)\), and suppose that
\begin{equation}\label{it:eq:map}
\Fop(Z)=0\quad\text{in }\T^2\times I,\qquad\Ber(Z;\mu)=0\quad\text{on }\T^2 .
\end{equation}
Then the functions \(\psi\) and \(\bm u\) of Proposition~\ref{prop:reduction}, together with
\(p=H(\psi)-\frac12|\bm u|^2-\mathfrak gz\) and \(\eta=\eta_Z\), are smooth and
satisfy~\eqref{eq:waterwaves}, the potential \(\alpha\) is as in that proposition, and \(\bm u\times(\nabla\times \bm u)=H'(\psi)\grad\psi\).
\end{proposition}

\begin{proof}
As in Proposition~\ref{prop:reduction}, \(F_1=F_2=0\) and~\eqref{SE:eq:forceidentity} give the equations in
\(\Omega_\eta\), and \(\bm u\) is tangent to the bottom and to the surface. On the surface,
\(p=H(s_*)-\frac12|\bm u|^2-\mathfrak g\eta=-\mathfrak s\curv(\eta)\) by \(\Ber(Z;\mu)=0\).
\end{proof}

\noindent By Lemma~\ref{te:lem:first}, the solutions of~\eqref{it:eq:map} are the critical points of
\(\mathscr J_\mu\) among the constrained states. For the shear flow, \(\Ber(Z_0;\mu)=0\) for every
\(\mu\), since \(H(s_*)=\frac12U(0)^2=\frac12\): the shear flow under a flat surface is a solution for all
values of \(\mathfrak g\) and \(\mathfrak s\).

The maps \(\Fop\) and \(\Ber(\cdot;\mu)\) commute with the horizontal translations \(Z\mapsto Z(\cdot+\bm a_0,\cdot)\),
\(\bm a_0\in\R^2\), since the equations do not depend on \(\bm a\) explicitly. They also preserve evenness: if \(Z\) is
even in \(\bm a\), then \(\chi[Z]\) is odd, and \(\Fop(Z)\) and \(\Ber(Z;\mu)\) are even.

\subsection{Straightening the flow on the invariant surfaces}\label{SE:sec:straightening}
On each surface \(\{\psi=s\}\) the function \(\alpha\) is a first integral of the flow. Together with
the conservation of volume this makes the flow on the surface conjugate to a linear flow on \(\T^2\) in the direction
\(\bm e_1\), provided that \(\alpha\) has no critical points on the surface and that a cohomological equation can be solved. This is where the Diophantine
condition~\eqref{SE:eq:dio} enters. For functions of the angles \(\bm\theta=(\theta_1,\theta_2)\in\T^2\) we write
\(\partial_1=\partial_{\theta_1}\) and \(\partial_2=\partial_{\theta_2}\), and we let \(P_0\) denote the angular mean and \(Q_0=1-P_0\). Since
\(\partial_1 e^{i\bm k\cdot\bm\theta}=ik_1e^{i\bm k\cdot\bm\theta}\) for \(\bm k\in\Perd\), \eqref{SE:eq:dio} gives
\begin{equation}\label{SE:eq:Dinverse}
\|\partial_1^{-1}Q_0h\|_{H^r(\T^2)}
\le\gamma_D^{-1}\|h\|_{H^{r+\tau_D}(\T^2)}\qquad(r\in\R).
\end{equation}

\begin{proposition}[Straightening]\label{prop:straightening}
Let \(Z\) be a constrained state with \(1+\partial_{a_2}\chi>0\), and put
\begin{equation}\label{eq:nu}
\nu(s)=\av{Z_s(\cdot,s)}_{\bm a}^{-1}=\bigl(\partial_s\av{Z(\cdot,s)}_{\bm a}\bigr)^{-1}.
\end{equation}
For each \(s\in I\) the map \(\bm Y(\cdot,s)\colon\bm a\mapsto\bm a+(0,\chi(\bm a,s))\) is a diffeomorphism of \(\T^2\). Let
\(\mathfrak u=\bigl(Z_s/(1+\partial_{a_2}\chi)\bigr)\circ\bm Y^{-1}\), where \(\bm Y^{-1}\) stands for the inverse of
\(\bm Y(\cdot,s)\) at each \(s\). Then \(\av{\mathfrak u}_{\bm Y}=\nu^{-1}\), the equation
\begin{equation}\label{SE:eq:straightcohomology}
\partial_{Y_1}\mathfrak h=\nu\mathfrak u-1,\qquad
\av{\mathfrak h}_{\bm Y}=0,
\end{equation}
has a unique smooth solution \(\mathfrak h(\bm Y,s)\), and
\begin{equation}\label{eq:Thetaformula}
\bm\Theta(\bm a,s)=\bm Y(\bm a,s)+\mathfrak h(\bm Y(\bm a,s),s)\,\bm e_1
\end{equation}
defines a smooth family \(\bm\Theta(\cdot,s)\), \(s\in I\), of diffeomorphisms of \(\T^2\) such that the map
\[
\bm X(\bm\theta,s)=\bm X_Z\bigl(\bm\Theta^{-1}(\bm\theta,s),s\bigr)
=\bigl(\bm\Theta^{-1}(\bm\theta,s),\,Z(\bm\Theta^{-1}(\bm\theta,s),s)\bigr)
\]
satisfies
\begin{equation}\label{SE:eq:straight}
\psi\circ \bm X=s,\qquad
\alpha\circ \bm X=\theta_2,\qquad
\det D\bm X=\nu(s)^{-1},\qquad
\bm u\circ \bm X=\nu(s)\,\partial_1\bm X .
\end{equation}
Moreover, \(\det D_{\bm a}\bm\Theta=\nu Z_s\).
\end{proposition}

\begin{figure}
\centering
\includegraphics[width=\textwidth]{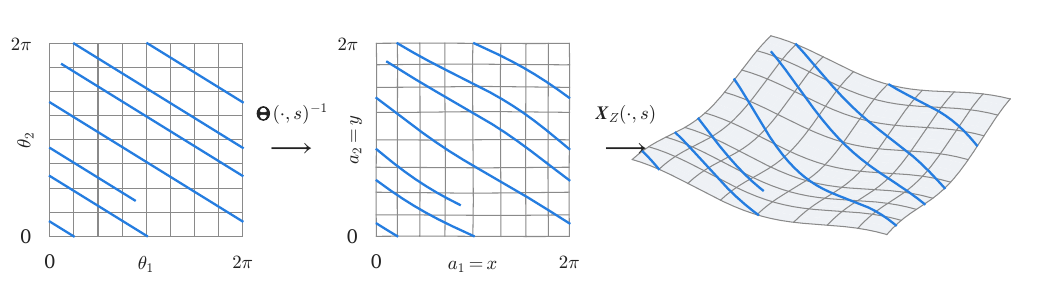}
\caption{The coordinates on an invariant torus, for the example of
Section~\ref{sec:intronumerics} (the square lattice, with the flow in the direction \((1,-\rho)\)) with \(\varepsilon=0.1\) and \(s=s_*\), so that the torus is the top
wall; the picture is drawn from the approximate solution \(\Zapp^{[8]}\). Left: the straight angles \(\bm\theta\), in which the orbits are straight lines of slope \(-\rho\).
Middle: the horizontal variables \(\bm a=(x,y)\), with the image of the coordinate grid under
\(\bm\Theta(\cdot,s)^{-1}\). Right: the torus in physical space, the image of \(\T^2\) under
\(\bm\theta\mapsto \bm X(\bm\theta,s)=\bm X_Z(\bm\Theta(\cdot,s)^{-1}(\bm\theta),s)\). A segment of an orbit is shown in all three pictures.}\label{fig:coordinates}
\end{figure}

\noindent 
We use the same letter \(\bm\Theta\) for the map \((\bm a, s) \mapsto (\bm\Theta(\bm a, s), s)\) of \(\T^2 \times I\); thus \(h \circ \bm\Theta^{-1}(\bm\theta, s) = h(\bm\Theta^{-1}(\bm\theta, s), s)\), and \(\bm X = \bm X_Z\circ \bm\Theta^{-1}\).
In the last identity of~\eqref{SE:eq:straight}, the derivative \(\partial_1=\partial_{\theta_1}\) acts on each component of \(\bm X\). It says
that, in the coordinates \(\bm\theta\), the flow on the surface with label \(s\) is the linear flow
\(\dot{\bm\theta}=\nu(s)\bm e_1\). We call \(\bm\theta\) the \emph{straight angles}; see
Figure~\ref{fig:coordinates}.

\begin{proof}
\emph{Step 1.} For each \(s\), the map \(\bm a\mapsto \bm Y=(a_1,a_2+\chi(\bm a,s))\) is a diffeomorphism since  
\(\min(1+\partial_{a_2}\chi)>0\); its inverse is smooth in \((\bm Y,s)\), by the inverse function theorem applied to the map
\((\bm a,s)\mapsto(\bm Y,s)\). In the variables \(\bm Y\), \(\check\alpha=Y_2\).

\emph{Step 2.} By~\eqref{SE:eq:graphvelocity}, a particle on the surface with label \(s\) moves
according to \(\dot {\bm a}=Z_s^{-1}\mathsf R\grad_{\bm a}\check\alpha=Z_s^{-1}(\partial_{a_2}\check\alpha,-\partial_{a_1}\check\alpha)\). Hence
\(\dot Y_1=Z_s^{-1}(1+\partial_{a_2}\chi)\). Since \(\check\alpha=Y_2\) is constant along the
motion, \(\dot Y_2=0\). Thus \(\dot{\bm Y}=\mathfrak u^{-1}\bm e_1\), with \(\mathfrak u>0\) as in the statement.
Changing variables, \(\int_{\T^2}\mathfrak u\dd \bm Y=\int_{\T^2}Z_s\dd \bm a\), so
\(\av{\mathfrak u}_{\bm Y}=\nu^{-1}\).

\emph{Step 3.} By Step~2 the function \(\nu\mathfrak u-1\) has
mean zero, so by~\eqref{SE:eq:Dinverse} the equation~\eqref{SE:eq:straightcohomology}
has a unique solution, which is smooth in \((\bm Y,s)\), since \(\partial_{Y_1}^{-1}Q_0\) commutes with
\(\partial_s\). Put \(\bm\theta=\bm Y+\mathfrak h(\bm Y,s)\,\bm e_1\).
The map \(\bm Y\mapsto\bm\theta\) sends each line \(t\mapsto \bm Y_0+t\bm e_1\) to itself and is strictly increasing along the line with derivative \(1+\partial_{Y_1}\mathfrak h=\nu\mathfrak u>0\) (uniformly), so this map is a
diffeomorphism of \(\T^2\) whose inverse is smooth in \((\bm\theta,s)\), as in Step~1. Along the motion,
\(\dot{\bm\theta}=\dot {\bm Y}(1+\partial_{Y_1}\mathfrak h)=\mathfrak u^{-1}\nu\mathfrak u\,\bm e_1=\nu \bm e_1\). Moreover
\(\theta_2=Y_2\).

\emph{Step 4.} The map \(\bm\Theta(\cdot,s)\colon \bm a\mapsto\bm\theta\) of~\eqref{eq:Thetaformula} is the composition of the two maps. Both maps
are the identity plus a periodic map, and hence so is \(\bm\Theta(\cdot,s)\). Moreover,
\(\det D_{\bm a}\bm\Theta=\nu\mathfrak u(1+\partial_{a_2}\chi)=\nu Z_s\). The first two identities
in~\eqref{SE:eq:straight} hold by construction, and the last one is the statement
\(\dot{\bm\theta}=\nu \bm e_1\). Finally, \(D\bm X\) is the product of the Jacobian matrix of \(\bm X_Z\), with
determinant \(Z_s\), and that of \((\bm\theta,s)\mapsto(\bm\Theta^{-1}(\bm\theta,s),s)\), with determinant
\((\nu Z_s)^{-1}\).
\end{proof}

\begin{remark}\label{rem:shearstraight}
If \(Z=Z(s)\) does not depend on the angles, then \(\chi=0\), \(\mathfrak h=0\), \(\bm\Theta=\mathrm{id}\)
and \(\bm X=(\bm\theta,Z(s))\). In particular this holds for the shear flow, where \(\nu=U(Z_0(s))\). The
condition \(1+\partial_{a_2}\chi>0\) holds whenever \(Z\) is sufficiently close to \(Z_0\) in
\(C^2(\T^2\times I)\).
\end{remark}

\subsection{Adapted frame and the current}\label{SE:sec:equilibriumidentities}
Let \(Z\) be a constrained state as in Proposition~\ref{prop:straightening}. On functions of
\((\bm\theta,s)\) we use the derivatives
\begin{equation}\label{SE:eq:adapted}
\partial_1=\partial_{\theta_1},\qquad
\partial_2=\partial_{\theta_2} ,
\end{equation}
so that \(\theta_1\) and \(\theta_2\) are the angles along and across the flow, and \(\psi\circ \bm X=s\),
\(\alpha\circ \bm X=\theta_2\). On Fourier modes,
\begin{equation}\label{eq:symbols}
\partial_1e^{i\bm k\cdot\bm\theta}=ik_1e^{i\bm k\cdot\bm\theta},\qquad\partial_2e^{i\bm k\cdot\bm\theta}=ik_2e^{i\bm k\cdot\bm\theta},\qquad
\bm k=(k_1,k_2),\quad |\bm k|^2=k_1^2+k_2^2 .
\end{equation}
We orthogonalise the frame \(\partial_1\bm X\), \(\partial_2\bm X\), \(\partial_s\bm X\):
\begin{equation}\label{SE:eq:metric2}
\begin{gathered}
\bm T_1=\partial_1\bm X,\qquad \bm T_2=\partial_2\bm X-q_1\bm T_1,\qquad \bm T_3=\partial_s\bm X-q_2\bm T_1-q_3\bm T_2,\\
q_1=\frac{\bm T_1\cdot \partial_2\bm X}{|\bm T_1|^2},\qquad q_2=\frac{\bm T_1\cdot \partial_s\bm X}{|\bm T_1|^2},\qquad
q_3=\frac{\bm T_2\cdot \partial_s\bm X}{|\bm T_2|^2}.
\end{gathered}
\end{equation}
The vectors \(\bm T_1\) and \(\bm T_2\) span the tangent plane of the surface, and \(\bm T_3\) is normal to it.
Since \(\grad\psi\cdot \partial_s\bm X=1\),
\begin{equation}\label{eq:Tperp}
\bm T_3=\ell\,\bm n,\qquad \bm n=\frac{\grad\psi}{|\grad\psi|}\circ \bm X,\qquad
\ell=\frac1{|\grad\psi|}\circ \bm X .
\end{equation}
The metric coefficients that appear below are
\begin{equation}\label{SE:eq:metric4}
\gamma_j=\nu|\bm T_j|^2\quad(j=1,2,3),\qquad\text{so that}\quad\gamma_3=\nu\ell^2 .
\end{equation}
Since \(\bm T_1\), \(\bm T_2\) and \(\bm T_3\) are orthogonal, \eqref{SE:eq:metric2} gives, for all real \(w^1,w^2,w^s\),
\begin{equation}\label{eq:metricform}
\bigl|w^1\partial_1\bm X+w^2\partial_2\bm X+w^s\partial_s\bm X\bigr|^2
=\frac1\nu\Bigl[\gamma_1\,(w^1+q_1\,w^2+q_2\,w^s)^2+\gamma_2\,(w^2+q_3\,w^s)^2+\gamma_3\,(w^s)^2\Bigr].
\end{equation}
The pulled-back velocity one-form is
\begin{equation}\label{SE:eq:oneform}
\bm X^*(\bm u^\flat)
=\gamma_1\dd\theta_1+\gamma_1q_1\dd\theta_2+\gamma_1q_2\dd s,\quad
\gamma_1q_1=\nu \partial_1\bm X\cdot \partial_2\bm X,\quad
\gamma_1q_2=\nu \partial_1\bm X\cdot \partial_s\bm X,
\end{equation}
because \(\bm u\circ \bm X=\nu \partial_1\bm X\).

\begin{lemma}[Vorticity]\label{S5:lem:j}
At every constrained state as in Proposition~\ref{prop:straightening},
\begin{equation}\label{eq:closed}
\partial_1(\gamma_1q_1)=\partial_2\gamma_1 ,
\end{equation}
and, with
\begin{equation}\label{SE:eq:offcurrents}
\fa=\partial_s\gamma_1-\partial_1(\gamma_1q_2),\qquad\ft=\partial_s(\gamma_1q_1)-\partial_2(\gamma_1q_2),\qquad\fj=\ft-q_1\,\fa ,
\end{equation}
we have
\begin{equation}\label{eq:omegaframe}
\bm\omega\circ \bm X=\nu\,(\fa\,\partial_2\bm X-\ft\,\partial_1\bm X)=\nu\,(\fa\,\bm T_2-\fj\,\partial_1\bm X),\qquad
\partial_1\ft=\partial_2\fa,\qquad
F_2\circ \bm X=H'(s)-\nu\,\fa .
\end{equation}
\end{lemma}

\begin{proof}
In the coordinates \((\bm\theta,s)\), the volume element is \(\det D\bm X=\nu^{-1}\), and the curl of the
field with covariant components \((\gamma_1,\gamma_1q_1,\gamma_1q_2)\) has the contravariant components
\[
\omega^1=\nu(\partial_2(\gamma_1q_2)-\partial_s(\gamma_1q_1)),\qquad\omega^2=\nu(\partial_s\gamma_1-\partial_1(\gamma_1q_2)),\qquad\omega^s=\nu(\partial_1(\gamma_1q_1)-\partial_2\gamma_1).
\]
Since \(\psi\circ \bm X=s\) and \(\alpha\circ \bm X=\theta_2\), we have \(F_1\circ \bm X=\omega^s\) and
\((\grad\alpha\cdot\bm\omega)\circ \bm X=\omega^2\). At a constrained state \(F_1=0\), which
is~\eqref{eq:closed}, and the formulas for \(\bm\omega\) and \(F_2\) follow. Finally
\(\partial_1\ft-\partial_2\fa=\partial_s(\partial_1(\gamma_1q_1)-\partial_2\gamma_1)=0\).
\end{proof}

\noindent We call \((\fa,\ft)\) the \emph{current}. In the magnetohydrostatic interpretation, where \(\bm u\) is the
magnetic field and \(\bm\omega\) the current density, the current density is tangent to the flux surfaces, and \(\fa\)
and \(\ft\) are its flux densities through the surfaces \(\theta_2=\) constant and \(\theta_1=\) constant: by~\eqref{eq:closed},
\[
\dd\bigl(\bm X^*(\bm u^\flat)\bigr)=\dd s\wedge(\fa\dd\theta_1+\ft\dd\theta_2) .
\]
By~\eqref{eq:omegaframe} and~\eqref{SE:eq:reducedresidual}, the
reduced map in straight angles is
\begin{equation}\label{SE:eq:offeqidentities}
\Fop(Z)\circ\bm\Theta^{-1}=\nu\,\fa-H'(s),\qquad\text{and}\qquad
\av{\fa}_{\bm\theta}=\partial_s\av{\gamma_1}_{\bm\theta} .
\end{equation}
In particular, \(\Fop(Z)=0\) if and only if \(\fa=H'/\nu\); the current component \(\fa\) is
then constant on each surface. At a general constrained state \(\fa\) depends on the angles.

At the shear flow, \(\bm X=(\bm\theta,Z_0(s))\), so \(\partial_1\bm X=(\bm e_1,0)\), \(\partial_2\bm X=(\bm e_2,0)\),
\(\partial_s\bm X=(\bm 0,1/U)\), and
\begin{equation}\label{eq:shearcoefficients}
\nu=U,\quad \gamma_1=\gamma_2=U,\quad \gamma_3=\frac1U,\quad q_1=q_2=q_3=0,\quad
\fa=U_s=\frac{U'}{U},\quad\ft=\fj=0,
\end{equation}
where \(U\) and \(U'\) are evaluated at \(z=Z_0(s)\).

Finally, we shall need the derivative with respect to \(s\) at a fixed position \(\bm a\), expressed in
the straight angles. For a function \(h(\bm\theta,s)\),
\begin{equation}\label{SE:eq:Ng}
\partial_s\bigl(h\circ\bm\Theta\bigr)=\bigl(\partial_sh+\bm z\cdot\grad_{\bm\theta}h\bigr)\circ\bm\Theta,\qquad
\bm z=(\partial_s\bm\Theta)\circ\bm\Theta^{-1}.
\end{equation}
Since \(\bm X_Z=\bm X\circ \bm\Theta\), the vector field \(\partial_s+\bm z\cdot\grad_{\bm\theta}\) is mapped by \(\bm X\) to
\(\partial_s\bm X_Z=(\bm 0,Z_s)\):
\begin{equation}\label{eq:Ngpush}
\partial_s\bm X+(\bm z\cdot\grad_{\bm\theta})\bm X=\Bigl(\bm 0,\frac1{\psi_z}\Bigr)\circ \bm X .
\end{equation}

\section{The second variation}\label{sec:secondvariation}

By~\eqref{eq:gradient}, the derivative \(D\Fop(Z)\) is the second variation of the reduced
functional. In this section we compute it at an arbitrary constrained state, in the straight angles,
and write it as a sum of squares and a potential term. We then show that the potential vanishes
identically at the flat lower wall, and reduce the positivity of the second variation to an integral
inequality for an effective potential, which is verified in Section~\ref{SE:sec:quadratic}.

Throughout the section, \(Z\) is a constrained state as in Proposition~\ref{prop:straightening}, and
we use the notation of Section~\ref{SE:sec:equilibriumidentities}. To a variation \(\zeta\) of \(Z\)
with \(\zeta(\cdot,0)=\zeta(\cdot,s_*)=0\) we associate the function
\begin{equation}\label{eq:goodunknown}
g=\Cz\zeta:=-\frac{\zeta}{Z_s}\circ\bm\Theta^{-1},
\end{equation}
that is, \(g(\bm\theta,s)=-(\zeta/Z_s)(\bm\Theta^{-1}(\bm\theta,s),s)\). By~\eqref{SE:eq:goodunknowns}, \(g\) is the
induced variation of \(\psi\) at a fixed point of the fluid domain, in straight angles. Integrals
without indication of the domain are over \(\T^2\times I\), with respect to \(\mathrm d\bm\theta\dd s\).

\subsection{Completion into squares}

\begin{proposition}[The second variation]\label{SE:prop:approxsquares}
Let \(Z\) be a constrained state as in Proposition~\ref{prop:straightening}, and let \(\zeta\) be
smooth and real with \(\zeta(\cdot,0)=\zeta(\cdot,s_*)=0\). Then
\begin{equation}\label{eq:secondvar}
\frac{\dd^2}{\dd\tau^2}\Ared(Z+\tau\zeta)\Big|_{\tau=0}
=\int_{\T^2\times I}\bigl(D\Fop(Z)\zeta\bigr)\,\zeta\dd \bm a\dd s=\qf_Z[\Cz\zeta],
\end{equation}
where, for smooth \(g\) with \(g(\cdot,0)=g(\cdot,s_*)=0\),
\begin{equation}\label{SE:eq:approxsquares}
\begin{aligned}
\mathfrak q_Z[g]
=\min_{f}\int_{\T^2\times I}\Bigl[
&\gamma_1\Bigl|\partial_2f-q_1\partial_1f+g_s-q_2\partial_1g-\frac{\fa}{\gamma_1}\,g\Bigr|^2
+\gamma_2\Bigl|\partial_1f+q_3\partial_1g+\frac{\fj}{\gamma_2}\,g\Bigr|^2\\
&+\gamma_3|\partial_1g|^2+\Mass|g|^2\Bigr]\dd\bm\theta\dd s,
\end{aligned}
\end{equation}
where the minimum is taken over smooth functions \(f\) on \(\T^2\times I\), and
\begin{equation}\label{SE:eq:massR}
\Mass
=\fa\Bigl(\frac{\nu_s}{\nu}-\frac{\fa}{\gamma_1}\Bigr)+\partial_1(\fa q_2+q_3\fj)-\frac{\fj^2}{\gamma_2}
+\bm z\cdot\grad_{\bm\theta}\fa .
\end{equation}
\end{proposition}

\noindent The functional under the minimum contains no derivative of \(f\) with respect to \(s\), and
\(\gamma_1|\partial_2f-q_1\partial_1f|^2+\gamma_2|\partial_1f|^2\ge c|\grad_{\bm\theta} f|^2\). So the minimisation is a family of elliptic problems on
the tori, and the minimiser is unique up to the addition of a function of \(s\). The minimisation can
be carried out explicitly. In Section~\ref{S7:sec:chain} the first two squares are written as one quadratic form
in a vector, and in Section~\ref{S3a:sec:three} the minimiser is determined; the result,~\eqref{S3a:eq:min},
expresses \(\qf_Z\) as a quadratic form in \(g\) without a minimum. The lower bounds of this section and the
computations of Section~\ref{SE:sec:quadratic} use~\eqref{SE:eq:approxsquares} as it stands. The
form~\eqref{SE:eq:approxsquares} extends to complex-valued \(g\), with complex-valued \(f\); we use
this extension without comment. The function \(\Mass\) is called the \emph{mass}. The last term
in~\eqref{SE:eq:massR} is absent at a solution, where \(\fa\) depends on \(s\) only. It is
essential that it is included at the approximate states: without it, the identity of
Corollary~\ref{SE:prop:flatwall} below fails.

\begin{proof}
\emph{Step 1: reduction to the full second variation.} Let \(\check\alpha=\check\alpha[Z]\). Since
\(\delta_{\check\alpha}\mathscr A(\check\alpha[Z+\tau\zeta],Z+\tau\zeta)=0\) for all sufficiently small \(\tau\), the chain rule gives
\[
\frac{\dd^2}{\dd\tau^2}\Ared(Z+\tau\zeta)\Big|_{\tau=0}
=\frac{\dd^2}{\dd\tau^2}\mathscr A(\check\alpha+\tau\varphi_\zeta,Z+\tau\zeta)\Big|_{\tau=0},
\qquad\varphi_\zeta=\frac{\dd}{\dd\tau}\check\alpha[Z+\tau\zeta]\Big|_{\tau=0},
\]
and \(\varphi_\zeta\) is a critical point of
\(\varphi\mapsto\frac{\dd^2}{\dd\tau^2}\mathscr A(\check\alpha+\tau\varphi,Z+\tau\zeta)|_{\tau=0}\). This
function of \(\varphi\) is convex, because \(\mathscr A\) is a convex quadratic functional of its first
argument. Hence
\begin{equation}\label{eq:step1}
\frac{\dd^2}{\dd\tau^2}\Ared(Z+\tau\zeta)\Big|_{\tau=0}
=\min_\varphi\frac{\dd^2}{\dd\tau^2}\mathscr A(\check\alpha+\tau\varphi,Z+\tau\zeta)\Big|_{\tau=0},
\end{equation}
the minimum being over smooth periodic \(\varphi\). The first equality in~\eqref{eq:secondvar}
follows from~\eqref{eq:gradient}.

\emph{Step 2: the second variation in the fluid domain.} Fix \(\varphi\), and let
\((\alpha_\tau,\psi_\tau)\) be the functions on \(\overline{\Omega_\eta}\) that correspond to
\((\check\alpha+\tau\varphi,Z+\tau\zeta)\). Write \(\dot\alpha\), \(\dot\psi\) for their
\(\tau\)-derivatives at \(\tau=0\), and \(\ddot\alpha\), \(\ddot\psi\) for the second derivatives. All of
them are periodic in \((x,y)\), and \(\dot\psi\) and \(\ddot\psi\) vanish on the boundary. Since
\(\mathscr A(\check\alpha+\tau\varphi,Z+\tau\zeta)=\mathscr E(\alpha_\tau,\psi_\tau)\),
\eqref{eq:firstvariation} and \(F_1=0\) give
\begin{equation}\label{eq:step2}
\frac{\dd^2}{\dd\tau^2}\mathscr A(\check\alpha+\tau\varphi,Z+\tau\zeta)\Big|_{\tau=0}
=\Hess_{\rm ph}[\dot\alpha,\dot\psi]+\int_{\Omega_\eta}F_2\,\ddot\psi\dd x\dd y\dd z ,
\end{equation}
where \(\Hess_{\rm ph}[\dot\alpha,\dot\psi]=\frac{\dd^2}{\dd\tau^2}\mathscr E(\alpha+\tau \dot\alpha,\psi+\tau \dot\psi)|_{\tau=0}\).
With \(\dot{\bm u}=\grad \dot\alpha\times\grad\psi+\grad\alpha\times\grad \dot\psi\), a direct computation gives
\(\Hess_{\rm ph}[\dot\alpha,\dot\psi]=\int_{\Omega_\eta}\{|\dot{\bm u}|^2+2\bm u\cdot(\grad \dot\alpha\times\grad \dot\psi)+H''(\psi)\dot\psi^2\}\dd x\dd y\dd z\), and an
integration by parts, in which the boundary term vanishes because \(\dot\psi=0\) on the boundary, turns this
into
\begin{equation}\label{eq:Hessph}
\Hess_{\rm ph}[\dot\alpha,\dot\psi]=\int_{\Omega_\eta}\bigl\{|\dot{\bm u}|^2+2\dot\alpha\,\bm\omega\cdot\grad \dot\psi
+H''(\psi)\dot\psi^2\bigr\}\dd x\dd y\dd z .
\end{equation}
For the last term in~\eqref{eq:step2}, differentiate
\(\psi_\tau(\bm a,Z(\bm a,s)+\tau\zeta(\bm a,s))=s\) twice with respect to \(\tau\). With
\(\check g=-\zeta/Z_s\), so that \(\dot\psi\circ \bm X_Z=\check g\) by~\eqref{SE:eq:goodunknowns}, this gives
\[
\ddot\psi\circ \bm X_Z=2\check g\,\partial_s\check g+\frac{Z_{ss}}{Z_s}\,\check g^2=\frac1{Z_s}\,\partial_s\bigl(Z_s\check g^2\bigr).
\]
Changing variables and integrating by parts in \(s\), we get
\begin{equation}\label{SE:eq:residualcorrection}
\int_{\Omega_\eta}F_2\,\ddot\psi\dd x\dd y\dd z
=-\int_{\T^2\times I}Z_s\,\partial_s(F_2\circ \bm X_Z)\,\check g^2\dd \bm a\dd s .
\end{equation}

\emph{Step 3: straight angles.} Let \(f=\dot\alpha\circ \bm X\) and \(g=\dot\psi\circ \bm X=\check g\circ\bm\Theta^{-1}\). In the
coordinates \((\bm\theta,s)\) we have \(\alpha=\theta_2\), \(\psi=s\) and \(\det D\bm X=\nu^{-1}\), hence
\(\grad\theta_2\times\grad s=\nu \partial_1\bm X\), \(\grad s\times\grad\theta_1=\nu \partial_2\bm X\) and
\(\grad\theta_1\times\grad\theta_2=\nu \partial_s\bm X\). Therefore
\begin{equation}\label{eq:deltau}
\dot{\bm u}\circ \bm X=\nu\bigl[(\partial_2f+g_s)\partial_1\bm X-(\partial_1f)\partial_2\bm X-(\partial_1g)\partial_s\bm X\bigr],\qquad
(\bm\omega\cdot\grad \dot\psi)\circ \bm X=\nu\,(\fa\,\partial_2g-\ft\,\partial_1g),
\end{equation}
the second identity by~\eqref{eq:omegaframe}. 
By~\eqref{eq:metricform} with \(w^1=\nu(\partial_2f+g_s)\),
\(w^2=-\nu \partial_1f\) and \(w^s=-\nu \partial_1g\),
\[
\nu^{-1}|\dot{\bm u}\circ \bm X|^2=\gamma_1|\partial_2f-q_1\partial_1f+g_s-q_2\partial_1g|^2+\gamma_2|\partial_1f+q_3\partial_1g|^2+\gamma_3|\partial_1g|^2 .
\]
The volume element is \(\nu^{-1}\dd\bm\theta\dd s\), and \(\mathrm d\bm a=(\nu Z_s)^{-1}\dd\bm\theta\) by
Proposition~\ref{prop:straightening}. By~\eqref{SE:eq:Ng}, \eqref{eq:omegaframe} and the fact that
\(H'\) and \(\nu\) depend on \(s\) only,
\[
\partial_s(F_2\circ \bm X_Z)=\bigl((\partial_s+\bm z\cdot\grad_{\bm\theta})(H'-\nu\fa)\bigr)\circ\bm\Theta
=\bigl(H''-\nu_s\fa-\nu\fa_s-\nu\,\bm z\cdot\grad_{\bm\theta}\fa\bigr)\circ\bm\Theta .
\]
Collecting~\eqref{eq:step2}--\eqref{SE:eq:residualcorrection}, the terms with \(H''\) cancel and
\begin{equation}\label{eq:fullform}
\begin{aligned}
\frac{\dd^2}{\dd\tau^2}\mathscr A(\check\alpha+\tau\varphi,Z+\tau\zeta)\Big|_{\tau=0}
=\int\Bigl[&\gamma_1|\partial_2f-q_1\partial_1f+g_s-q_2\partial_1g|^2+\gamma_2|\partial_1f+q_3\partial_1g|^2\\
&+\gamma_3|\partial_1g|^2+2f(\fa\,\partial_2g-\ft\,\partial_1g)+\Bigl(\fa_s+\frac{\nu_s}{\nu}\fa+\bm z\cdot\grad_{\bm\theta}\fa\Bigr)g^2\Bigr].
\end{aligned}
\end{equation}

\emph{Step 4: the squares.} We bring the right-hand side of~\eqref{eq:fullform} to the form~\eqref{SE:eq:approxsquares}.
Let \(R_1=\partial_2f-q_1\partial_1f+g_s-q_2\partial_1g\) and \(R_2=\partial_1f+q_3\partial_1g\) be the arguments of its
first two squares. Integrating the mixed term by parts in the angles, using \(\partial_1\ft=\partial_2\fa\)
from~\eqref{eq:omegaframe} and then \(\ft=\fj+q_1\fa\), we get
\[
\int2f(\fa\,\partial_2g-\ft\,\partial_1g)=\int2g(-\fa\,\partial_2f+\ft\,\partial_1f)
=\int\bigl[-2\fa\,g\,R_1+2\fj\,g\,R_2+\fa\,\partial_s(g^2)-(\fa q_2+q_3\fj)\,\partial_1(g^2)\bigr].
\]
The integral of the last two terms equals \(\int\{-\fa_s+\partial_1(\fa q_2+q_3\fj)\}g^2\), because \(g\) vanishes at
\(s=0,s_*\). Completing the squares,
\[
\gamma_1R_1^2-2\fa\,g\,R_1=\gamma_1\Bigl(R_1-\frac{\fa}{\gamma_1}g\Bigr)^2-\frac{\fa^2}{\gamma_1}g^2,\qquad
\gamma_2R_2^2+2\fj\,g\,R_2=\gamma_2\Bigl(R_2+\frac{\fj}{\gamma_2}g\Bigr)^2-\frac{\fj^2}{\gamma_2}g^2 .
\]
Hence the right-hand side of~\eqref{eq:fullform} is the integral in~\eqref{SE:eq:approxsquares}, in which the coefficient
of \(g^2\) is
\[
\Bigl(\fa_s+\frac{\nu_s}{\nu}\fa+\bm z\cdot\grad_{\bm\theta}\fa\Bigr)-\fa_s+\partial_1(\fa q_2+q_3\fj)
-\frac{\fa^2}{\gamma_1}-\frac{\fj^2}{\gamma_2},
\]
that is, \(\Mass\) as given by~\eqref{SE:eq:massR}.

\emph{Conclusion.} By~\eqref{SE:eq:goodunknowns}, \(f=(\varphi-\zeta\check\alpha_s/Z_s)\circ\bm\Theta^{-1}\).
For fixed \(\zeta\), the map \(\varphi\mapsto f\) is a bijection of the smooth periodic functions, so
the minimum over \(\varphi\) in~\eqref{eq:step1} is the minimum over \(f\)
in~\eqref{SE:eq:approxsquares}.
\end{proof}

\begin{remark}[Interpretation]\label{rem:physicalsquares}
With \(\bm K=\bm\omega\times\grad\psi/|\grad\psi|^2\), the first two squares
in~\eqref{SE:eq:approxsquares} and the term \(\gamma_3|\partial_1g|^2\) are the contributions of the three components of
\(\dot{\bm u}-\dot\psi\bm K\) in the orthogonal frame \((\partial_1\bm X,\bm T_2,\bm T_3)\) to \(\nu^{-1}|\dot{\bm u}-\dot\psi\bm K|^2\circ\bm X\). Indeed, when \(F_1=0\) one has the
identity
\[
\Hess_{\rm ph}[\dot\alpha,\dot\psi]=\int_{\Omega_\eta}\Bigl\{|\dot{\bm u}-\dot\psi\bm K|^2
+\bigl(H''(\psi)-\nabla\cdot(\bm K\times\grad\alpha)-|\bm K|^2\bigr)\dot\psi^2\Bigr\}\dd x\dd y\dd z,
\]
which can be used to give a coordinate-free proof of Proposition~\ref{SE:prop:approxsquares}. We shall not use this form.
\end{remark}

\subsection{Curvature identities and the flat wall}\label{SE:sec:wallcancellation}
We now relate the coefficients in~\eqref{SE:eq:approxsquares} to the second fundamental form of the
invariant surfaces,
\[
\II_{ij}=\bm n\cdot\partial_i\partial_j\bm X,\qquad i,j\in\{1,2\},
\]
with \(\bm n\)  as in~\eqref{eq:Tperp}. Define the vector field and the function
\begin{equation}\label{eq:Vc}
\bm v=(q_2-q_1q_3,\ q_3),\qquad
\Def=\fj-\gamma_2\,\partial_1q_3 .
\end{equation}
By~\eqref{SE:eq:metric2}, \(\partial_s\bm X=(q_2-q_1q_3)\partial_1\bm X+q_3\partial_2\bm X+\ell\bm n\); thus \(\bm v\) is the tangential
part of \(\partial_s\bm X\), expressed in the straight angles, and \(\bm v\cdot\grad_{\bm\theta}=(q_2-q_1q_3)\partial_1+q_3\partial_2\).

\begin{lemma}[Curvature identities]\label{S5:prop:curv}
At every constrained state as in Proposition~\ref{prop:straightening},
\begin{align}
\fa&=\frac{\nu_s}{\nu}\,\gamma_1+\gamma_1\,(\partial_1q_2-q_3\partial_1q_1)-2\nu\ell\,\II_{11},\label{eq:curv-a}\\
\Def&=-2\nu\ell\,\bigl(\II_{12}-q_1\,\II_{11}\bigr),\label{S5:eq:curv}\\
\Mass&=\frac{2\nu\ell\,\fa}{\gamma_1}\,\II_{11}-\frac{\fj\,\Def}{\gamma_2}+(\bm v+\bm z)\cdot\grad_{\bm\theta}\fa .\label{eq:curv-m}
\end{align}
Moreover, the vector field \((\bm v+\bm z)\cdot\grad_{\bm\theta}\) is mapped by \(\bm X\) to
\(\ell\,(\bm e_z/n_z-\bm n)\), where \(\bm e_z=(0,0,1)\) and \(n_z=\bm n\cdot \bm e_z\).
\end{lemma}

\begin{proof}
Put \(\beta=q_2-q_1q_3\), so that \(\partial_s\bm X=\beta \partial_1\bm X+q_3\partial_2\bm X+\ell\bm n\). Since \(\nu\) depends on
\(s\) only, differentiating \(\gamma_1=\nu|\partial_1\bm X|^2\) and \(\gamma_1q_2=\nu \partial_1\bm X\cdot \partial_s\bm X\) gives
\begin{equation}\label{eq:curvproof1}
\fa=\partial_s\gamma_1-\partial_1(\gamma_1q_2)=\frac{\nu_s}{\nu}\gamma_1+\nu\bigl(\partial_1\bm X\cdot \partial_1\partial_s\bm X-\partial_1^2\bm X\cdot \partial_s\bm X\bigr).
\end{equation}
Insert the decomposition of \(\partial_s\bm X\), and use \(\partial_1\bm X\cdot\bm n=0\) and
\(\partial_1\bm X\cdot \partial_1\bm n=-\II_{11}\):
\[
\partial_1\bm X\cdot \partial_1\partial_s\bm X-\partial_1^2\bm X\cdot \partial_s\bm X=|\partial_1\bm X|^2\partial_1\beta+(\partial_1\bm X\cdot \partial_2\bm X)\partial_1q_3
+q_3\,(\partial_1\bm X\cdot \partial_1\partial_2\bm X-\partial_1^2\bm X\cdot \partial_2\bm X)-2\ell\,\II_{11}.
\]
By~\eqref{eq:closed}, \(\partial_1(\partial_1\bm X\cdot \partial_2\bm X)=\partial_2|\partial_1\bm X|^2\), that is,
\(\partial_1^2\bm X\cdot \partial_2\bm X=\partial_1\bm X\cdot \partial_1\partial_2\bm X\), so the term with \(q_3\) vanishes. With
\(\nu \partial_1\bm X\cdot \partial_2\bm X=\gamma_1q_1\), this gives
\(\fa=(\nu_s/\nu)\gamma_1+\gamma_1\partial_1\beta+\gamma_1q_1\partial_1q_3-2\nu\ell\,\II_{11}\), which is~\eqref{eq:curv-a}.
In the same way,
\begin{align*}
\ft=\partial_s(\gamma_1q_1)-\partial_2(\gamma_1q_2)&=\frac{\nu_s}{\nu}\gamma_1q_1+\nu\bigl(\partial_2\bm X\cdot \partial_1\partial_s\bm X-\partial_1\partial_2\bm X\cdot \partial_s\bm X\bigr)\\
&=\frac{\nu_s}{\nu}\gamma_1q_1+\gamma_1q_1\partial_1\beta+\nu|\partial_2\bm X|^2\partial_1q_3-2\nu\ell\,\II_{12},
\end{align*}
where the term with \(\beta\) has dropped out for the same reason. Since \(\nu|\partial_2\bm X|^2=\gamma_2+\gamma_1q_1^2\),
subtracting \(q_1\) times the formula for \(\fa\) gives
\(\fj=\ft-q_1\fa=\gamma_2\,\partial_1q_3-2\nu\ell\,(\II_{12}-q_1\II_{11})\), which is~\eqref{S5:eq:curv}.

For~\eqref{eq:curv-m} we first note that, by~\eqref{eq:omegaframe},
\(\partial_1\fj=\partial_1\ft-q_1\partial_1\fa-\fa \partial_1q_1=(\partial_2-q_1\partial_1)\fa-\fa \partial_1q_1\). Hence
\begin{align*}
\partial_1(\fa q_2+q_3\fj)&=\fa\,(\partial_1q_2-q_3\partial_1q_1)+\bigl(q_2\partial_1+q_3(\partial_2-q_1\partial_1)\bigr)\fa+\fj\,\partial_1q_3\\
&=\fa\,(\partial_1q_2-q_3\partial_1q_1)+\bm v\cdot\grad_{\bm\theta}\fa+\fj\,\partial_1q_3 .
\end{align*}
Insert this into~\eqref{SE:eq:massR}. By~\eqref{eq:curv-a}, the terms proportional to \(\fa\) add up to
\(\fa\,(\nu_s/\nu-\fa/\gamma_1+\partial_1q_2-q_3\partial_1q_1)=2\nu\ell\,\fa\,\II_{11}/\gamma_1\), and
\(\fj \partial_1q_3-\fj^2/\gamma_2=-\fj\Def/\gamma_2\). This proves~\eqref{eq:curv-m}. Finally, \(\bm X\) maps \(\partial_s\)
to \(\partial_s\bm X\) and \(\bm v\cdot\grad_{\bm\theta}\) to \(\partial_s\bm X-\ell\bm n\), and it maps \(\partial_s+\bm z\cdot\grad_{\bm\theta}\) to
\((\bm 0,1/\psi_z)=\ell\,\bm e_z/n_z\) by~\eqref{eq:Ngpush}. The last assertion follows by
subtraction.
\end{proof}

\begin{corollary}[Vanishing at the flat wall]\label{SE:prop:flatwall}
At every constrained state as in Proposition~\ref{prop:straightening},
\begin{equation}\label{SE:eq:wallzero}
\Def(\bm\theta,0)=0\qquad\text{and}\qquad\Mass(\bm\theta,0)=0\qquad\text{for all }\bm\theta\in\T^2 .
\end{equation}
\end{corollary}

\begin{proof}
The surface \(s=0\) is the plane \(z=-d\). Hence \(\II=0\) and \(\bm n=\bm e_z\) there, and the vector
field \((\bm v+\bm z)\cdot\grad_{\bm\theta}\) vanishes at \(s=0\) by the last assertion of
Lemma~\ref{S5:prop:curv}. The claim follows from~\eqref{S5:eq:curv} and~\eqref{eq:curv-m}.
\end{proof}

\noindent The corollary uses the constraint and the fact that the surface \(s=0\) is a plane, but not the
equation \(\Fop(Z)=0\). It therefore holds at the approximate solutions of Section~\ref{sec:shear} and at
every iterate of the schemes of Sections~\ref{sec:NM} and~\ref{sec:waves}, all of which are constrained
states. At the shear flow, \eqref{eq:shearcoefficients} shows that \(\Def=0\) and \(\Mass=0\) everywhere,
and the second variation is degenerate: it is positive, but it does not control the \(L^2\)-norm; see Section~\ref{sec:formal}. At the perturbed states, \(\Mass\)
is of order \(\varepsilon\) and in general changes sign, and positivity appears only at order \(\varepsilon^2\), after
averaging over the invariant surfaces. By the corollary it degenerates at the flat wall, and the lower
bounds which we obtain are proportional to \(s\). The corollary is also what makes such a bound stable
under perturbations of the state: since \(\Mass\) vanishes at \(s=0\) at every constrained state, a
perturbation changes \(\Mass\) by at most \(s\) times a bound for the change of \(\partial_s\Mass\).

\subsection{The effective potential}\label{SE:sec:effective}
We now bound the form~\eqref{SE:eq:approxsquares} from below by a simpler one. Let \(\mathfrak M\) be the
solution of
\begin{equation}\label{SE:eq:psiR}
\partial_1\mathfrak M=\Mass-\av{\Mass}_{\bm\theta},\qquad\av{\mathfrak M}_{\bm\theta}=0,
\end{equation}
given by~\eqref{SE:eq:Dinverse}, and define the first-order operator
\begin{equation}\label{SE:eq:normalconnection}
\Ns=\partial_s-\bm v\cdot\grad_{\bm\theta}-\mathfrak n,\qquad \mathfrak n=(\partial_2-q_1\partial_1)q_3+\frac{\fa}{\gamma_1},
\end{equation}
with \(\bm v\) as in~\eqref{eq:Vc}. For parameters \(\iota>0\) and \(0<\vartheta<1\), which will be fixed
in Section~\ref{SE:sec:quadratic} in terms of the wall, the \emph{effective potential} is
\begin{equation}\label{SE:eq:effectiveR}
\Eff=\Eff_{\iota,\vartheta}
=\av{\Mass}_{\bm\theta}
-\iota\,\frac{\Def^2}{\gamma_2}
-\frac{\mathfrak M^2}{\vartheta\,\gamma_3}.
\end{equation}
By Corollary~\ref{SE:prop:flatwall}, \(\mathfrak M(\cdot,0)=0\), and therefore
\begin{equation}\label{eq:effwall}
\Eff(\bm\theta,0)=0\qquad\text{at every constrained state.}
\end{equation}

\begin{lemma}[A lower bound for the second variation]\label{lem:lowerform}
For smooth \(g\) with \(g(\cdot,0)=g(\cdot,s_*)=0\),
\begin{equation}\label{SE:eq:lowerform}
\mathfrak q_Z[g]\ge
\inf_\varphi\int_{\T^2\times I}\Bigl[
\gamma_1|\partial_2\varphi-q_1\partial_1\varphi+\Ns g|^2
+\frac{\iota}{1+\iota}\,\gamma_2|\partial_1\varphi|^2
+(1-\vartheta)\,\gamma_3|\partial_1g|^2+\Eff|g|^2\Bigr]\dd\bm\theta\dd s.
\end{equation}
\end{lemma}

\begin{proof}
Put \(\varphi=f+q_3 g\). A direct computation, using the definitions of \(\Ns\) and \(\Def\),
gives
\[
\partial_2f-q_1\partial_1f+g_s-q_2\partial_1g-\frac{\fa}{\gamma_1}g=\partial_2\varphi-q_1\partial_1\varphi+\Ns g,\qquad
\partial_1f+q_3\partial_1g+\frac{\fj}{\gamma_2}g=\partial_1\varphi+\frac{\Def}{\gamma_2}g .
\]
By the inequality \(|x+y|^2\ge\frac{\iota}{1+\iota}|x|^2-\iota|y|^2\),
\[
\gamma_2\Bigl|\partial_1\varphi+\frac{\Def}{\gamma_2}g\Bigr|^2\ge\frac{\iota}{1+\iota}\,\gamma_2|\partial_1\varphi|^2-\iota\,\frac{\Def^2}{\gamma_2}|g|^2 .
\]
Finally, by~\eqref{SE:eq:psiR}, an integration by parts and Young's inequality,
\[
\int\bigl(\Mass-\av\Mass_{\bm\theta}\bigr)|g|^2=-2\Rea\int\mathfrak M\,\bar g\,\partial_1g
\ge-\int\Bigl(\vartheta\,\gamma_3|\partial_1g|^2+\frac{\mathfrak M^2}{\vartheta \gamma_3}|g|^2\Bigr).\qedhere
\]
\end{proof}

\subsection{Coercivity}\label{SE:sec:coercivity}
The form on the right of~\eqref{SE:eq:lowerform} is coercive, in a weak norm, as soon as its last two
terms control \(\varepsilon^2\int s|g|^2\). We state this as a conditional result; the hypothesis is
verified in Sections~\ref{SE:sec:quadratic} and~\ref{S7:sec:chain}. Let \(B\) be the Fourier
multiplier on \(\T^2\) with symbol
\begin{equation}\label{eq:calB}
B(\bm 0)=1,\qquad
B(\bm k)
=\frac{ik_1}{|\bm k|}\quad(\bm k\ne\bm 0).
\end{equation}
The Diophantine condition~\eqref{SE:eq:dio} gives
\(|B(\bm k)|\ge\gamma_D\av {\bm k}^{-\ell_D}\) for \(\bm k\ne\bm 0\), with \(\ell_D=\tau_D+1\); we may assume that \(\gamma_D\le1\), so
that this also holds for \(\bm k=\bm 0\). Hence
\begin{equation}\label{SE:eq:Bweak}
\gamma_D\|h\|_{H^{-\ell_D}(\T^2)}\le C\|Bh\|_{L^2(\T^2)}.
\end{equation}
A direct computation in Fourier variables shows that, for \(h\in L^2(\T^2)\),
\begin{equation}\label{SE:eq:Hodge}
\inf_\varphi\int_{\T^2}
\bigl(|\partial_1\varphi|^2+|\partial_2\varphi+h|^2\bigr)\dd\bm\theta
=\|Bh\|_{L^2(\T^2)}^2 ;
\end{equation}
the minimiser has the Fourier coefficients \(\hat\varphi_{\bm k}=ik_2\hat h_{\bm k}/|\bm k|^2\), \(\bm k\ne\bm 0\). Note
that the mean of \(h\) is not reduced by the minimisation.

\begin{lemma}\label{S6:lem:hodge}
Let \(\gamma_1,\gamma_2,q_1\) be bounded measurable functions on \(\T^2\) with
\(\gamma_1\ge c_\gamma\), \(\gamma_2\ge c_\gamma\) and \(|q_1|\le C_q\), where \(c_\gamma>0\), and let \(0<c_\iota\le1\). Then for every \(h\in L^2(\T^2)\),
\[
\inf_{\varphi\in H^1(\T^2)}\int_{\T^2}\Bigl[\gamma_1|\partial_2\varphi-q_1\partial_1\varphi+h|^2
+c_\iota\,\gamma_2|\partial_1\varphi|^2\Bigr]\dd\bm\theta
\ \ge\ c_\gamma\min\Bigl\{\frac12,\frac{c_\iota}{1+2C_q^2}\Bigr\}\,\|Bh\|_{L^2(\T^2)}^2 .
\]
\end{lemma}

\begin{proof}
Put \(u=\partial_2\varphi+h\) and \(w=\partial_1\varphi\). Since \(|u|^2\le2|u-q_1w|^2+2q_1^2|w|^2\), we have
\(|u|^2+|w|^2\le2|u-q_1w|^2+(1+2C_q^2)|w|^2\), so that the integrand is at least
\(c_\gamma\min\{1/2,c_\iota/(1+2C_q^2)\}\,(|u|^2+|w|^2)\). Now apply~\eqref{SE:eq:Hodge}.
\end{proof}

\noindent In the following theorem, \(\varepsilon\ne0\) is a real number, which in the applications is
the amplitude of the wall or of the wave.

\begin{theorem}[Coercivity]\label{SE:thm:coercivity}
Let \(Z\) be a constrained state as in Proposition~\ref{prop:straightening}, and let
\(\iota>0\), \(0<\vartheta<1\) and \(c_0>0\). Assume that the coefficients satisfy
\begin{equation}\label{eq:coefbounds}
\gamma_1\ge c_\gamma,\qquad \gamma_2\ge c_\gamma,\qquad|q_1|\le C_q,
\end{equation}
for positive constants \(c_\gamma,C_q\), and that
\begin{equation}\label{SE:eq:potentialcondition}
\int_{\T^2\times I}\bigl[(1-\vartheta)\,\gamma_3|\partial_1g|^2+\Eff_{\iota,\vartheta}|g|^2\bigr]\dd\bm\theta\dd s
\ge c_0\int_{\T^2\times I}\bigl[|\partial_1g|^2+\varepsilon^2s\,|g|^2\bigr]\dd\bm\theta\dd s
\end{equation}
for all smooth \(g\) with \(g(\cdot,0)=g(\cdot,s_*)=0\). Then, for all such \(g\),
\begin{equation}\label{S6:eq:Bform}
\qf_Z[g]\ge c\,\Bigl(\n{B\Ns g}_{L^2}^2+\n{\partial_1g}_{L^2}^2
+\varepsilon^2\n{\sqrt s\,g}_{L^2}^2\Bigr),
\end{equation}
where \(c>0\) depends only on \(\iota\), \(c_0\) and the constants in~\eqref{eq:coefbounds}.
\end{theorem}

\begin{proof}
For each \(s\), apply Lemma~\ref{S6:lem:hodge} with \(h=\Ns g(\cdot,s)\) and
\(c_\iota=\iota/(1+\iota)\) to the first two terms of~\eqref{SE:eq:lowerform}; note that the infimum over \(\varphi(\bm\theta,s)\) is at least
the integral over \(s\) of the infima on the tori. Together
with~\eqref{SE:eq:potentialcondition} this gives~\eqref{S6:eq:Bform}.
\end{proof}

\noindent The constant in~\eqref{S6:eq:Bform} does not depend on \(\varepsilon\). The angular mean of \(g\), which is not
controlled by \(\partial_1g\), is controlled through the first term, since \(B(\bm 0)=1\), and through the last one.

\section{The linear problem at the shear flow}\label{sec:shear}

In this section we study the linearisations of the two problems at the shear flow. For the wall problem this is a
Dirichlet problem for a degenerate operator \(\Lop\), which is solved explicitly in terms of a family of ordinary
differential equations. For the water waves the linearisation at the top is governed by the dispersion relation, which we
formulate in terms of the same family. In both cases we construct approximate solutions of the nonlinear problem to
every order in \(\varepsilon\).

Throughout the section \textup{(H1)} holds. The Diophantine condition \textup{(H2)} is assumed in
Sections~\ref{sec:formal}, \ref{sec:formalwall} and~\ref{sec:formalwaves}; in Section~\ref{sec:dispersion} it is used only in Lemma~\ref{lem:lengths}.

Functions of \(z\in[-d,0]\), such as \(U\), \(\rate_U=-U'/U\) and the functions \(h_k\) below, are
identified with functions of \(s\in I\) through \(z=Z_0(s)\). Primes denote derivatives with respect
to \(z\), so that \(\partial_sf=U^{-1}\partial_zf=U^{-1}f'\) on such functions.

\subsection{The linearisation at the shear flow}\label{sec:formal}

Let \(\Lop=D\Fop(Z_0)\), acting on functions \(\zeta(\bm a,s)\), with Fourier coefficients \(\hat\zeta_{\bm k}(s)\),
\(\bm k\in\Perd\), with respect to \(\bm a\).

\begin{lemma}[Linearisation at the shear flow]\label{S6:lem:L}
The linearisation \(\Lop\) is given by
\begin{equation}\label{eq:L0}
\widehat{(\Lop\zeta)}_{\bm k}=k_1^2\Bigl[-\partial_s\Bigl(\frac{U^3}{|\bm k|^2}\partial_s\hat\zeta_{\bm k}\Bigr)
+U\hat\zeta_{\bm k}\Bigr]\quad(\bm k\ne\bm 0),\qquad
\widehat{(\Lop\zeta)}_{\bm 0}=-\partial_s\bigl(U^3\partial_s\hat\zeta_{\bm 0}\bigr).
\end{equation}
Equivalently, in the variables \((\bm a,z)\in\T^2\times[-d,0]\),
\begin{equation}\label{eq:L0div}
\Lop\zeta=-\mathcal D\Bigl[\frac1U\nabla_{(\bm a,z)}\cdot\bigl(U^2\grad_{(\bm a,z)}\zeta\bigr)\Bigr],
\end{equation}
where \(\mathcal D\) is the Fourier multiplier in \(\bm a\) with symbol \(k_1^2/|\bm k|^2\) for \(\bm k\ne\bm 0\)
and \(1\) for \(\bm k=\bm 0\).
\end{lemma}

\begin{proof}
Let
\(Z=Z_0+\zeta\) and \(\check\alpha=a_2+\varphi\). To first order in \((\zeta,\varphi)\), 
\[
\frac1{Z_s}=U-U^2\partial_s\zeta,\qquad \grad_{\bm a}Z\cdot\mathsf R\grad_{\bm a}\check\alpha=\partial_{a_1}\zeta,\qquad |\grad_{\bm a}\check\alpha|^2=1+2\partial_{a_2}\varphi,\qquad A_Z=\frac1{Z_s}\,I_2 .
\]
The first equation~\eqref{SE:eq:Epsi} becomes \(\Delta_{\bm a}\varphi=U\,\partial_{a_2}\partial_s\zeta\), so that
\(\widehat{(\partial_{a_2}\varphi)}_{\bm k}=Uk_2^2|\bm k|^{-2}\partial_s\hat\zeta_{\bm k}\) for \(\bm k\ne\bm 0\), and the linearisation
of~\eqref{SE:eq:EZ} is \(\partial_s(U^2\partial_{a_2}\varphi-U^3\partial_s\zeta)-U\partial_{a_1}^2\zeta\). Since
\(|\bm k|^2-k_2^2=k_1^2\), this gives~\eqref{eq:L0}; for \(\bm k=\bm 0\) the potential
\(\varphi\) does not enter. Finally \(\partial_s(U^3\partial_s\hat\zeta_{\bm k})=U^{-1}(U^2\hat\zeta_{\bm k}')'\), which
gives~\eqref{eq:L0div}.
\end{proof}

\noindent The operator \(\zeta\mapsto-\nabla\cdot(U^2\grad\zeta)\) is uniformly elliptic,
but the multiplier \(\mathcal D\) degenerates along the frequencies with \(k_1\) small. By the
Diophantine condition~\eqref{SE:eq:dio},
\begin{equation}\label{eq:Dmult}
k_1^{-2}|\bm k|^2\le\gamma_D^{-2}\av {\bm k}^{2+2\tau_D},
\end{equation}
so \(\mathcal D^{-1}\) loses \(2+2\tau_D\) derivatives, of which the elliptic operator recovers two.
This loss of derivatives in the linearised problem is the reason for using a Nash--Moser iteration.
For the statements of this section a bound of the form~\eqref{SE:eq:dio} with any finite exponent would suffice; the
restriction \(\tau_D\le\frac32\) is used in Section~\ref{sec:recovery}. For directions which admit no such bound, with any
exponent, \(\Lop^{-1}\) does not map smooth functions to
smooth functions.

\begin{lemma}[Dirichlet inverse]\label{S6:lem:Linv}
For every \(f\in C^\infty(\T^2\times I)\), the problem \(\Lop\zeta=f\), \(\zeta(\cdot,0)=\zeta(\cdot,s_*)=0\), has a
unique solution \(\zeta\in C^\infty(\T^2\times I)\).
\end{lemma}

\begin{proof}
By~\eqref{eq:Dmult}, \(\mathcal D^{-1}f\) is smooth; note that \(\mathcal D\) commutes with
\(\partial_s\). By~\eqref{eq:L0div}, the problem is the Dirichlet problem
\(-\nabla\cdot(U^2\grad\zeta)=U\mathcal D^{-1}f\) on \(\T^2\times[-d,0]\), which is uniquely
solvable in \(C^\infty\) by elliptic regularity up to the boundary.
\end{proof}
Write \(Z=Z_0+\varepsilon\zeta\). Since \(\Fop(Z_0)=0\), the
terms of order \(\varepsilon\) in \(\Fop(Z)=0\) give \(\Lop\zeta=0\).
In the coordinates \((\bm a,z)\), where \(z=Z_0(s)\), this becomes, by \eqref{eq:L0div}
and the injectivity of \(\mathcal D\),
\[
  \partial_z(U^2\partial_z\zeta)+U^2\Delta_{\bm a}\zeta=0.
\]
For a single Fourier mode, write \(\zeta(\bm a,z)=h_k(z)e^{i\bm k\cdot \bm a}\),
where \(k=|\bm k|\), and normalise its amplitude at the top to one.
Since \(\Delta_{\bm a} e^{i\bm k\cdot \bm a}=-k^2e^{i\bm k\cdot \bm a}\) and the perturbation
vanishes at the fixed bottom, we obtain
\begin{equation}\label{SE:eq:pressureODE}
(U^2h_k')'=k^2U^2h_k\quad\text{on }[-d,0],\qquad h_k(-d)=0,\qquad h_k(0)=1 .
\end{equation}

\begin{lemma}\label{lem:hK}
For every \(k\ge0\), problem~\eqref{SE:eq:pressureODE} has a unique solution. It satisfies
\(h_k>0\) and \(h_k'>0\) on \((-d,0]\), \(h_k'(-d)>0\), and \(h_k\le h_0\le1\). The function
\(T_k=h_k/h_k'\) solves
\begin{equation}\label{eq:Riccati}
T_k'=1-2\rate_UT_k-k^2T_k^2,\qquad T_k(-d)=0,
\end{equation}
and \(T_k>0\) on \((-d,0]\).
\end{lemma}

\begin{proof}
Let \(h\) solve the differential equation with \(h(-d)=0\), \(h'(-d)=1\). As long as \(h>0\), the
function \(U^2h'\) is nondecreasing, so \(h'>0\) and \(h\) cannot return to zero. Thus \(h,h'>0\) on
\((-d,0]\), and \(h_k=h/h(0)\). Uniqueness follows in the same way. The difference \(w=h_0-h_k\)
satisfies \((U^2w')'\le0\) and vanishes at both ends, hence \(w\ge0\); and \(h_0\) is increasing with
\(h_0(0)=1\). Finally \(h_k''=k^2h_k+2\rate_Uh_k'\), which gives~\eqref{eq:Riccati}.
\end{proof}

\begin{definition}\label{def:vb}
For \(b\in C^\infty(\T^2)\), let \(v_b\in C^\infty(\T^2\times[-d,0])\) be the solution of
\begin{equation}\label{eq:vb}
\nabla_{(\bm a,z)}\cdot\bigl(U(z)^2\grad_{(\bm a,z)}v_b\bigr)=0,\qquad v_b|_{z=-d}=0,\qquad v_b|_{z=0}=b .
\end{equation}
\end{definition}

\noindent In terms of the Fourier coefficients \(\hat b_{\bm k}\)  of \(b\),
\begin{equation}\label{SE:eq:xiz}
v_b(\bm a,z)=\sum_{\bm k\in\Perd}\hat b_{\bm k}\,h_{|\bm k|}(z)\,e^{i\bm k\cdot \bm a},
\end{equation}
where \(h_{|\bm k|}\) is the unique solution of \eqref{SE:eq:pressureODE} with \(k=|\bm k|\) and the series converges in \(C^\infty\). By Lemma~\ref{S6:lem:L}, \(\Lop v_b=0\). Thus
\(Z_0+\varepsilon v_b\circ Z_0\) has the top trace \(\varepsilon b\) and solves the problem to first order:
the function \(\varepsilon v_b\) is the first-order vertical displacement of the invariant surfaces.
By~\eqref{SE:eq:graphvelocity}, the corresponding first-order vertical velocity at the height
\(z\) is \(\varepsilon U(z)\,\partial_{a_1}v_b(\cdot,z)\), where \(\partial_{a_1}\) is the derivative along
the unperturbed flow.

\subsection{Approximate solutions for the wall problem}\label{sec:formalwall}

The approximate solutions are partial sums of expansions in powers of \(\varepsilon\); we mark a partial sum by a
superscript in square brackets.

\begin{proposition}[Approximate solutions]\label{S6:prop:formal}
There are functions \(v_j\in C^\infty(\T^2\times I)\), \(j\ge2\), vanishing at \(s=0\) and \(s=s_*\),
such that for every \(N\ge1\) the function
\begin{equation}\label{eq:Zapp}
\Zapp^{[N]}=Z_0+\varepsilon v_b+\sum_{j=2}^N\varepsilon^jv_j
\end{equation}
is a constrained state with top trace \(\varepsilon b\) for small \(|\varepsilon|\), and satisfies, for every \(m\ge0\),
\begin{equation}\label{eq:Zappresidual}
\|\Zapp^{[N]}-Z_0\|_{C^m}\le C_{m,N}|\varepsilon|,\qquad
\|\Fop(\Zapp^{[N]})\|_{C^m}\le C_{m,N}|\varepsilon|^{N+1}.
\end{equation}
\end{proposition}

\begin{proof}
Let \(Z(\varepsilon)\) be polynomial in \(\varepsilon\), with coefficients in
\(C^\infty(\T^2\times I)\) and \(Z(0)=Z_0\). For small \(|\varepsilon|\), equation~\eqref{eq:leaf} is uniformly elliptic, with coefficients that are smooth in
\((\bm a,s,\varepsilon)\). Differentiating it with respect to \(s\) and \(\varepsilon\), as in the proof of
Lemma~\ref{lem:leaf}, shows that \(\chi[Z(\varepsilon)]\) is smooth in \((\bm a,s,\varepsilon)\). Hence \(\Fop(Z(\varepsilon))\) is also smooth in \((\bm a,s,\varepsilon)\).

Fix \(N\geq 1\) and seek an approximate solution \(\Zapp^{[N]}\) of \(\Fop(Z)=0\), in the form \eqref{eq:Zapp}.
Set \(\Zapp^{[1]}=Z_0+\varepsilon v_b\). Since
\(\Fop(Z_0)=0\) and \(\Lop v_b=0\), we have
\(\Fop(\Zapp^{[1]})=O(\varepsilon^2)\).
Suppose now that \(2\leq\ell\leq N\) and that the corrections \(v_j\),
\(2\leq j<\ell\), have been chosen so that
\[
  \Fop(\Zapp^{[\ell-1]})
  =\varepsilon^\ell f_\ell+O(\varepsilon^{\ell+1})
\]
for some smooth \(f_\ell\). Set
\(\Zapp^{[\ell]}
=\Zapp^{[\ell-1]}+\varepsilon^\ell v_\ell\).
Since \(\Zapp^{[\ell-1]}=Z_0+O(\varepsilon)\) and
\(D\Fop(Z_0)=\Lop\), Taylor's formula gives
\[
\begin{aligned}
  \Fop(\Zapp^{[\ell]})
  &=\Fop(\Zapp^{[\ell-1]})
    +\varepsilon^\ell \Lop v_\ell+O(\varepsilon^{\ell+1})\\
  &=\varepsilon^\ell(f_\ell+\Lop v_\ell)+O(\varepsilon^{\ell+1}).
\end{aligned}
\]
By Lemma~\ref{S6:lem:Linv}, we may choose \(v_\ell\) with zero boundary
values so that \(\Lop v_\ell=-f_\ell\). The residual is then
\(O(\varepsilon^{\ell+1})\). Iterating up to \(\ell=N\) gives the second
estimate in \eqref{eq:Zappresidual}.
\end{proof}

\noindent We do not claim that the series \(\sum_j\varepsilon^jv_j\) converges. At each step the
solution \(v_\ell\) of \(\Lop v_\ell=-f_\ell\) may have up to \(2\tau_D\) derivatives less than \(f_\ell\), by~\eqref{eq:Dmult}.

\subsection{The dispersion relation}\label{sec:dispersion}

We turn to the water wave problem~\eqref{it:eq:map}, in which the parameters \(\mu=(\mathfrak g,\mathfrak s)\) enter
through the Bernoulli operator~\eqref{eq:Ber}. For \(\bm k\in\Perd\) put
\begin{equation}\label{eq:N0}
\begin{aligned}
N_0(\bm k)&=\frac{k_1^2}{|\bm k|^2}\,U(0)^2h_{|\bm k|}'(0)=\frac{k_1^2\,U(0)^2}{|\bm k|^2\,T_{|\bm k|}(0)}\qquad(\bm k\ne\bm 0),\\
N_0(\bm 0)&=U(0)^2h_0'(0)=\Bigl(\int_{-d}^0\frac{\dd z}{U(z)^2}\Bigr)^{-1},
\end{aligned}
\end{equation}
and
\begin{equation}\label{eq:disp}
\disp_\mu(\bm k)=N_0(\bm k)-\mathfrak g-\mathfrak s|\bm k|^2 .
\end{equation}
By the normalisation~\eqref{eq:normalisation}, \(U(0)=1\), so that \(N_0(\bm k)=k_1^2|\bm k|^{-2}h_{|\bm k|}'(0)\) for
\(\bm k\ne\bm 0\) and \(N_0(\bm 0)=h_0'(0)\); these are the expressions in~\eqref{eq:N0intro}.

\begin{lemma}[The linearised Bernoulli operator]\label{it:lem:mode}
Let \(\zeta\in C^\infty(\T^2\times I)\) with \(\zeta(\cdot,0)=0\). In the variables \((\bm a,z)\),
\begin{equation}\label{eq:DBer}
D_Z\Ber(Z_0;\mu)\zeta=-\mathcal D\bigl[U(0)^2\,\partial_z\zeta|_{z=0}\bigr]+\bigl(\mathfrak g-\mathfrak s\Delta_{\bm a}\bigr)\zeta|_{z=0}.
\end{equation}
In particular, for \(\eta\in C^\infty(\T^2)\),
\(D_Z\Ber(Z_0;\mu)v_\eta\) is the function with the Fourier coefficients \(-\disp_\mu(\bm k)\hat\eta_{\bm k}\). Moreover
\(\partial_\mu\Ber(Z;\mu)=(\eta_Z,-\curv(\eta_Z))\) for every constrained state \(Z\).
\end{lemma}
\begin{proof}
By a direct calculation from \eqref{eq:Ber}, using
\(\check\alpha(Z_0)=a_2\), \(\nabla_{\bm a} Z_0=0\) and
\((Z_0)_s=1/U\), we find that
\begin{equation*}
  D_Z\Ber(Z_0;\mu)\zeta
  = \left.
    \left(U^2 \partial_{a_2}\varphi-U^3\partial_s\zeta
          +\mathfrak g\zeta-\mathfrak s\Delta_{\bm a}\zeta\right)
    \right|_{s=s_*},
\end{equation*}
where
\(\varphi=D\check\alpha[Z_0]\zeta\). As in the proof of
Lemma~\ref{S6:lem:L}, \(\varphi\) satisfies \(\Delta_{\bm a}\varphi=U \partial_{a_2}\partial_s\zeta\).
Thus, for \(\bm k\ne\bm 0\), the \(\bm k\)-th Fourier coefficient of \(U^2 \partial_{a_2}\varphi-U^3\partial_s\zeta\) is
\begin{equation*}
  U^3\left(\frac{k_2^2}{|\bm k|^2}-1\right)
  \partial_s\hat\zeta_{\bm k}
  =-U^3\frac{k_1^2}{|\bm k|^2}\partial_s\hat\zeta_{\bm k},
\end{equation*}
while its zero Fourier coefficient is \(-U^3\partial_s\hat\zeta_{\bm 0}\).
By the definition of \(\mathcal D\) and the identity
\(U\partial_s=\partial_z\), we obtain
\begin{equation*}
  D_Z\Ber(Z_0;\mu)\zeta
  =-\mathcal D\!\left[U(0)^2\partial_z\zeta\big|_{z=0}\right]
   +(\mathfrak g-\mathfrak s\Delta_{\bm a})\zeta\big|_{z=0}.
\end{equation*}

Taking \(\zeta=v_\eta\) and using
\(\widehat{v_\eta}_{\bm k}(z)=\hat\eta_{\bm k} h_{|\bm k|}(z)\), we obtain that the \(\bm k\)-th Fourier coefficient of \(D_Z\Ber(Z_0;\mu)v_\eta\) is
\begin{equation*}
  \bigl(-N_0(\bm k)+\mathfrak g+\mathfrak s|\bm k|^2\bigr)\hat\eta_{\bm k}
  =-\mathsf D_\mu(\bm k)\hat\eta_{\bm k}.
\end{equation*}
Finally, differentiating~\eqref{eq:Ber} with respect to \(\mu=(\mathfrak g,\mathfrak s)\)
at fixed \(Z\) gives
\(\partial_\mu\Ber(Z;\mu)=(\eta_Z,-\curv(\eta_Z))\).
\end{proof}

\noindent Thus the linearisation of~\eqref{it:eq:map} at \((Z_0,\mu)\) has the solution
\(v_\eta\), \(\eta=\cos(\bm k\cdot \bm a)\), if and only if
\begin{equation}\label{eq:disprel}
\disp_\mu(\bm k)=0,\qquad\text{that is,}\qquad
k_1^2\,U(0)^2=\bigl(\mathfrak g+\mathfrak s|\bm k|^2\bigr)\,|\bm k|^2\,T_{|\bm k|}(0)\quad(\bm k\ne\bm 0).
\end{equation}
This is the linear \emph{dispersion relation} for steady waves with the wave vector \(\bm k\) on the shear flow.
For a uniform stream, \(U\equiv U(0)\), we have \(T_k(0)=k^{-1}\tanh(kd)\), and~\eqref{eq:disprel} is the
classical relation \(k_1^2=(\mathfrak g+\mathfrak s|\bm k|^2)|\bm k|\tanh(|\bm k|d)\) for waves on a stream of unit speed. For \(\bm k=\bm 0\) the equation
\(\disp_\mu(\bm 0)=0\) reads \(\int_{-d}^0|\bm u_0|^{-2}\dd z=1/\mathfrak g\); this is the condition of Burns~\cite{Burns53}
for long waves on the stream \(\bm u_0\), at which the flow is critical. The function \(N_0\) is the symbol of the
Dirichlet--Neumann operator of the shear flow. We record its basic properties, and those of the
extension operator
\[
E_0\eta=v_\eta\bigl(\cdot,Z_0(s)\bigr),\qquad\text{so that}\quad\Lop E_0\eta=0,\quad (E_0\eta)(\cdot,0)=0,\quad
(E_0\eta)(\cdot,s_*)=\eta .
\]
\begin{lemma}\label{te:lem:E0}
Let \(0<\rate_-\le\rate_U\le\rate_+\) on \([-d,0]\), and for \(q\ge0\) put
\[
m_\rate(q)=\rate+\varsigma\coth(\varsigma d),\quad\varsigma=\sqrt{q+\rate^2}\qquad(\rate>0).
\]
\begin{enumerate}[label=\textup{(\roman*)}]
\item \(m_{\rate_-}(k^2)\le h_k'(0)\le m_{\rate_+}(k^2)\) for every \(k\ge0\); in particular
\(|h_k'(0)-k|\le C\) and \(0\le N_0(\bm k)\le C\av {\bm k}\).
\item \(\int_{-d}^0|\partial_z^jh_k|^2\dd z\le C_j\av k^{2j-1}\) for every \(j\ge0\), and consequently
\begin{equation}\label{he:eq:E0}
\n{\partial_s^jE_0\eta}_{L^2(I;H^t(\T^2))}\le C_{j,t}\n\eta_{H^{t+j-1/2}(\T^2)}\qquad(j\ge0,\ t\in\R).
\end{equation}
\end{enumerate}
\end{lemma}

\begin{proof}
(i) Let \(\rate_1\le\rate_2\) be two positive continuous functions on \([-d,0]\), and let \(S\) and
\(T\) be the corresponding solutions of~\eqref{eq:Riccati}. Then \(w=S-T\) satisfies
\(w'+(2\rate_1+k^2(S+T))w=2(\rate_2-\rate_1)T\ge0\) and \(w(-d)=0\), so \(w\ge0\). Hence
\(h_k'(0)=1/T_k(0)\) is nondecreasing in the function \(\rate_U\). For a constant \(\rate_U=\rate\) the
solution of~\eqref{SE:eq:pressureODE} is
\(h_k(z)=e^{\rate z}\sinh(\varsigma(z+d))/\sinh(\varsigma d)\), with \(\varsigma=\sqrt{k^2+\rate^2}\), and
\(h_k'(0)=m_\rate(k^2)\). Since \(\rate_-\leq \rate_U(z)\leq \rate_+\) for all \(z\in[-d,0]\),
comparison with the constant coefficients \(\rate_-\) and \(\rate_+\) gives
\begin{equation*}
  m_{\rate_-}(k^2)\leq h_k'(0)\leq m_{\rate_+}(k^2).
\end{equation*}
Since \(k\leq\varsigma=\sqrt{k^2+\rate^2}\leq k+\rate\) and
\(1\leq\coth x\leq 1+x^{-1}\) for \(x>0\), the above inequality gives
\begin{equation*}
  0\leq h_k'(0)-k\leq 2\rate_++d^{-1}.
\end{equation*}
Moreover, since \(k_1^2\leq |\bm k|^2\), we get
\(0\leq N_0(\bm k)\leq h_{|\bm k|}'(0)\le C\langle \bm k\rangle\) for
\(\bm k\neq\bm 0\), while \(N_0(\bm 0)=h_0'(0)\).

(ii) Multiplying~\eqref{SE:eq:pressureODE} by \(h_k\) and integrating gives
\(\int_{-d}^0U^2((h_k')^2+k^2h_k^2)\dd z=U(0)^2h_k'(0)\le C\av k\), which is the claim for \(j=1\), and for \(j=0\) if \(k\ge1\); for \(k\le1\) the case \(j=0\) follows from
\(0\le h_k\le1\). The
higher derivatives are estimated inductively from \(h_k''=k^2h_k+2\rate_Uh_k'\). The bound~\eqref{he:eq:E0} follows by summing over the Fourier modes, since \(\widehat{(E_0\eta)}_{\bm k}(s) = \hat\eta_{\bm k}\,h_{|\bm k|}(Z_0(s))\) and
\(\partial_s=U^{-1}\partial_z\).
\end{proof}

We now formulate the conditions under which two-mode waves bifurcate from the shear flow. They concern a pair of wave
vectors and the corresponding values of the parameters.
\begin{description}[leftmargin=12mm,labelwidth=10mm,style=sameline,font=\normalfont]
\item[(F1)] \(\bm k_1,\bm k_2\) form a basis of the dual lattice \(\Perd\), and there is \(\mu_0=(\mathfrak g_0,\mathfrak s_0)\) with \(\mathfrak g_0>0\)
and \(\mathfrak s_0>0\) such that \(\mathfrak g_0+\mathfrak s_0|\bm k_j|^2=N_0(\bm k_j)\), \(j=1,2\).
\item[(F2)] \(\disp_{\mu_0}(\bm k)\ne0\) for every \(\bm k\in\Perd\setminus\{\pm \bm k_1,\pm \bm k_2\}\), including \(\bm k=\bm 0\).
\end{description}
Note that \(N_0(\bm k)\) depends on the direction of \(\bm k\), and not only on \(|\bm k|\).

\begin{lemma}\label{lem:lengths}
Assume~\textup{(H2)}. If \(\bm k,\bm k'\in\Perd\) are linearly independent and \(\disp_\mu(\bm k)=\disp_\mu(\bm k')=0\) for some
\(\mu\in\R^2\), then \(|\bm k|\ne|\bm k'|\). In particular, \(\mu_0\) in~\textup{(F1)} is unique, and the matrix \(\mathsf M\)
in~\eqref{eq:transversality} is invertible.
\end{lemma}

\begin{proof}
If \(|\bm k|=|\bm k'|=k\), then \(N_0(\bm k)=\mathfrak g+\mathfrak s k^2=N_0(\bm k')\). By~\eqref{eq:N0} and Lemma~\ref{lem:hK},
\(N_0(\bm k)=k_1^2k^{-2}h_k'(0)\) with \(h_k'(0)>0\), so that \(0=k_1^2-k_1'^2=(k_1-k_1')(k_1+k_1')\).
Since \(\bm k\pm \bm k'\in\Perd\setminus\{\bm 0\}\), this contradicts~\textup{(H2)}.
\end{proof}

\noindent Examples in which \textup{(F1)} and \textup{(F2)} hold are given in Section~\ref{sec:exwaves}. We write
\[
\mathcal K_0=\{\pm \bm k_1,\pm \bm k_2\},\qquad\mathcal K_+=\{\bm k\in\Perd:\disp_{\mu_0}(\bm k)>0\},\qquad\mathcal K_-=\{\bm k\in\Perd:\disp_{\mu_0}(\bm k)<0\}.
\]
Since \(N_0(\bm k)\le C\av {\bm k}\) and \(\mathfrak s_0>0\), the set \(\mathcal K_+\) is finite, and under~\textup{(F2)}
\begin{equation}\label{eq:dpm}
\mathsf d_+:=\min\bigl(\{1\}\cup\{\disp_{\mu_0}(\bm k):\bm k\in\mathcal K_+\}\bigr)>0,\qquad
\mathsf d_-:=\inf_{\bm k\in\mathcal K_-}\frac{-\disp_{\mu_0}(\bm k)}{\av {\bm k}^2}>0 ,
\end{equation}
because \(-\disp_{\mu_0}(\bm k)/\av {\bm k}^2\to\mathfrak s_0\) as \(|\bm k|\to\infty\). The set \(\mathcal K_+\) need not be empty; see
Proposition~\ref{prop:band}. When \(\mathcal K_+\) is not empty, the modes in \(\mathcal K_+\) and in \(\mathcal K_-\) contribute with opposite
signs to the second variation of \(\mathscr J_{\mu_0}\) on the extensions \(E_0\eta\).

\subsection{Approximate water waves}\label{sec:formalwaves}

Assume \textup{(H1)}, \textup{(H2)}, \textup{(F1)} and \textup{(F2)}, and let
\[
\mathsf c_j(\bm a)=\cos(\bm k_j\cdot \bm a),\quad j=1,2,\qquad W_0=\operatorname{span}\{\mathsf c_1,\mathsf c_2\},
\]
with the \(L^2(\T^2)\)-orthogonal projection \(\Pi_0\); thus \(W_0\) is the span of the functions \(\cos(\bm k\cdot\bm a)\) with \(\bm k\in\mathcal K_0\). The kernel of the linearisation of~\eqref{it:eq:map}
with respect to \(Z\) at \((Z_0,\mu_0)\), on the functions which vanish at \(s=0\), consists of the functions \(E_0\eta\), where \(\eta\) is a combination of
\(\cos(\bm k_j\cdot \bm a)\) and \(\sin(\bm k_j\cdot \bm a)\), \(j=1,2\). Indeed, suppose that \(\Lop\zeta=0\) with \(\zeta(\cdot,0)=0\), and let
\(\eta=\zeta(\cdot,s_*)\) be its top trace. Then \(\Lop(\zeta-E_0\eta)=0\)
and \(\zeta-E_0\eta\) vanishes at both boundaries, so
Lemma~\ref{S6:lem:Linv} gives \(\zeta=E_0\eta\). By
Lemma~\ref{it:lem:mode}, the linearised Bernoulli condition reduces to
\(\disp_{\mu_0}(\bm k)\hat\eta_{\bm k}=0\) for every \(\bm k\in\Perd\). By
\textup{(F1)} and \textup{(F2)}, \(\disp_{\mu_0}\) vanishes exactly at
\(\pm \bm k_1,\pm \bm k_2\), so this condition holds precisely when \(\eta\) is a
linear combination of the corresponding sines and cosines. The two phases can be fixed by a translation, since \(\bm k_1\)
and \(\bm k_2\) are linearly independent, so that \(\eta\) may be assumed to be a combination of the two cosines. We look for
solutions in the class of functions that are \emph{even} in \(\bm a\).
This class is invariant, by the remark at the end of Section~\ref{sec:freesurface}. Given \(\varepsilon\in\R\) and an angle
\(\beta\in\R\setminus\frac\pi2\Z\), we look for even solutions \((Z,\mu)\) of~\eqref{it:eq:map} with
\begin{equation}\label{it:eq:LS}
\Pi_0\eta_Z=\varepsilon\,b_\beta,\qquad b_\beta:=\cos\beta\,\mathsf c_1+\sin\beta\,\mathsf c_2 .
\end{equation}
Thus the components of the surface along \(\mathsf c_1\) and \(\mathsf c_2\) are the amplitudes
\(\varepsilon_1=\varepsilon\cos\beta\) and \(\varepsilon_2=\varepsilon\sin\beta\), and for \(\varepsilon\ne0\) neither of them vanishes.
The two parameters \((\mathfrak g,\mathfrak s)\) are unknowns, and they balance the two solvability conditions which
arise from the kernel.
We write \(\mathfrak F(Z,\mu)=(\Fop(Z),\Ber(Z;\mu))\).

\begin{lemma}\label{it:lem:solve}
Let \(\bm k\in\Perd\), and let \(f\in C^\infty([-d,0])\) and \(h\in\mathbb C\) be given. Consider the problem
\begin{equation}\label{eq:modeproblem}
\widehat{(\Lop\zeta)}_{\bm k}=f\quad\text{on }[-d,0],\qquad\hat\zeta_{\bm k}(-d)=0,\qquad D_Z\Ber(Z_0;\mu_0)\zeta=h\,e^{i\bm k\cdot\bm a}
\end{equation}
for a function \(\zeta=\hat\zeta_{\bm k}(z)e^{i\bm k\cdot \bm a}\). If \(\disp_{\mu_0}(\bm k)\ne0\), it has a unique smooth solution. If \(\disp_{\mu_0}(\bm k)=0\),
then for every \(c\in\mathbb C\) the first two equations have a unique smooth solution with \(\hat\zeta_{\bm k}(0)=c\), and
the last equation then holds if and only if \(h=\ell_{\bm k}(f)\), where \(\ell_{\bm k}\) is a linear functional which does
not depend on \(c\).
\end{lemma}

\begin{proof}
By Lemma~\ref{S6:lem:Linv} there is a unique \(\zeta^D\) with \(\widehat{(\Lop\zeta^D)}_{\bm k}=f\) and
\(\hat\zeta^D_{\bm k}(-d)=\hat\zeta^D_{\bm k}(0)=0\), and every solution of the first two equations is
\(\hat\zeta_{\bm k}=\hat\zeta_{\bm k}^D+c\,h_{|\bm k|}\) with \(c=\hat\zeta_{\bm k}(0)\). By Lemma~\ref{it:lem:mode} the last equation reads
\(-\disp_{\mu_0}(\bm k)\,c=h-h^D\), where \(D_Z\Ber(Z_0;\mu_0)\zeta^D=h^De^{i\bm k\cdot\bm a}\). If \(\disp_{\mu_0}(\bm k)\ne0\), this equation determines \(c\) uniquely. If
\(\disp_{\mu_0}(\bm k)=0\), it is solvable if and only if
\(h=h^D\), in which case \(c\) is arbitrary.
\end{proof}

\begin{proposition}[Approximate water waves]\label{it:prop:formal}
Assume \textup{(H1)}, \textup{(H2)}, \textup{(F1)} and \textup{(F2)}, and let \(\beta\in\R\setminus\frac\pi2\Z\). There are unique even functions
\(v_j\in C^\infty(\T^2\times I)\), \(j\ge1\), with \(v_j(\cdot,0)=0\), and unique \(\mu^{(j)}\in\R^2\), \(j\ge1\), such that
\(v_1=E_0b_\beta\), \(\Pi_0v_j(\cdot,s_*)=0\) for \(j\ge2\), and such that for every \(N\ge1\) there is \(\varepsilon_N>0\) with the following property: for \(|\varepsilon|<\varepsilon_N\),
the function \(\Zw^{[N]}\) below is a constrained state, and the pair
\begin{equation}\label{eq:Zw}
\Zw^{[N]}=Z_0+\sum_{j=1}^N\varepsilon^jv_j,\qquad\muw^{[N]}=\mu_0+\sum_{j=1}^{N-1}\varepsilon^j\mu^{(j)}
\end{equation}
satisfies~\eqref{it:eq:LS} and, for every \(m\ge0\),
\begin{equation}\label{eq:Zwresidual}
\|\Zw^{[N]}-Z_0\|_{C^m}\le C_{m,N}|\varepsilon|,\qquad
\|\Fop(\Zw^{[N]})\|_{C^m(\T^2\times I)}+\|\Ber(\Zw^{[N]};\muw^{[N]})\|_{C^m(\T^2)}\le C_{m,N}|\varepsilon|^{N+1}.
\end{equation}
The functions \(v_j\) are trigonometric polynomials in \(\bm a\) with coefficients in \(C^\infty(I)\), and \(\mu^{(j)}=0\) for
odd \(j\). The \(v_j\) and \(\mu^{(j)}\) depend continuously on \(\beta\in\R\setminus\frac\pi2\Z\), and the constants
in~\eqref{eq:Zwresidual} and \(\varepsilon_N^{-1}\) are bounded for \(\beta\) in compact subsets of this set.
\end{proposition}
\begin{proof}
Fix \(N\geq1\) and seek an approximate solution in the form~\eqref{eq:Zw}.
As in the proof of Proposition~\ref{S6:prop:formal}, \(\mathfrak F\) depends
smoothly on \(\varepsilon\) along such a polynomial family. If the
coefficients of \(\Zw^{[N]}\) are trigonometric polynomials in \(\bm a\), then
so are the Taylor coefficients of \(\mathfrak F\). Indeed, at each order,
\eqref{eq:leaf} gives a Poisson equation in \(\bm a\) for the corresponding
coefficient of \(\chi\), with a trigonometric polynomial on the right-hand
side.

Set \(\Zw^{[1]}=Z_0+\varepsilon v_1\) and \(\muw^{[1]}=\mu_0\), where
\(v_1=E_0b_\beta\). Then \(\Lop v_1=0\), and Lemma~\ref{it:lem:mode}
gives \(D_Z\Ber(Z_0;\mu_0)v_1=0\), since \(\disp_{\mu_0}(\bm k_1)=\disp_{\mu_0}(\bm k_2)=0\).
Thus
\begin{equation*}
  \mathfrak F(\Zw^{[1]},\muw^{[1]})=O(\varepsilon^2).
\end{equation*}

Suppose now that \(2\leq\ell\leq N\) and that \(v_1,\dots,v_{\ell-1}\)
and \(\mu^{(1)},\dots,\mu^{(\ell-2)}\) have been chosen so that
\begin{equation*}
  \mathfrak F(\Zw^{[\ell-1]},\muw^{[\ell-1]})
  =\varepsilon^\ell(f_\ell,h_\ell)+O(\varepsilon^{\ell+1}),
\end{equation*}
where \(f_\ell\) and \(h_\ell\) are even trigonometric polynomials in \(\bm a\).
Set
\begin{equation*}
  \Zw^{[\ell]}=\Zw^{[\ell-1]}+\varepsilon^\ell v_\ell,\qquad
  \muw^{[\ell]}=\muw^{[\ell-1]}+\varepsilon^{\ell-1}\mu^{(\ell-1)}.
\end{equation*}
At \(Z=\Zw^{[\ell-1]}\), the top trace satisfies
\(\eta_Z=\varepsilon b_\beta+O(\varepsilon^2)\). Hence, by
Lemma~\ref{it:lem:mode},
\begin{equation*}
  \partial_\mu\Ber(Z;\mu)
  =(\eta_Z,-\curv(\eta_Z))
  =\varepsilon(b_\beta,-\Delta_{\bm a}b_\beta)+O(\varepsilon^2).
\end{equation*}
Since \(\Ber\) is affine in \(\mu\), Taylor's formula gives
\begin{equation*}
  \mathfrak F(\Zw^{[\ell]},\muw^{[\ell]})
  =\varepsilon^\ell
  \begin{pmatrix}
    f_\ell+\Lop v_\ell\\[2pt]
    h_\ell+D_Z\Ber(Z_0;\mu_0)v_\ell
    +\mu^{(\ell-1)}\cdot(b_\beta,-\Delta_{\bm a}b_\beta)
  \end{pmatrix}
  +O(\varepsilon^{\ell+1}).
\end{equation*}

We choose \(v_\ell\) and \(\mu^{(\ell-1)}\) so that this coefficient vanishes.
For \(\bm k\notin\mathcal K_0\), the term involving \(\mu^{(\ell-1)}\) has zero
Fourier coefficient, and Lemma~\ref{it:lem:solve} determines the \(\bm k\)-th
Fourier coefficient of \(v_\ell\) uniquely. For \(\bm k=\pm \bm k_i\), we solve the
interior equation with zero bottom and top values, the latter being
required by~\eqref{it:eq:LS}. Since the data are even, the remaining
Bernoulli conditions give two equations for \(\mu^{(\ell-1)}\). Testing
against \(\mathsf c_1\) and \(\mathsf c_2\) gives the matrix
\begin{equation}\label{eq:transversality}
  \bigl(\la(b_\beta,-\Delta_{\bm a}b_\beta),\mathsf c_i
  \ra_{L^2(\T^2)}\bigr)_{i=1,2}
  =\frac{\area}{2}
    \begin{pmatrix}\cos\beta&0\\0&\sin\beta\end{pmatrix}\mathsf M,\qquad
  \mathsf M=\begin{pmatrix}1&|\bm k_1|^2\\1&|\bm k_2|^2\end{pmatrix}.
\end{equation}
This matrix is invertible because \(\sin\beta\cos\beta\ne0\) and, by Lemma~\ref{lem:lengths}, \(|\bm k_1|\ne|\bm k_2|\).
Thus \(v_\ell\) and \(\mu^{(\ell-1)}\) are uniquely determined, and the
residual is \(O(\varepsilon^{\ell+1})\). The construction gives \(v_\ell\)
as an even trigonometric polynomial in \(\bm a\) with smooth coefficients in
\(s\).

Iterating up to \(\ell=N\) gives the second estimate
in~\eqref{eq:Zwresidual}. The first follows directly from~\eqref{eq:Zw},
and \(\Zw^{[N]}\) is a constrained state for small \(|\varepsilon|\) since
\(\partial_s Z_0>0\). Each step depends continuously on \(\beta\). On compact
subsets of \(\R\setminus\frac\pi2\Z\), the matrix in~\eqref{eq:transversality}
is uniformly invertible, and both the Taylor estimates and the choice of
\(\varepsilon_N\) are uniform.

Finally, since \(\bm k_1,\bm k_2\) form a basis of \(\Perd\) by \textup{(F1)}, there is a unique
\(\bm a_*\in\R^2\) with \(\bm k_j\cdot \bm a_*=\pi\) for \(j=1,2\), and \(2\bm a_*\in\Per\). The translation \(\mathcal T f=f(\cdot+\bm a_*)\)
preserves evenness, commutes with \(\mathfrak F\), and satisfies
\(\mathcal T\mathsf c_j=-\mathsf c_j\). It follows that
\begin{equation*}
  \bigl(\mathcal T\Zw^{[N]}(-\varepsilon),\muw^{[N]}(-\varepsilon)\bigr)
\end{equation*}
satisfies the same normalisation~\eqref{it:eq:LS} and has residual
\(O(\varepsilon^{N+1})\). By uniqueness of the coefficients,
\(\muw^{[N]}(-\varepsilon)=\muw^{[N]}(\varepsilon)\). Since \(N\) is
arbitrary, \(\mu^{(j)}=0\) for every odd \(j\).
\end{proof}

\noindent
As in the wall problem, the
family \(\Zw^{[N]}\) satisfies~\eqref{eq:family}, with the function \(b_\beta\) in place of \(b\):
to first order, the water wave is the flow under the fixed wall \(\varepsilon b_\beta\).

\section{Positivity and the wall condition}\label{SE:sec:quadratic}

In this section we compute the effective potential of Section~\ref{SE:sec:effective} to second order in
\(\varepsilon\) along families of states whose first-order term is the extension \(v_b\) of a function \(b\) on
\(\T^2\). These include the approximate solutions of Section~\ref{sec:shear}, for both problems. We show that the
condition \(\Qw(b)<1\) implies the
hypothesis~\eqref{SE:eq:potentialcondition} of Theorem~\ref{SE:thm:coercivity} at these states, and that it cannot be
relaxed in this hypothesis. We also discuss the
condition itself, and show that a weaker condition of the same kind is necessary for the second
variation to be positive; it is also sufficient, by a different argument which we outline in
Remark~\ref{rem:weakerwall}.

Throughout the section \textup{(H1)} holds. The Diophantine condition \textup{(H2)} is assumed in
Sections~\ref{sec:expansion}, \ref{sec:potentialalong} and~\ref{sec:necessary}, where the straight angles of
Proposition~\ref{prop:straightening} are used; in Section~\ref{sec:wallcondition} only \(k_1\ne0\) for
\(\bm k\ne\bm 0\) is needed.

\subsection{Expansion of the coefficients}\label{sec:expansion}

Let \(b\in C^\infty(\T^2)\), and let \(\varepsilon\mapsto Z(\varepsilon)\) be a family of constrained
states which is smooth in \((\bm a,s,\varepsilon)\) for \(|\varepsilon|<\varepsilon_1\) and
satisfies
\begin{equation}\label{eq:family}
Z(\varepsilon)=Z_0+\varepsilon v_b+O(\varepsilon^2)\qquad\text{in }C^m(\T^2\times I)\text{ for every }m .
\end{equation}
Thus the top trace of \(Z(\varepsilon)\) is \(\varepsilon b+O(\varepsilon^2)\), but it is otherwise arbitrary. Examples
are the approximate solutions~\eqref{eq:Zapp} of the wall problem, and the approximate water waves of
Section~\ref{sec:formalwaves}, for which \(b\) is the leading term of the surface elevation. As in the proof of
Proposition~\ref{S6:prop:formal}, \(\chi[Z(\varepsilon)]\) is smooth in \((\bm a,s,\varepsilon)\). Since \(\chi[Z_0]=0\), we can decrease \(\varepsilon_1\) so that
\(1+\partial_{a_2}\chi[Z(\varepsilon)]>0\) for \(|\varepsilon|<\varepsilon_1\). The
straightening of Proposition~\ref{prop:straightening} then applies, and it is smooth in \(\varepsilon\) as well, because
\(\partial_{Y_1}^{-1}Q_0\) is a continuous linear operator on \(C^\infty(\T^2)\), and so are all the coefficients of
Sections~\ref{SE:sec:equilibriumidentities}--\ref{SE:sec:effective}. We write
\(\nu=\nu_0+\varepsilon\nu^{(1)}+\varepsilon^2\nu^{(2)}+\dotsb\), and similarly for the other quantities: the superscript in round brackets is the order in \(\varepsilon\), and the terms of order zero
are the shear values~\eqref{eq:shearcoefficients}. In the following lemma \(v_b\) is regarded as a
function of the straight angles \(\bm\theta\) and of \(s\), and \(\Delta_{\bm\theta}^{-1}\) denotes the inverse
of the Laplacian on functions on \(\T^2\) of mean zero.
\begin{lemma}[First-order coefficients]\label{lem:sec13}
Along a family~\eqref{eq:family}, we have the expansions
\begin{align*}
  \bm X     &= \bm X_0+\varepsilon\bm X^{(1)}+O(\varepsilon^2), & \Def  &= \Def_0+\varepsilon\Def^{(1)}+O(\varepsilon^2),&  \Mass &= \Mass_0+\varepsilon\Mass^{(1)}+O(\varepsilon^2),\\
  \mathfrak M  &= \mathfrak M_0+\varepsilon\mathfrak M^{(1)}+O(\varepsilon^2), &
  \fj   &= \fj_0+\varepsilon\fj^{(1)}+O(\varepsilon^2),
\end{align*}
where
\begin{equation*}
  \bm X_0(\bm\theta,s)=(\bm\theta,Z_0(s)),\qquad
  \Def_0=\Mass_0=\mathfrak M_0=\fj_0=0.
\end{equation*}
The first-order coefficients are given by
\begin{equation}\label{SE:eq:xi}
  \bm X^{(1)}=(\bm X^{(1)}_h,X^{(1)}_z),\qquad
  \bm X^{(1)}_h=-\grad_{\bm\theta}\Delta_{\bm\theta}^{-1}Q_0\,\partial_zv_b,
  \qquad X^{(1)}_z=v_b,
\end{equation}
and
\begin{equation}\label{SE:eq:firstcoefficients}
  \begin{aligned}
    \Def^{(1)}&=-2\,\partial_1\partial_2v_b,
    &\Mass^{(1)}&=\partial_1\mathfrak M^{(1)},\\
    \mathfrak M^{(1)}&=-\frac{2\rate_U}{U}\,\partial_1v_b,
    &\fj^{(1)}&=-2\rate_U\,\partial_1\partial_2\Delta_{\bm\theta}^{-1}
    Q_0\,\partial_zv_b.
  \end{aligned}
\end{equation}
Here \(\mathfrak M\) is the function defined by~\eqref{SE:eq:psiR}.
\end{lemma}

\begin{proof}
All first-order quantities are linear in \(v_b\). By~\eqref{SE:eq:xiz} it therefore suffices to
consider \(v_b=\zeta(z)\cos(\bm k\cdot \bm a)\) with \(\bm k\ne\bm 0\), where \(\zeta\) is a multiple of \(h_{|\bm k|}\), and
\(v_b=\zeta(z)\) with \(\zeta\) a multiple of \(h_0\); the modes \(\sin(\bm k\cdot \bm a)\) are obtained from the cosines by a
translation.

We first compute the expansion of \(\bm X\). Let \(\bm k\ne\bm 0\). To first order,
\(1/Z_s=U(1-\varepsilon\zeta'\cos(\bm k\cdot \bm a))\) and \(A_Z=Z_s^{-1}I_2\), so~\eqref{eq:leaf} gives
\(\Delta_{\bm a}\chi^{(1)}=\partial_{a_2}(\zeta'\cos(\bm k\cdot \bm a))\), that is,
\(\chi^{(1)}=k_2|\bm k|^{-2}\zeta'\sin(\bm k\cdot \bm a)\). 
By~\eqref{eq:nu}, \(\nu=U+O(\varepsilon^2)\), since the term of first order in \(Z\) has mean zero in
\(\bm a\). With \(\mathfrak u\) and \(\mathfrak h\) as in Proposition~\ref{prop:straightening},
\[
\nu\mathfrak u-1=\varepsilon\bigl(\zeta'\cos(\bm k\cdot \bm a)-\partial_{a_2}\chi^{(1)}\bigr)+O(\varepsilon^2)
=\varepsilon\,\frac{k_1^2}{|\bm k|^2}\,\zeta'\cos(\bm k\cdot \bm a)+O(\varepsilon^2),
\]
because \(|\bm k|^2-k_2^2=k_1^2\). Hence
\(\mathfrak h=\varepsilon k_1|\bm k|^{-2}\zeta'\sin(\bm k\cdot \bm a)+O(\varepsilon^2)\), and
\[
\bm\Theta(\bm a,s)-\bm a=(0,\chi)+\mathfrak h\bm e_1+O(\varepsilon^2)
=\varepsilon\,\frac{\bm k}{|\bm k|^2}\,\zeta'\sin(\bm k\cdot \bm a)+O(\varepsilon^2).
\]
Inverting, we find that \(\bm X=(\bm\Theta^{-1},Z\circ\bm\Theta^{-1})\) has the first-order part
\[
\bm X^{(1)}=\Bigl(-\frac{\bm k}{|\bm k|^2}\,\zeta'\sin(\bm k\cdot\bm\theta),\ \zeta\cos(\bm k\cdot\bm\theta)\Bigr),
\]
which is~\eqref{SE:eq:xi} for this mode. For \(\bm k=\bm 0\) the terms of first order of \(\chi\) and \(\mathfrak h\) vanish, and
\(\bm X^{(1)}=(\bm 0,\zeta)\); in this case \(\nu=U+\varepsilon\nu^{(1)}+O(\varepsilon^2)\) with \(\nu^{(1)}\) depending on
\(s\) only.

We proceed to compute the expansions of \(\Def\), \(\Mass\) and \(\mathfrak M\). Since \(\bm X_0\) is affine in \(\bm\theta\), we have
\(\bm n=\bm e_z+O(\varepsilon)\) and
\[
\II_{11}=\varepsilon \partial_1^2X^{(1)}_z+O(\varepsilon^2),\qquad
\II_{12}=\varepsilon \partial_1\partial_2X^{(1)}_z+O(\varepsilon^2).
\]
At the shear flow \(\nu\ell=1\), \(q_1=0\), \(\fj=0\) and \(\fa/\gamma_1=U'/U^2=-\rate_U/U\),
by~\eqref{eq:shearcoefficients}. So~\eqref{S5:eq:curv} gives \(\Def_0=0\) and
\(\Def^{(1)}=-2\partial_1\partial_2X^{(1)}_z\). 
At the shear flow we also have \(q_1=q_2=q_3=0\) and \(\bm\Theta=\mathrm{id}\), so that the vector fields \(\bm v\) and
\(\bm z=(\partial_s\bm\Theta)\circ\bm\Theta^{-1}\) vanish, and \(\fa=U'/U\) depends on \(s\) only, by~\eqref{eq:shearcoefficients}.
Hence \(\bm v+\bm z\) and \(\grad_{\bm\theta}\fa\) are \(O(\varepsilon)\), and the last term \((\bm v+\bm z)\cdot\grad_{\bm\theta}\fa\) in~\eqref{eq:curv-m} is
\(O(\varepsilon^2)\). So is the term \(\fj\Def/\gamma_2\), since \(\fj_0=\Def_0=0\). In the first term
\(\II_{11}=O(\varepsilon)\), and its coefficient \(2\nu\ell\fa/\gamma_1\) may be taken at the shear flow, where it equals
\(-2\rate_U/U\). Therefore \(\Mass_0=0\) and \(\Mass^{(1)}=-(2\rate_U/U)\partial_1^2X^{(1)}_z\). Since \(\Mass_0=0\), it follows from~\eqref{SE:eq:psiR} that \(\mathfrak M_0=0\).
Moreover, since \(\av{\Mass^{(1)}}_{\bm\theta}=0\), we have \(\partial_1\mathfrak M^{(1)}=\Mass^{(1)}\),
and hence, by uniqueness of the mean-zero solution,
\begin{equation*}
  \mathfrak M^{(1)}=-\frac{2\rate_U}{U}\partial_1v_b.
\end{equation*}

We finally turn to the expansion of \(\fj\).  By~\eqref{eq:Vc} and~\eqref{eq:shearcoefficients}, \(q_3\) vanishes at the shear flow and \(\fj^{(1)}=\Def^{(1)}+U\,\partial_1q_3^{(1)}\), where \(q_3^{(1)}\) is the term of first order of \(q_3\). At the shear
flow, by~\eqref{eq:shearcoefficients} and the sentence before it, \(\partial_1\bm X=(\bm e_1,0)\), \(\partial_2\bm X=(\bm e_2,0)\), \(\partial_s\bm X=(\bm 0,1/U)\) and \(|\bm T_2|^2=1\), so the
definition~\eqref{SE:eq:metric2} and the expansion \(\bm X=\bm X_0+\varepsilon\bm X^{(1)}+O(\varepsilon^2)\) give
\[
q_3^{(1)}=\bm e_2\cdot\partial_s\bm X^{(1)}_h+\frac1U\,\partial_2X^{(1)}_z .
\]
For \(\bm k\ne\bm 0\), \(\partial_s\bm X^{(1)}_h=-\bm k|\bm k|^{-2}U^{-1}\zeta''\sin(\bm k\cdot\bm\theta)\) and
\(\bm e_2\cdot \bm k=k_2\), so
\(q_3^{(1)}=-k_2U^{-1}|\bm k|^{-2}(\zeta''+|\bm k|^2\zeta)\sin(\bm k\cdot\bm\theta)\). Since
\(\zeta''=|\bm k|^2\zeta+2\rate_U\zeta'\) by~\eqref{SE:eq:pressureODE},
\[
U\partial_1q_3^{(1)}=-2k_1k_2\Bigl(\zeta+\frac{\rate_U}{|\bm k|^2}\zeta'\Bigr)\cos(\bm k\cdot\bm\theta).
\]
Since \(\Def^{(1)}=2k_1k_2\,\zeta\cos(\bm k\cdot\bm\theta)\) we find that \(\fj^{(1)}=-2\rate_Uk_1k_2|\bm k|^{-2}\zeta'\cos(\bm k\cdot\bm\theta)\), which is the last formula
in~\eqref{SE:eq:firstcoefficients} for this mode.
For \(\bm k=\bm 0\), \(\bm X^{(1)}=(\bm 0,\zeta)\) does not depend on \(\bm\theta\), so that \(\Def^{(1)}\), \(\Mass^{(1)}\) and \(\fj^{(1)}\) vanish,
in agreement with~\eqref{SE:eq:firstcoefficients}.
\end{proof}

For a function \(b\in C^\infty(\T^2)\) we define
\begin{equation}\label{SE:eq:testfunctions}
N_b(z)=\bigl\langle\bigl(\partial_{a_1}v_b(\cdot,z)\bigr)^2\bigr\rangle_{\bm a}
=\sum_{\bm k\ne\bm 0}k_1^2\,|\hat b_{\bm k}|^2\,h_{|\bm k|}(z)^2,\qquad z\in[-d,0].
\end{equation}
The coefficients of first order in Lemma~\ref{lem:sec13} are functions of \(v_b\) written in the
variables \(\bm\theta\), so that their averages over \(\bm\theta\) equal the averages over \(\bm a\) of the
corresponding functions of \(v_b\); for the latter we use the notation \(\av{\cdot}_{\bm a}\).
By the remark after Definition~\ref{def:vb}, \(\varepsilon^2U(z)^2N_b(z)\) is the mean square of the
vertical velocity at the height \(z\), to leading order.

\begin{proposition}[The averaged mass]\label{SE:prop:exactquad}
Along every family~\eqref{eq:family},
\begin{equation}\label{SE:eq:mass2}
\av{\Mass}_{\bm\theta}=\varepsilon^2\,\overline{\Mass}^{(2)}+O(\varepsilon^3),\qquad
\overline{\Mass}^{(2)}=\frac{2\rate_U}{U}\,N_b' ,
\end{equation}
where \(N_b'=\partial_zN_b\), and the remainder is bounded by \(C_m|\varepsilon|^3\) in
\(C^m(I)\) for every \(m\). In particular, \(\overline{\Mass}^{(2)}\) depends on the family only through
\(b\).
\end{proposition}

\begin{proof}
We average~\eqref{SE:eq:massR} over the torus. The term \(\partial_1(\fa q_2+q_3\fj)\) has mean zero and so 
\begin{align*}
  \av{\Mass}_{\bm\theta}
  &=\Bigl\langle \fa\Bigl(
    \frac{\nu_s}{\nu}-\frac{\fa}{\gamma_1}
    \Bigr)\Bigr\rangle_{\bm\theta}-\Bigl\langle\frac{\fj^2}{\gamma_2}\Bigr\rangle_{\bm\theta}
  +\av{\bm z\cdot\grad_{\bm\theta}\fa}_{\bm\theta}.
\end{align*}
By~\eqref{SE:eq:offeqidentities},
\(\nu\fa=H'+\Fop(Z(\varepsilon))\circ\bm\Theta^{-1}\), and \(\Fop(Z(\varepsilon))=O(\varepsilon^2)\)
because \(\Lop v_b=0\). Since \(\nu\) and \(H'\) depend on \(s\) only,
\begin{equation}\label{eq:aosc}
\fa=\partial_s\bar\gamma_1+\fa^\circ,\qquad \bar\gamma_1=\av{\gamma_1}_{\bm\theta},\qquad \av{\fa^\circ}_{\bm\theta}=0,\qquad\fa^\circ=O(\varepsilon^2).
\end{equation}
Consequently \(\grad_{\bm\theta}\fa=O(\varepsilon^2)\). The vector field \(\bm z\) vanishes at
\(\varepsilon=0\) by Remark~\ref{rem:shearstraight}, so
\(\av{\bm z\cdot\grad_{\bm\theta}\fa}_{\bm\theta}=O(\varepsilon^3)\). Also \(\fj=O(\varepsilon)\) by
Lemma~\ref{lem:sec13}, so \(\av{\fj^2/\gamma_2}_{\bm\theta}=\varepsilon^2\av{(\fj^{(1)})^2}_{\bm\theta}/U+O(\varepsilon^3)\). Next, since \(\gamma_1^{-1}-\av{\gamma_1^{-1}}_{\bm\theta}=O(\varepsilon)\),
\eqref{eq:aosc} gives \(\av{\fa^2/\gamma_1}_{\bm\theta}=(\partial_s\bar\gamma_1)^2\av{\gamma_1^{-1}}_{\bm\theta}+O(\varepsilon^3)\), and
hence
\[
\Bigl\langle\fa\Bigl(\frac{\nu_s}\nu-\frac{\fa}{\gamma_1}\Bigr)\Bigr\rangle_{\bm\theta}
=\partial_s\bar\gamma_1\Bigl(\frac{\nu_s}{\nu}-\frac{\partial_s\bar\gamma_1}{\bar\gamma_1}\Bigr)-(\partial_s\bar\gamma_1)^2\Bigl(\av{\gamma_1^{-1}}_{\bm\theta}-\frac1{\bar\gamma_1}\Bigr)+O(\varepsilon^3).
\]
Let \(\Sigma=\av{|\partial_1\bm X|^2}_{\bm\theta}\), so that \(\bar\gamma_1=\nu\Sigma\) and
\(\nu_s/\nu-\partial_s\bar\gamma_1/\bar\gamma_1=-\Sigma_s/\Sigma\). Now \(\partial_1\bm X=(\bm e_1,0)+\varepsilon \partial_1\bm X^{(1)}+\varepsilon^2\partial_1\bm X^{(2)}+O(\varepsilon^3)\),
and the mean of a \(\partial_1\)-derivative vanishes. Therefore
\[
\Sigma=1+\varepsilon^2\Sigma^{(2)}+O(\varepsilon^3),\qquad \Sigma^{(2)}=\av{|\partial_1\bm X^{(1)}|^2}_{\bm\theta},
\]
and so 
\begin{equation*}
  \frac{\nu_s}{\nu}-\frac{\partial_s\bar\gamma_1}{\bar\gamma_1}
  =-\frac{\Sigma_s}{\Sigma}
  =-\frac{\varepsilon^2}{U}\partial_z\Sigma^{(2)}+O(\varepsilon^3).
\end{equation*}
Next, since
\begin{equation*}
  |\partial_1\bm X|^2-\Sigma
  =2\varepsilon\,\bm e_1\cdot \partial_1\bm X^{(1)}_h+O(\varepsilon^2),
\end{equation*}
we have
\begin{equation*}
  \av{(|\partial_1\bm X|^2-\Sigma)^2}_{\bm\theta}
  =4\varepsilon^2\av{(\bm e_1\cdot \partial_1\bm X^{(1)}_h)^2}_{\bm\theta}
  +O(\varepsilon^3).
\end{equation*}
Therefore
\begin{align*}
\av{\gamma_1^{-1}}_{\bm\theta}-\frac1{\bar\gamma_1}
&=\frac1\nu\Bigl(\bigl\langle|\partial_1\bm X|^{-2}\bigr\rangle_{\bm\theta}
-\frac1\Sigma\Bigr)\\
&=\frac1{\nu\Sigma^3}\av{(|\partial_1\bm X|^2-\Sigma)^2}_{\bm\theta}
+O(\varepsilon^3)\\
&=\frac{4\varepsilon^2}{U}\,L+O(\varepsilon^3),
\end{align*}
where \(L=\av{(\bm e_1\cdot \partial_1\bm X^{(1)}_h)^2}_{\bm\theta}\).
Combining the above identities and using
\(\partial_s\bar\gamma_1=-\rate_U+O(\varepsilon)\), we obtain
\begin{equation*}
  \av{\Mass}_{\bm\theta}
  =\varepsilon^2\overline{\Mass}^{(2)}+O(\varepsilon^3),
\end{equation*}
where
\begin{equation}\label{eq:m2raw}
\overline{\Mass}^{(2)}=\frac{\rate_U}{U}\,\partial_z\Sigma^{(2)}-\frac{4\rate_U^2}{U}\,L-\frac1U\,\av{(\fj^{(1)})^2}_{\bm\theta} .
\end{equation}
The remainders are smooth in \((s,\varepsilon)\), which gives the bound in \(C^m(I)\).

By Lemma~\ref{lem:sec13} and Parseval's identity, with \(\hat v_{\bm k}=\hat b_{\bm k}h_{|\bm k|}\),
\[
\Sigma^{(2)}=\sum_{\bm k\ne\bm 0}k_1^2\Bigl(\frac{|\hat v_{\bm k}'|^2}{|\bm k|^2}+|\hat v_{\bm k}|^2\Bigr),\qquad
L=\sum_{\bm k\ne\bm 0}\frac{k_1^4}{|\bm k|^4}\,|\hat v_{\bm k}'|^2,\qquad
\av{(\fj^{(1)})^2}_{\bm\theta}=4\rate_U^2\sum_{\bm k\ne\bm 0}\frac{k_1^2k_2^2}{|\bm k|^4}\,|\hat v_{\bm k}'|^2 .
\]
Using \(\hat v_{\bm k}''=|\bm k|^2\hat v_{\bm k}+2\rate_U\hat v_{\bm k}'\), we get
\(\partial_z\Sigma^{(2)}=\sum_{\bm k\ne\bm 0}k_1^2\bigl(4\Rea(\hat v_{\bm k}\overline{\hat v_{\bm k}'})+4\rate_U|\bm k|^{-2}|\hat v_{\bm k}'|^2\bigr)\). The
terms containing \(|\hat v_{\bm k}'|^2\) in~\eqref{eq:m2raw} then add up to
\[
\frac{4\rate_U^2}{U}\sum_{\bm k\ne\bm 0}\frac{k_1^2}{|\bm k|^4}\Bigl(|\bm k|^2-k_1^2-k_2^2\Bigr)|\hat v_{\bm k}'|^2=0,
\]
by~\eqref{eq:symbols}. What remains is
\(\overline{\Mass}^{(2)}=(\rate_U/U)\sum_{\bm k\ne\bm 0}4k_1^2\Rea(\hat v_{\bm k}\overline{\hat v_{\bm k}'})=(2\rate_U/U)N_b'\).
\end{proof}

\noindent Thus the mass, which is of order \(\varepsilon\) and oscillates, has a positive mean of
order \(\varepsilon^2\): by Lemma~\ref{lem:hK}, \(N_b'>0\) on \((-d,0]\) unless \(b\) is constant. The
positivity comes from the monotonicity \(\rate_U>0\) of the shear and from the growth of the
displacement \(v_b\) towards the top wall. The effective potential~\eqref{SE:eq:effectiveR}
contains two further terms of order \(\varepsilon^2\), with the opposite sign, and the wall condition
is the requirement that the positive term dominates.

\subsection{The wall condition}\label{sec:wallcondition}

Let \(b\in C^\infty(\T^2)\) be nonconstant, and suppose that \(k_1\ne0\) for every \(\bm k\in\Perd\setminus\{\bm 0\}\). This holds
under~\textup{(H2)}, and it means that no period is parallel to the flow. By Lemma~\ref{lem:hK} the function \(N_b\) of~\eqref{SE:eq:testfunctions} satisfies
\(N_b>0\) and \(N_b'>0\) on \((-d,0]\). The \emph{wall quotient} is
\begin{equation}\label{SE:eq:Qtest}
\Qw(b)=\sup_{-d<z\le0}\frac{2\,\rate_U(z)\,N_b(z)}{N_b'(z)},
\end{equation}
and the wall condition~(H3) is \(\Qw(b)<1\). 
Since \((U^2N_b)'=U^2(N_b'-2\rate_UN_b)\), the wall
condition holds if and only if
\[
\bigl(U^2N_b\bigr)'\ge c\,U^2N_b'\quad\text{on }[-d,0]\qquad\text{for some }c>0 ;
\]
that is, the mean square \(U^2N_b\) of the first-order vertical velocity must increase with the height,
at a rate comparable to that of \(N_b\). 

\begin{lemma}\label{lem:Qbasic}
Let \(b\in C^\infty(\T^2)\) be nonconstant.
\begin{enumerate}[label=\textup{(\roman*)}]
\item \(N_b\in C^\infty([-d,0])\), \(N_b(-d)=N_b'(-d)=0\) and \(N_b''(-d)>0\). In particular the
quotient in~\eqref{SE:eq:Qtest} extends continuously to \([-d,0]\), with the value \(0\) at \(z=-d\),
and \(\Qw(b)<\infty\).
\item For \(z\in(-d,0]\),
\begin{equation}\label{eq:Qconvex}
\frac{2\,\rate_UN_b}{N_b'}=\sum_{\bm k\ne\bm 0}\varpi_{\bm k}\,\rate_UT_{|\bm k|},\qquad
\varpi_{\bm k}=\frac{k_1^2|\hat b_{\bm k}|^2(h_{|\bm k|}^2)'}{N_b'}\ge0,\qquad\sum_{\bm k\ne\bm 0}\varpi_{\bm k}=1 ,
\end{equation}
where \(T_k=h_k/h_k'\) is the function of Lemma~\ref{lem:hK}.
\end{enumerate}
\end{lemma}

\begin{proof}
(i) By elliptic regularity \(\partial_{a_1}v_b\) is smooth, so \(N_b\) is smooth. Since \(h_k(-d)=0\), the first two
derivatives of \(N_b\) at \(z=-d\) are \(0\) and \(N_b''(-d)=2\sum_{\bm k\ne\bm 0}k_1^2|\hat b_{\bm k}|^2h_{|\bm k|}'(-d)^2>0\), since \(b\) is assumed to be nonconstant. A Taylor expansion about \(z=-d\) gives
\begin{equation*}
  \frac{2\rate_U(z)N_b(z)}{N_b'(z)}
  =\rate_U(-d)(z+d)+O((z+d)^2),
\end{equation*}
which shows that
\begin{equation*}
  \lim_{z\to-d^+}\frac{2\rate_U(z)N_b(z)}{N_b'(z)}=0.
\end{equation*}

(ii) By the definition of \(T_k\), we have
\(2h_k^2=T_k(h_k^2)'\). Hence, by~\eqref{SE:eq:testfunctions},
\begin{equation*}
  \frac{2\rate_U N_b}{N_b'}
  =\sum_{\bm k\ne\bm 0}
  \frac{k_1^2|\hat b_{\bm k}|^2(h_{|\bm k|}^2)'}{N_b'}
  \rate_U T_{|\bm k|}
  =\sum_{\bm k\ne\bm 0}\varpi_{\bm k}\rate_U T_{|\bm k|}.
\end{equation*}
The weights \(\varpi_{\bm k}\) are nonnegative by Lemma~\ref{lem:hK}
and sum to one since
\begin{equation*}
  N_b'=\sum_{\bm k\ne\bm 0}k_1^2|\hat b_{\bm k}|^2(h_{|\bm k|}^2)'. \qedhere
\end{equation*}
\end{proof}

\noindent By~\eqref{eq:Qconvex}, the quotient is a convex combination of the functions
\(\rate_UT_k\) that belong to single Fourier modes; these depend only on the length \(k\) of the
frequency. The following comparison result shows that the lowest frequencies are the critical ones.

\begin{proposition}[Comparison]\label{prop:length-one}\leavevmode
\begin{enumerate}[label=\textup{(\roman*)}]
\item If \(0\le k'\le k\), then \(T_k\le T_{k'}\) on \([-d,0]\).
\item For \(k>0\), \(T_k(z)\le k^{-1}\tanh(k(z+d))\).
\item If \(k>0\) and \(U''\ge-k^2U\) on \([-d,0]\), then \(\rate_UT_k<1\) on \([-d,0]\). In particular this holds for
every \(k>0\) if \(U\) is convex.
\end{enumerate}
Consequently, if the Fourier coefficients \(\hat b_{\bm k}\) of a nonconstant \(b\in C^\infty(\T^2)\) vanish
for \(0<|\bm k|<k\), then
\begin{equation}\label{SE:eq:budget}
\Qw(b)\le\max_{[-d,0]}\rate_UT_k\le\max_{z\in[-d,0]}\rate_U(z)\,\frac{\tanh(k(z+d))}{k}
\le\frac{\rate_+\tanh(kd)}{k}\le\frac{\rate_+}{k},
\end{equation}
where \(\rate_+=\max_{[-d,0]}\rate_U\), and for every nonconstant \(b\in C^\infty(\T^2)\),
\begin{equation}\label{eq:lengthone}
\Qw(b)\le\max_{[-d,0]}\rate_UT_{\Kmin},\qquad\Kmin=\min\{|\bm k|:\ \bm k\in\Perd\setminus\{\bm 0\}\},
\end{equation}
with equality for \(b=\cos(\bm k\cdot \bm a)\), \(|\bm k|=\Kmin\). For the square lattice, \(\Kmin=1\) and the bound is
\(\Qw(\cos x)=\max\rate_UT_1\).
\end{proposition}

\begin{proof}
(i) By~\eqref{eq:Riccati}, \(w=T_{k'}-T_k\) satisfies
\[
w'+\bigl(2\rate_U+k'^2(T_{k'}+T_k)\bigr)w=(k^2-k'^2)T_k^2\ge0,\qquad w(-d)=0.
\]
It then follows by the standard integrating-factor method that \(w\geq0\) on \([-d,0]\). 

(ii) The function \(S(z)=k^{-1}\tanh(k(z+d))\) solves \(S'=1-k^2S^2\), \(S(-d)=0\), and
\(w=S-T_k\) satisfies \(w'+k^2(S+T_k)w=2\rate_UT_k\ge0\). We conclude, as in the proof of (i), that \(w\geq 0\). 

(iii) The function \(w=Uh_k\) satisfies
\[
w''=\Bigl(k^2+\frac{U''}U\Bigr)w,\qquad w(-d)=0,\qquad w'(-d)=U(-d)h_k'(-d)>0,
\]
by~\eqref{SE:eq:pressureODE} and Lemma~\ref{lem:hK}, and \(w>0\) on \((-d,0]\). If \(U''\ge-k^2U\), then \(w''\ge0\), so that \(w'>0\) on \([-d,0]\),
and \(1-\rate_UT_k=w'/(Uh_k')>0\) on \((-d,0]\). 

The bound~\eqref{SE:eq:budget}
follows from (i), (ii) and~\eqref{eq:Qconvex}. Every nonzero frequency has length at least
\(\Kmin\), which gives the inequality in~\eqref{eq:lengthone}; for \(b=\cos(\bm k\cdot \bm a)\) the quotient
in~\eqref{SE:eq:Qtest} equals \(\rate_UT_{|\bm k|}\).
\end{proof}

\begin{corollary}\label{cor:wallcondition}
The wall condition \(\Qw(b)<1\) holds for every nonconstant \(b\in C^\infty(\T^2)\) if and only if
\(\max\rate_UT_{\Kmin}<1\). This is the case if \(U''\ge-\Kmin^2U\) on \([-d,0]\), in particular if \(U\) is convex, and also
if \(\rate_+\tanh(\Kmin d)<\Kmin\). For an arbitrary
shear satisfying~\textup{(H1)}, the wall condition holds for every nonconstant \(b\in C^\infty(\T^2)\)
with \(\hat b_{\bm k}=0\) for \(0<|\bm k|\le\rate_+\).
\end{corollary}

\noindent Proposition~\ref{prop:introwall} is contained in Proposition~\ref{prop:length-one} and
Corollary~\ref{cor:wallcondition}.

\subsection{The effective potential along the approximate solutions}\label{sec:potentialalong}

Fix a nonconstant \(b\in C^\infty(\T^2)\) with \(\Qw(b)<1\). We now fix the parameters \(\iota\) and
\(\vartheta\) of the effective potential~\eqref{SE:eq:effectiveR},
\[
\Eff=\Eff_{\iota,\vartheta}=\av{\Mass}_{\bm\theta}-\iota\,\frac{\Def^2}{\gamma_2}-\frac{\mathfrak M^2}{\vartheta\,\gamma_3},
\]
by
\begin{equation}\label{eq:iotatheta}
\vartheta=\frac{1+\Qw(b)}2,\qquad
\iota=\min\Bigl\{1,\ \frac{1-\Qw(b)}{1+\Qw(b)}\ \inf_{-d<z\le0}\frac{\rate_U\,N_b'}{4\av{(\partial_1\partial_2v_b)^2}_{\bm a}}\Bigr\} ,
\end{equation}
where the quotient is understood as \(+\infty\) at the points at which its denominator vanishes. The infimum is
positive: the denominator is a smooth nonnegative function of \(z\) that vanishes to second order at \(z=-d\), while
\(N_b'\) is positive on \((-d,0]\) and vanishes exactly to first order at \(z=-d\), by
Lemma~\ref{lem:Qbasic}. We have that  \(\av{(\partial_1\partial_2 v_b)^2}_{\bm a}=\sum_{\bm k\ne\bm 0}k_1^2k_2^2|\hat b_{\bm k}|^2h_{|\bm k|}^2\). This sum vanishes
identically if all the wave vectors of \(b\) are parallel to the flow, which is possible for some lattices,
though not for the square lattice of our examples; in that case \(\iota=1\). With these values, define the function
\begin{equation}\label{SE:eq:eff2}
\Eff^{(2)}
=\overline{\Mass}^{(2)}
-\iota\,\frac{(\Def^{(1)})^2}{U}
-\frac{U(\mathfrak M^{(1)})^2}{\vartheta}
\end{equation}
on \(\T^2\times I\), with \(\overline{\Mass}^{(2)}\), \(\Def^{(1)}\) and \(\mathfrak M^{(1)}\) as
in~\eqref{SE:eq:mass2} and~\eqref{SE:eq:firstcoefficients}. It depends only on \(U\) and \(b\).

\begin{lemma}\label{lem:p2}
The function \(\Eff^{(2)}\) is smooth on \(\T^2\times I\) and vanishes at \(s=0\), and there is \(c_b>0\) such
that
\begin{equation}\label{SE:eq:quadraticpositive}
\av{\Eff^{(2)}}_{\bm\theta}(s)\ge c_b\,s\qquad(s\in I).
\end{equation}
\end{lemma}

\begin{proof}
By~\eqref{SE:eq:firstcoefficients}, \eqref{SE:eq:mass2} and~\eqref{SE:eq:testfunctions},
\[
\av{\Eff^{(2)}}_{\bm\theta}=\frac{2\rate_U}{U}\Bigl(N_b'-\frac{2\rate_U}{\vartheta}N_b\Bigr)
-\frac{4\iota}{U}\av{(\partial_1\partial_2v_b)^2}_{\bm a} .
\]
By the definition of \(\Qw(b)\) and of \(\vartheta\),
\[
N_b'-\frac{2\rate_UN_b}{\vartheta}\ge\Bigl(1-\frac{\Qw(b)}{\vartheta}\Bigr)N_b'=\frac{1-\Qw(b)}{1+\Qw(b)}N_b',
\]
and therefore by the choice
of \(\iota\),
\[
\av{\Eff^{(2)}}_{\bm\theta}\ge \frac{\rate_U}{U}\frac{1-\Qw(b)}{1+\Qw(b)}N_b'.
\]
By Lemma~\ref{lem:Qbasic},
\(N_b'(z)\ge c(z+d)\) on \([-d,0]\), and \(z+d\ge s/\max U\). All three terms of~\eqref{SE:eq:eff2} vanish at
\(s=0\), because \(v_b\) does.
\end{proof}

\begin{proposition}[The effective potential at the approximate solutions]\label{S6:prop:seed}
Let \(Z(\varepsilon)\) be a family as in~\eqref{eq:family}. Then
\begin{equation}\label{eq:seedexpansion}
\Eff[Z(\varepsilon)]=\varepsilon^2\,\Eff^{(2)}+\varepsilon^3\,r_\varepsilon,\qquad |r_\varepsilon(\bm\theta,s)|\le C\,s,
\end{equation}
for \(|\varepsilon|\le\varepsilon_1/2\), with \(C\) depending on the family. In particular this holds
for \(Z(\varepsilon)=\Zapp^{[N]}\), for every \(N\ge1\).
\end{proposition}

\begin{proof}
The function \(\Eff[Z(\varepsilon)]\) is smooth in \((\bm\theta,s,\varepsilon)\). By
Lemma~\ref{lem:sec13}, \(\Def=\varepsilon\Def^{(1)}+O(\varepsilon^2)\),
\(\Mass=\varepsilon \partial_1\mathfrak M^{(1)}+O(\varepsilon^2)\) and \(\mathfrak M=\varepsilon\mathfrak M^{(1)}+O(\varepsilon^2)\). With
Proposition~\ref{SE:prop:exactquad} and the shear values of \(\gamma_2\) and \(\gamma_3\) in \eqref{eq:shearcoefficients}, this shows that
\(\Eff[Z(\varepsilon)]=\varepsilon^2\Eff^{(2)}+\varepsilon^3r_\varepsilon\) with \(r_\varepsilon\) smooth in
\((\bm\theta,s,\varepsilon)\). By~\eqref{eq:effwall} and Lemma~\ref{lem:p2}, \(r_\varepsilon(\bm\theta,0)=0\), and so
\(|r_\varepsilon|\le s\sup|\partial_sr_\varepsilon|\).
\end{proof}

The next lemma turns the bound~\eqref{SE:eq:quadraticpositive} on the mean into the
hypothesis~\eqref{SE:eq:potentialcondition} of Theorem~\ref{SE:thm:coercivity}. It applies to every
constrained state whose effective potential is close to \(\varepsilon^2\Eff^{(2)}\) in a weighted sense; in
Section~\ref{S7:sec:chain} we show that this holds in a neighbourhood of the approximate solutions.
\begin{lemma}[A criterion for coercivity]\label{lem:meanform}
There are constants \(\varkappa_b>0\) and \(\varepsilon_b>0\), depending only on \(U\), \(\Per\), \(b\) and the Diophantine constants \(\gamma_D\) and \(\tau_D\) in \textup{(H2)}, with the following property. Let \(0<|\varepsilon|\le\varepsilon_b\), and let
\(Z\) be a constrained state as in Proposition~\ref{prop:straightening} such that
\begin{equation}\label{eq:closepotential}
\bigl|\Eff[Z](\bm\theta,s)-\varepsilon^2\Eff^{(2)}(\bm\theta,s)\bigr|\le\varkappa_b\,\varepsilon^2s
\qquad\text{and}\qquad \gamma_3\ge\frac1{2\max U}
\end{equation}
on \(\T^2\times I\). Then~\eqref{SE:eq:potentialcondition} holds at \(Z\), with a constant \(c_0>0\) that
depends only on \(U\), \(\Per\), \(b\), \(\gamma_D\) and \(\tau_D\).
\end{lemma}

\begin{proof}
For each \(s\) let \(\Xi(\cdot,s)\) be the solution of \(\partial_1\Xi=\Eff^{(2)}-\av{\Eff^{(2)}}_{\bm\theta}\) with mean
zero. Since \(\Eff^{(2)}\) is smooth and vanishes at \(s=0\), the function \(\Eff^{(2)}/s\) is smooth on
\(\T^2\times I\). Applying~\eqref{SE:eq:Dinverse} to it, and using the Sobolev embedding, we get
\(|\Xi(\bm\theta,s)|\le C_bs\). For smooth \(g\) with \(g(\cdot,0)=g(\cdot,s_*)=0\), an integration by parts gives, with all integrals taken over \(\T^2\times I\) with respect to \(\mathrm d\bm\theta\dd s\),
\begin{equation}\label{int_est_lemma59}
\varepsilon^2\Bigl|\int\bigl(\Eff^{(2)}-\av{\Eff^{(2)}}_{\bm\theta}\bigr)|g|^2\Bigr|
=2\varepsilon^2\Bigl|\Rea\int\Xi\,\bar g\,\partial_1g\Bigr|
\le\frac{1-\vartheta}{2}\int \gamma_3|\partial_1g|^2+C_b'\,\varepsilon^4\int s^2|g|^2,
\end{equation}
with \(C_b'=4\max U\, C_b^2/(1-\vartheta)\), where we have used Young's inequality, \eqref{eq:closepotential} and the bound \(|\Xi|\le C_bs\).
Writing
\begin{equation*}
  \Eff[Z]=\varepsilon^2\av{\Eff^{(2)}}_{\bm\theta}
  +\varepsilon^2\bigl(\Eff^{(2)}-\av{\Eff^{(2)}}_{\bm\theta}\bigr)
  +\bigl(\Eff[Z]-\varepsilon^2\Eff^{(2)}\bigr),
\end{equation*}
we obtain from~\eqref{SE:eq:quadraticpositive}
and~\eqref{eq:closepotential} that
\begin{equation*}
  \Eff[Z]\ge\varepsilon^2(c_b-\varkappa_b)s
  +\varepsilon^2\bigl(\Eff^{(2)}-\av{\Eff^{(2)}}_{\bm\theta}\bigr).
\end{equation*}
Combining this with \eqref{int_est_lemma59} and using
\(s^2\le s_*s\), we find that
\begin{align*}
  \int\bigl[(1-\vartheta)\gamma_3|\partial_1g|^2+\Eff[Z]|g|^2\bigr]&\ge\frac{1-\vartheta}{2}\int \gamma_3|\partial_1g|^2
  +\varepsilon^2(c_b-\varkappa_b)\int s|g|^2
  -C_b'\varepsilon^4\int s^2|g|^2\\
  &\ge\frac{1-\vartheta}{2}\int \gamma_3|\partial_1g|^2
  +\varepsilon^2\int
  \bigl(c_b-\varkappa_b-C_b'\varepsilon^2s_*\bigr)s|g|^2.
\end{align*}
With \(\varkappa_b=c_b/4\) and \(\varepsilon_b^2=c_b/(4C_b's_*)\), the last integrand is at least
\(\frac12c_bs|g|^2\), and~\eqref{SE:eq:potentialcondition} holds with
\(c_0=\min\{(1-\vartheta)/(4\max U),c_b/2\}\).
\end{proof}

\noindent We now show that the wall condition \textup{(H3)} is also necessary
for~\eqref{SE:eq:potentialcondition} to hold uniformly along a family
satisfying~\eqref{eq:family}. Suppose that~\eqref{SE:eq:potentialcondition} holds along a
family~\eqref{eq:family} for all small \(\varepsilon\ne0\), with fixed parameters \(\iota>0\), \(\vartheta\in(0,1)\) and
\(c_0>0\). For functions \(g=g(s)\) the first term on the left vanishes. Dividing by \(\varepsilon^2\) and letting
\(\varepsilon\to0\), we obtain from the expansion in the proof of Proposition~\ref{S6:prop:seed}, which holds for all
\(\iota\) and \(\vartheta\), that
\[
0\le\av{\Eff^{(2)}}_{\bm\theta}\le\frac{2\rate_U}{U}\Bigl(N_b'-\frac{2\rate_U}{\vartheta}N_b\Bigr),
\]
and hence \(\Qw(b)\le\vartheta<1\).

For the water waves we need the constants of this subsection for a set of walls.

\begin{lemma}[Uniformity with respect to the wall]\label{lem:uniformwall}
Let \(\mathcal W\) be a set of
nonconstant functions \(b\in C^\infty(\T^2)\) which is bounded in \(C^m(\T^2)\) for every \(m\), and suppose that
there is \(\delta_{\mathcal W}>0\) such that
\[
\Qw(b)\le1-\delta_{\mathcal W}\qquad\text{and}\qquad N_b'(z)\ge\delta_{\mathcal W}\,(z+d)\quad(-d\le z\le0)
\]
for every \(b\in\mathcal W\). Then \(\iota\) is bounded from below on \(\mathcal W\), and the constants \(c_b\),
\(\varkappa_b\), \(\varepsilon_b\) and \(c_0\) of Lemmas~\ref{lem:p2} and~\ref{lem:meanform} can be chosen
independently of \(b\in\mathcal W\). Suppose in addition that \(Z_b(\varepsilon)\), \(b\in\mathcal W\), are families as in~\eqref{eq:family}, defined
for \(|\varepsilon|<\varepsilon_1\) and bounded in \(C^m(\T^2\times I\times(-\varepsilon_1,\varepsilon_1))\) for
every \(m\), uniformly in \(b\). Then, after decreasing \(\varepsilon_1\), the constant in
Proposition~\ref{S6:prop:seed} can be chosen independently of \(b\).
\end{lemma}

\begin{proof}
The function \(v_b\) depends linearly on \(b\), it vanishes at \(z=-d\), and its
norm in \(C^m\) is bounded by a norm of \(b\). Hence \(\av{(\partial_1\partial_2v_b)^2}_{\bm a}\le C(z+d)^2\) with \(C\)
independent of \(b\in\mathcal W\), so that the quotient in~\eqref{eq:iotatheta} is bounded from below, and
\(\frac12\le\vartheta\le1-\frac12\delta_{\mathcal W}\). The proof of Lemma~\ref{lem:p2} gives
\(c_b\ge c\,\delta_{\mathcal W}^2\), with \(c>0\) depending only on \(U\). Since \(\iota\le1\) and
\(\vartheta\ge\frac12\), the functions \(\Eff^{(2)}/s\) are bounded in every \(C^m\), uniformly in \(b\in\mathcal W\),
and this gives uniform constants \(C_b\) and \(C_b'\) in the proof of Lemma~\ref{lem:meanform}.

For the last statement, we first decrease \(\varepsilon_1\) so that \(1+\partial_{a_2}\chi[Z_b(\varepsilon)]\ge\frac12\) for all \(b\in\mathcal W\) and \(|\varepsilon|<\varepsilon_1\), which is possible
since \(\chi[Z_0]=0\) and the families are bounded uniformly in \(b\). Then \(\Eff[Z_b(\varepsilon)]\) is obtained
from \(Z_b(\varepsilon)\) by solving the leaf equation~\eqref{eq:leaf} and the equation~\eqref{SE:eq:straightcohomology}, by composition with and inversion of diffeomorphisms of \(\T^2\), and by
differentiation, and each of these operations maps sets of functions of \((\bm a,s,\varepsilon)\) which are bounded
in every \(C^m\) to sets of the same kind.
\end{proof}

\subsection{A necessary condition}\label{sec:necessary}

A condition of the same kind as the wall condition, with an additional term, is necessary for the positivity of the
second variation, on which our proof rests. For a nonconstant \(b\in C^\infty(\T^2)\) put
\begin{equation}\label{eq:Jb}
G_b(z)=\bigl\langle\bigl(\partial_{a_1}\partial_{a_2}\Delta_{\bm a}^{-1}Q_0\,\partial_zv_b(\cdot,z)\bigr)^2\bigr\rangle_{\bm a}
=\sum_{\bm k\ne\bm 0}\frac{k_1^2k_2^2}{|\bm k|^4}\,|\hat b_{\bm k}|^2\,h_{|\bm k|}'(z)^2.
\end{equation}

\begin{proposition}[Necessity]\label{prop:necessary}
Let \(Z(\varepsilon)\) be a family of constrained states as in~\eqref{eq:family}, and suppose that
\begin{equation}\label{eq:negative}
N_b'(z_0)-2\rate_U(z_0)N_b(z_0)+2\rate_U(z_0)G_b(z_0)<0\qquad\text{for some }z_0\in(-d,0).
\end{equation}
Then there is \(\varepsilon_2>0\) such that, for \(0<|\varepsilon|<\varepsilon_2\), the quadratic form
\(\qf_{Z(\varepsilon)}\) takes negative values. In particular, a solution \(Z_\varepsilon\) of
\(\Fop(Z_\varepsilon)=0\) which depends smoothly on \(\varepsilon\) and
satisfies~\eqref{eq:family} is then not a local minimiser of \(\Ared\) among the states with the same top
trace, for small \(\varepsilon\ne0\).
\end{proposition}

\noindent The wall condition requires \(N_b'-2\rate_UN_b\ge cN_b'\), so the two conditions differ by the
nonnegative term \(2\rate_UG_b\). This term comes from the second square
in~\eqref{SE:eq:approxsquares}, most of which is discarded in Lemma~\ref{lem:lowerform}. For a single mode
\(b=\cos(\bm k\cdot \bm a)\) with \(|\bm k|=1\), condition~\eqref{eq:negative} reads \(T_1^2>T_1/\rate_U+k_2^2\) at \(z_0\), where
\(k_2^2\) is the square of the sine of the angle between \(\bm k\) and the flow. By
Proposition~\ref{prop:length-one}(ii) this is impossible if \(k_2^2\ge\tanh^2d\), whatever the shear,
while for the steep shears of Example~\ref{ex:shears}(c) it does occur if \(k_2^2<\tanh^21\) and \(M\) is
large. Indeed, let \(z_M=-(\log M)/(2M)\). Then \(\rate_U(z_M)=\sqrt M/(2-M^{-1/2})\to\infty\) as \(M\to\infty\), and by the
proof of Proposition~\ref{prop:length-one}(ii),
\[
0\le\tanh(z_M+1)-T_1(z_M)\le2\int_{-1}^{z_M}\rate_U\dd z=2\log\frac{2-e^{-M}}{2-M^{-1/2}}\longrightarrow0,
\]
so that \(T_1^2-T_1/\rate_U\to\tanh^21\) at \(z_M\). For the square lattice with the flow in the direction \((1,-\rho)\) and
\(b=\cos x\), we have \(k_2^2=\rho^2/(1+\rho^2)\), and \(k_2^2<\tanh^21\) if and only if \(|\rho|<\sinh1\). In that case the flow nevertheless exists for all small \(\varepsilon\): for a wall that
depends on \(\bm k\cdot \bm a\) only, the problem reduces to a two-dimensional elliptic problem, and the
implicit function theorem applies. So positivity of the second variation is a limitation of the
method, and not a necessary condition for existence.

\begin{proof}[Proof of Proposition~\ref{prop:necessary}]
By~\eqref{SE:eq:firstcoefficients}, \eqref{SE:eq:mass2}, \eqref{SE:eq:testfunctions}
and~\eqref{eq:Jb},
\begin{equation}\label{eq:threemeans}
\overline{\Mass}^{(2)}=\frac{2\rate_U}{U}N_b',\qquad
U\av{(\mathfrak M^{(1)})^2}_{\bm\theta}=\frac{4\rate_U^2}{U}N_b,\qquad
\frac{\av{(\fj^{(1)})^2}_{\bm\theta}}{U}=\frac{4\rate_U^2}{U}G_b .
\end{equation}
So~\eqref{eq:negative} says that
\(\varsigma:=\overline{\Mass}^{(2)}+\av{(\fj^{(1)})^2}_{\bm\theta}/U-U\av{(\mathfrak M^{(1)})^2}_{\bm\theta}\) is negative at
\(s_0=\psi_0(z_0)\), and hence on a neighbourhood of \(s_0\). Fix a real function
\(\chi_0\in C_c^\infty(0,s_*)\), not identically zero, supported in this neighbourhood, and let
\(w=-2\rate_UQ_0v_b\), so that \(\partial_1w=U\mathfrak M^{(1)}\) and \(\av w_{\bm\theta}=0\). Put
\[
h=\chi_0(s)\,(1+\varepsilon w),\qquad g_{\bm k}=e^{i\bm k\cdot\bm\theta}h,\qquad
f_{\bm k}=-\frac{e^{i\bm k\cdot\bm\theta}}{ik_2}\Bigl(h_s-q_2\partial_1h-\frac{\fa}{\gamma_1}h\Bigr),
\]
for \(\bm k\in\Perd\) with \(k_2\ne0\), where the coefficients are those of \(Z(\varepsilon)\). The numbers \(k_1\),
\(\bm k\in\Perd\), are the integer combinations of two numbers whose ratio is irrational, since \(k_1\ne0\) for \(\bm k\ne\bm 0\).
Hence they are dense in \(\R\), and there are \(\bm k\in\Perd\) with \(k_1\to0\) and \(|k_2|\to\infty\). We
evaluate the integral in~\eqref{SE:eq:approxsquares} at \((f_{\bm k},g_{\bm k})\) in this limit, for fixed
\(\varepsilon\). Since \(\partial_2e^{i\bm k\cdot\bm\theta}=ik_2e^{i\bm k\cdot\bm\theta}\) and
\(\partial_1e^{i\bm k\cdot\bm\theta}=ik_1e^{i\bm k\cdot\bm\theta}\), the argument of the first square is
\(O(|k_1|+|k_2|^{-1})\), and \(\partial_1f_{\bm k}=O(|k_2|^{-1})\), uniformly on \(\T^2\times I\). Moreover
\(e^{-i\bm k\cdot\bm\theta}\partial_1g_{\bm k}\to \partial_1h=\varepsilon\chi_0U\mathfrak M^{(1)}\). Hence, for every fixed \(\varepsilon\), the integral converges to
\begin{equation}\label{eq:klimit}
\int\Bigl[\gamma_2\Bigl|\varepsilon q_3\chi_0U\mathfrak M^{(1)}+\frac{\fj}{\gamma_2}h\Bigr|^2
+\gamma_3\,\varepsilon^2\chi_0^2U^2(\mathfrak M^{(1)})^2+\Mass\,h^2\Bigr]
\end{equation}
as \(k_1\to0\) and \(|k_2|\to\infty\). It remains to show that the expression~\eqref{eq:klimit} is negative
for small \(\varepsilon\ne0\), and to this end we expand it in powers of \(\varepsilon\). By
Lemma~\ref{lem:sec13} and~\eqref{eq:shearcoefficients}, \(\gamma_2=U+O(\varepsilon)\),
\(\gamma_3=1/U+O(\varepsilon)\), \(q_3=O(\varepsilon)\),
\(\fj=\varepsilon\fj^{(1)}+O(\varepsilon^2)\) and
\(\Mass=\varepsilon \partial_1\mathfrak M^{(1)}+\varepsilon^2\Mass^{(2)}+O(\varepsilon^3)\),
with \(\av{\Mass^{(2)}}_{\bm\theta}=\overline{\Mass}^{(2)}\) by Proposition~\ref{SE:prop:exactquad}. Since
\(\av{\partial_1\mathfrak M^{(1)}}_{\bm\theta}=0\) and
\(\av{2w\,\partial_1\mathfrak M^{(1)}}_{\bm\theta}=-2\av{\mathfrak M^{(1)}\partial_1w}_{\bm\theta}
=-2U\av{(\mathfrak M^{(1)})^2}_{\bm\theta}\), the expression~\eqref{eq:klimit} is equal to
\begin{multline*}
\area\,\varepsilon^2\int_I\chi_0^2\Bigl(\frac{\av{(\fj^{(1)})^2}_{\bm\theta}}{U}+U\av{(\mathfrak M^{(1)})^2}_{\bm\theta}
+\overline{\Mass}^{(2)}-2U\av{(\mathfrak M^{(1)})^2}_{\bm\theta}\Bigr)\dd s+O(|\varepsilon|^3)\\
=\area\,\varepsilon^2\int_I\chi_0^2\,\varsigma\dd s+O(|\varepsilon|^3)
\end{multline*}
as \(\varepsilon\to0\). Since \(\varsigma<0\) on the support of \(\chi_0\), there is \(\varepsilon_2>0\) such
that~\eqref{eq:klimit} is negative for \(0<|\varepsilon|<\varepsilon_2\). For such \(\varepsilon\), the integral
in~\eqref{SE:eq:approxsquares} is therefore negative at \((f_{\bm k},g_{\bm k})\) for some \(\bm k\). Since the
form is real, it is then negative for the real or the imaginary parts of \((f_{\bm k},g_{\bm k})\), and
\(\qf_{Z(\varepsilon)}[g]<0\) for the corresponding \(g\). The last assertion follows from
Proposition~\ref{SE:prop:approxsquares}.
\end{proof}

\begin{remark}[A weaker wall condition]\label{rem:weakerwall}
Put \(R_b=N_b'-2\rate_U(N_b-G_b)\), so that~\eqref{eq:negative} says that \(R_b(z_0)<0\). Since \(G_b\ge0\), the wall
condition gives \(R_b\ge N_b'-2\rate_UN_b\ge(1-\Qw(b))N_b'>0\) on \((-d,0]\). Conversely, one can show that
Theorems~\ref{thm:main} and~\ref{thm:waves} remain valid if~\textup{(H3)} is replaced by the condition \(R_b>0\) on
\((-d,0]\), and~\textup{(F3)} by \(R_{b_\beta}>0\) on \((-d,0]\) (while still assuming that \(\beta\in\R\) is not an integer multiple of \(\frac\pi2\)). Only the proof of~\eqref{S6:eq:Bform}
near the approximate solutions, in Proposition~\ref{prop:Ueps}, changes. Instead of
verifying~\eqref{SE:eq:potentialcondition} by Lemma~\ref{lem:meanform}, one proves directly that
\(\qf_Z[g]\ge c\,\varepsilon^2\int s|g|^2\) at all states \(Z\) near the approximate solutions, with \(c>0\) independent of
\(\varepsilon\) and \(Z\). Together with Lemma~\ref{lem:lowerform}, with \(\iota=1\) and \(\vartheta=\frac12\), and a bound
\(\Eff\ge-C\varepsilon^2s\), this gives~\eqref{S6:eq:Bform}. In Proposition~\ref{prop:Ueps}\textup{(iii)} and in the assumptions of
Sections~\ref{sec:angular} and~\ref{sec:angularinput}, the estimate~\eqref{S6:eq:Bform} then takes the place of the hypotheses of
Theorem~\ref{SE:thm:coercivity}, which enter the later sections only through this estimate. The weighted bound is proved by
contradiction, and the constants are not explicit. In contrast to Lemma~\ref{lem:lowerform}, the second square
in~\eqref{SE:eq:approxsquares} is kept in full. On the modes \(\bm k\) with small \(k_1\), which the Diophantine condition
separates from each other, it is combined with the first square, and completing the square with the weight
\((4\rate_U^2/U)\max\{N_b,G_b\}\) leaves the potential \((2\rate_U/U)\min\{N_b',R_b\}\). The complete proof is quite lengthy,
and we do not write it out in full here. For simplicity, we have only included the proof of \eqref{SE:eq:potentialcondition} (and hence \eqref{S6:eq:Bform}) under the stronger condition~\textup{(H3)}.

The weaker condition is also necessary for a weighted bound of this kind: if
\(\qf_{Z(\varepsilon_m)}[g]\ge c\,\varepsilon_m^2\int s\,g^2\) for all real \(g\) with \(g(\cdot,0)=g(\cdot,s_*)=0\), along a sequence
\(\varepsilon_m\to0\) with \(\varepsilon_m\ne0\), then the test functions in the proof of Proposition~\ref{prop:necessary} give
\(R_b\ge cUs/(2\rate_U)\). It is strictly weaker than~\textup{(H3)}. To see this, consider the square lattice, in the coordinates of
Section~\ref{sec:introsetting} in which the flow has the direction \((1,-\rho)\), and let
\[
\rho=1+\sqrt2,\qquad d=1,\qquad b(x,y)=\cos x+\cos(x+y).
\]
Then~\textup{(H2)} holds with \(\tau_D=1\), and \(b\) does not depend on one direction only. The wave vector
\(\bm k\) with the coordinates \((m,n)\) along the periods has \(k_2^2=(\rho m+n)^2/(1+\rho^2)\), and for the two
wave vectors of \(b\), with the coordinates \((1,0)\) and \((1,1)\), this gives
\(k_2^2/|\bm k|^2=\cos^2(\pi/8)>\tanh^2|\bm k|\). Since \(|\bm k|T_{|\bm k|}\le\tanh|\bm k|\) by
Proposition~\ref{prop:length-one}(ii), a comparison of the series~\eqref{SE:eq:testfunctions} and~\eqref{eq:Jb}
term by term gives \(G_b\ge N_b\), and hence \(R_b\ge N_b'>0\) on \((-1,0]\), for every profile
satisfying~\textup{(H1)}. On the other hand, the quotient in~\eqref{SE:eq:Qtest} is at least
\(\rate_UT_{\sqrt2}\), by~\eqref{eq:Qconvex} and Proposition~\ref{prop:length-one}(i). For \(U(z)=2-e^{Mz}\), the
argument of Example~\ref{ex:shears}(c), applied to \(T_{\sqrt2}\), gives
\(T_{\sqrt2}(0)\ge(1-e^{-\sqrt2})/(4\sqrt2)\), so that \(\Qw(b)\ge M(1-e^{-\sqrt2})/(4\sqrt2)\), which exceeds one
for \(M\ge8\). The amplitudes of the two modes play no role in this argument, as long as neither of them vanishes.
\end{remark}

\section{Function spaces and tame calculus}\label{sec:scale}
The linearised operator \(D\Fop(Z)\) is inverted in Section~\ref{sec:linear}, with a loss
of derivatives, and the nonlinear problem is then solved by a Nash--Moser iteration in
Section~\ref{sec:NM}. In this section we introduce the scale of function spaces in which this is
done, and prove tame estimates for the map \(Z\mapsto\Fop(Z)\) and for the coefficients of the
quadratic form \(\qf_Z\). We then show that the hypotheses of
Theorem~\ref{SE:thm:coercivity} hold in a neighbourhood of the approximate solutions. Finally we introduce the
corresponding scales for the water wave problem, with the direct estimates for the map which defines it.

\subsection{The anisotropic scale}

All estimates are done on the cylinder \(\T^2\times I\), \(I=[0,s_*]\), in a scale in
which one normal derivative counts as five angular ones. The weight \(5\) is dictated by the
recovery of the normal derivatives in Section~\ref{sec:recovery}, which trades one normal derivative for at most
five angular ones. For integers \(\sigma\ge0\) put
\[
\n{v}_\sigma=\n{v}_{\X\sigma}=\sum_{j\le\sigma}
\n{\partial_s^jv}_{L^2_sH^{5(\sigma-j)}_{\bm\theta}},
\]
and let \(\X\sigma\) be the corresponding space of functions on \(\T^2\times I\). We call
\(\sigma\) the regularity level, or simply the level, of the norm and of the space. For \(\sigma\ge1\),
\(\E\sigma\subset\X\sigma\) consists of the functions with zero traces at \(s=0\) and \(s=s_*\). We
write \(\bm\theta\) for the angular variable here, but the same spaces are used for functions of
\((\bm a,s)\). Directly
from the definition, and by \(H^1(I)\subset L^\infty(I)\) and \(H^2(\T^2)\subset C^0(\T^2)\),
\begin{gather}
\n v_\sigma=\n v_{L^2_sH^{5\sigma}_{\bm\theta}}+\n{\partial_sv}_{\sigma-1}\quad(\sigma\ge1),\qquad
\n{\partial_{\bm\theta}^\alpha v}_{\sigma-1}\le\n v_\sigma\ (|\alpha|\le5),\label{S7:eq:recursion}\\
\n{\partial_s^jv}_{L^2_sH^n_{\bm\theta}}\le\n v_{j+\lceil n/5\rceil},\qquad
\sup_s\n{\partial_s^jv(s)}_{H^n}\le C\n v_{j+1+\lceil n/5\rceil},\label{S7:eq:embed}\\
\n v_{L^\infty(\T^2\times I)}\le C\n v_1,\qquad \X\sigma\subset H^\sigma(\T^2\times I).\notag
\end{gather}
For the bound in \(L^\infty\), apply \(\sup_I|f|^2\le C\n f_{L^2(I)}\bigl(\n f_{L^2(I)}+\n{f'}_{L^2(I)}\bigr)\) to each
Fourier coefficient of \(v\); this gives \(\sup_s\n{v(s)}_{H^{5/2}}\le C\n v_1\), and \(H^{5/2}(\T^2)\subset C^0(\T^2)\).
We also write \(\X\infty=\bigcap_\sigma\X\sigma=C^\infty(\T^2\times I)\) and
\(\E\infty=\bigcap_\sigma\E\sigma\).

\subsection{Smoothing and interpolation}
For a decreasing scale of Banach spaces \((E_\sigma,\n\cdot_\sigma)\), \(\sigma\in\{0,1,2,\dots\}\),
with nondecreasing norms, put \(E_\infty=\bigcap_\sigma E_\sigma\). We use the smoothing property
\begin{description}[leftmargin=10mm,style=sameline,font=\normalfont]
\item[(S)] for \(\mathsf N\ge\mathsf N_{\min}\) there are linear maps \(S_{\mathsf N}:E_1\to E_\infty\), independent
of \(\sigma\) and \(t\), with
\(\n{S_{\mathsf N} u}_{\sigma+t}\le C_{\sigma,t}\mathsf N^t\n u_\sigma\) and
\(\n{(1-S_{\mathsf N})u}_\sigma\le C_{\sigma,t}\mathsf N^{-t}\n u_{\sigma+t}\), for all integers \(\sigma\ge1\)
and \(t\ge0\).
\end{description}
On the anisotropic scale the smoothing operators must also preserve the zero traces, so that
every iterate keeps the flat bottom wall. Here \(E_\sigma=\E\sigma\). The operators act at every
level at once; this is what allows the convergence at every level in Proposition~\ref{NM:prop:closing}.

\begin{lemma}[Smoothing without traces]\label{S1b:lem:smooth}
Let \(\Pi_{\mathsf N}\) be the angular Fourier cut-off to \(|\bm k|\le\mathsf N^{1/5}\). Let
\(M_{\mathsf N} v=R(\varphi_{1/\mathsf N}*\mathsf Ev)\), where \(\mathsf E\) is Seeley's extension
operator~\cite{Seeley64} from \(I\) to \(\mathbb R\), bounded from \(H^j(I)\) to \(H^j(\R)\) for every
\(j\), \(R\) is restriction to \(I\), and \(\varphi\in\mathcal S(\mathbb R)\) has
\(\hat\varphi\in C_c^\infty\) real and even, with \(\hat\varphi=1\) near \(0\), so that \(\varphi\) is real, and
\(\varphi_{1/\mathsf N}=\mathsf N\varphi(\mathsf N\,\cdot)\). Then \(S_{\mathsf N}=\Pi_{\mathsf N} M_{\mathsf N}\)
satisfies (S) on \(\X{\sigma}\), for \(\mathsf N\ge1\) and all integers \(0\le\sigma\le\sigma+t\). It
maps real functions to real functions.
\end{lemma}

\begin{proof}
One grading step is five angular derivatives, which cost \((\mathsf N^{1/5})^5=\mathsf N\) under
\(\Pi_{\mathsf N}\), or one normal derivative, which costs \(\mathsf N\) under \(M_{\mathsf N}\). For the first
estimate and \(j\le\sigma\),
\(\|\partial_s^jS_{\mathsf N} u\|_{L^2_sH^{5(\sigma+t-j)}_{\bm\theta}}\le C_t\mathsf N^t\|M_{\mathsf N} u\|_{H^j_sH^{5(\sigma-j)}_{\bm\theta}}
\le C\mathsf N^t\|u\|_{\sigma}\). For \(j=\sigma+i\), \(1\le i\le t\),
\(\|\partial_s^{\sigma+i}S_{\mathsf N} u\|_{L^2_sH^{5(t-i)}_{\bm\theta}}\le C_t\mathsf N^{t-i}\cdot C\mathsf N^i
\|u\|_{H^\sigma_sL^2_{\bm\theta}}\). For the second, write \(1-S_{\mathsf N}=(1-\Pi_{\mathsf N})+\Pi_{\mathsf N}(1-M_{\mathsf N})\).
Then \(\|(1-\Pi_{\mathsf N})f\|_{H^a}\le\mathsf N^{-t}\|f\|_{H^{a+5t}}\), and
\(\|(1-M_{\mathsf N})v\|_{H^j_s}\le C\mathsf N^{-t}\|v\|_{H^{j+t}_s}\), since
\(|1-\hat\varphi(\xi/\mathsf N)|\le C_t(|\xi|/\mathsf N)^t\); we apply the first estimate to \(\partial_s^ju\) and the second one to \(u\) as a function of \(s\) with values in
\(H^{5(\sigma-j)}_{\bm\theta}\), whose derivatives \(\partial_s^{i}u\) with \(i\le j+t\) lie in \(L^2_sH^{5(\sigma-j)}_{\bm\theta}\) with norm
\(\le\|u\|_{\sigma+t}\). This yields the claim.
\end{proof}

\begin{lemma}[Trace-preserving smoothing]\label{S1b:lem:trace}
Fix \(\chi_0\in C_c^\infty([0,1))\) with \(\chi_0=1\) near \(0\), and for
\(\mathsf N\ge\mathsf N_{\min}:=\max\{1,2/s_*\}\) put
\[
\widetilde S_{\mathsf N} u=S_{\mathsf N} u-(S_{\mathsf N} u)(\cdot,0)\,\chi_0(\mathsf N s)
-(S_{\mathsf N} u)(\cdot,s_*)\,\chi_0(\mathsf N(s_*-s)).
\]
Then \(\widetilde S_{\mathsf N}\) maps \(\E{1}\) into \(\E\infty\) and satisfies (S) on \(\E{\sigma}\),
for all integers \(\sigma\ge1\) and \(t\ge0\).
\end{lemma}

\begin{proof}
The traces vanish by construction, since the two layers have disjoint supports. Let
\(u\in\E{\sigma'}\), \(\sigma'\ge1\), and \(f=(S_{\mathsf N} u)(\cdot,0)=-v(\cdot,0)\) with
\(v=(1-S_{\mathsf N})u\). The one-dimensional trace inequality gives
\(\|f\|_{H^{5a}}\le C\|v\|_{L^2_sH^{5a}_{\bm\theta}}^{1/2}(\|v\|_{L^2_sH^{5a}_{\bm\theta}}+\|v_s\|_{L^2_sH^{5a}_{\bm\theta}})^{1/2}\). For
\(a\le\sigma'-1\), Lemma~\ref{S1b:lem:smooth} gives \(\|v\|_{a}\le C\mathsf N^{a-\sigma'}\|u\|_{\sigma'}\)
and \(\|v\|_{a+1}\le C\mathsf N^{a+1-\sigma'}\|u\|_{\sigma'}\). For \(a\ge\sigma'-1\), use
that \(f\) is band-limited at \(\mathsf N^{1/5}\). In both cases
\begin{equation}\label{S1b:eq:trace}
\|f\|_{H^{5a}}\le C\mathsf N^{\,a-\sigma'+1/2}\|u\|_{\sigma'}\qquad(a\ge0).
\end{equation}
The layer costs \(\mathsf N\) per normal derivative and gains \(\mathsf N^{-1/2}\) in \(L^2_s\), so
by \eqref{S1b:eq:trace}
\[
\|f\chi_0(\mathsf N\cdot)\|_{\sigma''}\le C\sum_{j\le\sigma''}\mathsf N^{j-1/2}
\|f\|_{H^{5(\sigma''-j)}}\le C\mathsf N^{\sigma''-\sigma'}\|u\|_{\sigma'}.
\] The same holds at \(s=s_*\). With \((\sigma',\sigma'')=(\sigma,\sigma+t)\) this gives the first estimate
in (S); with \((\sigma+t,\sigma)\), the second.
\end{proof}

\begin{lemma}[Interpolation]\label{S1b:lem:interp}
For integers \(1\le\sigma_0<\sigma<\sigma_1\) and \(\lambda=(\sigma-\sigma_0)/(\sigma_1-\sigma_0)\),
\(\|u\|_\sigma\le C\|u\|_{\sigma_0}^{1-\lambda}\|u\|_{\sigma_1}^{\lambda}\) on \(\E{\sigma_1}\);
likewise on \(\X{\sigma_1}\) with \(\sigma_0\ge0\).
\end{lemma}

\begin{proof}
Estimate \(\|u\|_\sigma\le\|\widetilde S_{\mathsf N} u\|_\sigma+\|(1-\widetilde S_{\mathsf N})u\|_\sigma\le
C(\mathsf N^{\sigma-\sigma_0}\|u\|_{\sigma_0}+\mathsf N^{\sigma-\sigma_1}\|u\|_{\sigma_1})\) and take
\(\mathsf N=\max\{\mathsf N_{\min},(\|u\|_{\sigma_1}/\|u\|_{\sigma_0})^{1/(\sigma_1-\sigma_0)}\}\). On \(\X{\sigma_1}\) use the same argument with \(S_{\mathsf N}\) instead of \(\widetilde S_{\mathsf N}\) and \(0\) instead of \(\mathsf N_{\min}\).
\end{proof}

\subsection{Level counting and isotropic facts}

By Lemma~\ref{S1b:lem:interp} the scale is log-convex: \(\n v_\sigma\le C\n v_{\sigma_0}^{1-\lambda}\n v_{\sigma_1}^\lambda\) for
\(\sigma=(1-\lambda)\sigma_0+\lambda\sigma_1\).

\begin{lemma}[Level counting]\label{S7:lem:count}
Fix nonnegative integers \(l_1,\ldots,l_K\) and a positive integer \(L\). For each \(k\), let \(f_k\in \X{l_k+L}\), and let
\(\sigma_k\le l_k+L\) be levels with \(\sum_k(\sigma_k-l_k)^+\le L\). Then
\[
\prod_k\n{f_k}_{\sigma_k}\le C\sum_k\n{f_k}_{l_k+L}\prod_{k'\ne k}\n{f_{k'}}_{l_{k'}}.
\]
The same holds if the factors are measured in different scales of norms, each of which is monotone and log-convex in the
level, for instance in the norms of \(H^{5\sigma+c}(\T^2)\) with a fixed \(c\in\R\), as functions of \(\sigma\).
\end{lemma}

\begin{proof}
Put \(\omega_k=(\sigma_k-l_k)^+/L\), so that \(\sum_k\omega_k\le1\). By log-convexity and monotonicity, which is all that is used of the norms,
\(\n{f_k}_{\sigma_k}\le C\n{f_k}_{l_k}^{1-\omega_k}\n{f_k}_{l_k+L}^{\omega_k}\). Now apply the weighted
AM--GM inequality \(\prod_kr_k^{\omega_k}\le\sum_k\omega_kr_k+(1-\sum_k\omega_k)\) to
\(r_k=\n{f_k}_{l_k+L}/\n{f_k}_{l_k}\).
\end{proof}

\noindent We shall use the following tame estimates on \(\T^2\). In~\textup{(I1)} and~\textup{(I3)} the order \(t\ge0\)
is real, except that \(t=0\) or \(t\ge1\) in the composition estimate of~\textup{(I1)}, and in~\textup{(I2)} the order \(n\ge0\) is an integer. For~\textup{(I1)} see
Berti, Maspero and Murgante~\cite[(2.1), (2.2) and Theorem~2.8]{BertiMasperoMurgante21}. The composition estimate is
stated there for scalar \(u\) and \(t>1\); the proof is the same for vector-valued \(u\) (compare Alazard, Burq and
Zuily~\cite[Proposition~7.3(iii)]{AlazardBurqZuily16} and Berti and Bolle~\cite[Lemma~4.5.5]{BertiBolle20}), and for
\(t=1\) it follows from the chain rule. For integer orders see also Baldi~\cite[Lemma~B.3]{Baldi13}. For~\textup{(I2)} compare
Hamilton~\cite[Part~II, \S3.3]{Hamilton82}, where the corresponding estimate is proved with the coefficients measured
in \(C^n\), by differentiating the equation; the same induction on \(n\) gives~\textup{(I2)}. The two estimates of~\textup{(I3)} are proved below.
Fix \(\delta>0\) small. The constants depend on \(t\) or \(n\), and in addition on \(F\) and the compact set in
the composition estimate of~\textup{(I1)}, on the ellipticity constant and on
\(\n{A-A_0}_{H^3}\) in~\textup{(I2)}:
\begin{enumerate}[label=(I\arabic*)]
\item \(\n{FG}_{H^t}\le C(\n F_{H^t}\n G_{H^2}+\n F_{H^2}\n G_{H^t})\), and
\(\n{F(u)}_{H^t}\le C(1+\n u_{H^t})\) for smooth~\(F\) and \(u\) with values in a fixed compact subset of the domain of \(F\).
\item For uniformly elliptic \(A\) and any constant \(A_0\), the mean-zero solution of
\(-\nabla\cdot(A\nabla\chi)=\nabla\cdot \bm F\) satisfies
\(\n{\nabla\chi}_{H^n}\le C(\n {\bm F}_{H^n}+\n{A-A_0}_{H^n}\n {\bm F}_{H^3})\).
\item If \(\n{\bm\beta}_{H^3}\le\delta\), then
\(\n{u\circ(\mathrm{id}+\bm\beta)}_{H^t}\le C(\n u_{H^t}+\n{\bm\beta}_{H^t}\n u_{H^3})\), and
\((\mathrm{id}+\bm\beta)^{-1}=\mathrm{id}+\tilde{\bm\beta}\) with \(\n{\tilde{\bm\beta}}_{H^t}\le C\n{\bm\beta}_{H^t}\).
\end{enumerate}

\begin{proof}[Proof of~\textup{(I3)}]
We may assume that the functions are smooth; the general case follows by approximation. Let \(\hat u_{\bm k}\),
\(\bm k\in\Perd\), be the Fourier coefficients of \(u\), let \(\n u_{\ell^1}=\sum_{\bm k}|\hat u_{\bm k}|\), with the Euclidean norm of \(\hat u_{\bm k}\) for vector- and matrix-valued \(u\), and let
\(\Lambda^t\) be the Fourier multiplier \(\langle\bm k\rangle^t\). Then \(\n u_{L^\infty}\le\n u_{\ell^1}\), and
\(\n{\nabla u}_{\ell^1}\le C\n u_{H^3}\) by the Cauchy--Schwarz inequality.

\emph{A commutator.} For \(t\ge1\),
\[
\n{[\Lambda^t,f]g}_{L^2}\le C_t\bigl(\n{\nabla f}_{\ell^1}\n g_{H^{t-1}}+\n f_{H^t}\n g_{\ell^1}\bigr).
\]
Indeed, the Fourier coefficients of \([\Lambda^t,f]g\) are
\(\sum_{\bm l}(\langle\bm k\rangle^t-\langle\bm l\rangle^t)\hat f_{\bm k-\bm l}\hat g_{\bm l}\), and
\[
|\langle\bm k\rangle^t-\langle\bm l\rangle^t|\le t\,|\bm k-\bm l|\max\{\langle\bm k\rangle,\langle\bm l\rangle\}^{t-1}
\le C_t|\bm k-\bm l|\bigl(\langle\bm l\rangle^{t-1}+\langle\bm k-\bm l\rangle^{t-1}\bigr),
\]
so that the claim follows from Young's inequality \(\ell^1*\ell^2\to\ell^2\).

\emph{A transport equation.} Let \(\n{\bm\beta}_{H^3}\le\delta\). If \(\delta\) is small, then
\(\n{D\bm\beta}_{L^\infty}\le\n{\nabla\bm\beta}_{\ell^1}\le\frac12\), so that \(\bm\varphi_\tau=\mathrm{id}+\tau\bm\beta\),
\(0\le\tau\le1\), is a diffeomorphism of \(\T^2\) which depends smoothly on \(\tau\). Put
\(\bm\beta(\tau)=\bm\beta\circ\bm\varphi_\tau^{-1}\). Then \(\bm\varphi_\tau^{-1}=\mathrm{id}-\tau\bm\beta(\tau)\); in particular
\(\tilde{\bm\beta}=-\bm\beta(1)\). Let \(w_0\) be a smooth real function and let \(w(\tau)=w_0\circ\bm\varphi_\tau^{-1}\).
Differentiating the identity \(w(\tau)\circ\bm\varphi_\tau=w_0\) with respect to \(\tau\), we obtain
\[
\partial_\tau w+\bm\beta(\tau)\cdot\nabla w=0 .
\]
Let \(t\ge1\). We apply \(\Lambda^t\) to this equation and take the inner product in \(L^2\) with \(\Lambda^tw\). Since
\(\int_{\T^2}\bm\beta(\tau)\cdot\nabla(\Lambda^tw)\,\Lambda^tw=-\frac12\int_{\T^2}(\nabla\cdot\bm\beta(\tau))|\Lambda^tw|^2\),
the commutator estimate gives
\[
\frac{\mathrm d}{\mathrm d\tau}\n{w}_{H^t}\le C_t\bigl(\n{\nabla\bm\beta(\tau)}_{\ell^1}\n w_{H^t}+\n{\bm\beta(\tau)}_{H^t}\n{\nabla w}_{\ell^1}\bigr).
\]

\emph{The inverse.} The components of \(\bm\beta(\tau)\) are of the form \(w(\tau)\), with \(w_0\) the components of
\(\bm\beta\). For \(t=3\) the last estimate gives
\(\frac{\mathrm d}{\mathrm d\tau}\n{\bm\beta(\tau)}_{H^3}\le C\n{\bm\beta(\tau)}_{H^3}^2\), and hence
\(\n{\bm\beta(\tau)}_{H^3}\le2\n{\bm\beta}_{H^3}\) for \(0\le\tau\le1\), if \(\delta\) is small. For \(t\ge1\) it then gives
\(\frac{\mathrm d}{\mathrm d\tau}\n{\bm\beta(\tau)}_{H^t}\le C_t\n{\bm\beta(\tau)}_{H^t}\), and hence
\(\n{\bm\beta(\tau)}_{H^t}\le C_t\n{\bm\beta}_{H^t}\). At \(\tau=1\) this is the bound for \(\tilde{\bm\beta}\).

\emph{The composition.} Let \(w_0=u\); for complex or vector-valued \(u\) we argue for the components. For \(t=3\) the transport estimate and the bounds for \(\bm\beta(\tau)\) give
\(\n{w(\tau)}_{H^3}\le C\n u_{H^3}\), and for \(t\ge1\) they then give
\(\frac{\mathrm d}{\mathrm d\tau}\n{w}_{H^t}\le C_t(\n w_{H^t}+\n{\bm\beta}_{H^t}\n u_{H^3})\). Hence
\[
\n{u\circ(\mathrm{id}+\bm\beta)^{-1}}_{H^t}\le C_t\bigl(\n u_{H^t}+\n{\bm\beta}_{H^t}\n u_{H^3}\bigr).
\]
Since \((\mathrm{id}+\tilde{\bm\beta})^{-1}=\mathrm{id}+\bm\beta\) and
\(\n{\tilde{\bm\beta}}_{H^3}\le2\n{\bm\beta}_{H^3}\), we may apply this estimate with \(\tilde{\bm\beta}\) in place of
\(\bm\beta\), if \(\delta\) is small. Together with the bound for \(\tilde{\bm\beta}\) this gives~\textup{(I3)} for
\(t\ge1\). For \(t=0\) both estimates of~\textup{(I3)} follow by a change of variables in the integrals.
By the chain rule, the compositions with \(\mathrm{id}+\bm\beta\) and with \((\mathrm{id}+\bm\beta)^{-1}\) are also
bounded on \(H^1(\T^2)\), and hence on \(H^t(\T^2)\) for \(0<t<1\), by interpolation. Since
\(\tilde{\bm\beta}=-\bm\beta\circ(\mathrm{id}+\bm\beta)^{-1}\), this gives~\textup{(I3)} for these \(t\).
\end{proof}

\subsection{Calculus on \texorpdfstring{\(\X\sigma\)}{the scale}}\label{S7:sec:calc}

Every lemma below holds for all integers \(\sigma\ge0\). The number \(\delta\) is decreased finitely many
times in the course of Sections~\ref{sec:scale} and~\ref{sec:linear}; each statement holds for the number chosen up to that point. The constants depend on \(\sigma\) and on the low norms named in each statement.

\begin{lemma}[Products]\label{S7:lem:prod}\leavevmode
\begin{enumerate}[label=(\alph*)]
\item \(\n{fg}_\sigma\le C_\sigma(\n f_\sigma\n g_3+\n f_3\n g_\sigma)\). Hence
\(\n{\prod_kf_k}_\sigma\le C\sum_k\n{f_k}_\sigma\prod_{k'\ne k}\n{f_{k'}}_3\).
\item \(\n{fw}_\sigma\le C_\sigma\n f_{\sigma+2}\n w_\sigma\).
\end{enumerate}
\end{lemma}

\begin{proof}
(a) Expand \(\partial_s^j(fg)\) by Leibniz into terms \(\partial_s^af\,\partial_s^bg\) with
\(a+b=j\), and put \(n=5(\sigma-j)\).

\emph{Case \(n>0\).} By (I1), at fixed \(s\) it suffices to bound
\(\n{\partial_s^af}_{H^n}\n{\partial_s^bg}_{H^2}\) in \(L^2_s\); the other term is symmetric.
There are two ways to place the factors:
\begin{itemize}
\item[(A)] \(f\)-factor in \(L^2_s\) and \(g\)-factor in \(L^\infty_s\): by~\eqref{S7:eq:embed} the
levels are \(\sigma_f=\sigma-b\) and \(\sigma_g=b+2\);
\item[(B)] the reverse: \(\sigma_f=\sigma-b+1\) and \(\sigma_g=b+1\).
\end{itemize}
Use (A) if \(b\le\sigma-2\), and (B) if \(b=\sigma-1\).

\emph{Case \(n=0\).} Then \(a+b=\sigma\); say \(a\le b\). Bound
\(\n{\partial_s^af\,\partial_s^bg}_{L^2}\le\n{\partial_s^af}_{L^\infty}\n{\partial_s^bg}_{L^2}\),
with levels \(a+2\) and \(b\).

In every case the two levels add up to \(\sigma+2\), one of them is \(\le\sigma\), and the other
is \(\le\max\{\sigma,3\}\). If \(\sigma\le3\), this gives the bound directly. If \(\sigma>3\),
apply Lemma~\ref{S7:lem:count} with \(l_1=l_2=3\) and \(L=\sigma-3\). For
several factors, induct on their number; note that \(\X3\) is an algebra.

(b) Expand \(\partial_s^j\partial_{\bm\theta}^\alpha(fw)\) with \(5j+|\alpha|\le5\sigma\) by Leibniz.
Each \(f\)-factor \(\partial_s^k\partial^\beta f\) has \(5k+|\beta|\le5\sigma\). By~\eqref{S7:eq:embed}
its sup-norm is at most \(C\sup_s\n{\partial_s^kf}_{H^{|\beta|+2}}\le C\n f_{\sigma+2}\). Each
\(w\)-factor is bounded in \(L^2\) by \(\n w_\sigma\).
\end{proof}

\begin{lemma}[Smooth functions]\label{S7:lem:smooth}
Let \(F\) be a smooth function on an open set, and let \(\mathcal K\) be a compact subset of this set which contains the
range of \(u\) (for the difference bounds, the ranges
of \(u+t(v-u)\), \(0\le t\le1\)). Then \(\n{F(u)}_\sigma\le C_\sigma(1+\n u_\sigma)\), with \(C_\sigma\) depending on \(\mathcal K\) and \(\n u_3\),
and, with \(C_\sigma\) depending on \(\mathcal K\), \(\n u_4\) and \(\n v_4\),
\begin{align*}
\n{F(u)-F(v)}_\sigma&\le C_\sigma\n{u-v}_\sigma&&(\sigma\le3),\\
\n{F(u)-F(v)}_\sigma&\le C_\sigma\bigl(\n{u-v}_\sigma+(\n u_\sigma+\n v_\sigma)\n{u-v}_3\bigr)&&(\sigma\ge4).
\end{align*}
 For \(\sigma\ge4\), \(u\mapsto F(u)\) is
\(C^\infty\) on bounded sets of \(\X\sigma\). Its \(k\)-th derivative,
\(D^kF(u)[h_1,\dots,h_k]=D^kF(u)h_1\cdots h_k\), is tame by Lemma~\ref{S7:lem:prod}.
\end{lemma}

\begin{proof}
\emph{\(\sigma\le3\).} By Faà di Bruno, \(\partial_s^j\partial^\alpha F(u)\) is a sum of terms
\(D^qF(u)\prod_l\partial^{\gamma_l}u\), whose weights \(5j_l+|\alpha_l|\) add up to at most
\(15\). Put the factor of largest weight in \(L^2\), bounded by \(\n u_\sigma\). The others have
weight \(\le7\), so their sup-norms are at most \(C\n u_3\) by~\eqref{S7:eq:embed}.

\emph{\(\sigma\ge4\).} Use the recursion~\eqref{S7:eq:recursion}. By (I1),
\(\n{F(u)}_{L^2_sH^{5\sigma}_{\bm\theta}}\le C(1+\n u_\sigma)\). For the \(s\)-derivative, write
\(\partial_sF(u)=DF(u)u_s\). By Lemma~\ref{S7:lem:prod}(a) at level \(\sigma-1\ge3\) and induction,
\(\n{DF(u)u_s}_{\sigma-1}\le C(\n u_{\sigma-1}\n u_4+\n u_\sigma)\). Log-convexity gives
\(\n u_{\sigma-1}\n u_4\le C\n u_3\n u_\sigma\).

\emph{Differences.} Write \(F(u)-F(v)=f\cdot(u-v)\) with \(f=\int_0^1DF(v+t(u-v))\dd t\). For
\(\sigma\le2\), Lemma~\ref{S7:lem:prod}(b) gives \(C\n f_{\sigma+2}\n{u-v}_\sigma\), with
\(\n f_{\sigma+2}\le\n f_4\le C\). For \(\sigma\ge3\), Lemma~\ref{S7:lem:prod}(a) gives
\(C(\n f_\sigma\n{u-v}_3+\n f_3\n{u-v}_\sigma)\), with \(\n f_3\le C\) and
\(\n f_\sigma\le C(1+\n u_\sigma+\n v_\sigma)\); at \(\sigma=3\) this is \(C\n{u-v}_3\). Smoothness follows from Taylor's formula with the same bounds.
\end{proof}

\noindent An angular Fourier multiplier of order \(p\in[0,5]\) that commutes with \(\partial_s\)
maps \(\X{\sigma+1}\) to \(\X\sigma\). In particular,
\(\n{\partial_1^{-1}Q_0f}_\sigma\le\gamma_D^{-1}\n f_{\sigma+1}\), by~\eqref{SE:eq:Dinverse}.

\noindent In the proofs of the next two lemmas the functions are assumed to be smooth. The estimates extend to the stated
regularity by approximation, since the smooth functions are dense in \(\X\sigma\) and the norms are lower semicontinuous
with respect to convergence in \(L^2(\T^2\times I)\).

\begin{lemma}[Elliptic equations on the leaves]\label{S7:lem:ell}
Let \(A(\cdot,s)\) be uniformly elliptic, let \(A_0=A_0(s)\) be smooth and independent of the
angles, and let \(\chi(\cdot,s)\) have mean zero and solve
\(-\nabla\cdot(A\nabla\chi)=\nabla\cdot \bm F\). Then
\[
\n{\nabla\chi}_\sigma+\n\chi_\sigma\le C_\sigma\bigl(\n {\bm F}_\sigma+\n{A-A_0}_\sigma\n {\bm F}_4\bigr),
\]
with \(C_\sigma\) depending on \(\n{A-A_0}_5\), on the ellipticity, and on the derivatives of \(A_0\) of order at
most \(\sigma\). The map
\((A,\bm F)\mapsto\nabla\chi\) is \(C^\infty\) (indeed analytic) on the set of pairs with \(A\) uniformly elliptic,
\(A-A_0\in\X\sigma\) and \(\bm F\in\X\sigma\), for \(\sigma\ge5\).
\end{lemma}

\begin{proof}
\emph{\(\sigma\le3\).} Induct on \(j\le\sigma\). The function \(\partial_s^j\chi\) solves
\(-\nabla\cdot(A\nabla\partial_s^j\chi)=\nabla\cdot \bm F_j\), where
\(\bm F_j=\partial_s^j\bm F+\sum_{i=1}^j\binom ji\partial_s^iA\,\nabla\partial_s^{j-i}\chi\). Put
\(n=5(\sigma-j)\).
\begin{itemize}
\item If \(j<\sigma\), then \(n\ge5\), and by (I2), \(\n{\nabla\partial_s^j\chi}_{H^n}\le C\n{\bm F_j}_{H^n}\), with \(C\) depending on
\(\sup_s\n{A-A_0}_{H^n}\le C\n{A-A_0}_5\). If \(j=\sigma\), then \(n=0\), and testing the equation with
\(\partial_s^j\chi\) gives \(\lambda_A\n{\nabla\partial_s^j\chi}_{L^2}\le\n{\bm F_j}_{L^2}\) on each leaf, where \(\lambda_A>0\) is
the ellipticity constant.
\item In \(\bm F_j\), multiplication by \(\partial_s^iA\) on \(H^n\) is bounded by
\(\sup_s\n{\partial_s^iA}_{H^{n+2}}\). That norm is at level \(\le\sigma+2\le5\).
\item The factors \(\nabla\partial_s^{j-i}\chi\) are bounded by the earlier steps of the
induction.
\end{itemize}
Hence \(\n{\nabla\chi}_\sigma\le C\n {\bm F}_\sigma\).

\emph{\(\sigma\in\{4,5\}\).} Use the recursion~\eqref{S7:eq:recursion}. By (I2),
\(\n{\nabla\chi}_{L^2_sH^{5\sigma}_{\bm\theta}}\le C(\n {\bm F}_\sigma+\n{A-A_0}_\sigma\n {\bm F}_2)\). The function \(\chi_s\)
solves the same problem with \(\tilde {\bm F}=\bm F_s+A_s\nabla\chi\). The case already proved at level
\(\sigma-1\in\{3,4\}\), together with Lemma~\ref{S7:lem:prod}(a), gives
\(\n{\nabla\chi_s}_{\sigma-1}\le C(\n {\bm F}_\sigma+\n{A-A_0}_\sigma\n {\bm F}_3+\n {\bm F}_4)\).

\emph{\(\sigma\ge6\).} Use the recursion again. By (I2) and~\eqref{S7:eq:embed},
\(\n{\nabla\chi}_{L^2_sH^{5\sigma}_{\bm\theta}}\le C(\n {\bm F}_\sigma+\n{A-A_0}_\sigma\n {\bm F}_2)\). The estimate at
level \(\sigma-1\), together with Lemma~\ref{S7:lem:prod}(a), bounds \(\n{\nabla\chi_s}_{\sigma-1}\) by
\[
C\bigl(\n {\bm F}_\sigma+\n{A-A_0}_\sigma\n{\nabla\chi}_3+\n{\nabla\chi}_{\sigma-1}\bigr)
+C\n{A-A_0}_{\sigma-1}\bigl(\n {\bm F}_5+\n{\nabla\chi}_4\bigr).
\]
Here \(\n{\nabla\chi}_4\le C\n {\bm F}_4\). The term \(\n{A-A_0}_{\sigma-1}\n {\bm F}_5\) is handled by
Lemma~\ref{S7:lem:count}, with \(l_1=l_2=4\) and \(L=\sigma-4\).

Poincaré's inequality at each \(s\) gives \(\n\chi_\sigma\le C\n{\nabla\chi}_\sigma\). For
analyticity, write \(A=A_1+A^\bullet\), and let \(\mathcal R(A_1)\bm G\) be the gradient of the mean-zero
solution of \(-\nabla\cdot(A_1\nabla\chi)=\nabla\cdot \bm G\). Then
\(\nabla\chi=\mathcal R(A_1)(\bm F+A^\bullet\,\nabla\chi)\), so
\(\nabla\chi=(1-\mathcal R(A_1)\,A^\bullet)^{-1}\mathcal R(A_1)\bm F\). This Neumann series converges in
\(\X\sigma\) for small \(A^\bullet\), by the bound just proved.
\end{proof}

\begin{lemma}[\(s\)-dependent torus diffeomorphisms]\label{S7:lem:diff}
Let \(\bm\varphi=\mathrm{id}+\bm\beta\), with \(\bm\beta(\bm\theta,s)\in\mathbb R^2\) and \(\n{\bm\beta}_5\le\delta\).
\begin{enumerate}[label=(\alph*)]
\item[(a)] \(\n{u\circ\bm\varphi}_\sigma\le C_\sigma(\n u_\sigma+\n{\bm\beta}_\sigma\n u_5)\).
\item[(b)] \(\bm\varphi^{-1}=\mathrm{id}+\tilde{\bm\beta}\), with \(\n{\tilde{\bm\beta}}_\sigma\le C_\sigma\n{\bm\beta}_\sigma\);
(a) also holds with \(\bm\varphi^{-1}\) in place of \(\bm\varphi\).
\item[(c)] \(\n{u\circ\bm\varphi_1-u\circ\bm\varphi_2}_\sigma\le C_\sigma\bigl(\n u_{\sigma+1}\n{\bm\beta_1-\bm\beta_2}_3
+\n u_6\n{\bm\beta_1-\bm\beta_2}_\sigma+(\n{\bm\beta_1}_\sigma+\n{\bm\beta_2}_\sigma)\n u_6\n{\bm\beta_1-\bm\beta_2}_3\bigr)\).
\item[(c\('\))] \(\n{\bm\varphi_1^{-1}-\bm\varphi_2^{-1}}_\sigma\le C_\sigma\bigl(\n{\bm\beta_1-\bm\beta_2}_\sigma
+(\n{\bm\beta_1}_{\sigma+1}+\n{\bm\beta_2}_{\sigma+1})\n{\bm\beta_1-\bm\beta_2}_5\bigr)\), with constants
depending on \(\n{\bm\beta_i}_6\).
\item[(d)] \emph{(Non-tame bound, all \(\sigma\).)}
\(\n{u\circ\bm\varphi}_\sigma+\n{u\circ\bm\varphi^{-1}}_\sigma\le C\n u_\sigma\), with \(C\) depending on
\(\n{\bm\beta}_{\max\{\sigma+2,5\}}\).
\end{enumerate}
\end{lemma}

\begin{proof}
(d) Use the weighted Faà di Bruno formula. \(\partial_s^j\partial_{\bm\theta}^\alpha(u\circ\bm\varphi)\) is a
sum of terms \((\partial_s^{j'}\partial_{\bm\theta}^\gamma u)\circ\bm\varphi\) with
\(5j'+|\gamma|\le5j+|\alpha|\), times derivatives \(\partial_s^k\partial^\nu\bm\beta\) with
\(5k+|\nu|\le5j+|\alpha|\le5\sigma\). By~\eqref{S7:eq:embed}, the latter are bounded in sup-norm
by \(C\n{\bm\beta}_{\sigma+2}\). Composition with \(\bm\varphi\) changes \(L^2\)-norms by at most a
constant factor, so each \(u\)-factor is \(\le C\n u_\sigma\). For \(\bm\varphi^{-1}\), the inverse
function rule writes every derivative of \(\bm\varphi^{-1}\) as a polynomial in
\((\partial^\gamma\bm\beta)\circ\bm\varphi^{-1}\) and \((I_2+D\bm\beta)^{-1}\circ\bm\varphi^{-1}\). Their
sup-norms are those of the derivatives of \(\bm\beta\), so the same count applies.

(a) The cases are taken in increasing order of \(\sigma\).
\begin{itemize}
\item \(\sigma\le3\): this is~(d), which needs only \(\n{\bm\beta}_5\).
\item \(\sigma=4\): use the recursion and (I3), and bound \(\partial_s(u\circ\bm\varphi)=
u_s\circ\bm\varphi+((\nabla u)\circ\bm\varphi)\cdot\bm\beta_s\) in \(\X3\) by (d) at level~3 and the algebra
property. This gives \(\n{u\circ\bm\varphi}_4\le C\n u_4\).
\item \(\sigma=5\): the same, using the case \(\sigma=4\) for \(u_s\circ\bm\varphi\) and
\((\nabla u)\circ\bm\varphi\), and Lemma~\ref{S7:lem:prod}(a) at level~4. This gives
\(\n{u\circ\bm\varphi}_5\le C\n u_5\).
\item \(\sigma\ge6\): by (I3) at fixed \(s\),
\(\n{u\circ\bm\varphi}_{L^2_sH^{5\sigma}_{\bm\theta}}\le C(\n u_\sigma+\n{\bm\beta}_\sigma\n u_2)\). By the estimate at
level \(\sigma-1\), \(\n{u_s\circ\bm\varphi}_{\sigma-1}\le C(\n u_\sigma+\n{\bm\beta}_{\sigma-1}\n u_6)\). The
product \(((\nabla u)\circ\bm\varphi)\cdot\bm\beta_s\) is bounded by Lemma~\ref{S7:lem:prod}(a), with
\(\n{(\nabla u)\circ\bm\varphi}_3\le C\n u_4\) by~(d). The term \(\n{\bm\beta}_{\sigma-1}\n u_6\) is reduced
by Lemma~\ref{S7:lem:count}, with \(l_1=l_2=5\) and \(L=\sigma-5\).
\end{itemize}

(b) For each \(s\), (I3) gives \(\bm\varphi^{-1}(\cdot,s)\) and
\(\n{\tilde{\bm\beta}(s)}_{H^n}\le C\n{\bm\beta(s)}_{H^n}\). Normal derivatives come from
\(\partial_s\tilde{\bm\beta}=-\bm w\circ\bm\varphi^{-1}\), with \(\bm w=(I_2+D\bm\beta)^{-1}\bm\beta_s\). For
\(1\le\sigma\le4\), use~(d) for \(\bm\varphi^{-1}\) at level \(\sigma-1\le3\), whose constant depends only
on \(\n{\bm\beta}_5\). This gives (b) at level~\(4\), and then (a) for \(\bm\varphi^{-1}\) at level~\(4\), by
the argument of~(a). With it, \(\n{\bm w\circ\bm\varphi^{-1}}_4\le C\n {\bm w}_4\le C\n{\bm\beta}_5\), which is (b) at
level~\(5\). Each step needs only \(\n{\bm\beta}_5\). For \(\sigma\ge6\), induct without absorption. By (a) for \(\bm\varphi^{-1}\),
which is legitimate since \(\n{\tilde{\bm\beta}}_5\le C\n{\bm\beta}_5\),
\[
\n{\bm w\circ\bm\varphi^{-1}}_{\sigma-1}\le C(\n {\bm w}_{\sigma-1}+\n{\tilde{\bm\beta}}_{\sigma-1}\n {\bm w}_5)
\le C(\n{\bm\beta}_\sigma+\n{\bm\beta}_{\sigma-1}\n{\bm\beta}_6)\le C\n{\bm\beta}_\sigma .
\]
The last step uses the induction hypothesis and log-convexity.

(c) Write \(u\circ\bm\varphi_1-u\circ\bm\varphi_2=\int_0^1(\nabla u)\circ\bm\varphi_t\dd t\cdot(\bm\beta_1-\bm\beta_2)\), with \(\bm\varphi_t=t\bm\varphi_1+(1-t)\bm\varphi_2\), and apply Lemma~\ref{S7:lem:prod}(a) and~(a) to \(\nabla u\).

(c\('\)) Use \(\frac{\dd}{\dd t}\bm\varphi_t^{-1}=-[(D\bm\varphi_t)^{-1}(\bm\beta_1-\bm\beta_2)]\circ\bm\varphi_t^{-1}\),
and apply Lemma~\ref{S7:lem:smooth}, Lemma~\ref{S7:lem:prod}(a) to the product \(((D\bm\varphi_t)^{-1}-I_2)(\bm\beta_1-\bm\beta_2)\), and (a) for \(\bm\varphi_t^{-1}\). The factor
\((D\bm\varphi_t)^{-1}\) costs one level of the base; the increment loses nothing.
\end{proof}

\subsection{From the state to the coefficients}\label{S7:sec:chain}

Recall from Sections~\ref{SE:sec:graph}--\ref{SE:sec:straightening} how the
embedding \(\bm X\) is obtained from \(Z\):
\begin{itemize}
\item \(A_Z=((1+|\nabla_{\bm a}Z|^2)I_2-\nabla_{\bm a}Z\otimes\nabla_{\bm a}Z)/Z_s\);
\item \(\chi\) solves
\(-\nabla_{\bm a}\cdot(A_Z\nabla_{\bm a}\chi)=\nabla_{\bm a}\cdot((A_Z-A_0)\bm e_2)\), where
\(A_0=A_{Z_0}=U(Z_0(s))I_2\);
\item \(\nu=\langle Z_s\rangle_{\bm a}^{-1}\), \(\bm Y=\mathrm{id}+(0,\chi)\) and
\(\mathfrak u=\bigl(Z_s/(1+\partial_{a_2}\chi)\bigr)\circ \bm Y^{-1}\);
\item \(\mathfrak h=\partial_{Y_1}^{-1}Q_0(\nu\,\mathfrak u-1)\);
\item \(\bm\Theta=\bm Y+(\mathfrak h\circ \bm Y)\,\bm e_1\);
\item \(\bm X(\bm\theta,s)=(\bm\Theta^{-1}(\bm\theta,s),\,Z(\bm\Theta^{-1}(\bm\theta,s),s))\).
\end{itemize}
We collect the coefficients of the quadratic form~\eqref{SE:eq:approxsquares} in the tuple
\begin{equation}\label{eq:tuple}
\begin{gathered}
\mathbf c=(M,\fr_1,\fr_2,\gamma_3,\Mass),\qquad
M=\begin{pmatrix}\gamma_2+\gamma_1q_1^2&-\gamma_1q_1\\-\gamma_1q_1&\gamma_1\end{pmatrix},\\
\fr_1=(q_3,\ q_1q_3-q_2),\qquad
\fr_2=\Bigl(\frac{\fj}{\gamma_2},\ \frac{q_1\fj}{\gamma_2}-\frac{\fa}{\gamma_1}\Bigr).
\end{gathered}
\end{equation}
The grouping comes
from writing the first two squares in~\eqref{SE:eq:approxsquares} as one quadratic form in a vector. Let
\(\nabla_{\bm\theta}f=(\partial_1f,\partial_2f)^{T}\) be the angular gradient in the adapted variables, let \(\bm e_2=(0,1)^{T}\), and put
\begin{equation}\label{eq:Vvector}
\bm V=\nabla_{\bm\theta}f+\bm w,\qquad \bm w=\bm e_2\,g_s+\fr_1\partial_1g+\fr_2 g .
\end{equation}
The first component \(V_1=\partial_1f+q_3\partial_1g+(\fj/\gamma_2)g\) is the expression in the second square
of~\eqref{SE:eq:approxsquares}, and \(V_2-q_1V_1=\partial_2f-q_1\partial_1f+g_s-q_2\partial_1g-(\fa/\gamma_1)g\) is the
expression in the first. As \(\gamma_2|V_1|^2+\gamma_1|V_2-q_1V_1|^2=\bm V^*M\bm V\), with \(\bm V^*=\overline {\bm V}^{T}\), the
form~\eqref{SE:eq:approxsquares} reads
\begin{equation}\label{eq:qvector}
\qf_Z[g]=\min_f\int\bigl\{\bm V^*M\bm V+\gamma_3|\partial_1g|^2+\Mass|g|^2\bigr\}.
\end{equation}
Thus \(M\) is the matrix of the first two squares, \(\fr_1\) and \(\fr_2\) are the coefficients of \(\partial_1g\) and \(g\)
in \(\bm V\), and \(\gamma_3\) and \(\Mass\) are taken over from~\eqref{SE:eq:approxsquares}. The minimisation in \(f\) is
carried out in Section~\ref{S3a:sec:three}. The components of \(\mathbf c\) are smooth
functions of the derivatives of \(\bm X\) of order at most three, as long as \(\det D\bm X=\nu^{-1}\) and the determinant of its horizontal block \(D_{\bm\theta}\bm\Theta^{-1}\), which is needed for \(\bm z\) in~\eqref{SE:eq:Ng}, stay
bounded away from zero, as they do near the shear flow: the first derivatives give \(M\), \(\fr_1\) and \(\gamma_3\), the second
derivatives give \(\fr_2\), and the third give \(\Mass\), by~\eqref{SE:eq:massR}
and~\eqref{SE:eq:Ng}. The subscript~\(0\) denotes the values at the shear flow.

\begin{proposition}[Bounds in terms of the state]\label{S7:prop:chain}
There is \(\delta>0\) such that, for \(\n{Z-Z_0}_7\le\delta\) and \(\sigma\ge0\):
\begin{enumerate}[label=\textup{(\roman*)}]
\item \(\n{\bm X-\bm X_0}_\sigma\le C_\sigma\n{Z-Z_0}_{\sigma+2}\);
\item \(\n{\mathbf c-\mathbf c_0}_\sigma\le C_\sigma\n{Z-Z_0}_{\sigma+5}\);
\item \(\n{\Fop(Z)}_\sigma\le C_\sigma\n{Z-Z_0}_{\sigma+2}\).
\end{enumerate}
The constants depend on \(\n{Z-Z_0}_7\) in~\textup{(i)} and~\textup{(iii)}. In~\textup{(ii)} we assume in addition that \(Z-Z_0\in\X9\), and the constants depend on \(\n{Z-Z_0}_9\).
\end{proposition}

\begin{proof}
Each step costs at most the indicated number of additional levels.
\begin{itemize}
\item \(Z\mapsto(Z_s,\nabla_{\bm a}Z)\) costs one level, and \(A_Z-A_0\) costs nothing more
(Lemma~\ref{S7:lem:smooth}).
\item \(\nabla_{\bm a}\chi\) and \(\chi\) cost nothing, by Lemma~\ref{S7:lem:ell}.
\item \(Z_s/(1+\partial_{a_2}\chi)\), \(\nu\), \(\bm Y-\mathrm{id}\) and \(\bm Y^{-1}-\mathrm{id}\) cost nothing
(Lemma~\ref{S7:lem:diff}(b)).
\item \(\mathfrak u\) and \(\nu\,\mathfrak u-1\) cost nothing (Lemma~\ref{S7:lem:diff}(a); the shear value of
\(Z_s/(1+\partial_{a_2}\chi)\) does not depend on the angles).
\item \(\mathfrak h\) costs one level; this is the Diophantine loss, and this step needs \(\tau_D\le5\).
\item \(\bm\Theta-\mathrm{id}\) and \(\bm\Theta^{-1}-\mathrm{id}\) cost nothing.
\item \(Z\circ\bm\Theta^{-1}-Z_0=(Z-Z_0)\circ\bm\Theta^{-1}\) costs nothing.
\end{itemize}
This proves~(i). For~(ii), apply Lemma~\ref{S7:lem:smooth} to \(\mathbf c\) as a function of the
derivatives of \(\bm X\) of order at most three, at a cost
of three more levels. For~(iii), by~\eqref{SE:eq:EZ},
\(\Fop(Z)=\partial_s(\mathfrak e-\mathfrak e_0)-\nabla_{\bm a}\cdot\bigl((\grad_{\bm a}Z\cdot\mathsf R\grad_{\bm a}\check\alpha)\,\mathsf R\grad_{\bm a}\check\alpha/Z_s\bigr)\), where the kinetic term \(\mathfrak e\)
and the vector field under the divergence are smooth functions of \((Z_s,\nabla_{\bm a}Z,\nabla_{\bm a}\chi)\), with the values
\(\mathfrak e_0=\frac12U(Z_0)^2\) and \(\bm 0\) at the shear flow; each of \(\partial_s\) and
\(\nabla_{\bm a}\cdot\) costs one level. The low norms that enter are those of
Lemmas~\ref{S7:lem:smooth}--\ref{S7:lem:diff}, at most \(\n\cdot_5\). In~(i) and~(iii) they are applied to quantities
that sit at most two levels below \(Z-Z_0\), and are therefore bounded by \(\n{Z-Z_0}_7\). In~(ii),
Lemma~\ref{S7:lem:smooth}, whose low norm is \(\n\cdot_4\), is also applied to the derivatives of \(\bm X\) of order at
most three, which sit five levels below \(Z-Z_0\); this gives \(\n{Z-Z_0}_9\).
\end{proof}

\begin{proposition}[Smoothness of \(\Fop\)]\label{S7:prop:R4}
For \(\sigma\ge5\), the map \(Z\mapsto\Fop(Z)\) is \(C^\infty\) from
\(\{Z:\ Z-Z_0\in\X{\sigma+2},\ \n{Z-Z_0}_7<\delta\}\) to \(\X\sigma\), and
\begin{align*}
\n{D\Fop(Z)\varrho}_\sigma&\le C(\n\varrho_{\sigma+2}+\n{Z-Z_0}_{\sigma+2}\n\varrho_7),\\
\n{D^2\Fop(Z)[\varrho_1,\varrho_2]}_\sigma&\le C(\n{\varrho_1}_{\sigma+2}\n{\varrho_2}_7+\n{\varrho_1}_7\n{\varrho_2}_{\sigma+2}
+\n{Z-Z_0}_{\sigma+2}\n{\varrho_1}_7\n{\varrho_2}_7).
\end{align*}
\end{proposition}

\begin{proof}
The map \(\Fop\) is a composition of bounded linear maps (\(\partial_s\), \(\nabla_{\bm a}\),
\(\nabla_{\bm a}\cdot\)), of Nemytskii maps (Lemma~\ref{S7:lem:smooth}), and of the analytic
solution map of Lemma~\ref{S7:lem:ell}. So the chain rule applies, and
every derivative is a sum of products bounded by Lemmas~\ref{S7:lem:prod}--\ref{S7:lem:ell}. For the solution map, let
\(A=A_Z\) and \(\bm G=\grad_{\bm a}\chi=\mathcal R(A)[A\bm e_2]\), with the notation of the proof of Lemma~\ref{S7:lem:ell}. With subscripts for the derivatives in the directions \(\varrho_1\) and \(\varrho_2\),
\(\bm G_i=\mathcal R(A)[A_i(\bm e_2+\bm G)]\) and \(\bm G_{12}=\mathcal R(A)[A_{12}(\bm e_2+\bm G)+A_1\bm G_2+A_2\bm G_1]\).
\end{proof}

\begin{proposition}[Lipschitz bounds]\label{S7:prop:R5}
Let \(\iota>0\) and \(0<\vartheta<1\) be fixed, and let \(\Eff=\Eff_{\iota,\vartheta}\) be the effective
potential~\eqref{SE:eq:effectiveR}. There is a constant \(C_{\rm Lip}\) such that, for all states \(Z_1\) and \(Z_2\) with
\(\n{Z_i-Z_0}_7\le\delta\) and \(\n{Z_i-Z_0}_{10}\le1\), \(i=1,2\),
\[
\n{\mathbf c[Z_1]-\mathbf c[Z_2]}_4\le C_{\rm Lip}\n{Z_1-Z_2}_9,\qquad
\sup_{\T^2\times I}\bigl|\partial_s\bigl(\Eff[Z_1]-\Eff[Z_2]\bigr)\bigr|\le C_{\rm Lip}\n{Z_1-Z_2}_9 .
\]
\end{proposition}

\begin{proof}
We write \(\mathbf c^\bullet=\mathbf c[Z_1]-\mathbf c[Z_2]\), and similarly for the other quantities that depend on the state.
Differentiate along the line segment from \(Z_2\) to \(Z_1\). Links without composition are
Lipschitz without loss. A composition link or an inversion link loses one level of the
\emph{base} function, but none of the increment (Lemma~\ref{S7:lem:diff}(c), (c\('\))). Counting
backwards: \(\mathbf c^\bullet\in\X4\)
needs \(\bm X^\bullet\in\X7\). That needs \((\bm\Theta^{\pm1})^\bullet\in\X7\), with \(\bm\Theta^{\pm1}\in\X8\);
these in turn need \(\mathfrak h^\bullet\in\X7\), \((\nu\,\mathfrak u)^\bullet\in\X8\), \(\mathfrak u^\bullet\),
\(\chi^\bullet\in\X8\), and base functions in \(\X9\), \(\X8\). So everything follows from
\(Z_1-Z_2\in\X9\) and \(Z_i-Z_0\in\X{10}\).

By~\eqref{SE:eq:psiR}--\eqref{SE:eq:effectiveR}, \(\Eff\) is a smooth function of
\(\mathbf c\), \(\partial_1\mathbf c\), \(\partial_1^{-1}Q_0\Mass\) and the angular mean \(\av\Mass_{\bm\theta}\).
By~\eqref{S7:eq:embed}, \(\sup|\partial_sv|\le C\n v_3\). At level~\(3\), the
difference of \(\Eff\) is bounded by the lossless form of Lemma~\ref{S7:lem:smooth}, and \(\partial_1\),
\(\partial_1^{-1}Q_0\) each cost at most one level. So it needs only \(\mathbf c^\bullet\in\X4\), which gives
the second bound.
\end{proof}

We can now verify the hypotheses of Theorem~\ref{SE:thm:coercivity} near the approximate solutions.
The states in the following proposition have finite regularity. The constructions and identities
of Sections~\ref{sec:formulation} and~\ref{sec:secondvariation} involve at most three derivatives of
\(\bm X\), and by Proposition~\ref{S7:prop:chain} they remain valid, with the same proofs, for states
\(Z\) with \(Z-Z_0\in\X{10}\) and \(\n{Z-Z_0}_7\le\delta\); the coefficients \(\mathbf c\) then belong
to \(\mathbf c_0+\X5\subset C^3(\T^2\times I)\). For such states the minimiser in~\eqref{SE:eq:approxsquares} need not be smooth, and the minimum is taken over \(f\in L^2(I;H^1(\T^2))\).

\begin{proposition}[The neighbourhood \(\mathcal U_\varepsilon\)]\label{prop:Ueps}
Let \(b\in C^\infty(\T^2)\) be nonconstant with \(\Qw(b)<1\), let \(\iota\) and \(\vartheta\) be given
by~\eqref{eq:iotatheta}, and let \(Z^\sharp(\varepsilon)\) be a family of constrained states as
in~\eqref{eq:family}. There
are \(c_*>0\) and \(\varepsilon_2>0\) such that, for \(0<|\varepsilon|<\varepsilon_2\), every state \(Z\) in
\begin{equation}\label{eq:Ueps}
\mathcal U_\varepsilon=\mathcal U_\varepsilon[Z^\sharp]=\bigl\{Z^\sharp(\varepsilon)+\varepsilon^2w:\ w\in\X{10},\ w(\cdot,0)=0,\ \n w_{10}\le c_*\bigr\}
\end{equation}
has the following properties:
\begin{enumerate}[label=\textup{(\roman*)}]
\item \(Z\) is a constrained state as in Proposition~\ref{prop:straightening}, of the finite regularity just described, and \(\n{Z-Z_0}_{10}\le C|\varepsilon|\le\min\{\delta,1\}\), where \(\delta\) is as in Proposition~\ref{S7:prop:chain};
\item \(\n{\mathbf c[Z]-\mathbf c_0}_5\le C|\varepsilon|\);
\item the hypotheses of Theorem~\ref{SE:thm:coercivity} hold at \(Z\), with constants
\(c_\gamma,C_q,c_0\) that do not depend on \(\varepsilon\) or on \(Z\), and the coefficients \(\bm v\) and \(\mathfrak n\) of \(\Ns\)
are bounded in \(C^4(\T^2)\), uniformly in \(s\), by a constant \(C_{\rm v}\) that does not depend on \(\varepsilon\) or on \(Z\).
\end{enumerate}
In particular, the estimate~\eqref{S6:eq:Bform} holds at every
\(Z\in\mathcal U_\varepsilon\), with a constant \(c>0\) independent of \(\varepsilon\) and \(Z\).
If \(b\) ranges over a set \(\mathcal W\) and \(Z^\sharp=Z_b\) over a set of families as in
Lemma~\ref{lem:uniformwall}, then \(c_*\), \(\varepsilon_2\) and all these constants can be chosen independently
of \(b\in\mathcal W\).
\end{proposition}

\begin{proof}
(i) Since \(\n v_\sigma\le C\n v_{C^{5\sigma}}\), \eqref{eq:family} gives
\(\n{Z^\sharp-Z_0}_{10}\le C|\varepsilon|\), and hence \(\n{Z-Z_0}_{10}\le C|\varepsilon|+c_*\varepsilon^2\).
Moreover \(Z(\cdot,0)=-d\), since \(w\) vanishes at \(s=0\). By~\eqref{S7:eq:embed} and
Proposition~\ref{S7:prop:chain}, \(Z_s-1/U\) and \(\partial_{a_2}\chi\) are \(O(\varepsilon)\) in the
supremum norm, so \(Z_s>0\) and \(1+\partial_{a_2}\chi>0\) for small \(|\varepsilon|\).

(ii) This is Proposition~\ref{S7:prop:chain}(ii) with \(\sigma=5\), together with~(i).

(iii) By~\eqref{eq:shearcoefficients} the shear values are \(\gamma_1=\gamma_2=U\), \(\gamma_3=1/U\) and
\(q_1=0\). The coefficients \(\bm v\) and \(\mathfrak n\) of \(\Ns\) are smooth functions of \(\mathbf c\) and its first
angular derivatives. By~\eqref{S7:eq:embed}, \(\sup_s\n{f(s)}_{C^4(\T^2)}\le C\sup_s\n{f(s)}_{H^7}\le C\n f_3\).
So by~(ii) all these coefficients differ from their shear values by \(O(\varepsilon)\) in the relevant norms, and
the bounds~\eqref{eq:coefbounds} and those on \(\bm v\) and \(\mathfrak n\) hold for small \(|\varepsilon|\), with fixed
constants; also \(\gamma_3\ge1/(2\max U)\).

It remains to verify~\eqref{SE:eq:potentialcondition}, and for this we use
Lemma~\ref{lem:meanform}. Write
\[
\Eff[Z]-\varepsilon^2\Eff^{(2)}=\bigl(\Eff[Z]-\Eff[Z^\sharp]\bigr)+\bigl(\Eff[Z^\sharp]-\varepsilon^2\Eff^{(2)}\bigr).
\]
By Proposition~\ref{S6:prop:seed}, the second bracket is bounded by \(C|\varepsilon|^3s\). The first
bracket vanishes at \(s=0\), by~\eqref{eq:effwall}, because both states have the flat bottom wall. By
Proposition~\ref{S7:prop:R5}, which applies by~(i), its \(s\)-derivative is at most
\(C_{\rm Lip}\n{Z-Z^\sharp}_9\le C_{\rm Lip}c_*\varepsilon^2\), so the bracket is at most \(C_{\rm Lip}c_*\varepsilon^2s\) in
absolute value. With \(c_*=\varkappa_b/(2C_{\rm Lip})\) and \(|\varepsilon|\) small, \eqref{eq:closepotential} holds.

For the last statement, note that the constants obtained above depend on \(b\) and on the family only through the
quantities of Lemma~\ref{lem:uniformwall}, through bounds for \(\varepsilon^{-1}(Z^\sharp-Z_0)\) in
\(C^{50}(\T^2\times I)\), and through \(C_{\rm Lip}\). The potential \(\Eff_{\iota,\vartheta}\) is an affine function of
\(\iota\) and of \(1/\vartheta\), so \(C_{\rm Lip}\) can be taken independent of \(\iota\in(0,1]\) and
\(\vartheta\in[\frac12,1)\). The constant \(c\) of Theorem~\ref{SE:thm:coercivity} depends on \(\iota\) and \(c_0\),
which are bounded from below on \(\mathcal W\).
\end{proof}

\noindent The states of \(\mathcal U_\varepsilon\) are not required to have a prescribed top trace. For the
wall problem we take \(Z^\sharp=\Zapp^{[2]}\), the approximate solution of
Proposition~\ref{S6:prop:formal}, and use the states of \(\mathcal U_\varepsilon\) with top trace
\(\varepsilon b\), that is, with \(w\in\E{10}\). For the water waves, \(Z^\sharp\) is the approximate wave of
Proposition~\ref{it:prop:formal} and the top trace is free.

\subsection{The water wave map}\label{sec:wavescale}

For the water waves the unknowns are a state \(Z\) and the parameters \(\mu=(\mathfrak g,\mathfrak s)\), and the
equations are \(\mathfrak F(Z,\mu)=(\Fop(Z),\Ber(Z;\mu))=0\), as in Section~\ref{sec:formalwaves}; the second
component is the Bernoulli condition on the top surface. We work with functions which are even in the angles, and
with the normalisation~\eqref{it:eq:LS}, which fixes the components of the surface along \(\mathsf c_1\) and
\(\mathsf c_2\); as in Section~\ref{sec:formalwaves}, \(\Pi_0\) is the \(L^2(\T^2)\)-orthogonal projection onto
\(W_0=\operatorname{span}\{\mathsf c_1,\mathsf c_2\}\). The scales and estimates of this section are used in Sections~\ref{sec:wavelinear}
and~\ref{sec:waves}.

For integers \(\sigma\ge1\) let
\begin{gather*}
\Ys\sigma=\bigl\{(w,\varpi):\ w\in\X\sigma\text{ even},\ w(\cdot,0)=0,\ \Pi_0w(\cdot,s_*)=0,\ \varpi\in\R^2\bigr\},\\
\n{(w,\varpi)}_\sigma=\n w_\sigma+|\varpi| ,
\end{gather*}
and let \(\Rs\sigma\) be the space of pairs \((f,h)\) of even functions with
\[
\n{(f,h)}_\sigma=\n f_\sigma+\n h_{H^{5\sigma-4}(\T^2)}<\infty .
\]
The first scale contains the increments of the unknowns \((Z,\mu)\), and the second one the residuals. The condition
on the top trace of \(w\) preserves the normalisation~\eqref{it:eq:LS}.

\begin{lemma}[Smoothing and traces]\label{it:lem:smoothing}\leavevmode
\begin{enumerate}[label=\textup{(\roman*)}]
\item With \(S_{\mathsf N}\) and \(\chi_0\) as in Lemmas~\ref{S1b:lem:smooth} and~\ref{S1b:lem:trace}, the operators
\[
\widetilde S^{\rm w}_{\mathsf N}(w,\varpi)=\Bigl(S_{\mathsf N}w-(S_{\mathsf N}w)(\cdot,0)\,\chi_0(\mathsf Ns)
-\Pi_0\bigl[(S_{\mathsf N}w)(\cdot,s_*)\bigr]\,\chi_0(\mathsf N(s_*-s)),\ \varpi\Bigr)
\]
map \(\Ys1\) into \(\Ys\infty\) and satisfy~\textup{(S)} on \(\Ys\sigma\), for all integers \(\sigma\ge1\) and \(t\ge0\). The norms of
\(\Rs\sigma\) are log-convex.
\item For \(v\in\X{\sigma+2}\), \(\n{v(\cdot,s_*)}_{H^{5\sigma-2}}\le C\n v_{\sigma+1}\) and
\(\n{\partial_sv(\cdot,s_*)}_{H^{5\sigma-4}}\le C\n v_{\sigma+2}\).
\end{enumerate}
\end{lemma}

\begin{proof}
(i) This is similar to the proof of Lemma~\ref{S1b:lem:trace}. Since \(\Pi_0\bigl[w(\cdot,s_*)\bigr]=0\), we have
\(\Pi_0\bigl[(S_{\mathsf N}w)(\cdot,s_*)\bigr]=-\Pi_0\bigl[((1-S_{\mathsf N})w)(\cdot,s_*)\bigr]\), and the bound~\eqref{S1b:eq:trace}
holds for it, because \(\Pi_0\) is bounded on every Sobolev space. The property~\textup{(S)} then follows in the same way as in the proof of Lemma~\ref{S1b:lem:trace}. The Fourier cut-off, the mollification in
\(s\) and the multiplication by \(\chi_0\) preserve the parity in the angles.  The log-convexity follows from
Lemma~\ref{S1b:lem:interp} and the corresponding property of Sobolev norms on \(\T^2\). (ii) follows
from~\eqref{S7:eq:embed}, since \(\lceil(5\sigma-2)/5\rceil=\lceil(5\sigma-4)/5\rceil=\sigma\).
\end{proof}

\begin{proposition}[Direct estimates]\label{it:prop:direct}
Let \(\sigma\ge5\). The map \((Z,\mu)\mapsto\mathfrak F(Z,\mu)\) is smooth from
\(\{Z:\ Z-Z_0\in\X{\sigma+2},\ Z\text{ even},\ Z(\cdot,0)=-d,\ \n{Z-Z_0}_7<\delta\}\times\{|\mu-\mu_0|<1\}\) to \(\Rs\sigma\). 
For \(\varrho,\varrho_1,\varrho_2\in\X{\sigma+2}\) which are even and vanish at \(s=0\), and for
\(\nu,\nu_1,\nu_2\in\R^2\),
\begin{align*}
\n{D\mathfrak F\,(\varrho,\nu)}_\sigma&\le C\bigl(\n{(\varrho,\nu)}_{\sigma+2}+\n{Z-Z_0}_{\sigma+2}\n{(\varrho,\nu)}_7\bigr),\\
\n{D^2\mathfrak F[(\varrho_1,\nu_1),(\varrho_2,\nu_2)]}_\sigma&\le C\bigl(\n{(\varrho_1,\nu_1)}_{\sigma+2}\n{(\varrho_2,\nu_2)}_7
+\n{(\varrho_1,\nu_1)}_7\n{(\varrho_2,\nu_2)}_{\sigma+2}\\
&\qquad\quad+\n{Z-Z_0}_{\sigma+2}\n{(\varrho_1,\nu_1)}_7\n{(\varrho_2,\nu_2)}_7\bigr),
\end{align*}
where \(\n{(\varrho,\nu)}_\sigma=\n\varrho_\sigma+|\nu|\). The parameters enter the derivative through
\begin{equation}\label{it:eq:Gammabound}
D\mathfrak F\,(0,\nu)=\bigl(0,\nu\cdot\Gamma_Z\bigr),\qquad\n{\nu\cdot\Gamma_Z}_{H^{5\sigma-4}(\T^2)}\le C|\nu|\n{Z-Z_0}_{\sigma+2},
\end{equation}
with \(\Gamma_Z=(\eta_Z,-\curv(\eta_Z))\).
\end{proposition}

\begin{proof}
For the component \(\Fop\) this is Proposition~\ref{S7:prop:R4}. On the top surface,
\[
\Ber(Z;\mu)=\mathfrak e(\cdot,s_*)+\mathfrak g\,\eta_Z-\mathfrak s\curv(\eta_Z)-H(s_*),
\]
where the kinetic term \(\mathfrak e\) of~\eqref{SE:eq:graphvelocity} is a smooth function of \((Z_s,\grad_{\bm a}Z,\grad_{\bm a}\chi)\), and \(\chi(\cdot,s_*)\) solves the equation~\eqref{eq:leaf} on the top surface,
whose coefficients are smooth functions of \(Z_s(\cdot,s_*)\) and \(\grad_{\bm a}Z(\cdot,s_*)\). The function \(Z_0'\) does not depend on \(\bm a\), and by Lemma~\ref{it:lem:smoothing}(ii) the
traces of \(\partial_s(Z-Z_0)\) and of \(\grad_{\bm a}Z\) lie in \(H^{5\sigma-4}(\T^2)\), with norms at most \(C\n{Z-Z_0}_{\sigma+2}\), and \(\eta_Z-Z_0(s_*)\) lies in
\(H^{5\sigma-2}(\T^2)\). 
The tame estimates~\textup{(I1)} for products and compositions in \(H^t(\T^2)\), \(t\ge2\), and the tame
elliptic estimate~\textup{(I2)} for the equation on the top surface give the bounds for
\(\mathfrak e(\cdot,s_*)\), for \(\curv\) and for their derivatives in \(H^{5\sigma-4}(\T^2)\). In each term
of these bounds one factor is measured in \(H^{5\sigma-4}(\T^2)\), or in \(H^{5\sigma-2}(\T^2)\)
for the curvature, 
and all the others in \(H^3(\T^2)\); the constants depend on the norms in \(H^3(\T^2)\) of the
traces of \(\partial_s(Z-Z_0)\) and \(\grad_{\bm a}Z\). By
Lemma~\ref{it:lem:smoothing}(ii) with \(\sigma=5\), these traces, and the corresponding traces of
\(\varrho\), \(\varrho_1\) and \(\varrho_2\), are bounded in \(H^{21}(\T^2)\subset H^4(\T^2)\) by \(C\n{Z-Z_0}_7\),
\(C\n\varrho_7\), \(C\n{\varrho_1}_7\) and \(C\n{\varrho_2}_7\). This gives the factors with the index \(7\) in the two
estimates. The parameters enter linearly, multiplied by \(\eta_Z\) and \(\curv(\eta_Z)\). Since \(Z_0(s_*)=0\), the function
\(\eta_Z\) is the top trace of \(Z-Z_0\), and \(\curv(0)=0\); this gives~\eqref{it:eq:Gammabound}.
\end{proof}

\section{The linearised operator}\label{sec:linear}

In this section we invert the linearised operator \(D\Fop(Z)\) at the states of the
neighbourhood \(\mathcal U_\varepsilon\) of Proposition~\ref{prop:Ueps}, with tame estimates in the
scale \(\X\sigma\); the result is Theorem~\ref{S4:thm:Hlin}. Throughout, \(Z\) is a constrained state as in
Proposition~\ref{prop:straightening}. Let \(S_Z\) be the symmetric operator, defined on the smooth functions on
\(\T^2\times I\) which vanish at \(s=0,s_*\), whose quadratic form is \(\qf_Z\) of~\eqref{SE:eq:approxsquares}:
\(\la g,S_Zg\ra=\qf_Z[g]\). This is a quadratic form in \(g\), since the minimiser in~\eqref{SE:eq:approxsquares}
depends linearly on \(g\), and \(S_Z\) is computed explicitly in Section~\ref{S3a:sec:three}. By
Proposition~\ref{SE:prop:approxsquares}, \(D\Fop(Z)\) is congruent to \(S_Z\).

\begin{lemma}[Congruence]\label{S4:lem:congruence}
Let \(\bm\Theta\) be the straightening map of \(Z\). Then \(D\Fop(Z)=\Cz^*S_Z\Cz\), where \(\Cz\) is the
operator~\eqref{eq:goodunknown} and
\[
(\Cz\zeta)(\bm\theta,s)=-\frac{\zeta}{Z_s}\bigl(\bm\Theta^{-1}(\bm\theta,s),s\bigr),\qquad
(\Cz^*h)(\bm a,s)=-\nu(s)\,h(\bm\Theta(\bm a,s),s);
\]
here \(\Cz^*\) is the adjoint from \(L^2(\dd\bm\theta\dd s)\) to \(L^2(\dd \bm a\dd s)\). Both maps and
their inverses preserve the Dirichlet traces. On \(\{\n{Z-Z_0}_7\le\delta\}\),
\[
\n{\mathcal C_Z^{\pm1}v}_\sigma+\n{(\mathcal C_Z^{*})^{\pm1}v}_\sigma\le C_\sigma\bigl(\n v_\sigma
+\n{Z-Z_0}_{\sigma+2}\n v_5\bigr),
\]
and for \(\sigma\le5\) the left-hand side is at most \(C\n v_\sigma\), with \(C\) depending on
\(\n{Z-Z_0}_{10}\).
\end{lemma}

\begin{proof}
By~\eqref{eq:gradient}, \(\Fop\) is the gradient of \(\Ared\), so
\(D\Fop(Z)\) is symmetric, and by Proposition~\ref{SE:prop:approxsquares} its
quadratic form is \(\zeta\mapsto\qf_Z[\Cz\zeta]\). Polarisation gives the operator identity. For the
adjoint, change variables with \(\det D_{\bm a}\bm\Theta=\nu Z_s\) (Proposition~\ref{prop:straightening}):
\(\int(\Cz\zeta)h\dd\bm\theta=-\int\zeta\,\nu\,h\circ\bm\Theta\dd \bm a\). The tame bounds follow from
Proposition~\ref{S7:prop:chain}, Lemma~\ref{S7:lem:prod} and Lemma~\ref{S7:lem:diff}, and the
bounds for \(\sigma\le5\) from Lemma~\ref{S7:lem:diff}(d). Since \(\bm\Theta\) acts on the angles
only, the traces at \(s=0,s_*\) are preserved.
\end{proof}

\noindent It therefore suffices to invert \(S_Z\), with tame estimates. The
coercivity estimate~\eqref{S6:eq:Bform} of Theorem~\ref{SE:thm:coercivity} controls \(S_Z^{-1}\) only in weak norms, with
a loss of angular derivatives, but with constants which do not depend on \(\varepsilon\), and the same is true of the
inverse which we construct. The proof has four steps. We first write \(\qf_Z\) in a form in which the angular derivatives of \(g\) enter only
through three quantities that commute with angular Fourier multipliers
(Section~\ref{S3a:sec:three}). Angular regularity is then obtained from energy estimates with a Fourier multiplier which is adapted to
the small divisors; the commutators are measured in norms adapted to the decay of the Fourier matrix away from the
diagonal and are absorbed by interpolation
(Sections~\ref{S3a:sec:decay}--\ref{sec:angular}). Normal derivatives are recovered from the
equation (Section~\ref{sec:recovery}), and existence follows from a Galerkin approximation
(Section~\ref{sec:existence}).

\subsection{The form in three components}\label{S3a:sec:three}

We work in the straight coordinates \((\bm\theta,s)\) of Section~\ref{SE:sec:straightening}, with the
adapted angular derivatives \(\partial_1=\partial_{\theta_1}\) and
\(\partial_2=\partial_{\theta_2}\), and put
\(\Lambda=(1-\Delta_{\bm\theta})^{1/2}\). The Diophantine bound~\eqref{SE:eq:dio} is used throughout;
constants need not be uniform as \(\gamma_D\downarrow0\). Let \(|\nabla_{\bm\theta}|=(-\Delta_{\bm\theta})^{1/2}\). The multiplier \(B\) of~\eqref{eq:calB} is
\[
B=P_0+|\nabla_{\bm\theta}|^{-1}\partial_1Q_0,
\]
where \(|\nabla_{\bm\theta}|^{-1}\) is zero on constants, and \(P_0\) and \(Q_0=1-P_0\) are the angular mean and
its complement, as in Section~\ref{SE:sec:straightening}.
On the Fourier mode \(\bm l=(l_1,l_2)\ne\bm 0\) the symbols of \(\partial_1\), \(\partial_2\),
\(|\nabla_{\bm\theta}|\) and \(B\) are \(il_1\), \(il_2\), \(|\bm l|\) and \(il_1/|\bm l|\); and \(B(\bm 0)=1\). All these multipliers commute
with \(\Lambda\) and \(\partial_s\), and
\begin{equation}\label{RP:eq:B}
|\nabla_{\bm\theta}|B=\partial_1,\qquad \n{B^{-1}v}_{H^{-\ell_D}_{\bm\theta}}\le C\n v_{L^2_{\bm\theta}},\qquad
\sup_{\bm l}\langle \bm l\rangle^{-\ell_D}|B^{-1}(\bm l)|\le C\gamma_D^{-1},
\end{equation}
because \(|\bm l|/|l_1|\le C\gamma_D^{-1}\langle \bm l\rangle^{\ell_D}\) by~\eqref{SE:eq:dio}, with
\(\ell_D=\tau_D+1\le\frac52\). For the square lattice with the flow in the direction \((1,-\sqrt2)\), for instance, the loss \(\ell_D=2\) cannot be
improved, since \(|l_1|\asymp\langle \bm l\rangle^{-1}\) along the wave vectors \(\bm l\) whose coordinates \((m,n)\in\Z^2\) along the periods satisfy \(m^2-2n^2=\pm1\) and
\(mn>0\). The
multiplier \(B\) is neither positive nor self-adjoint on nonzero modes. This does not matter:
all factorisations below use \(B^*\), and all estimates use \(\n{Bv}\).

\emph{The minimisation in \(f\).} Let \(\bm e_2\) and \(\bm w=\bm e_2g_s+\fr_1\partial_1g+\fr_2 g\) be as
in~\eqref{eq:Vvector}, with \(M\), \(\fr_1\) and \(\fr_2\) as in~\eqref{eq:tuple}, and let
\(\nabla_{\bm\theta}\cdot(v_1,v_2)=\partial_1v_1+\partial_2v_2\) be the angular divergence. By~\eqref{eq:qvector}, \(\qf_Z[g]\) is the minimum over
\(f\) of \(\int\{\bm V^*M\bm V+\gamma_3|\partial_1g|^2+\Mass|g|^2\}\), with \(\bm V=\nabla_{\bm\theta}f+\bm w\). No \(s\)-derivative of \(f\) occurs, so the
minimisation can be done at each fixed \(s\). The matrix \(M\) is positive definite, since \(\gamma_1,\gamma_2>0\), so
\(-\nabla_{\bm\theta}\cdot M\nabla_{\bm\theta}\) is an elliptic operator of the second order on \(\T^2\) which maps the functions of mean zero bijectively onto
themselves. Let
\[
G=(-\nabla_{\bm\theta}\cdot M\nabla_{\bm\theta}|_{\operatorname{ran}Q_0})^{-1}Q_0 ,
\]
so that \(G\) is self-adjoint, \(-\nabla_{\bm\theta}\cdot M\nabla_{\bm\theta}G=Q_0\) and \(-G\nabla_{\bm\theta}\cdot M\nabla_{\bm\theta}=Q_0\); moreover \(Q_0(\nabla_{\bm\theta}\cdot\bm b)=\nabla_{\bm\theta}\cdot\bm b\) for every vector field \(\bm b\), since a divergence has mean zero.
The functional \(f\mapsto\int \bm V^*M\bm V\) is convex, and its Euler--Lagrange equation \(\nabla_{\bm\theta}\cdot\bigl(M(\nabla_{\bm\theta}f+\bm w)\bigr)=0\) has the solution
\[
f=G\,\nabla_{\bm\theta}\cdot(M\bm w) ,
\]
which is therefore the minimiser, unique up to the addition of a function of \(s\). For this \(f\),
\(\la \nabla_{\bm\theta}f,M\nabla_{\bm\theta}f\ra=\la G\,\nabla_{\bm\theta}\cdot(M\bm w),Q_0\nabla_{\bm\theta}\cdot(M\bm w)\ra=-\la \bm w,M\nabla_{\bm\theta}G\,\nabla_{\bm\theta}\cdot(M\bm w)\ra=-\la \nabla_{\bm\theta}f,M\bm w\ra\), and so
\begin{equation}\label{S3a:eq:min}
\qf_Z[g]=\la \bm w,\Pi_M\bm w\ra+\la \partial_1g,\gamma_3\partial_1g\ra+\la g,\Mass g\ra,\qquad \Pi_M=M+M\nabla_{\bm\theta}G\,\nabla_{\bm\theta}\cdot M ,
\end{equation}
where \(\la\cdot,\cdot\ra\) is the inner product of \(L^2(\T^2\times I)\). This is the form~\eqref{SE:eq:approxsquares}
without the minimum. The minimising \(\bm V\) is \(\tilde\Pi \bm w\), with \(\tilde\Pi=1+\nabla_{\bm\theta}G\,\nabla_{\bm\theta}\cdot M\), and
\(\Pi_M=\tilde\Pi^*M\tilde\Pi\); see Lemma~\ref{S7:lem:identities}.

\emph{The three components.} Let \(\Uu\) be the multiplier with \(\Uu(\bm l)=i\mathsf R\bm l/|\bm l|\) for \(\bm l\ne\bm 0\) and
\(\Uu(\bm 0)=\bm e_2\). Then \(\bm e_2=\Uu B-\nabla_{\bm\theta}|\nabla_{\bm\theta}|^{-2}\partial_2Q_0\), as one checks on each Fourier mode. Since \(-G\nabla_{\bm\theta}\cdot M\nabla_{\bm\theta}=Q_0\) and
\(\nabla_{\bm\theta}Q_0=\nabla_{\bm\theta}\), we have \(\Pi_M\nabla_{\bm\theta}=0\), and we
obtain from~\eqref{S3a:eq:min} the identity
\begin{equation}\label{S3a:eq:three}
\begin{gathered}
\qf_Z[g]=\langle\Phi g,\Op\,\Phi g\rangle,\qquad
\Phi g=(Bg_s,\ \partial_1g,\ g),\\
\Op=\mathcal W^*\Pi_M\mathcal W+\operatorname{diag}(0,\gamma_3,\Mass),\qquad
\mathcal W=(\Uu,\fr_1,\fr_2).
\end{gathered}
\end{equation}
All three components of \(\Phi\) commute with every angular Fourier multiplier \(A\) which does not depend on \(s\), so
that \([A,[A,S_Z]]=\Phi^*[A,[A,\Op]]\Phi\). The entries of
\(\Op\) are angular operators of order zero:
\(\Uu^*\Pi_M\Uu\), \(\Uu^*\Pi_M\fr_1\), \(\Uu^*\Pi_M\fr_2\), \(\fr_1^{T}\Pi_M\fr_1+\gamma_3\),
\(\fr_1^{T}\Pi_M\fr_2\), \(\fr_2^{T}\Pi_M\fr_2+\Mass\). As in~\eqref{eq:tuple} we write
\(\mathbf c=(M,\fr_1,\fr_2,\gamma_3,\Mass)\) for the coefficient functions, and \(\bar{\mathbf c}\) for their
angular means.

\subsection{Decay norms}\label{S3a:sec:decay}

For an angular operator \(P\) with Fourier matrix \(P_{\bm k,\bm l}\) and \(N\ge0\), put
\[
a_{\bm q}(P)=\sup_{\bm l\in\Perd}|P_{\bm l+\bm q,\bm l}|,\qquad
\nrm{P}{N}=\sum_{\bm q\in\Perd}\langle \bm q\rangle^Na_{\bm q}(P),\qquad
\nrm{P}{N}^\circ=\sum_{\bm q\ne\bm 0}\langle \bm q\rangle^Na_{\bm q}(P).
\]
The seminorm \(\nrm{P}{N}^\circ\) omits the diagonal. For matrices of operators take
the sum over entries. Most operators below depend on \(s\in I\); for such a family, \(\nrm{P}{N}\) and
\(\nrm{P}{N}^\circ\) denote the suprema over \(s\) of these norms at fixed \(s\). Put \(c_N=\max\{1,2^{N-1}\}\).

\begin{lemma}\label{S3a:lem:basic}\leavevmode
\begin{enumerate}[label=(\alph*)]
\item A multiplier \(m\) has \(\nrm{m}{N}=\sup_{\bm l}|m(\bm l)|\) for every \(N\), and \(\nrm{m}{N}^\circ=0\).
\item Multiplication by \(f\in H^{N+1+\delta}(\T^2)\), \(\delta>0\), has
\(\nrm{f}{N}\le C_\delta\|f\|_{H^{N+1+\delta}}\) and
\(\nrm{f}{N}^\circ\le C_\delta\|f-\bar f\|_{H^{N+1+\delta}}\), where \(\bar f\) is the mean of \(f\).
\item \(\nrm{PQ}{N}\le c_N\bigl(\nrm{P}{N}\nrm{Q}{0}+\nrm{P}{0}\nrm{Q}{N}\bigr)\). If \(Q\) is a multiplier,
\(\nrm{PQ}{N}\le\nrm{P}{N}\nrm{Q}{0}\); if \(P\) is, \(\nrm{PQ}{N}\le\nrm{P}{0}\nrm{Q}{N}\).
\item For \(t\ge0\),
\(\|Pu\|_{H^t}\le c_t\bigl(\nrm{P}{0}\|u\|_{H^{t}}+\nrm{P}{t}\|u\|_{L^2}\bigr)\);
moreover \(\|P\|_{L^2\to L^2}\le\nrm{P}{0}\).
\item \(\nrm{P^*}{N}=\nrm{P}{N}\).
\end{enumerate}
\end{lemma}

\begin{proof}
(a) is immediate. (b): \(a_{\bm q}=|\hat f_{\bm q}|\) and Cauchy--Schwarz with \(\sum_{\bm q}\langle \bm q\rangle^{-2-2\delta}<\infty\).
(c): \((PQ)_{\bm l+\bm q,\bm l}=\sum_{\bm r}P_{\bm l+\bm q,\bm l+\bm r}Q_{\bm l+\bm r,\bm l}\), so that
\[
a_{\bm q}(PQ)\le\sum_{\bm r}a_{\bm q-\bm r}(P)\,a_{\bm r}(Q).
\]
Multiply by \(\langle \bm q\rangle^N\le c_N(\langle \bm q-\bm r\rangle^N+\langle \bm r\rangle^N)\) and sum. The
multiplier cases have no sum over \(\bm r\). (d): split
\(\langle \bm k\rangle^t\le c_t(\langle \bm k-\bm l\rangle^t+\langle \bm l\rangle^t)\) and apply Young's
inequality \(\ell^1*\ell^2\to\ell^2\). (e): \((P^*)_{\bm l+\bm q,\bm l}=\overline{P_{\bm l,\bm l+\bm q}}\), so that \(a_{\bm q}(P^*)=a_{-\bm q}(P)\).
\end{proof}

\begin{lemma}[Powers and Neumann series]\label{S3a:lem:neumann}
We have \(a_{\bm q}(P^n)\le\sum_{\bm p_1+\dots+\bm p_n=\bm q}\prod_ia_{\bm p_i}(P)\), hence, with
\(N_1=\max\{N,1\}\),
\[
\nrm{P^n}{N}\le n^{N_1}\,\nrm{P}{N}\,\nrm{P}{0}^{\,n-1}.
\]
If \(\xi=\nrm{P}{0}<1\), then \(1+P\) is invertible on \(L^2\) and
\(\nrm{(1+P)^{-1}-1}{N}\le C_N(1-\xi)^{-N_1-1}\nrm{P}{N}\).
\end{lemma}

\begin{proof}
Use \(\langle \bm p_1+\dots+\bm p_n\rangle\le\sum_i\langle \bm p_i\rangle\) and
\((\sum_{i=1}^nx_i)^N\le n^{N_1-1}\sum_ix_i^N\); then sum the series
\(\sum_{n\ge1}(-P)^n\), which converges in operator norm by
Lemma~\ref{S3a:lem:basic}(d), since \(\xi<1\), and absolutely in \(\nrm{\cdot}{N}\) if \(\nrm PN<\infty\); otherwise there is nothing to prove.
\end{proof}

\noindent The factor \(n^{N_1}\), polynomial in \(n\), is what keeps the smallness condition
independent of \(N\).

\subsection{The leafwise inverse}\label{S3a:sec:leafwise}

Recall that \(i\bm l\) is the symbol of \(\nabla_{\bm\theta}\). Split
\(M=\bar M+M^\circ\), with \(\bar M\) the angular mean, let \(\lambda_*=\lambda_*(s)>0\) be the smallest eigenvalue of \(\bar M\),
and put \(\Delta_{\bar M}=-\nabla_{\bm\theta}\cdot\bar M\nabla_{\bm\theta}\), \(G_{\rm f}=\Delta_{\bar M}^{-1}Q_0\) and
\[
K\bm b=-\nabla_{\bm\theta}G(\nabla_{\bm\theta}\cdot\bm b),\qquad K_{\rm f}\bm b=-\nabla_{\bm\theta}G_{\rm f}(\nabla_{\bm\theta}\cdot\bm b),\qquad P_K=K_{\rm f}M^\circ ,
\]
for vector fields \(\bm b\) on \(\T^2\). The frozen operator \(K_{\rm f}\) is the multiplier with the symbol \(\bm l\otimes\bm l/(\bm l^T\bar M\bm l)\) for \(\bm l\ne\bm 0\), which
vanishes at \(\bm l=\bm 0\). It has order zero, and \(\nrm{K_{\rm f}}{0}\le C\lambda_*^{-1}\). We estimate \(K\) directly, as an
operator of order zero.

\begin{lemma}[Lower bound for \(\lambda_*\)]\label{S3a:lem:lambda}
Let \(M_0\) be the matrix \(M\) at the shear flow, and let
\(\underline\lambda=\frac12\min_{s\in I}\lambda_{\min}(M_0(s))\). Then \(\underline\lambda>0\), and
\(\lambda_*(s)\ge\underline\lambda\) for every \(s\in I\) whenever \(|M-M_0|\le\underline\lambda\) on \(\T^2\times I\).
There is \(\delta>0\) such that this condition holds at every state \(Z\) with \(\n{Z-Z_0}_7\le\delta\).
\end{lemma}

\begin{proof}
At the shear flow, \(\gamma_1\) and \(\gamma_2\) are positive smooth functions of \(s\in I\), and \(\det M_0=\gamma_1\gamma_2\). So
\(M_0(s)\) is positive definite, and its smallest eigenvalue is a positive continuous function on \(I\). Since \(M_0\)
does not depend on the angles, \(\bar M-M_0\) is the angular mean of \(M-M_0\), so that \(|\bar M-M_0|\le\underline\lambda\), and
\(\lambda_*\ge\lambda_{\min}(M_0)-\underline\lambda\ge\underline\lambda\) by Weyl's inequality. For the last statement, let
\(\n{Z-Z_0}_7\le\delta\le1\). The matrix \(M\) is a smooth function of the first derivatives of \(\bm X\),
so~\eqref{S7:eq:embed}, Lemma~\ref{S7:lem:smooth} and Proposition~\ref{S7:prop:chain}(i), whose constants depend on
\(\n{Z-Z_0}_7\) only, give
\begin{equation}\label{S3a:eq:Mclose}
\sup_s\n{M-M_0}_{H^5(\T^2)}\le C\n{M-M_0}_2\le C\n{\bm X-\bm X_0}_3\le C\n{Z-Z_0}_5\le C\delta .
\end{equation}
Since \(H^5(\T^2)\subset L^\infty(\T^2)\), the condition holds for small \(\delta\).
\end{proof}

\noindent In Propositions~\ref{S3a:prop:G}--\ref{S3a:prop:T} below, the constants depend on \(\lambda_*\) only through
powers of \(\lambda_*^{-1}\), which are written out in Propositions~\ref{S3a:prop:G} and~\ref{S3a:prop:T}. These propositions are understood at each fixed \(s\); they give the corresponding bounds
for the suprema over \(s\), with the infimum of \(\lambda_*\) in place of \(\lambda_*\). From
Proposition~\ref{S7:prop:coef} on, we assume \(\lambda_*\ge\underline\lambda\), and constants may depend on
\(\underline\lambda\).

\begin{proposition}[Leafwise inverse]\label{S3a:prop:G}
We have \(\nrm{P_K}{N}\le C\lambda_*^{-1}\nrm{M^\circ}{N}\le C\lambda_*^{-1}\|M^\circ\|_{H^{N+1+\delta}}\). If
\(\nrm{P_K}{0}\le\tfrac12\), then \(K=(1+P_K)^{-1}K_{\rm f}\) and
\[
\nrm{K-K_{\rm f}}{N}\le C_N\lambda_*^{-2}\|M^\circ\|_{H^{N+1+\delta}}.
\]
The constants are allowed to depend on \(\delta>0\). Bounds for \(s\)-derivatives are proved in Section~\ref{S7:sec:coef}.
\end{proposition}

\begin{proof}
The first bound is Lemma~\ref{S3a:lem:basic}(b),(c). Since \(-\nabla_{\bm\theta}\cdot M\nabla_{\bm\theta}G=Q_0\), we have
\(\Delta_{\bar M}G=Q_0+\nabla_{\bm\theta}\cdot M^\circ \nabla_{\bm\theta}G\), hence \(G=G_{\rm f}+G_{\rm f}\nabla_{\bm\theta}\cdot M^\circ \nabla_{\bm\theta}G\) and \(K=K_{\rm f}-P_KK\). Then
\(K-K_{\rm f}=((1+P_K)^{-1}-1)K_{\rm f}\), and Lemmas~\ref{S3a:lem:basic}(c), \ref{S3a:lem:neumann} apply, with
right multiplication by the multiplier \(K_{\rm f}\).
\end{proof}

\begin{proposition}[\(\Pi_M\) and the coefficient operator]\label{S3a:prop:O}
Assume \(\nrm{P_K}{0}\le\frac12\) and \(\|\mathbf c\|_{H^{4}}\le C_{\mathbf c}\) uniformly in \(s\). Then, with
constants depending on \(N\) and \(C_{\mathbf c}\), and polynomially on \(\lambda_*^{-1}\),
\begin{align*}
\nrm{\Pi_M}{N}&\le C_N\bigl(1+\|M\|_{H^{N+4}}\bigr),\\
\nrm{\Pi_M-\Pi_{\bar M}}{N}&\le C_N\bigl(\|M^\circ\|_{H^{N+4}}
+\|M^\circ\|_{H^4}\|M\|_{H^{N+4}}\bigr),\\
\nrm{\Op}{N}&\le C_N\bigl(1+\|\mathbf c\|_{H^{N+4}}\bigr),\\
\nrm{\Op}{N}^\circ\le\nrm{\Op-\bar\Op}{N}&\le C_N\bigl(\|\mathbf c-\bar{\mathbf c}\|_{H^{N+4}}
+\|\mathbf c-\bar{\mathbf c}\|_{H^4}\|\mathbf c\|_{H^{N+4}}\bigr),
\end{align*}
where \(\Pi_{\bar M}=\bar M-\bar MK_{\rm f}\bar M\) and \(\bar\Op\) (\(\mathbf c\) replaced by \(\bar{\mathbf c}\)) are multipliers.
\end{proposition}

\begin{proof}
Recall that \(\Pi_M=M-MKM\). By Lemma~\ref{S3a:lem:basic}(b),(c) and Proposition~\ref{S3a:prop:G},
\(\nrm{MKM}{N}\) is bounded by \(\nrm M{N}\) and \(\nrm{K}{N}\) times low norms, hence by
\(C(1+\|M\|_{H^{N+2}})\), which is more than is claimed. For the differences,
expand \(M=\bar M+M^\circ\) and \(K=K_{\rm f}+(K-K_{\rm f})\): every term of
\(\Pi_M-\Pi_{\bar M}\) contains \(M^\circ\) or \(K-K_{\rm f}\), and
Proposition~\ref{S3a:prop:G} bounds the latter linearly in \(M^\circ\). Left and right
multiplication by the multiplier \(\Uu\) costs nothing; multiplication by \(\fr_1\),
\(\fr_2\), \(\gamma_3\), \(\Mass\) is order zero and tame.
\end{proof}

\begin{proposition}[The coefficient of the normal derivative]\label{S3a:prop:T}
For \(T=\Uu^*\Pi_M\Uu=\Op_{11}\), the frozen part \(\bar T=\Uu^*\Pi_{\bar M}\Uu\) is the multiplier
\[
\bar T(\bm l)=\frac{\det\bar M\,|\bm l|^2}{\bm l^{T}\bar M\bm l}\ \ (\bm l\ne\bm 0),\qquad
\bar T(\bm 0)=\bar M_{22},
\qquad\text{so that}\qquad \bar T\ge\lambda_* .
\]
If \(\nrm{T-\bar T}{0}\le\lambda_*/2\), then \(T^{-1}=(1+\bar T^{-1}(T-\bar T))^{-1}\bar T^{-1}\)
and \(\nrm{T^{-1}}{N}\le C_N\lambda_*^{-1}\bigl(1+\lambda_*^{-1}\nrm{T-\bar T}{N}\bigr)\).
\end{proposition}

\begin{proof}
For a constant positive definite matrix \(M\), the symbol of \(\Pi_M\) at \(\bm\xi\ne\bm 0\) is
\(\Pi=M-M\bm\xi\bm\xi^{T}M/(\bm\xi^{T}M\bm\xi)\), and for real \(\bm u\perp\bm\xi\),
\[
\bm u^{T}\Pi\bm u=\frac{(\bm u^{T}M\bm u)(\bm\xi^{T}M\bm\xi)-(\bm u^{T}M\bm\xi)^2}{\bm\xi^{T}M\bm\xi}
=\frac{\det M\,|\bm u|^2|\bm\xi|^2}{\bm\xi^{T}M\bm\xi},
\]
and \(\Uu(\bm l)\) is the unit vector \(i\mathsf R\bm l/|\bm l|\).
Since \(\det\bar M=\lambda_*\lambda_{\max}(\bar M)\) and \(\bm\xi^{T}\bar M\bm\xi\le\lambda_{\max}(\bar M)|\bm\xi|^2\), we have
\(\bar T(\bm l)\ge\lambda_*\) for \(\bm l\ne\bm 0\), and \(\bar T(\bm 0)=\bm e_2^{T}\bar M\bm e_2\ge\lambda_*\). Hence
\(\nrm{\bar T^{-1}}{0}\le\lambda_*^{-1}\) and \(\nrm{\bar T^{-1}(T-\bar T)}{N}\le\lambda_*^{-1}\nrm{T-\bar T}{N}\), by
Lemma~\ref{S3a:lem:basic}(a),(c). The rest is Lemma~\ref{S3a:lem:neumann}.
\end{proof}

\noindent Proposition~\ref{S3a:prop:T} supplies the bound on \(T^{-1}\) used in the recovery of the normal derivatives
in Section~\ref{sec:recovery}.

\subsection{Coefficient operators and their \texorpdfstring{\(s\)}{s}-derivatives}\label{S7:sec:coef}

Recall from Section~\ref{S3a:sec:three} the operators \(G\), \(\Pi_M\) and \(\tilde\Pi=1-KM\), with \(K\) as
above. In the following lemma, \(M_s=\partial_sM\).

\begin{lemma}\label{S7:lem:identities}
We have \(\Pi_M=\tilde\Pi^*M\tilde\Pi\), \(KMK=K\), \(\partial_sK=-KM_sK\),
\(\partial_s\tilde\Pi=-KM_s\tilde\Pi\), and \(\partial_s\Pi_M=\tilde\Pi^*M_s\tilde\Pi\).
\end{lemma}

\begin{proof}
From \(-G\nabla_{\bm\theta}\cdot M\nabla_{\bm\theta}G=G\) (since \(-\nabla_{\bm\theta}\cdot M\nabla_{\bm\theta}G=Q_0\)), we get \(KMK=K\). Then \(\tilde\Pi^*M\tilde\Pi=
M-2MKM+MKMKM=\Pi_M\). Differentiating \(-\nabla_{\bm\theta}\cdot M\nabla_{\bm\theta}G=Q_0\) gives \(\partial_sG=G\nabla_{\bm\theta}\cdot M_s\nabla_{\bm\theta}G\), and
hence the next two identities. Finally,
\(\partial_s(\tilde\Pi^*M\tilde\Pi)=\tilde\Pi^*M_s\tilde\Pi\), because
\(\tilde\Pi^*MK=MK-MKMK=0\) and \(KM\tilde\Pi=0\).
\end{proof}

\noindent By induction, \(\partial_s^i\) of each of \(K,\tilde\Pi,\Pi_M\) is a finite sum of
products of the operators \(K,\tilde\Pi,\tilde\Pi^*,\partial_s^kM\), each of which is of order zero. In each product the
exponents \(k\) add up to~\(i\): every \(\partial_s\) either raises one \(k\) by one or inserts a
factor \(M_s\). The same holds for \(\Op=\mathcal W^*\Pi_M\mathcal W+\operatorname{diag}(0,\gamma_3,\Mass)\)
and \(T=\Uu^*\Pi_M\Uu\), where the factors \(\partial_s^k\mathbf c\) (multiplications) are added; \(\Uu\) does not
depend on~\(s\). It also holds for \(T^{-1}\), with the factors \(T^{-1}\) and \(\partial_s^kT\), via
\(\partial_sT^{-1}=-T^{-1}T_sT^{-1}\).

In the following, we frequently use that the shear values \(\mathbf c_0\) do not depend on the angles.

\begin{proposition}\label{S7:prop:coef}
Assume \(\lambda_*\ge\underline\lambda\) and the low-norm smallness of Propositions~\ref{S3a:prop:G}, \ref{S3a:prop:T}. Then for
\(P\in\{K,\tilde\Pi,\Pi_M,\Op,T,T^{-1}\}\), \(i\ge0\) and \(N\ge0\),
\[
\sup_s\nrm{\partial_s^iP(s)}{N}\le C_{i,N}\bigl(1+\n{\mathbf c-\mathbf c_0}_{\,i+1+\lceil(N+4)/5\rceil}\bigr),
\]
with constants depending on \(\underline\lambda\) and \(\n{\mathbf c-\mathbf c_0}_2\).
\end{proposition}

\begin{proof}
For operators \(\varpi_1,\dots,\varpi_r\) of order zero, Lemma~\ref{S3a:lem:basic}(c) gives
\[
\nrm{\varpi_1\cdots\varpi_r}{N}\le c_N^r\sum_q\nrm{\varpi_q}{N}\prod_{q'\ne q}\nrm{\varpi_{q'}}{0} .
\]
At fixed~\(s\), the factors are bounded as follows:
\begin{itemize}
\item multiplication by \(\partial_s^k\mathbf c\) is bounded by \(C\n{\partial_s^k\mathbf c}_{H^{N+2}}\);
\item \(K\) is bounded by \(C(1+\n{\mathbf c-\mathbf c_0}_{H^{N+4}})\), by Proposition~\ref{S3a:prop:G};
\item the same bound holds for \(\tilde\Pi\), and for \(T^{-1}\) by Proposition~\ref{S3a:prop:T}.
\end{itemize}
Take \(\sup_s\) and use~\eqref{S7:eq:embed}. The factor with index \(q\) is then at level
\(k_q+1+\lceil(N+4)/5\rceil\) and the others are at levels \(k_{q'}+2\). The excesses over~2 add up
to \((i+1+\lceil(N+4)/5\rceil)-2\), and Lemma~\ref{S7:lem:count} concludes.
\end{proof}

\begin{corollary}\label{S7:cor:coefZ}
If \(\delta\) is sufficiently small, then on \(\{\n{Z-Z_0}_7\le\delta\}\) and with constants depending on \(\n{Z-Z_0}_9\),
\[
\sup_s\nrm{\partial_s^iP}{N}\le C\bigl(1+\n{Z-Z_0}_{\sigma(i,N)}\bigr),\qquad \sigma(i,N)=i+6+\lceil(N+4)/5\rceil ,
\]
for \(P\in\{K,\tilde\Pi,\Pi_M,\Op,T,T^{-1}\}\). Moreover, for \(0<|\varepsilon|<\varepsilon_2\), with a
possibly smaller \(\varepsilon_2\), the following conditions hold at every state of the
neighbourhood \(\mathcal U_\varepsilon\) of Proposition~\ref{prop:Ueps}, with constants \(C_{\mathbf c}\) and
\(C\) independent of \(\varepsilon\) and of the state, and also of \(b\) in the situation of the last statement of
that proposition:
\begin{itemize}
\item \(\lambda_*\ge\underline\lambda\), and \(\nrm{P_K}{0}\le\frac12\) for the operator \(P_K\) of
Proposition~\ref{S3a:prop:G};
\item \(\nrm{T-\bar T}{0}\le\lambda_*/2\);
\item \(\sup_s\n{\mathbf c(s)}_{H^4}\le C_{\mathbf c}\);
\item \(\nrm\Op{14}^\circ\le C\), and the coefficients \(\bm v\) and \(\mathfrak n\) of \(\Ns\) are bounded by \(C\) in
\(H^{12}(\T^2)\), uniformly in \(s\).
\end{itemize}
\end{corollary}

\begin{proof}
The lower bound for \(\lambda_*\) and the two smallness conditions of
Section~\ref{S3a:sec:leafwise} involve only the matrix \(M\). On \(\{\n{Z-Z_0}_7\le\delta\}\), \eqref{S3a:eq:Mclose} shows
that \(M^\circ\) is \(O(\delta)\) in \(H^5(\T^2)\), uniformly in \(s\). For small \(\delta\), therefore,
\(\lambda_*\ge\underline\lambda\) by Lemma~\ref{S3a:lem:lambda}, \(\nrm{P_K}{0}\le\frac12\) by
Proposition~\ref{S3a:prop:G}, and \(\nrm{T-\bar T}{0}\le\nrm{\Pi_M-\Pi_{\bar M}}{0}\le\underline\lambda/2\le\lambda_*/2\) by
Proposition~\ref{S3a:prop:O}. So the low-norm smallness required in Proposition~\ref{S7:prop:coef} holds on this set, and
the first assertion follows from that proposition and Proposition~\ref{S7:prop:chain}(ii). For
the second, note that \(\mathbf c-\bar{\mathbf c}=Q_0(\mathbf c-\mathbf c_0)\), because the shear values
\(\mathbf c_0\) do not depend on the angles. By~\eqref{S7:eq:embed} and Proposition~\ref{prop:Ueps}(ii),
\(\sup_s\n{\mathbf c-\mathbf c_0}_{H^{20}}\le C\n{\mathbf c-\mathbf c_0}_5\le C|\varepsilon|\) on
\(\mathcal U_\varepsilon\). So the oscillatory parts of the coefficients are \(O(\varepsilon)\) in
\(H^{20}(\T^2)\), uniformly in \(s\), and their means are within \(O(\varepsilon)\) of the shear values. The first three
conditions and the bound for \(\nrm\Op{14}^\circ\) now follow from Lemma~\ref{S3a:lem:lambda} and
Propositions~\ref{S3a:prop:G}--\ref{S3a:prop:T}, for small \(|\varepsilon|\); the
last of them needs \(\mathbf c\) in \(H^{18}(\T^2)\). The coefficients \(\bm v\) and \(\mathfrak n\) of \(\Ns\) are smooth functions of
\(\mathbf c\) and its first angular derivatives, so that they are bounded in \(H^{19}(\T^2)\).
\end{proof}

\noindent In particular, \(\sigma(0,5m+3\tau_D)\le m+8\), since \(3\tau_D+4\le10\); this is the shift \(8\) in the
coefficient term of Theorem~\ref{S4:thm:Hlin}.

\subsection{Angular estimates}\label{sec:angular}

Throughout, a \emph{Dirichlet function} is a function on
\(\T^2\times I\) that vanishes at \(s=0\) and \(s=s_*\). In this subsection \(Z\) is a constrained state at which the hypotheses of
Theorem~\ref{SE:thm:coercivity} hold, for some \(\varepsilon\ne0\), and at which the coefficients \(\bm v\) and \(\mathfrak n\)
introduced below are bounded in \(C^4(\T^2)\), uniformly in \(s\), by a constant \(C_{\rm v}\). We write
\(\n v_{(t)}=\n v_{L^2(I;H^t(\T^2))}\) and \(\qf_Z[w]=\langle w,S_Zw\rangle\),
and recall from~\eqref{SE:eq:normalconnection} that \(\Ns=\partial_s-\bm v\cdot\nabla_{\bm\theta}-\mathfrak n\), with the vector field
\(\bm v=(q_2-q_1q_3,\,q_3)\) and the function \(\mathfrak n=(\partial_2-q_1\partial_1)q_3+\fa/\gamma_1\).
By Theorem~\ref{SE:thm:coercivity},
\begin{equation}\label{eq:E}
\qf_Z[w]\ge c_E\bigl(\n{B\Ns w}_{(0)}^2+\n{\partial_1w}_{(0)}^2\bigr)
\end{equation}
for every smooth Dirichlet function \(w\), with \(c_E>0\) independent of \(\varepsilon\). This is the only consequence of
Theorem~\ref{SE:thm:coercivity} which is used in this subsection, and none of the constants below depends on
\(\varepsilon\). The constants may depend on fixed norms of \(\bm v\) and \(\mathfrak n\): on \(C_{\rm v}\) and, from
Lemma~\ref{lem:twoweights} on, on a bound in \(H^{12}(\T^2)\).

\subsubsection{Uniform bounds in weak norms}

\begin{lemma}[Uniform bounds in weak norms]\label{RP:lem:weak}
Under \eqref{eq:E}, for every smooth Dirichlet \(w\),
\begin{equation}\label{RP:eq:weak}
 \norm[(-\tau_D)]{w}+\norm[(-\ell_D)]{w_s}+\norm[(-\tau_D)]{(Bw)_s}
       +\norm[(0)]{\partial_1w}\leq C\qf_Z[w]^{1/2}.
\end{equation}
The constant is independent of \(\varepsilon\).
\end{lemma}

\begin{proof}
Write \(w=\bar w+w^\circ\), with the angular mean \(\bar w=P_0w\), so that \(P_0w^\circ=0\). The Diophantine condition gives
\begin{equation}\label{RP:eq:nonmean}
 \norm[(-\tau_D)]{w^\circ}\leq \gamma_D^{-1}\norm[(0)]{\partial_1w^\circ}\leq C\qf_Z[w]^{1/2}.
\end{equation}
Since \(P_0B=P_0\), averaging the equation defining \(\Ns\) yields
\[
 \bar w_s-\la \mathfrak n\ra \bar w=P_0B\Ns w+P_0(\bm v\cdot\nabla_{\bm\theta}w^\circ+\mathfrak n w^\circ),\qquad \bar w(0)=0.
\]
An angular integration by parts gives
\[
 |P_0(\bm v\cdot\nabla_{\bm\theta}w^\circ+\mathfrak n w^\circ)|
  =|\av{(-\nabla_{\bm\theta}\cdot \bm v+\mathfrak n)\,w^\circ}|
  \leq C\norm[H^{-\tau_D}_{\bm\theta}]{w^\circ}.
\]
The elementary integrating-factor formula on \(I\) therefore bounds \(\norm[L^2(I)]{\bar w}\) by
\(C\qf_Z[w]^{1/2}\). Together with \eqref{RP:eq:nonmean}, this proves the estimate for \(w\).

Next,
\[
 w_s=B^{-1}(B\Ns w)+\bm v\cdot\nabla_{\bm\theta}w+\mathfrak n w.
\]
The first term is bounded in \(H^{-\ell_D}_{\bm\theta}\) by \eqref{RP:eq:B}; the remaining terms map
\(H^{-\tau_D}_{\bm\theta}\) into \(H^{-\ell_D}_{\bm\theta}\). This proves the estimate for \(w_s\).

For the estimate on \((Bw)_s\), use
\begin{equation}\label{RP:eq:BV}
 \norm[H^t_{\bm\theta}]{B(\bm v\cdot\nabla_{\bm\theta}w)}
 \leq C\bigl(\norm[H^t_{\bm\theta}]{\partial_1w}
                +\norm[H^t_{\bm\theta}]{w}\bigr),
 \qquad -\ell_D\leq t\leq0.
\end{equation}
To verify this, write \(\bm v\cdot\nabla_{\bm\theta}w=\sum_j\partial_j(v_jw)-(\nabla_{\bm\theta}\cdot \bm v)\,w\). The mean of this function is
\(-\av{(\nabla_{\bm\theta}\cdot \bm v)\,w}\), as above, and it is bounded by \(C\norm[H^t_{\bm\theta}]{w}\). On the nonzero modes \(B=|\nabla_{\bm\theta}|^{-1}\partial_1\), and since \(\partial_1\) commutes with
\(\partial_j\),
\[
 Q_0B(\bm v\cdot\nabla_{\bm\theta}w)=\sum_jM_j\bigl(v_j\partial_1w+(\partial_1v_j)w\bigr)-BQ_0\bigl((\nabla_{\bm\theta}\cdot \bm v)\,w\bigr),
 \qquad M_j=|\nabla_{\bm\theta}|^{-1}\partial_jQ_0 .
\]
The multipliers \(M_j\) and \(B\) have order zero, so they are bounded on every \(H^t_{\bm\theta}\), and the
multiplications by \(v_j\), \(\partial_1v_j\) and \(\nabla_{\bm\theta}\cdot \bm v\) are bounded on \(H^t_{\bm\theta}\) for \(|t|\leq3\),
because \(\bm v\) is bounded in \(C^4\). This gives \eqref{RP:eq:BV}; no commutator with \(\bm v\cdot\nabla_{\bm\theta}\) is needed.
Likewise \(B\mathfrak n\) is bounded on those spaces. Taking
\(t=-\tau_D\) in
\begin{equation}\label{RP:eq:Bws}
 (Bw)_s=B\Ns w+B(\bm v\cdot\nabla_{\bm\theta}w)+B(\mathfrak n w)
\end{equation}
and using the estimates already proved finishes the argument.
\end{proof}

If \(S_Zg=h\) for a smooth Dirichlet function \(g\), then \(\qf_Z[g]=\la h,g\ra\le\n h_{(\tau_D)}\n g_{(-\tau_D)}\),
so
\begin{equation}\label{RP:eq:weak-inverse}
 \qf_Z[g]^{1/2}\leq C\norm[(\tau_D)]{h}.
\end{equation}
The estimates of this subsection are uniform in \(\varepsilon\), and they lose \(\tau_D\) derivatives in the angles. For the
energy estimates of higher order we need to know where this loss occurs.

\subsubsection{The weight \texorpdfstring{\(\Ls\)}{Lambda-sharp}}

The loss of \(\tau_D\) derivatives in~\eqref{RP:eq:weak} occurs only at a sparse set of frequencies: at all the others the
component \(\partial_1w\) controls \(w\) with the loss of half a derivative. Angular regularity is obtained by commuting the equation
with a Fourier multiplier which is constant near these frequencies. Put
\[
\alpha_\sharp=\frac1{4\tau_D},\qquad R_\sharp=2+4\tau_D(2\tau_D-1),
\]
so that \(\frac16\le\alpha_\sharp\le\frac14\) and \(6\le R_\sharp\le14\) under~\textup{(H2)}. Fix a radial function
\(\chi_\sharp\in C_c^\infty(\R^2)\) with \(0\le\chi_\sharp\le1\), \(\chi_\sharp(\bm x)=1\) for \(|\bm x|\le2\) and
\(\chi_\sharp(\bm x)=0\) for \(|\bm x|\ge3\). For \(L_\sharp\ge1\) let
\begin{gather*}
\mathcal M_\sharp=\bigl\{\bm j\in\Perd:\ \av {\bm j}\ge L_\sharp,\ |j_1|<\av {\bm j}^{-1/2}\bigr\},\\
r_{\bm j}=\av {\bm j}^{\alpha_\sharp}\qquad(\bm j\in\mathcal M_\sharp),
\end{gather*}
and write \(B_r(\bm x)=\{\bm y\in\R^2:\ |\bm y-\bm x|\le r\}\) for the closed ball of radius \(r>0\) about
\(\bm x\in\R^2\).
We call the elements of \(\mathcal M_\sharp\) \emph{singular}, and the other frequencies \(\bm k\) with \(\av {\bm k}\ge L_\sharp\)
\emph{regular}. At a regular frequency the
divisor \(k_1\) is at least \(\av {\bm k}^{-1/2}\) in absolute value.

\begin{lemma}[Singular frequencies]\label{lem:singular}
There is \(L_\sharp\ge1\), depending only on \(\gamma_D\) and \(\tau_D\), such that the balls \(B_{3r_{\bm j}}(\bm j)\),
\(\bm j\in\mathcal M_\sharp\), are pairwise disjoint and do not contain the origin, and
\begin{equation}\label{eq:comparable}
\tfrac12\av {\bm j}\le\av {\bm x}\le\tfrac32\av {\bm j}\qquad\text{for }\bm x\in B_{3r_{\bm j}}(\bm j),\ \bm j\in\mathcal M_\sharp .
\end{equation}
\end{lemma}

\begin{proof}
Let \(L_\sharp\ge40\). For \(\bm x\in B_{3r_{\bm j}}(\bm j)\) we have \(|\av {\bm x}-\av {\bm j}|\le|\bm x-\bm j|\le3\av {\bm j}^{1/4}\le\frac12\av {\bm j}\), which
is~\eqref{eq:comparable}, and \(|\bm j|\ge\av {\bm j}-1>3\av {\bm j}^{1/4}\), so that \(\bm 0\notin B_{3r_{\bm j}}(\bm j)\). Let
\(\bm j,\bm j'\in\mathcal M_\sharp\) be distinct, with \(\av{\bm j'}\ge\av {\bm j}\). Applied to the wave vector \(\bm j'-\bm j\), \eqref{SE:eq:dio} gives
\[
\gamma_D\av{\bm j'-\bm j}^{-\tau_D}\le|j_1'-j_1|<2\av {\bm j}^{-1/2},\qquad\text{so}\qquad
\av{\bm j'-\bm j}>c_\sharp\av {\bm j}^{2\alpha_\sharp},
\]
with \(c_\sharp=(\gamma_D/2)^{1/\tau_D}\). If \(\av{\bm j'}\le2\av {\bm j}\), the radii of \(B_{3r_{\bm j'}}(\bm j')\) and \(B_{3r_{\bm j}}(\bm j)\) add up to at most
\(3(2^{1/4}+1)\av {\bm j}^{\alpha_\sharp}\le7\av {\bm j}^{\alpha_\sharp}\), and
\(|\bm j'-\bm j|\ge\av{\bm j'-\bm j}-1>c_\sharp\av {\bm j}^{2\alpha_\sharp}-1\ge7\av {\bm j}^{\alpha_\sharp}\) as soon as
\(\av {\bm j}^{\alpha_\sharp}\ge8/c_\sharp\). If \(\av{\bm j'}>2\av {\bm j}\), then
\(|\bm j'-\bm j|\ge\av{\bm j'}-1-\av {\bm j}>\frac12\av{\bm j'}-1\ge6\av{\bm j'}^{1/4}\), which is more than the sum of the radii. So the claim holds with
\(L_\sharp=\max\{40,(8/c_\sharp)^{4\tau_D}\}\).
\end{proof}

From now on \(L_\sharp\) is fixed in this way. It is a large number, but it depends only on the constants
in~\textup{(H2)}. The \emph{small balls} are the balls \(B_{r_{\bm j}}(\bm j)\), \(\bm j\in\mathcal M_\sharp\). Let \(\Ls\) be the Fourier
multiplier on \(\T^2\) with the symbol
\begin{equation}\label{eq:sharpsymbol}
\lambda_{\bm k}=\av {\bm k}+\sum_{\bm j\in\mathcal M_\sharp}\chi_\sharp\Bigl(\frac{\bm k-\bm j}{\av {\bm j}^{\alpha_\sharp}}\Bigr)\bigl(\av {\bm j}-\av {\bm k}\bigr),
\qquad \bm k\in\Perd ,
\end{equation}
in which at most one term is nonzero. Thus \(\lambda_{\bm k}=\av {\bm j}\) on \(B_{2r_{\bm j}}(\bm j)\), and \(\lambda_{\bm k}=\av {\bm k}\) outside the balls
\(B_{3r_{\bm j}}(\bm j)\).

\begin{lemma}[Properties of \(\Ls\)]\label{lem:sharp}
\leavevmode
\begin{enumerate}[label=\textup{(\(\Lambda\)\arabic*)}]
\item \(\frac23\av {\bm k}\le\lambda_{\bm k}\le2\av {\bm k}\). Hence
\(C_r^{-1}\n v_{H^{t+r}}\le\n{\Ls^rv}_{H^t}\le C_r\n v_{H^{t+r}}\) for all real \(r\) and \(t\).
\item \(|\lambda_{\bm k}-\lambda_{\bm l}|\le C|\bm k-\bm l|\) for all \(\bm k,\bm l\), and for \(r\ge1\)
\[
|\lambda_{\bm k}^r-\lambda_{\bm l}^r|\le C_r|\bm k-\bm l|\av {\bm k}^{r-1}\qquad\text{if }\av {\bm k}\le2\av {\bm l}\le4\av {\bm k} .
\]
\item \(\lambda_{-\bm k}=\lambda_{\bm k}\), \(\lambda_{\bm 0}=1\), and \(\lambda\) does not depend on \(s\). Hence \(\Ls\) maps real
functions to real functions, it is symmetric, it preserves the parity in the angles and the Dirichlet conditions, and it
commutes with \(\partial_s\), with the three components of \(\Phi\), and with every angular Fourier multiplier.
\item If \(\bm k\in B_{r_{\bm j}}(\bm j)\) for some \(\bm j\in\mathcal M_\sharp\), and \(|\bm k-\bm l|\le\frac12\av {\bm k}^{\alpha_\sharp}\), then
\(\lambda_{\bm l}=\lambda_{\bm k}\).
\end{enumerate}
\end{lemma}

\begin{proof}
(\(\Lambda\)1) On \(B_{3r_{\bm j}}(\bm j)\), \(\lambda_{\bm k}\) lies between \(\av {\bm k}\) and \(\av {\bm j}\), and
\(\frac23\av {\bm k}\le\av {\bm j}\le2\av {\bm k}\) by~\eqref{eq:comparable}. (\(\Lambda\)2) The function
\(G_{\bm j}(\bm x)=\chi_\sharp((\bm x-\bm j)/\av {\bm j}^{\alpha_\sharp})(\av {\bm j}-\av {\bm x})\) is smooth, supported in \(B_{3r_{\bm j}}(\bm j)\), and
\(|\nabla G_{\bm j}|\le3\n{\nabla\chi_\sharp}_\infty+1\), because \(|\av {\bm j}-\av {\bm x}|\le3\av {\bm j}^{\alpha_\sharp}\) there. The supports
are disjoint, so the sum of the \(G_{\bm j}\) is a smooth function on \(\R^2\) with the same bound for its gradient, and
\(\bm x\mapsto\av {\bm x}\) has Lipschitz constant one. The second bound follows from
\(|a^r-b^r|\le r\max\{a,b\}^{r-1}|a-b|\) and~(\(\Lambda\)1). (\(\Lambda\)3) \(\mathcal M_\sharp=-\mathcal M_\sharp\) and
\(\chi_\sharp\) is radial, and no ball contains the origin. (\(\Lambda\)4) By~\eqref{eq:comparable},
\(\av {\bm k}^{\alpha_\sharp}\le(\frac32)^{1/4}\av {\bm j}^{\alpha_\sharp}\le2\av {\bm j}^{\alpha_\sharp}\), so that
\(|\bm l-\bm j|\le2\av {\bm j}^{\alpha_\sharp}\), and both \(\bm k\) and \(\bm l\) lie in \(B_{2r_{\bm j}}(\bm j)\).
\end{proof}

For a smooth Dirichlet function \(g\) and \(r\ge0\) put
\[
\Ew_r(g)=\qf_Z[\Ls^rg].
\]
By~(\(\Lambda\)3), \(\Ls^rg\) is a smooth Dirichlet function. Applying Lemma~\ref{RP:lem:weak} to it, and using~(\(\Lambda\)1),
we get, for every \(r\ge0\),
\begin{equation}\label{RP:eq:weak-r}
 \norm[(r-\tau_D)]{g}+\norm[(r-\ell_D)]{g_s}
 +\norm[(r-\tau_D)]{(Bg)_s}+\norm[(r)]{\partial_1g}
 \leq C_r\Es_r(g)^{1/2}.
\end{equation}
There is no commutator with \(\Ns\) in this argument: its input is exactly \(w=\Ls^rg\), and the
energy is defined as \(\qf_Z[w]\).

\subsubsection{Two weighted norms}

The loss of angular derivatives is measured by two functions on \(\Perd\),
\[
d_{\bm k}=\begin{cases}\tau_D&\text{if }\bm k\text{ lies in a small ball},\\[1pt]\frac12&\text{otherwise},\end{cases}
\qquad\qquad
\underline d_{\bm k}=\begin{cases}\tau_D&\text{if }\bm k\in\mathcal M_\sharp,\\[1pt]\frac12&\text{otherwise},\end{cases}
\]
so that \(\underline d_{\bm k}\le d_{\bm k}\le\tau_D\). For a function \(u\) on \(\T^2\times I\), possibly vector-valued, with the
Fourier coefficients \(\hat u_{\bm k}(s)\), and for \(t\in\R\), put
\[
\wn ut^2=\sum_{\bm k\in\Perd}\av {\bm k}^{2(t-d_{\bm k})}\,\n{\hat u_{\bm k}}_{L^2(I)}^2,\qquad\text{so that}\qquad
\n u_{(t-\tau_D)}\le\area^{1/2}\wn ut\le\n u_{(t-1/2)} .
\]
The weight \(\underline d\) is the true loss of the function itself: only at the singular frequencies does the component \(\partial_1w\)
fail to control \(w\) with the loss \(\frac12\). The weight \(d\) is the one for which \(\Ls\) is constant where the loss is
\(\tau_D\), by~(\(\Lambda\)4).

\begin{lemma}[Bounds in two weighted norms]\label{lem:twoweights}
Suppose that the coefficients \(\bm v\) and \(\mathfrak n\) of \(\Ns\) satisfy
\(\sup_s\bigl(\n{\bm v(s)}_{H^{\sigma+1}}+\n{\mathfrak n(s)}_{H^\sigma}\bigr)\le C_1\) for some \(\sigma>4\tau_D^2+1\). Then, for every
smooth Dirichlet function \(w\),
\begin{equation}\label{eq:two}
\sum_{\bm k}\av {\bm k}^{-2\underline d_{\bm k}}\n{\hat w_{\bm k}}_{L^2(I)}^2+\wn{\Phi w}0^2\le C\,\qf_Z[w],
\end{equation}
with a constant which depends only on \(c_E\), \(\gamma_D\), \(\tau_D\), \(\sigma\), \(C_1\) and the constant of
Lemma~\ref{RP:lem:weak}. Consequently, for every smooth Dirichlet function \(g\) and \(r\ge0\),
\begin{equation}\label{eq:Fr}
\wn{\Phi g}r\le C_r\,\Ew_r(g)^{1/2} .
\end{equation}
\end{lemma}

\begin{proof}
Write \(\qf=\qf_Z[w]\), and \(|\hat u_{\bm k}|\) for the norm of a Fourier coefficient in \(L^2(I)\) when no argument is shown.

\emph{The component \(\partial_1w\).} By~\eqref{eq:E}, \(\n{\partial_1w}_{(0)}^2\le c_E^{-1}\qf\), and \(\widehat{(\partial_1w)}_{\bm k}=ik_1\hat w_{\bm k}\).

\emph{The function \(w\).} Let \(\bm k\ne\bm 0\). If \(\bm k\in\mathcal M_\sharp\), then
\(\av {\bm k}^{-\tau_D}|\hat w_{\bm k}|\le\gamma_D^{-1}|k_1\hat w_{\bm k}|\), by~\eqref{SE:eq:dio}. If \(\bm k\notin\mathcal M_\sharp\) and
\(\av {\bm k}\ge L_\sharp\), then \(|k_1|\ge\av {\bm k}^{-1/2}\), so that \(\av {\bm k}^{-1/2}|\hat w_{\bm k}|\le|k_1\hat w_{\bm k}|\). If
\(\av {\bm k}<L_\sharp\), then \(\av {\bm k}^{-1/2}|\hat w_{\bm k}|\le\gamma_D^{-1}L_\sharp^{\tau_D-1/2}|k_1\hat w_{\bm k}|\). Finally
\(|\hat w_{\bm 0}|\le\area^{-1/2}\n w_{(-\tau_D)}\le C\qf^{1/2}\), by~\eqref{RP:eq:weak}. This gives the bound for the first sum
in~\eqref{eq:two}, and for the third component of \(\Phi w\), since \(\underline d_{\bm k}\le d_{\bm k}\).

\emph{The component \((Bw)_s\).} By~\eqref{RP:eq:Bws} and the computation in the proof of~\eqref{RP:eq:BV}, in which the mean
and the other modes of \(B(\bm v\cdot\nabla_{\bm\theta}w)\) combine because \(BP_0=P_0\),
\[
(Bw)_s=B\Ns w+\sum_jM_j(v_j\partial_1w)+\sum_jM_j\bigl((\partial_1v_j)w\bigr)-B\bigl((\nabla_{\bm\theta}\cdot \bm v)\,w\bigr)+B(\mathfrak n w),
\]
with \(M_j=|\nabla_{\bm\theta}|^{-1}\partial_jQ_0\). The symbols of \(B\) and \(M_j\) are bounded by one. The first two terms are
bounded in \(L^2\), and hence in the norm \(\wn\cdot0\), by \(C\qf^{1/2}\): this follows from~\eqref{eq:E} and
\(\sup|\bm v|\le CC_1\). The other terms have the form \(m(fw)\), with a multiplier \(m\) whose symbol is bounded by one and
with \(f\in\{\partial_1v_j,\nabla_{\bm\theta}\cdot \bm v,\mathfrak n\}\), so that \(\wn{m(fw)}0\le\wn{fw}0\) and \(\sup_s\n f_{H^\sigma}\le CC_1\). For all
\(\bm k,\bm l\in\Perd\),
\begin{equation}\label{eq:kernel}
\av {\bm k}^{-d_{\bm k}}\av {\bm l}^{\underline d_{\bm l}}\le2^{\tau_D}\av{\bm k-\bm l}^{4\tau_D^2}.
\end{equation}
Indeed, if \(\underline d_{\bm l}=\frac12\), the left-hand side is at most \((\av {\bm l}/\av {\bm k})^{1/2}\le2^{1/4}\av{\bm k-\bm l}^{1/2}\), by Peetre's
inequality. If \(\bm l=\bm j\in\mathcal M_\sharp\) and \(\bm k\in B_{r_{\bm j}}(\bm j)\), then \(d_{\bm k}=\tau_D\) and
\((\av {\bm j}/\av {\bm k})^{\tau_D}\le2^{\tau_D/2}\av{\bm k-\bm j}^{\tau_D}\). If \(\bm l=\bm j\in\mathcal M_\sharp\) and \(\bm k\notin B_{r_{\bm j}}(\bm j)\), then
\(\av {\bm j}^{\tau_D}<|\bm k-\bm j|^{\tau_D/\alpha_\sharp}=|\bm k-\bm j|^{4\tau_D^2}\). At fixed \(s\), the convolution
\(\widehat{(fw)}_{\bm k}=\sum_{\bm l}\hat f_{\bm k-\bm l}\hat w_{\bm l}\), \eqref{eq:kernel} and Young's inequality \(\ell^1*\ell^2\to\ell^2\) give
\begin{align*}
\sum_{\bm k}\av {\bm k}^{-2d_{\bm k}}|\widehat{(fw)}_{\bm k}(s)|^2&\le C\Bigl(\sum_{\bm q}\av {\bm q}^{4\tau_D^2}|\hat f_{\bm q}(s)|\Bigr)^2\sum_{\bm l}\av {\bm l}^{-2\underline d_{\bm l}}|\hat w_{\bm l}(s)|^2\\
&\le C\n{f(s)}_{H^\sigma}^2\sum_{\bm l}\av {\bm l}^{-2\underline d_{\bm l}}|\hat w_{\bm l}(s)|^2,
\end{align*}
because \(\sigma-4\tau_D^2>1\). Integrating in \(s\) and using the bound for \(w\) gives~\eqref{eq:two}.

\emph{The consequence.} The function \(w=\Ls^rg\) is a smooth Dirichlet function, and
\(\widehat{(\Phi w)}_{\bm k}=\lambda_{\bm k}^r\widehat{(\Phi g)}_{\bm k}\), by~(\(\Lambda\)3). By~(\(\Lambda\)1) and~\eqref{eq:two},
\(\wn{\Phi g}r\le C_r\wn{\Phi w}0\le C_r\qf_Z[w]^{1/2}\).
\end{proof}

\noindent Only a fixed norm of \(\bm v\) and \(\mathfrak n\) enters the estimate~\eqref{eq:Fr}, for every \(r\).

\subsubsection{The double commutator}

For an angular operator \(P\), the matrix of the double commutator with \(\Ls^r\) is
\begin{equation}\label{RP:eq:matrix}
 [\Ls^r,[\Ls^r,P]]_{\bm k,\bm l}=(\lambda_{\bm k}^r-\lambda_{\bm l}^r)^2P_{\bm k,\bm l}.
\end{equation}
In particular, the diagonal makes no contribution.

\begin{lemma}[Double commutator]\label{lem:sharpcomm}
Let \(r\ge1\). Then, with the decay seminorms of Section~\ref{S3a:sec:decay},
\begin{equation}\label{eq:sharpcomm}
\bigl|\la u,[\Ls^r,[\Ls^r,P]]v\ra\bigr|\le C_r\nrm P{R_\sharp}^\circ\,\wn u{r-1/2}\wn v{r-1/2}
+C_r\nrm P{r+2\tau_D}^\circ\bigl(\wn ur\wn v0+\wn u0\wn vr\bigr).
\end{equation}
The pairing includes integration in \(s\).
\end{lemma}

\begin{proof}
The diagonal does not contribute, and \(|P_{\bm k,\bm l}|\le a_{\bm k-\bm l}(P)\). We bound the entry~\eqref{RP:eq:matrix}, divided by the
weights of the norms on the right, by a power of \(\av{\bm k-\bm l}\) times \(a_{\bm k-\bm l}(P)\); the convolution inequality
\(\ell^1*\ell^2\to\ell^2\) at fixed \(s\) and the Cauchy--Schwarz inequality in \(s\) then give the claim, since the decay
norms are uniform in \(s\).

\emph{Comparable frequencies,} \(\av {\bm k}\le2\av {\bm l}\le4\av {\bm k}\). By~(\(\Lambda\)2), the entry is at most
\(C_r|\bm k-\bm l|^2\av {\bm k}^{2r-2}a_{\bm k-\bm l}(P)\). The weights of the first term are
\(\av {\bm k}^{r-1/2-d_{\bm k}}\av {\bm l}^{r-1/2-d_{\bm l}}\ge C_r^{-1}\av {\bm k}^{2r-1-d_{\bm k}-d_{\bm l}}\), so that the quotient is at most
\[
C_r\,|\bm k-\bm l|^2\,\av {\bm k}^{d_{\bm k}+d_{\bm l}-1}\,a_{\bm k-\bm l}(P).
\]
Let \(\mu=\min\{\av {\bm k},\av {\bm l}\}\). If \(|\bm k-\bm l|\le\frac12\mu^{\alpha_\sharp}\) and \(\bm k\) or \(\bm l\) lies in a small ball, then
\(\lambda_{\bm k}=\lambda_{\bm l}\) by~(\(\Lambda\)4), and the entry vanishes. If \(|\bm k-\bm l|\le\frac12\mu^{\alpha_\sharp}\) and neither lies
in a small ball, then \(d_{\bm k}=d_{\bm l}=\frac12\) and the quotient is at most \(C_r|\bm k-\bm l|^2a_{\bm k-\bm l}(P)\). If
\(|\bm k-\bm l|>\frac12\mu^{\alpha_\sharp}\), then \(\av {\bm k}\le2\mu<2(2\av{\bm k-\bm l})^{4\tau_D}\), and since
\(0\le d_{\bm k}+d_{\bm l}-1\le2\tau_D-1\),
\[
\av {\bm k}^{d_{\bm k}+d_{\bm l}-1}\le\av {\bm k}^{2\tau_D-1}\le C\av{\bm k-\bm l}^{4\tau_D(2\tau_D-1)},
\]
so that the quotient is at most \(C_r\av{\bm k-\bm l}^{R_\sharp}a_{\bm k-\bm l}(P)\). Since \(R_\sharp\ge2\), this bound holds in all three
cases.

\emph{Separated frequencies.} If \(\av {\bm k}>2\av {\bm l}\), then \(\av{\bm k-\bm l}\ge\av {\bm k}-\av {\bm l}>\frac12\av {\bm k}\). The entry is at most
\(C_r\av {\bm k}^{2r}a_{\bm k-\bm l}(P)\), by~(\(\Lambda\)1). Divided by the weights \(\av {\bm k}^{r-d_{\bm k}}\av {\bm l}^{-d_{\bm l}}\) of \(\wn ur\wn v0\), it is
at most
\[
C_r\av {\bm k}^{r+d_{\bm k}}\av {\bm l}^{d_{\bm l}}a_{\bm k-\bm l}(P)\le C_r\av {\bm k}^{r+2\tau_D}a_{\bm k-\bm l}(P)\le C_r\av{\bm k-\bm l}^{r+2\tau_D}a_{\bm k-\bm l}(P).
\]
The case \(\av {\bm l}>2\av {\bm k}\) is symmetric and gives the term \(\wn u0\wn vr\).
\end{proof}

\noindent The order \(R_\sharp\) of decay is needed for the entries which
leave a small ball; it is a fixed number. In the first term of~\eqref{eq:sharpcomm} the three components enter at the order
\(r-\frac12\), half a derivative below the order \(r\) which the energy \(\Ew_r\) controls by~\eqref{eq:Fr}, and this margin
of half a derivative is uniform in \(\varepsilon\). It is what allows us to absorb the commutator by interpolation, without a smallness
condition that depends on~\(r\).

\subsubsection{Estimates of every order}

By~(\(\Lambda\)3) and the symmetry of \(S_Z\),
\begin{equation}\label{RP:eq:identity}
\Ew_r(g)=\Rea\la S_Zg,\Ls^{2r}g\ra-\tfrac12\la g,[\Ls^r,[\Ls^r,S_Z]]g\ra ,
\end{equation}
for every smooth Dirichlet \(g\). Indeed \(\la S_Zg,\Ls^{2r}g\ra=\Ew_r(g)+\la[\Ls^r,S_Z]g,\Ls^rg\ra\),
and, since \([\Ls^r,S_Z]\) is skew-symmetric,
\(\frac12\la g,[\Ls^r,[\Ls^r,S_Z]]g\ra=\Rea\la[\Ls^r,S_Z]g,\Ls^rg\ra\). Put
\[
\mathfrak f_r=1+\nrm\Op{r+2\tau_D}^\circ .
\]

\begin{proposition}[Angular estimates of every order]\label{prop:allevel}
Let \(Z\) be as at the start of Section~\ref{sec:angular}, and assume that \(\nrm\Op{14}^\circ\) and the norms of \(\bm v\) and \(\mathfrak n\) in
\(H^{12}(\T^2)\), uniformly in \(s\), are bounded by a constant \(C_2\). Every smooth Dirichlet solution of \(S_Zg=h\)
satisfies, for every real \(r\ge1\),
\begin{equation}\label{RP:eq:Er}
\Ew_r(g)^{1/2}\le C_r\bigl(\n h_{(r+\tau_D)}+\mathfrak f_r\n h_{(\tau_D)}\bigr),
\end{equation}
and~\eqref{RP:eq:weak-r} bounds \(\n g_{(r-\tau_D)}+\n{g_s}_{(r-\ell_D)}+\n{\partial_1g}_{(r)}\) by
\(C_r\Ew_r(g)^{1/2}\). The constants depend on \(r\), on \(C_{\rm v}\), \(C_2\) and on the constants in the hypotheses of
Theorem~\ref{SE:thm:coercivity}, but not on \(\varepsilon\) and not on any high norm of the state.
\end{proposition}

\begin{proof}
Write \(\Ew_r=\Ew_r(g)\). The hypothesis of Lemma~\ref{lem:twoweights} holds with \(\sigma=11\), since
\(4\tau_D^2+1\le10\).

\emph{The commutator.} By~\eqref{S3a:eq:three} and~(\(\Lambda\)3),
\(\la g,[\Ls^r,[\Ls^r,S_Z]]g\ra=\la\Phi g,[\Ls^r,[\Ls^r,\Op]]\Phi g\ra\). Apply Lemma~\ref{lem:sharpcomm} to the entries
of \(\Op\), with \(u=v=\Phi g\), and recall that \(R_\sharp\le14\). By H\"older's inequality for the sum over \(\bm k\), with
\(\av {\bm k}^{2(r-1/2-d_{\bm k})}=\bigl(\av {\bm k}^{2(r-d_{\bm k})}\bigr)^{1-1/(2r)}\bigl(\av {\bm k}^{-2d_{\bm k}}\bigr)^{1/(2r)}\), and by~\eqref{eq:Fr},
\[
\wn{\Phi g}{r-1/2}^2\le\wn{\Phi g}r^{2-1/r}\wn{\Phi g}0^{1/r}\le C_r\Ew_r^{1-1/(2r)}\Ew_0^{1/(2r)},\qquad
\wn{\Phi g}r\wn{\Phi g}0\le C_r\Ew_r^{1/2}\Ew_0^{1/2}.
\]
Hence, by Young's inequality, for every \(\varkappa>0\),
\begin{equation}\label{RP:eq:Xbound}
\bigl|\la g,[\Ls^r,[\Ls^r,S_Z]]g\ra\bigr|\le\varkappa\,\Ew_r+C_{r,\varkappa}\,\mathfrak f_r^2\,\Ew_0 .
\end{equation}

\emph{The source.} By~(\(\Lambda\)1) and~\eqref{RP:eq:weak-r},
\(|\la h,\Ls^{2r}g\ra|=|\la\Ls^rh,\Ls^rg\ra|\le\n{\Ls^rh}_{(\tau_D)}\n{\Ls^rg}_{(-\tau_D)}\le C_r\n h_{(r+\tau_D)}\Ew_r^{1/2}\).

\emph{Conclusion.} With \(\varkappa=\frac12\), \eqref{RP:eq:identity} gives
\(\Ew_r\le C_r\n h_{(r+\tau_D)}\Ew_r^{1/2}+\frac14\Ew_r+C_r\mathfrak f_r^2\Ew_0\), so that
\(\Ew_r\le C_r\n h_{(r+\tau_D)}^2+C_r\mathfrak f_r^2\Ew_0\). Insert~\eqref{RP:eq:weak-inverse} and take square roots.
\end{proof}

\begin{remark}\label{rem:nosmall}
The constants \(C_r\) grow with \(r\), through Young's inequality with exponents depending on \(r\);
compare the matrix entries~\eqref{RP:eq:matrix} of the double commutator, which for multiplication by a nonconstant
coefficient can be of the order \(r^2|\bm l|^{2r-2}\) at a fixed shift \(\bm k-\bm l\), as \(|\bm l|\to\infty\). This growth is harmless
here, because the commutator is absorbed by interpolation, not by smallness of its coefficient. The coefficient enters
linearly, through \(\mathfrak f_r\), and only multiplied by a fixed low norm of \(h\). No power of \(\varepsilon\) occurs.
The estimate loses \(2\tau_D\) angular derivatives, from \(h\) at the
order \(r+\tau_D\) to \(g\) at the order \(r-\tau_D\); this is the loss of the linearisation at the shear flow, by the
discussion after~\eqref{eq:Dmult}.
\end{remark}

\begin{remark}\label{rem:taurange}
Lemmas~\ref{lem:singular}--\ref{lem:sharpcomm} hold for every \(\tau_D\ge1\): the exponent enters through \(\alpha_\sharp\), through
the order \(R_\sharp\) of decay and through the regularity \(\sigma>4\tau_D^2+1\) of the coefficients in
Lemma~\ref{lem:twoweights}. The proof of Lemma~\ref{RP:lem:weak} uses the bound for \(\bm v\) and \(\mathfrak n\) in \(C^4(\T^2)\) on the
spaces \(H^t_{\bm\theta}\), \(-\ell_D\le t\le0\), which needs \(\tau_D\le2\); for larger exponents the bound for the coefficients
in Lemma~\ref{lem:twoweights} serves instead.
The bound \(\tau_D\le\frac32\) of~\textup{(H2)} is used here only to place these fixed norms at fixed levels of the scale
\(\X\sigma\), through \(R_\sharp\le14\) and \(4\tau_D^2+1\le10\). Its main use is in the recovery of the normal derivatives in
Section~\ref{sec:recovery}, where one normal derivative costs \(2\ell_D=2\tau_D+2\) angular ones, which must not exceed the
weight five of the scale. For larger exponents the weight has to be increased, and with it the levels at which the state
enters in Sections~\ref{sec:scale}--\ref{sec:waves}; the fixed norms of the coefficients then grow like \(\tau_D^2\). To simplify the notation we have only written out the proof in full in the case $\tau_D\le \frac32$.
\end{remark}

\subsection{Normal derivatives}\label{sec:recovery}

\subsubsection{The equation in the three components}

By~\eqref{S3a:eq:three}, \(S_Z=\Phi^*\Op\,\Phi\) with \(\Phi g=(Bg_s,\partial_1g,g)\). Since
\((B\partial_s)^*=-B^*\partial_s\) on Dirichlet functions and \(\partial_1^*=-\partial_1=B^*|\nabla_{\bm\theta}|\) (because
\(|\nabla_{\bm\theta}|B=\partial_1\) and \(\partial_1^*P_0=0\)),
\begin{equation}\label{S4:eq:channel}
\begin{aligned}
S_Zg={}&B^*\Bigl[-\partial_s\bigl(T\,Bg_s+\Op_{12}\partial_1g+\Op_{13}g\bigr)
+|\nabla_{\bm\theta}|\bigl(\Op_{21}Bg_s+\Op_{22}\partial_1g+\Op_{23}g\bigr)\Bigr]\\
&+\bigl(\Op_{31}Bg_s+\Op_{32}\partial_1g+\Op_{33}g\bigr),
\end{aligned}
\end{equation}
with \(T=\Op_{11}=\Uu^*\Pi_M\Uu\). Solving \(S_Zg=h\) for \(g_{ss}\) gives
\begin{equation}\label{S4:eq:recovery}
\begin{aligned}
g_{ss}=B^{-1}T^{-1}\Bigl[&-B^{-*}\bigl(h-\Op_{3\cdot}\Phi g\bigr)-T_s\,Bg_s
-\partial_s\bigl(\Op_{12}\partial_1g+\Op_{13}g\bigr)\\
&+|\nabla_{\bm\theta}|\bigl(\Op_{21}Bg_s+\Op_{22}\partial_1g+\Op_{23}g\bigr)\Bigr].
\end{aligned}
\end{equation}
Recall Corollary~\ref{S7:cor:coefZ}, and Propositions~\ref{S3a:prop:O}, \ref{S3a:prop:T}, and \ref{S7:prop:coef}. By~\eqref{RP:eq:B}, \(B^{-1}\) and \(B^{-*}=(B^*)^{-1}\) lose \(\ell_D=\tau_D+1\) angular derivatives each; \(|\nabla_{\bm\theta}|\) and
\(\partial_1\) lose one each; \(T^{-1}\) and the \(\Op_{ij}\) are of order zero. Counting:

\begin{center}
\renewcommand{\arraystretch}{1.12}
\begin{tabular}{@{}lll@{}}
\toprule
Term in \eqref{S4:eq:recovery} & Extra angular derivatives & On\\
\midrule
\(B^{-1}T^{-1}B^{-*}h\) & \(2\ell_D\) & \(h\)\\
\(B^{-1}T^{-1}B^{-*}\Op_{31}Bg_s\) & \(2\ell_D\) & \(g_s\)\\
\(B^{-1}T^{-1}B^{-*}\Op_{32}\partial_1g\) & \(2\ell_D+1\) & \(g\)\\
\(B^{-1}T^{-1}B^{-*}\Op_{33}g\) & \(2\ell_D\) & \(g\)\\
\(B^{-1}T^{-1}|\nabla_{\bm\theta}|\Op_{22}\partial_1g\) & \(\ell_D+2\) & \(g\)\\
\(B^{-1}T^{-1}(\partial_s\Op_{12})\partial_1g\), \(B^{-1}T^{-1}|\nabla_{\bm\theta}|\Op_{23}g\) & \(\ell_D+1\) & \(g\)\\
\(B^{-1}T^{-1}\Op_{12}\partial_1g_s\), \(B^{-1}T^{-1}|\nabla_{\bm\theta}|\Op_{21}Bg_s\) & \(\ell_D+1\) & \(g_s\)\\
\(B^{-1}T^{-1}T_sBg_s\), \(B^{-1}T^{-1}\Op_{13}g_s\) & \(\ell_D\) & \(g_s\)\\
\(B^{-1}T^{-1}(\partial_s\Op_{13})g\) & \(\ell_D\) & \(g\)\\
\bottomrule
\end{tabular}
\end{center}

\noindent So \(g_{ss}\in H^t\) needs \(g_s\in H^{t+2\ell_D}\), \(g\in H^{t+2\ell_D+1}\) and
\(h\in H^{t+2\ell_D}\). Under~\textup{(H2)}, \(2\ell_D\le5\): one normal derivative costs at most five angular
ones, which is the weight of the scale \(\X\sigma\). This is the main reason for the bound \(\tau_D\le \frac32\); see
Remark~\ref{rem:taurange}. For \(\tau_D=1\) the counts are \(4\), \(5\) and \(4\).

\subsubsection{Standing assumptions}\label{sec:angularinput}

The estimates of Section~\ref{sec:angular} and of the rest of this section hold under the following
conditions on the state \(Z\) and on \(\varepsilon\ne0\), none of which depends on the level:
\begin{itemize}
\item the hypotheses of Theorem~\ref{SE:thm:coercivity}, which give~\eqref{eq:E}, and the bound \(C_{\rm v}\) for \(\bm v\) and \(\mathfrak n\)
in \(C^4(\T^2)\);
\item \(\lambda_*\ge\underline\lambda\), \(\nrm{P_K}{0}\le\frac12\), \(\nrm{T-\bar T}{0}\le\lambda_*/2\) and
\(\sup_s\n{\mathbf c(s)}_{H^4}\le C_{\mathbf c}\) (Section~\ref{S3a:sec:leafwise});
\item fixed bounds for \(\nrm\Op{14}^\circ\) and for the norms of \(\bm v\) and \(\mathfrak n\) in \(H^{12}(\T^2)\), uniformly in \(s\)
(Proposition~\ref{prop:allevel});
\item \(\n{Z-Z_0}_7\le\delta\) and \(\n{Z-Z_0}_{10}\le1\).
\end{itemize}
By Proposition~\ref{prop:Ueps} and Corollary~\ref{S7:cor:coefZ}, all of them hold at every state of
\(\mathcal U_\varepsilon\), for \(0<|\varepsilon|<\varepsilon_2\), with constants independent of
\(\varepsilon\) and of the state.

At such states, Proposition~\ref{prop:allevel} gives, for every smooth Dirichlet solution of \(S_Zg=h\) and every real
\(r\ge1\),
\begin{gather}
\n g_{(r-\tau_D)}+\n{g_s}_{(r-\ell_D)}+\n{\partial_1g}_{(r)}\le C_r\,\Ew_r(g)^{1/2},\label{S4:eq:weak}\\
\Ew_r(g)^{1/2}\le C_r\bigl(\n h_{(r+\tau_D)}+\mathfrak f_r\n h_{(\tau_D)}\bigr),\label{S4:eq:angular}
\end{gather}
with \(\mathfrak f_r=1+\nrm\Op{r+2\tau_D}^\circ\). By Corollary~\ref{S7:cor:coefZ}, this factor satisfies
\begin{equation}\label{S4:eq:Ar}
\mathfrak f_r\le C_r\bigl(1+\n{Z-Z_0}_{\sigma(0,r+2\tau_D)}\bigr),
\end{equation}
with \(\sigma(i,N)\) as in that corollary.

\subsubsection{Recovery of the normal derivatives}

Put
\[
R_m=\n h_{m+1}+\bigl(1+\n{Z-Z_0}_{m+8}\bigr)\n h_3 .
\]

\begin{proposition}[Tame inverse of \(S_Z\)]\label{S7:prop:S}
Under the conditions of Section~\ref{sec:angularinput}, every smooth Dirichlet solution of
\(S_Zg=h\) satisfies \(\n g_m\le C_mR_m\) for every \(m\ge0\). The constants \(C_m\)
do not depend on \(\varepsilon\).
\end{proposition}

\medskip\noindent\emph{Structure of the terms.} Recall \(\n g_m=\sum_{j\le m}\n{\partial_s^jg}_{(5(m-j))}\).
The terms with \(j=0\) and \(j=1\) come from one angular estimate. Let \(m\ge0\) and \(r=5m+\tau_D\), so that
\(r-\tau_D=5m\) and \(r-\ell_D=5m-1\). By~\eqref{S4:eq:weak}--\eqref{S4:eq:Ar},
\begin{equation}\label{S4:eq:j01}
\n g_{(5m)}+\n{g_s}_{(5m-1)}\le C\,\Ew_r(g)^{1/2}\le C\bigl(\n h_{(5m+2\tau_D)}+\mathfrak f_r\n h_{(\tau_D)}\bigr)\le CR_m,
\end{equation}
since \(5m+2\tau_D\le5(m+1)\), \(\n h_{(\tau_D)}\le\n h_1\) and \(\sigma(0,5m+3\tau_D)\le m+8\). This bounds the term \(j=0\) for every
\(m\ge0\), and the term \(j=1\) for every \(m\ge1\), because \(5m-1\ge5(m-1)\).

For \(j\ge2\), apply \(\partial_s^{j-2}\) to~\eqref{S4:eq:recovery}. Every term then has the form
\[
\tau=B^{-1}(\partial_s^{i_1}T^{-1})\,Q\,(\partial_s^{i_2}P)\,W\,\partial_s^bg
\qquad\text{or}\qquad
\tau_h=B^{-1}(\partial_s^{i_1}T^{-1})B^{-*}\partial_s^ph .
\]
Here \(P\) is \(T\) or an entry of \(\Op\), while \(Q\in\{1,|\nabla_{\bm\theta}|,B^{-*}\}\) and \(W\in\{1,\partial_1,B\}\) are
multipliers of orders \(q\in\{0,1,\ell_D\}\) and \(\mu\le1\), and
\[
i_1+i_2+b=j-2+n_P+n_g,\qquad i_2\ge n_P,\quad b\ge n_g,\qquad i_1+p=j-2 .
\]
In the original term, \(n_P,n_g\in\{0,1\}\) are the numbers of \(s\)-derivatives on \(P\) and on
\(g\); \(n_P=n_g=1\) only for \(T_sBg_s\). The angular loss is \(l=\ell_D+q+\mu\). It satisfies
\(l\le2\ell_D\le5\) when \(n_g=1\), and \(l\le2\ell_D+1\le6\) always; \(l>5\) occurs only for the term
\(B^{-1}T^{-1}B^{-*}\Op_{32}\partial_1g\), and only when \(\tau_D>1\).

With \(t=5(m-j)\), two applications of Lemma~\ref{S3a:lem:basic}(d) give
\begin{equation}\label{S7:eq:three}
\n\tau_{H^t}\le C\Bigl[\nrm{F_1}{0}\nrm{F_2}{0}\n{\partial_s^bg}_{H^{t+l}}
+\nrm{F_1}{0}\nrm{F_2}{t+5}\n{\partial_s^bg}_{H^1}
+\nrm{F_1}{t+3}\nrm{F_2}{3}\n{\partial_s^bg}_{H^4}\Bigr],
\end{equation}
where \(F_1=\partial_s^{i_1}T^{-1}\) and \(F_2=\partial_s^{i_2}P\). Indeed, the precise bound has
the indices \(t+\ell_D+q\le t+5\), \(t+\ell_D\le t+3\), \(q\le3\) and \(q+\mu\le4\). Take \(\sup_s\)
on the coefficients and \(L^2_s\) on \(g\). By Corollary~\ref{S7:cor:coefZ} and~\eqref{S7:eq:embed}, each of
the three products is bounded by \(C(1+\n{Z-Z_0}_A)\n g_a\), where:
\begin{itemize}
\item \(A=10+\sum_k(\sigma_k-10)^+\), by convexity of \(\sigma\mapsto\log\n{Z-Z_0}_\sigma\), up to constants, on
\([10,\infty)\) (Lemma~\ref{S1b:lem:interp});
\item the coefficient levels are \(\sigma(i,0)=i+7\), \(\sigma(i,3)=i+8\), and
\(\sigma(i,t+3)=\sigma(i,t+5)=i+m-j+8\);
\item the \(g\)-levels are \(a=b+m-j+\lceil l/5\rceil\) for the first product and \(a=b+1\) for the
other two.
\end{itemize}
For \(\tau_h\) the analogous bound has the two products
\(\nrm{F_1}{0}\n{\partial_s^ph}_{H^{t+2\ell_D}}\) and \(\nrm{F_1}{t+3}\n{\partial_s^ph}_{H^3}\), with
\(h\)-levels \(a_h=p+m-j+1\) and \(p+1\).

\begin{lemma}[Level count]\label{S7:lem:levels}
For every \(m\ge2\), \(2\le j\le m\) and every term:
\begin{itemize}
\item either \(a=m\), and then \(A=10\) and the \(g\)-factor is \(\partial_s^bg\) with \(b<j\), at an
angular index at most \(5(m-b)\); precisely, either \(b=j-1\), \(i_1=0\), \(i_2=n_P\), or \(b=j-2\),
\(i_1=i_2=0\) and the term is \(B^{-1}T^{-1}B^{-*}\Op_{32}\partial_1g\) with \(l>5\);
\item or \(1\le a\le m-1\), \(A\le m+8\) and \(A+a\le m+9\).
\end{itemize}
For \(h\)-terms, \(a_h\le m-1\) and \(A+a_h\le m+9\).
\end{lemma}

\begin{proof}
Put \(\Sigma=i_1+i_2+b=j-2+n_P+n_g\), so that \(b=\Sigma-i_1-i_2\), and recall \(i_2\ge n_P\).

\emph{First product.} Here \(A=10+(i_1-3)^++(i_2-3)^+\). Put \(k_0=n_P+n_g+\lceil l/5\rceil-1\); then
\(k_0\le2\), and \(k_0\le1\) when \(l>5\), since then \(n_P=n_g=0\). One computes
\[
a=m-j+b+\lceil l/5\rceil=m-1+k_0-(i_1+i_2),\qquad
A+a=m+9+k_0-\min(i_1,3)-\min(i_2,3).
\]
If \(k_0=2\), then \(n_P=n_g=1\) and \(i_2\ge1\). Hence always \(i_1+i_2\ge k_0-1\), so \(a\le m\), with
equality exactly when \(i_1+i_2=k_0-1\). Going through \(k_0\in\{1,2\}\), equality means \(b=j-1\),
\(i_1=0\), \(i_2=n_P\) (if \(l\le5\)), or \(b=j-2\), \(i_1=i_2=0\) (if \(l>5\)). Then \(A=10\), and the angular
index is \(t+l\le5(m-j+\lceil l/5\rceil)=5(m-b)\). Otherwise \(i_1+i_2\ge k_0\), and \(A+a\le m+9\): this
is clear if \(i_1,i_2\le3\), and otherwise the minima add up to at least \(3\ge k_0\).

\emph{Second product.} Here
\[
A=10+(i_1-3)^++(i_2+m-j-2)^+,\qquad a=b+1=j-1+n_P+n_g-i_1-i_2\le j\le m .
\]
Equality \(a=m\) forces \(j=m\), \(n_g=1\), \(i_1=0\), \(i_2=n_P\), which is the case \(b=j-1\) above, with \(A=10\)
and the factor \(\partial_s^{m-1}g\) in \(H^1\). When \(a\le m-1\),
\[
A+a=
\begin{cases}
m+7+n_P+n_g-\min(i_1,3)\le m+9, & i_2+m-j-2\ge0,\\
10+a\le m+9, & i_2+m-j-2<0,\ i_1\le3,\\
j+6+n_P+n_g-i_2\le m+7, & i_2+m-j-2<0,\ i_1>3.
\end{cases}
\]

\emph{Third product.} Here
\[
A=10+(i_1+m-j-2)^++(i_2-2)^+,\qquad a=b+1 ,
\]
as before. The case \(a=m\) is again \(b=j-1=m-1\), with \(A=10\) and the factor in \(H^4\). When \(a\le m-1\),
since \(n_P+n_g\le2\) and \(j\le m\),
\[
A+a=
\begin{cases}
m+7+n_P+n_g+(i_2-2)^+-i_2\le m+9, & i_1+m-j-2\ge0,\\
10+a\le m+9, & i_1+m-j-2<0,\ i_2\le2,\\
j+7+n_P+n_g-i_1\le m+9, & i_1+m-j-2<0,\ i_2>2.
\end{cases}
\]

In every case with \(a\le m-1\), also \(a\ge1\), so \(A\le m+9-a\le m+8\). For the \(h\)-terms,
\(i_1+p=j-2\), and the two products have
\[
\begin{aligned}
A&=10+(i_1-3)^+, & a_h&=m-1-i_1, & A+a_h&\le m+9,\\
A&=10+(i_1+m-j-2)^+, & a_h&=j-1-i_1, & A+a_h&\le\max\{m+7,\ 9+j-i_1\}\le m+9 .
\end{aligned}
\]
\end{proof}

\begin{proof}[Proof of Proposition~\ref{S7:prop:S}]
For \(m\le1\) only the steps \(j=0,1\) occur, and they are covered by~\eqref{S4:eq:j01}. For \(m\ge2\), induct on \(m\), and within level \(m\) on
\(j\). Terms with \(a=m\) involve \(\partial_s^bg\) with \(b<j\) at an angular index at most
\(5(m-b)\), or \(\partial_s^{m-1}g\) in \(H^4\). They are bounded at the previous steps in~\(j\), with
coefficients bounded by the standing assumptions, by \(CR_m\).

For the other terms, the induction hypothesis gives \(\n g_a\le CR_a\). We need to estimate
\((1+\n{Z-Z_0}_A)R_a\) by \(R_m\). There are two cases.
\begin{itemize}
\item \(a\ge3\): apply Lemma~\ref{S7:lem:count} to \(Z-Z_0\) and \(h\) with \(l_1=10\), \(l_2=3\), \(L=m-2\); the excess is \((A-10)+(a-2)\le m-3\le L\). This gives
\((1+\n{Z-Z_0}_A)\n h_{a+1}\le CR_m\). Also \(\n{Z-Z_0}_A\n{Z-Z_0}_{a+8}\le C\n{Z-Z_0}_{10}\n{Z-Z_0}_{A+a-2}\)
with \(A+a-2\le m+7\).
\item \(a\le2\): \(\n g_a\le CR_2\le C\n h_3\), since \(\n{Z-Z_0}_{10}\le1\), and \(A\le m+8\).
\end{itemize}
For the \(h\)-terms, estimate \((1+\n{Z-Z_0}_A)\|h\|_{a_h}\) using \(A+a_h\le m+9\), \(a_h\ge1\), and the same counting. In all cases the term is at most \(CR_m\).
\end{proof}

\subsection{Existence and the tame inverse}\label{sec:existence}

\begin{proposition}[Existence]\label{S4:prop:galerkin}
Under the conditions of Section~\ref{sec:angularinput}, let \(\tilde m\ge2\), \(Z-Z_0\in\X{\tilde m+8}\)
and \(h\in\X{\tilde m+1}\). Then \(S_Zg=h\) has a unique solution \(g\in\E{\tilde m}\), and it satisfies
the bounds of Proposition~\ref{S7:prop:S} for \(0\le m\le\tilde m\).
\end{proposition}

\begin{proof}
Let \(P_N\) be the angular Fourier projection onto \(|\bm k|\le N\). On \(P_N L^2\otimes H^1_0(I)\) the
form \(\qf_Z\) is coercive. Indeed, for smooth \(w\) in this space,
\(\n{B\Ns w}\ge\n{P_NB\Ns w}\ge\min_{|\bm k|\le N}|B(\bm k)|\,\n{w_s-P_N(\bm v\cdot\nabla_{\bm\theta}+\mathfrak n)w}\), and
\(\n w_{L^2_sH^1_{\bm\theta}}\le C_N\n w_{(-\tau_D)}\le C_N\qf_Z[w]^{1/2}\) by~\eqref{RP:eq:weak}; both extend to
this space by density, since for band-limited \(w\) both sides are continuous in \(H^1_s\).
So~\eqref{eq:E} gives \(\n{w_s}_{(0)}\le C_N\qf_Z[w]^{1/2}\). Lax--Milgram gives \(g_N\) with
\(P_NS_Zg_N=P_Nh\). This is a second-order ODE system in \(s\) with invertible leading matrix
\(B^*(P_NTP_N)B\) (see \eqref{S4:eq:channel}), so \(g_N\) is as smooth in \(s\) as the state and the data allow.

\emph{Uniform estimates.} Lemmas~\ref{RP:lem:weak}, \ref{lem:twoweights} and~\ref{lem:sharpcomm}, the
identity~\eqref{RP:eq:identity} and the bound~\eqref{RP:eq:Xbound} are stated for smooth Dirichlet functions. They extend by
density to Dirichlet functions which are band-limited in the angles and belong to \(H^1\) in \(s\), since for such functions
both sides are continuous in \(H^1(I)\); in~\eqref{RP:eq:identity} the term \(\la S_Zg,\Ls^{2r}g\ra\) is then read as
\(\qf_Z(g,\Ls^{2r}g)\). The proof of Proposition~\ref{prop:allevel} applies to \(g_N\), with \(h\)
replaced by \(P_Nh\). Indeed \(\Ls^{2r}g_N\) lies in the range of \(P_N\), so
\(\la S_Zg_N,\Ls^{2r}g_N\ra=\la P_Nh,\Ls^{2r}g_N\ra\) and~\eqref{RP:eq:identity} holds; the other
ingredients (Lemmas~\ref{RP:lem:weak}, \ref{lem:twoweights} and~\ref{lem:sharpcomm}) concern the function \(g_N\) and
the operator \(S_Z\), not the equation. Also
\(\n{P_Nh}_{(t)}\le\n h_{(t)}\). For the recovery of the normal derivatives, \eqref{S4:eq:recovery} holds with every operator
compressed by \(P_N\). Compression does not increase decay norms, \(\nrm{P_NAP_N}{N'}\le\nrm{A}{N'}\). The
frozen part \(\bar T\) of \(T\) is a multiplier and commutes with \(P_N\). Hence
\((P_NTP_N)^{-1}=\bigl(1+\bar T^{-1}P_N(T-\bar T)P_N\bigr)^{-1}(P_N\bar TP_N)^{-1}\) on
\(\operatorname{ran}P_N\), and this inverse obeys the bounds of Proposition~\ref{S3a:prop:T}, uniformly in \(N\), and the derivatives
\(\partial_s^i(P_NTP_N)^{-1}\) are sums of products of \((P_NTP_N)^{-1}\) and \(P_N\partial_s^kTP_N\). So the proof of
Proposition~\ref{S7:prop:S} applies verbatim to \(g_N\), and the proposition holds for \(g_N\) uniformly in \(N\), for
\(m\le\tilde m\).

\emph{Limit and uniqueness.} A subsequence converges weakly in \(\X{\tilde m}\) to some
\(g\in\E{\tilde m}\) with the same bounds. Testing \(P_NS_Zg_N=P_Nh\) against a fixed band-limited
Dirichlet function and passing to the limit gives \(S_Zg=h\) in the weak sense, hence in
\(\X{\tilde m-2}\). If \(S_Zg=0\), then \(\qf_Z[g]=0\), so \(g=0\) by Theorem~\ref{SE:thm:coercivity}.
\end{proof}

\begin{theorem}[Tame inverse]\label{S4:thm:Hlin}
There is \(\varepsilon_1\in(0,\varepsilon_2]\), and for every integer \(m\ge0\) a constant \(C_m\), with
the following property. Let \(0<|\varepsilon|<\varepsilon_1\), let \(\tilde m\ge2\), let
\(Z\in\mathcal U_\varepsilon\) with \(Z-Z_0\in\X{\tilde m+8}\), where \(\mathcal U_\varepsilon\) is a neighbourhood as
in Proposition~\ref{prop:Ueps}, and let \(h\in\X{\tilde m+1}\). Then \(D\Fop(Z)\varrho=h\) has a unique
solution \(\varrho\in\E{\tilde m}\), and
\begin{equation}\label{S4:eq:main}
\n\varrho_m\le C_m\Bigl(\n h_{m+1}+\bigl(1+\n{Z-Z_0}_{m+8}\bigr)\n h_3\Bigr),
\qquad 0\le m\le\tilde m .
\end{equation}
Neither \(\varepsilon_1\) nor the constants \(C_m\) depend on
\(\varepsilon\) or on \(\tilde m\). The top trace of \(Z\) is arbitrary here; the Dirichlet conditions are imposed on
\(\varrho\). If \(\tilde m<7\), where Proposition~\ref{S7:prop:R4} does not apply, \(D\Fop(Z)\varrho\) is understood as
\(\Cz^*S_Z\Cz\varrho\), in accordance with Lemma~\ref{S4:lem:congruence}.
\end{theorem}

\begin{proof}
On \(\mathcal U_\varepsilon\) the conditions of Section~\ref{sec:angularinput} hold for small
\(|\varepsilon|\), and the threshold does not depend on any level; we call it \(\varepsilon_1\). Given
\(h\), set \(\tilde h=(\Cz^*)^{-1}h=-\nu^{-1}h\circ\bm\Theta^{-1}\), solve
\(S_Zg=\tilde h\) by Proposition~\ref{S4:prop:galerkin}, and put \(\varrho=\Cz^{-1}g=-Z_s\,g\circ\bm\Theta\).
Then \(D\Fop(Z)\varrho=h\) by Lemma~\ref{S4:lem:congruence}, and uniqueness follows from
that of \(S_Z\).

For the estimate we combine Proposition~\ref{S7:prop:S} with Lemma~\ref{S4:lem:congruence}. At level
\(m\), Proposition~\ref{S7:prop:S} needs \(\tilde h\) at level \(m+1\), and \(\varrho=\Cz^{-1}g\) needs
\(g\) at level \(m\). For \(m\le4\) we use the non-tame bounds of Lemma~\ref{S4:lem:congruence} (levels
\(\le5\)) for both \(\Cz^{-1}\) and \((\Cz^{*})^{-1}\); this introduces no extra term. For \(m=5\), the same
holds for \(\Cz^{-1}\), and the tame bound gives \(\n{\tilde h}_6\le C(\n h_6+\n{Z-Z_0}_8\n h_5)\le
C\n h_6\), since \(\n{Z-Z_0}_8\) is bounded on \(\mathcal U_\varepsilon\). For \(m\ge6\), the extra terms are
\(\n{Z-Z_0}_{m+3}\n h_5\) and
\(\n{Z-Z_0}_{m+2}\n g_5\le C\n{Z-Z_0}_{m+2}(\n h_6+(1+\n{Z-Z_0}_{13})\n h_3)\).
Lemma~\ref{S7:lem:count} reduces each of them to \(C(\n h_{m+1}+(1+\n{Z-Z_0}_{m+8})\n h_3)\).
\end{proof}

\noindent Thus the inverse loses one level on the source, the coefficient term is eight levels above
the output, and the low norm of the source is at level \(3\). The constants do not depend on \(\varepsilon\). The
amplitude enters only through the neighbourhood \(\mathcal U_\varepsilon\), whose radius is of the order
\(\varepsilon^2\), and through the thresholds.

\section{The iteration scheme and the wall problem}\label{sec:NM}

In this section we formulate the Nash--Moser iteration which is used for both problems, and prove
Theorem~\ref{thm:main}. The inverse of Theorem~\ref{S4:thm:Hlin} loses a fixed number of levels, with constants which do
not depend on \(\varepsilon\), but it is available only on the neighbourhood \(\mathcal U_\varepsilon\), whose radius is
of the order \(\varepsilon^2\). We therefore start the iteration at an approximate solution and rescale the increment by
\(\varepsilon^2\). In the rescaled variables the scheme is a standard one, on a ball whose radius is large compared with
the residual at the starting point.
In the induction we control the residual at level \(5\) and the iterates at level \(12\); all
higher norms are allowed to grow, and a bootstrap argument then gives convergence at every level. The scheme also bounds
the solution by the residual at the starting point, and this gives the expansions in powers of \(\varepsilon\).
The inverse of the linearised water
wave problem, which is constructed in Section~\ref{sec:wavelinear}, has the same structure after a rescaling of the
parameters, and we therefore state the scheme in a form which covers both cases.

\begin{remark}\label{rem:abstractNM}
The scheme~\eqref{NM:eq:iteration} below, which alternates Newton steps with smoothing, goes back to
Moser~\cite{Moser61}. Saint Raymond~\cite{SaintRaymond89} used it in a short proof of a Nash--Moser theorem with smooth
solutions, in which the residual at the starting point has to be small in one low norm only. Texier and
Zumbrun~\cite{TexierZumbrun11} extended his proof to singular perturbation problems, in which the inverse loses powers
of \(\varepsilon\). Proposition~\ref{NM:prop:closing} is a version of Saint Raymond's theorem, and the proof follows
his. We give the proof in full, because it is short and because we use two facts which are not part of his statement:
the solution lies in the ball \(\mathcal V\), and it is bounded by the residual at every level, which
is~\eqref{NM:eq:linear}. The Nash--Moser--H\"ormander theorem of Baldi and Haus~\cite{BaldiHaus17} gives such bounds,
with a sharp loss of regularity, but it requires more of the smoothing operators, for instance an inverse inequality
on their ranges. This holds for Fourier projections, but not for the operators of Section~\ref{sec:scale}, whose
ranges have infinite dimension.
\end{remark}

\subsection{The scheme}\label{sec:ingredients}

Let \((E_\sigma)_{\sigma\ge1}\) and \((F_\sigma)_{\sigma\ge5}\) be two decreasing families of Banach spaces,
indexed by integers, with nondecreasing norms, which are both denoted by \(\n\cdot_\sigma\), and let
\(E_\infty=\bigcap_\sigma E_\sigma\) and \(F_\infty=\bigcap_\sigma F_\sigma\). Let \(0<\mathsf r\le1\) and
\(\mathsf e\ge0\) be two numbers: the radius of a ball, and a bound for the residual at its centre. We make the
following assumptions, in which the constants do not depend on \(\mathsf r\) and \(\mathsf e\).
\begin{enumerate}[label=(\Roman*)]
\item \emph{Smoothing.} The scale \((E_\sigma)\) has the smoothing property~\textup{(S)} of
Section~\ref{sec:scale}.
\item \emph{Direct estimates.} There is a map \(\mathscr G\) from
\[
\mathcal V=\bigl\{y\in E_{10}:\ \n y_{10}\le\mathsf r\bigr\}
\]
to \(F_5\), which maps \(\mathcal V\cap E_\infty\) into \(F_\infty\) and is twice continuously
differentiable along every line segment in \(\mathcal V\), with derivatives \(D\mathscr G(y)\varrho\) and
\(D^2\mathscr G(y)[\varrho,\varrho]\) which are linear and quadratic in \(\varrho\in E_{10}\). For
\(y\in\mathcal V\cap E_\infty\) and \(\sigma\ge5\), and for \(y\in\mathcal V\) and
\(\varrho\in E_{10}\), respectively,
\begin{equation}\label{NM:eq:direct}
\begin{gathered}
\n{\mathscr G(y)}_\sigma\le C_{\sigma}\bigl(\mathsf e+\n y_{\sigma+2}\bigr),\\
\n{D\mathscr G(y)\varrho}_5\le C\n\varrho_7,\qquad
\n{D^2\mathscr G(y)[\varrho,\varrho]}_5\le C\n\varrho_7^2 .
\end{gathered}
\end{equation}
\item \emph{Inverse.} For \(y\in\mathcal V\cap E_\infty\), the operator
\(D\mathscr G(y)\) is a bijection from \(E_\infty\) onto \(F_\infty\), and for every \(\sigma\ge4\) and \(h\in F_\infty\),
\begin{equation}\label{NM:eq:inverse}
\n{D\mathscr G(y)^{-1}h}_\sigma\le C_{\sigma}\bigl(\n h_{\sigma+1}+(1+\n y_{\sigma+8})\n h_5\bigr).
\end{equation}
\end{enumerate}
In the applications \(\mathscr G\) and \(\mathsf e\) depend on \(\varepsilon\), \(\mathsf r\) does not, and \(\mathsf e\) is a
positive power of \(|\varepsilon|\).

For \(M\ge\max\{2,\mathsf N_{\min}\}\), with \(\mathsf N_{\min}\) as in~\textup{(S)}, put
\[
\mathsf N_n=M^{(3/2)^n},
\]
so that \(\mathsf N_{n+1}=\mathsf N_n^{3/2}\) and \(\mathsf N_n\ge\mathsf N_0=M\).
Set \(y_0=0\) and, as long as \(y_n\in\mathcal V\cap E_\infty\),
\begin{equation}\label{NM:eq:iteration}
r_n=\mathscr G(y_n),\qquad v_n=-D\mathscr G(y_n)^{-1}r_n,\qquad
w_n=S_{\mathsf N_n}v_n,\qquad y_{n+1}=y_n+w_n .
\end{equation}
The inverse is taken exactly, at the current point; all \(y_n\) lie in \(E_\infty\). Since
\(r_n+D\mathscr G(y_n)v_n=0\), Taylor's formula gives
\begin{equation}\label{NM:eq:residual}
r_{n+1}=-D\mathscr G(y_n)(1-S_{\mathsf N_n})v_n+\int_0^1(1-t)\,
D^2\mathscr G(y_n+tw_n)[w_n,w_n]\dd t .
\end{equation}

\begin{proposition}[Convergence of the scheme]\label{NM:prop:closing}
Suppose that \textup{(I)--(III)} hold. Then there are \(M\ge\max\{2,\mathsf N_{\min}\}\) and \(c>0\), depending only
on the constants in \textup{(I)--(III)}, such that the following holds if \(\mathsf e\le c\,\mathsf r\). The
iteration~\eqref{NM:eq:iteration} is defined for every \(n\), and \(\n{y_n}_{12}\le\mathsf r\); in particular
\(y_n\in\mathcal V\). Moreover \(y_n\to y_\infty\) in \(E_\sigma\) for every \(\sigma\), so that
\(y_\infty\in\mathcal V\cap E_\infty\). The limit satisfies \(\mathscr G(y_\infty)=0\) and
\begin{equation}\label{NM:eq:linear}
\n{y_\infty}_\sigma\le C_\sigma\,\mathsf e\qquad\text{for every }\sigma\ge1 .
\end{equation}
The constants in~\eqref{NM:eq:linear} depend only on \(\sigma\) and on the constants in \textup{(I)--(III)}.
\end{proposition}

\begin{proof}
Constants \(C\) below can change between steps, and may depend on the constants in \textup{(I)--(III)}, but not on
\(\mathsf r\), \(\mathsf e\), \(n\) or \(M\). Put \(\mathsf e_*=C_5M^{16}\mathsf e\), where \(C_5\ge1\) is the constant
in~\eqref{NM:eq:direct} for \(\sigma=5\). The order of choices is: first \(M\) large, then \(c\) small. We assume
throughout that \(\mathsf e_*\le1\); note that \(\mathsf e\le\mathsf e_*\). Since \((3/2)^i\ge1+i/2\) and \(M\ge2\),
\[
\sum_{i\ge0}\mathsf N_i^{-8}\le2\,\mathsf N_0^{-8}=2M^{-8} .
\]
We prove by induction that, for every \(n\),
\[
\n{y_n}_{12}\le\mathsf r\qquad\text{and}\qquad\n{r_n}_5\le\mathsf e_*\mathsf N_n^{-16} .
\]

\emph{Start.} \(y_0=0\), and \(\n{r_0}_5\le C_5\mathsf e=\mathsf e_*\mathsf N_0^{-16}\), by the definition of
\(\mathsf e_*\).

\emph{The increment.} Assume that the two bounds hold for the indices \(i\le n\). Since \(\mathsf r\le1\),
\eqref{NM:eq:inverse} at \(\sigma=4\) gives \(\n{v_i}_4\le C\n{r_i}_5\); here the iterate enters at level \(12\) and the
residual at level \(5\). By (S) at levels \(4\to\sigma\),
\[
\n{w_i}_\sigma\le C_\sigma\mathsf N_i^{\sigma-4}\n{r_i}_5\le C_\sigma\mathsf e_*\mathsf N_i^{\sigma-20}\qquad(\sigma\ge4,\ i\le n).
\]

\emph{The ball.} By the bound for the increments at \(\sigma=12\), for \(0\le t\le1\),
\[
\n{y_n+tw_n}_{12}\le\sum_{i\le n}\n{w_i}_{12}\le C\mathsf e_*\sum_i\mathsf N_i^{-8}\le2CM^{-8}\mathsf e_*=C_*\mathsf e,
\]
with \(C_*=2CC_5M^{8}\). This is at most \(\mathsf r\) if \(\mathsf e\le\mathsf r/C_*\). Then the first bound holds at
\(n+1\), and the line segment from \(y_n\) to \(y_{n+1}\) lies in \(\mathcal V\).

\emph{Growth.} If \(\sigma\ge12\) and \(i<n\), then
\(\mathsf N_i^{\sigma-20}\le\mathsf N_{n-1}^{\sigma-12}\mathsf N_i^{-8}\), and \(\mathsf N_{n-1}=\mathsf N_n^{2/3}\).
Summing the bounds for the increments over \(i<n\), we get
\[
\n{y_n}_\sigma\le C_\sigma\mathsf e_*\mathsf N_n^{2(\sigma-12)/3}\qquad(\sigma\ge12).
\]

\emph{The residual.} Consider the two terms of~\eqref{NM:eq:residual}, and let \(k\ge2\) be an integer.
By~\eqref{NM:eq:direct} at the level \(8+k\) and~\eqref{NM:eq:inverse} at \(\sigma=7+k\),
\begin{align*}
\n{v_n}_{7+k}&\le C_k\bigl(\mathsf e+\n{y_n}_{10+k}+(1+\n{y_n}_{15+k})\n{r_n}_5\bigr)\\
&\le C_k\mathsf e_*\bigl(\mathsf N_n^{2(k-2)/3}+\mathsf N_n^{2(k+3)/3-16}\bigr)
\le C_k\mathsf e_*\mathsf N_n^{2(k-2)/3},
\end{align*}
where we have used \(\mathsf e\le\mathsf e_*\le1\), in particular in the term which is quadratic in \(\mathsf e_*\).
For the first term of~\eqref{NM:eq:residual}, by~\eqref{NM:eq:direct} and (S),
\(\n{D\mathscr G(y_n)(1-S_{\mathsf N_n})v_n}_5\le C\n{(1-S_{\mathsf N_n})v_n}_7\le C_k\mathsf N_n^{-k}\n{v_n}_{7+k}
\le C_k\mathsf e_*\mathsf N_n^{-(k+4)/3}\). For the second term,~\eqref{NM:eq:direct} and the bound for the increments at
\(\sigma=7\) give \(C\n{w_n}_7^2\le C\mathsf N_n^6\n{r_n}_5^2\). Hence
\begin{equation}\label{NM:eq:rgrowth}
\n{r_{n+1}}_5\le C_k\mathsf e_*\mathsf N_n^{-(k+4)/3}+C\mathsf N_n^6\n{r_n}_5^2 .
\end{equation}
Take \(k=96\). By the second bound at \(n\), and since \(\mathsf e_*\le1\), the right-hand side is at most
\(C\mathsf e_*\bigl(\mathsf N_n^{-100/3}+\mathsf N_n^{-26}\bigr)\le C\mathsf e_*\mathsf N_n^{-26}\le
CM^{-2}\mathsf e_*\mathsf N_{n+1}^{-16}\), because \(\mathsf N_{n+1}^{16}=\mathsf N_n^{24}\) and \(\mathsf N_n\ge M\). If
\(M\) is sufficiently large, this is the second bound at \(n+1\).

This fixes \(M\). The two conditions on \(\mathsf e\) which were used are \(\mathsf e_*\le1\) and
\(C_*\mathsf e\le\mathsf r\). Since \(\mathsf r\le1\), both hold if \(\mathsf e\le c\,\mathsf r\), with
\(c=\min\{(C_5M^{16})^{-1},C_*^{-1}\}\).

\emph{Convergence at every level.} From now on constants may depend on \(M\), which is fixed.
We show: if \(\n{r_n}_5\le C_Q\mathsf e_*\mathsf N_n^{-Q}\) for all \(n\),
with an integer \(Q\ge16\), then the same holds with \(Q+1\) in place of \(Q\) and with another constant; hence it holds
for every \(Q\). Indeed,~\eqref{NM:eq:rgrowth} with \(k=6Q\) gives
\[
\n{r_{n+1}}_5\le C\mathsf e_*\bigl(\mathsf N_n^{-2Q-4/3}+\mathsf N_n^{-(2Q-6)}\bigr)
\le C\mathsf e_*\mathsf N_n^{-\frac32(Q+1)}=C\mathsf e_*\mathsf N_{n+1}^{-(Q+1)}
\]
for all \(n\), because \(2Q-6\ge\frac32(Q+1)\) and \(\mathsf e_*\le1\), and \(\n{r_0}_5\le\mathsf e_*\). Consequently, by
the bound for the increments, \(\n{w_n}_\sigma\le C_{\sigma,Q}\mathsf e_*\mathsf N_n^{\sigma-4-Q}\) for \(\sigma\ge4\) and
every \(Q\), and \(\n{w_n}_\sigma\le\n{w_n}_4\) for \(\sigma<4\). For every \(\sigma\), this is summable once
\(Q>\sigma-4\), and the sum is at most \(C_\sigma\mathsf e_*=C_\sigma C_5M^{16}\mathsf e\). This gives the convergence in
every \(E_\sigma\) and~\eqref{NM:eq:linear}. The limit satisfies \(\n{y_\infty}_{12}\le\mathsf r\), so that
\(y_\infty\in\mathcal V\cap E_\infty\). By the second line of~\eqref{NM:eq:direct}, applied along the line segment
from \(y_n\) to \(y_\infty\), \(\n{\mathscr G(y_\infty)-r_n}_5\le C\n{y_\infty-y_n}_7\to0\), and \(\n{r_n}_5\to0\). Hence
\(\mathscr G(y_\infty)=0\).
\end{proof}

\begin{remark}\label{rem:NMparameters}
The last step of the proof needs no further smallness. It uses the inverse at every level, with a loss of levels which
is independent of the level, so that the first term of~\eqref{NM:eq:rgrowth} decays to any order. Every bound of the
proof is at least linear in the residual at the starting point; this is the reason for the linear
bound~\eqref{NM:eq:linear}, which we use for the expansions of the solutions and for the bounds on the parameters.
\end{remark}

\subsection{The wall problem: verification of the assumptions}\label{sec:wallNM}

Let \(b\) satisfy~\textup{(H3)}. Fix \(N\ge2\) and let \(\Zapp^{[N]}\) be the approximate solution of
Proposition~\ref{S6:prop:formal}. Let \(c_*\), \(\varepsilon_2\) and
\(\mathcal U_\varepsilon=\mathcal U_\varepsilon[\Zapp^{[2]}]\) be as in Proposition~\ref{prop:Ueps}, and let
\(\varepsilon_1\) be as in Theorem~\ref{S4:thm:Hlin}. For \(0<|\varepsilon|<\varepsilon_1\) we take
\[
E_\sigma=\E\sigma,\qquad F_\sigma=\X\sigma,\qquad\mathscr G(y)=\varepsilon^{-2}\Fop\bigl(\Zapp^{[N]}+\varepsilon^2y\bigr),
\qquad\mathsf r=\min\bigl\{1,\tfrac12c_*\bigr\},\qquad\mathsf e=|\varepsilon|^{N-1} .
\]
Since \(\n{\Zapp^{[N]}-\Zapp^{[2]}}_{10}\le C_N|\varepsilon|^3\), every \(Z=\Zapp^{[N]}+\varepsilon^2y\) with
\(y\in\mathcal V\) lies in \(\mathcal U_\varepsilon\) and has the top trace \(\varepsilon b\), for small
\(|\varepsilon|\). We check the three assumptions; the constants depend on \(N\), but not on \(\varepsilon\).

\textup{(I)} The operators \(\widetilde S_{\mathsf N}\) of Lemma~\ref{S1b:lem:trace} satisfy (S) on
\(\E\sigma\) at every level, map \(\E1\) into \(\E\infty\), and preserve the zero traces.

\textup{(II)} We have \(\n{Z-Z_0}_7\le C_N|\varepsilon|+\varepsilon^2\n y_7\le\delta\) for small
\(|\varepsilon|\), and \(\n{Z-Z_0}_{\sigma+2}\le C_{N,\sigma}|\varepsilon|+\varepsilon^2\n y_{\sigma+2}\). Since
\(D\mathscr G(y)\varrho=D\Fop(Z)\varrho\) and \(D^2\mathscr G(y)[\varrho,\varrho]=\varepsilon^2D^2\Fop(Z)[\varrho,\varrho]\),
the second line of~\eqref{NM:eq:direct} is Proposition~\ref{S7:prop:R4} at \(\sigma=5\). For the first, write
\(\mathscr G(y)=\varepsilon^{-2}\Fop(\Zapp^{[N]})+\int_0^1D\Fop(\Zapp^{[N]}+t\varepsilon^2y)y\dd t\) and use
Propositions~\ref{S6:prop:formal} and~\ref{S7:prop:R4}: the first term is \(O(|\varepsilon|^{N-1})\) at every level.

\textup{(III)} For \(y\in\mathcal V\cap\E\infty\) and \(\sigma\ge4\),
Theorem~\ref{S4:thm:Hlin} with \(m=\sigma\) gives \(v=D\Fop(Z)^{-1}h\in\E\infty\) for \(h\in\X\infty\),
with~\eqref{NM:eq:inverse}; note that \(\n h_3\le\n h_5\) and that
\(\n{Z-Z_0}_{\sigma+8}\le C_{N,\sigma}(1+\n y_{\sigma+8})\).

\subsection{Local uniqueness}\label{sec:proof}

\begin{proposition}[Local uniqueness]\label{prop:uniq}
For \(0<|\varepsilon|<\varepsilon_2\), the equation \(\Fop(Z)=0\) has at most one solution in
\(\mathcal U_\varepsilon\) with \(Z(\cdot,s_*)=\varepsilon b\). 
\end{proposition}

\begin{proof}
Let \(Z,\widetilde Z\in\mathcal U_\varepsilon\) be solutions with the same top trace. The line segment
\(Z_t=Z+t(\widetilde Z-Z)\), \(0\le t\le1\), lies in the convex set \(\mathcal U_\varepsilon\), and
by~\eqref{eq:gradient} the function \(\phi(t)=\Ared(Z_t)\) satisfies \(\phi'(0)=\phi'(1)=0\). By
Proposition~\ref{SE:prop:approxsquares}, \(\phi''(t)=\qf_{Z_t}[g_t]\) with
\(g_t=\mathcal C_{Z_t}(\widetilde Z-Z)\), which is a Dirichlet function in \(\X8\), by
Lemma~\ref{S4:lem:congruence}. By Proposition~\ref{prop:Ueps}, the estimate~\eqref{S6:eq:Bform}
holds at \(Z_t\); it extends to such \(g_t\) by density. Hence
\(\phi''(t)\ge c\,\varepsilon^2\int s|g_t|^2>0\) for every \(t\), unless \(\widetilde Z=Z\). Since
\(\phi'\) vanishes at both ends, we conclude that \(\widetilde Z=Z\).
\end{proof}

\noindent Thus \(\Ared\) is strictly convex on the set of states in \(\mathcal U_\varepsilon\) with a given top trace. The same convexity argument
was used for the uniqueness statement in~\cite{BuffoniWahlen19, BuffoniSere25}. The coefficients of \(\qf_Z\) involve
at most three derivatives of the embedding \(\bm X\), which is why the quadratic form makes sense on
\(\mathcal U_\varepsilon\), whose states lie in \(Z_0+\X{10}\).

\subsection{Existence, smoothness and the expansion}\label{sec:application}

\begin{proposition}[The solution]\label{prop:solution}
There is \(\varepsilon_0>0\) such that, for \(0<|\varepsilon|<\varepsilon_0\), the equation \(\Fop(Z)=0\) has a solution
\(Z_\varepsilon\in\mathcal U_\varepsilon \cap C^\infty(\T^2\times I)\). It is the only
solution in \(\mathcal U_\varepsilon\) with \(Z(\cdot,s_*)=\varepsilon b\). For every \(L\ge1\) and \(m\ge0\) there is \(C_{L,m}\) such that
\begin{equation}\label{eq:expansion}
\|Z_\varepsilon-\Zapp^{[L]}\|_{C^m(\T^2\times I)}+\n{Z_\varepsilon-\Zapp^{[L]}}_{m+2}\le C_{L,m}|\varepsilon|^{L+1}\qquad(0<|\varepsilon|<\varepsilon_0),
\end{equation}
where \(\Zapp^{[L]}\) is the approximate solution of
Proposition~\ref{S6:prop:formal}.
\end{proposition}

\begin{proof}
\emph{Existence.} Take \(N=2\) in the scheme of Section~\ref{sec:wallNM}, so that \(\mathsf e=|\varepsilon|\).
Let \(\varepsilon_0\) be the smallest of \(c\,\mathsf r\), with \(c\) as in Proposition~\ref{NM:prop:closing}, the threshold
of Section~\ref{sec:wallNM},
\(\varepsilon_1\) of Theorem~\ref{S4:thm:Hlin} and \((1+\sup|b|)^{-1}\); recall that \(\varepsilon_1\le\varepsilon_2\). For
\(0<|\varepsilon|<\varepsilon_0\), Proposition~\ref{NM:prop:closing} gives \(y_\infty\in\mathcal V\cap\E\infty\) with
\(\mathscr G(y_\infty)=0\). Then \(Z_\varepsilon=\Zapp^{[2]}+\varepsilon^2y_\infty\) lies in \(\mathcal U_\varepsilon\) and
solves \(\Fop(Z_\varepsilon)=0\). Since
\(\E\infty\subset C^\infty(\T^2\times I)\), \(Z_\varepsilon\) is smooth. Uniqueness is
Proposition~\ref{prop:uniq}.

\emph{The expansion.} Fix \(L\ge1\) and \(m\ge0\), and let \(N=\max\{L,2\}\). For small \(|\varepsilon|\),
Proposition~\ref{NM:prop:closing}, applied to the scheme of Section~\ref{sec:wallNM} with this \(N\), gives a solution
\(\Zapp^{[N]}+\varepsilon^2y_\infty\in\mathcal U_\varepsilon\) of \(\Fop(Z)=0\) with
\(\n{y_\infty}_{m+2}\le C\mathsf e=C|\varepsilon|^{N-1}\), by~\eqref{NM:eq:linear}. By uniqueness
this solution is \(Z_\varepsilon\), so that \(\n{Z_\varepsilon-\Zapp^{[N]}}_{m+2}\le C|\varepsilon|^{N+1}\). Also
\(\Zapp^{[N]}-\Zapp^{[L]}=\sum_{j=L+1}^N\varepsilon^j v_j\) is \(O(|\varepsilon|^{L+1})\) in every norm. Hence
\(\n{Z_\varepsilon-\Zapp^{[L]}}_{m+2}\le C|\varepsilon|^{L+1}\), and~\eqref{eq:expansion} follows from
\(\X{m+2}\subset H^{m+2}(\T^2\times I)\subset C^m\).
This proves~\eqref{eq:expansion} for \(0<|\varepsilon|<\varepsilon'\), with some \(\varepsilon'\in(0,\varepsilon_0]\)
depending on \(L\). For \(\varepsilon'\le|\varepsilon|<\varepsilon_0\) the left-hand side is bounded,
by~\eqref{NM:eq:linear} for the scheme of the existence step, and
\(|\varepsilon|^{L+1}\ge\varepsilon'^{\,L+1}\). So~\eqref{eq:expansion} holds for \(0<|\varepsilon|<\varepsilon_0\), with a
larger constant.
\end{proof}

\subsection{The flow: proof of Theorem~\ref{thm:main}}

\begin{proposition}[The flow]\label{S6:prop:flow}
Let \(0<|\varepsilon|<\varepsilon_0\), and let \(Z_\varepsilon\) be the solution in
Proposition~\ref{prop:solution}. Then the functions \(\psi_\varepsilon\),
\(\bm u_\varepsilon\) and \(p_\varepsilon\) obtained from \(Z_\varepsilon\) in
Proposition~\ref{prop:reduction} belong to \(C^\infty(\overline{\Omega_\varepsilon})\) and solve~\eqref{SE:eq:euler}, the
potential \(\alpha_\varepsilon\) of that proposition is smooth on the covering of \(\overline{\Omega_\varepsilon}\), and the
properties \textup{(i)--(vi)} of Theorem~\ref{thm:main} hold.
\end{proposition}

\begin{proof}
By Proposition~\ref{prop:solution}, \(Z_\varepsilon\) is a smooth constrained state with
\(\Fop(Z_\varepsilon)=0\). Hence Proposition~\ref{prop:reduction} applies. It gives the
regularity, the Euler equations with \(p_\varepsilon=H(\psi_\varepsilon)-\frac12|\bm u_\varepsilon|^2\), and
the identity \(\bm u_\varepsilon\times(\nabla\times \bm u_\varepsilon)=H'(\psi_\varepsilon)\grad\psi_\varepsilon\).

\emph{Properties \textup{(i)}, \textup{(ii)} and \textup{(iv)}.} Since
\(\psi_\varepsilon\circ \bm X_Z=s\), we have \(\partial_z\psi_\varepsilon=1/Z_s>0\), and the walls are the
level sets \(\psi_\varepsilon=0\) and \(\psi_\varepsilon=s_*\). The field
\(\bm u_\varepsilon=\grad\alpha_\varepsilon\times\grad\psi_\varepsilon\) is tangent to the level sets of
\(\psi_\varepsilon\), and \(\alpha_\varepsilon\circ \bm X_Z=a_2+\chi\) with \(\chi\) periodic. Finally
\(H'(\psi_\varepsilon)\grad\psi_\varepsilon\ne0\), since \(H'<0\) by~\eqref{SE:eq:Bernoulli}
and~\textup{(H1)}.

\emph{Property \textup{(iii)}.} By Proposition~\ref{prop:Ueps}(i), Proposition~\ref{prop:straightening}
applies to \(Z_\varepsilon\). For each \(s\), \(\bm\theta=\bm\Theta(\bm a,s)\) are smooth angles on the torus
\(\psi_\varepsilon=s\), and by~\eqref{SE:eq:straight} the flow reads
\(\dot{\bm\theta}=\nu(s)\bm e_1\) in these angles. So the orbits are the lines parallel to the \(x\)-axis, traversed with
the constant speed \(\nu(s)\). By~\textup{(H2)}, \(k_1\ne0\) for every \(\bm k\in\Perd\setminus\{\bm 0\}\), so that every
such line is dense in \(\T^2=\R^2/\Per\), by Kronecker's theorem. The linear flow is the same on all the tori, up to
the factor \(\nu(s)\).

\emph{Property \textup{(v)}.} By~\eqref{eq:expansion} with
\(L=1\), and since \(\Zapp^{[1]}-Z_0=\varepsilon v_b\), we have \(\n{Z_\varepsilon-Z_0}_{m+2}\le C|\varepsilon|\) for
\(|\varepsilon|<\varepsilon_{0}\). In the variables \((\bm a,s)\),
\(\bm u_\varepsilon\circ \bm X_Z\) is a smooth function of \((Z_s,\nabla_{\bm a}Z,\nabla_{\bm a}\chi)\), by~\eqref{SE:eq:graphvelocity}, and
\(\bm u_0\circ \bm X_Z=(U(Z_\varepsilon),0,0)\), with the extension of \(U\); the two agree when
\(Z_\varepsilon=Z_0\). By Proposition~\ref{S7:prop:chain}, \((Z_s,\nabla_{\bm a}Z)\) costs one
level and \(\nabla_{\bm a}\chi\) none, so \(\|\bm u_\varepsilon\circ \bm X_Z-\bm u_0\circ \bm X_Z\|_{C^{k}(\T^2\times I)}\le
C\n{Z_\varepsilon-Z_0}_{k+3}\). Likewise \(\psi_\varepsilon\circ \bm X_Z=s\) and
\(\psi_0\circ \bm X_Z=\psi_0(Z_\varepsilon)\), where \(\psi_0(Z_0(s))=s\), so
\(\|\psi_\varepsilon\circ \bm X_Z-\psi_0\circ \bm X_Z\|_{C^k}\le C\n{Z_\varepsilon-Z_0}_{k+2}\). Composing with
\(\bm X_Z^{-1}\), whose \(C^k\) norm is bounded, gives~\textup{(v)}. Here \(Z_\varepsilon\le|\varepsilon|\sup|b|<1\), by the choice of \(\varepsilon_0\), so that the
extension of \(U\) is defined on the range of \(Z_\varepsilon\).

\emph{Property \textup{(vi)}, the vertical velocity.} By~\eqref{SE:eq:graphvelocity},
\(u_{\varepsilon,z}\circ \bm X_Z=t/Z_s\) with \(t=\grad_{\bm a}Z\cdot\mathsf R\grad_{\bm a}\check\alpha\), a smooth function of \((Z_s,\nabla_{\bm a}Z,\nabla_{\bm a}\chi)\) which vanishes at the
shear flow. At \(\Zapp^{[1]}=Z_0+\varepsilon v_b\) it equals \(\varepsilon U\,\partial_{a_1}v_b+O(\varepsilon^2)\) in
\(\X2\), because \(t=\varepsilon \partial_{a_1}v_b+O(\varepsilon^2)\) and \(Z_s=1/U+O(\varepsilon)\); see the proof of
Lemma~\ref{S6:lem:L}. At \(Z_\varepsilon\) we write \(\grad_{\bm a}Z_\varepsilon=\varepsilon\grad_{\bm a}v_b+\grad_{\bm a}(Z_\varepsilon-\Zapp^{[1]})\) and
\(\mathsf R\grad_{\bm a}\check\alpha=\bm e_1+\mathsf R\grad_{\bm a}\chi\), so that
\[
\frac{t}{Z_s}=\bigl(\varepsilon\grad_{\bm a}v_b+\grad_{\bm a}(Z_\varepsilon-\Zapp^{[1]})\bigr)\cdot\frac{\bm e_1+\mathsf R\grad_{\bm a}\chi}{Z_s} .
\]
Here \(\n{\grad_{\bm a}\chi}_2+\n{1/Z_s-U}_2\le C\n{Z_\varepsilon-Z_0}_3\le C|\varepsilon|\), by
Proposition~\ref{S7:prop:chain}, and \(\n{Z_\varepsilon-\Zapp^{[1]}}_3\le C\varepsilon^2\) by~\eqref{eq:expansion}. Since
\(\X2\subset C^0\), all these quantities are bounded in the supremum norm, and the difference between \(t/Z_s\) at
\(Z_\varepsilon\) and \(\varepsilon U\,\partial_{a_1}v_b\) is \(O(\varepsilon^2)\), uniformly. This gives~\eqref{eq:verticalvelocity}. The leading term does not vanish identically, since \(N_b>0\) on \((-d,0]\) (Section~\ref{sec:wallcondition}).

\emph{Property \textup{(vi)}, symmetries.} Let \(\bm v_h\in\R^2\). The map \(\Fop\), the norms
\(\n\cdot_\sigma\) and the construction of the approximate solutions in
Proposition~\ref{S6:prop:formal} commute with horizontal translations. If \(b(\cdot+\bm v_h)=b\), then
\(\Zapp^{[2]}\) is invariant under the translation by \(\bm v_h\), and so is the set
\(\mathcal U_\varepsilon\). Then \(Z_\varepsilon(\cdot+\bm v_h,\cdot)\) is a solution of \(\Fop(Z)=0\) in
\(\mathcal U_\varepsilon\), hence equal to \(Z_\varepsilon\) by Proposition~\ref{prop:uniq}, and the flow
is invariant. Conversely, a horizontal translation that leaves the flow invariant leaves its domain invariant, and thus
\(b(\cdot+\bm v_h)=b\).

Next, let \(\bm v_0\in\R^2\). If \(\bm v_0\cdot\grad b\equiv0\), then \(b\) is invariant under the translations by \(\tau\bm v_0\),
\(\tau\in\R\), and hence so is the flow, by what we have just shown; differentiating with respect to \(\tau\) at \(\tau=0\) gives
\((\bm v_0\cdot\grad)\bm u_\varepsilon\equiv0\) in \(\Omega_\varepsilon\). Conversely, suppose that
\((\bm v_0\cdot\grad)\bm u_\varepsilon\equiv0\) in \(\Omega_\varepsilon\).
Applying \(\bm v_0\cdot\grad\) to the Euler equations, we get
\(\grad(\bm v_0\cdot\grad p_\varepsilon)=0\), so that \(\bm v_0\cdot\grad p_\varepsilon\) is constant in the connected set
\(\Omega_\varepsilon\). 
The slab \(\T^2\times(-d,\min_{\T^2}(\varepsilon b))\) is nonempty, because
\(\varepsilon b=Z_\varepsilon(\cdot,s_*)>Z_\varepsilon(\cdot,0)=-d\), 
and the mean of \(\bm v_0\cdot\grad p_\varepsilon\) over a horizontal torus in it vanishes; hence the constant is zero.
Thus \(\bm v_0\cdot\grad H(\psi_\varepsilon)=\bm v_0\cdot\grad(p_\varepsilon+\frac12|\bm u_\varepsilon|^2)=0\),
and \(H'<0\) gives \(\bm v_0\cdot\grad\psi_\varepsilon=0\) in \(\Omega_\varepsilon\), and by
continuity up to the top wall. Differentiating
\(\psi_\varepsilon(x,y,\varepsilon b(x,y))=s_*\) along \(\bm v_0\), and using \(\partial_z\psi_\varepsilon>0\), gives \(\bm v_0\cdot\grad b\equiv0\).

Finally, suppose that \(\bm v_0\cdot\grad b\not\equiv0\) for every \(\bm v_0\in\R^2\setminus\{\bm 0\}\). Then no horizontal vector
\(\bm v_0\ne\bm 0\) satisfies \((\bm v_0\cdot\grad)\bm u_\varepsilon\equiv0\), by the preceding paragraph. Nor does a vector \(\bm v\in\R^3\) with a vertical component
\(v_z\ne0\), after decreasing \(\varepsilon_0\) if necessary: at the height \(z=-\frac12d\), which lies below the top wall, the mean over the horizontal torus of the first component of
\((\bm v\cdot\grad)\bm u_\varepsilon\) is \(v_z\,\partial_z\av{u_{\varepsilon,x}}=v_z\,(U'(-\frac12d)+O(\varepsilon))\), by~\textup{(v)}, and \(U'<0\) by~\textup{(H1)}. In particular the flow is not
invariant under any one-parameter group of isometries
of \(\T^2\times\R\), since such a group consists of translations, and a translation which leaves the fluid domain
invariant is horizontal.
The same is true for the periodic extension of the
flow to the slab in \(\R^3\). A one-parameter group of isometries of \(\R^3\) which maps this slab to itself consists
of horizontal translations, which we have excluded, or of the rotations \(R_\theta\), \(\theta\in\R\), about a vertical
axis. In the second case, conjugation with the translation by a period \(\bm\lambda\in\Per\setminus\{\bm 0\}\) shows that the
flow is invariant under the translations by \((I_2-R_\theta)\bm\lambda\). These vectors are nonzero for small
\(\theta\ne0\) and tend to zero as \(\theta\to0\). The horizontal translations which leave the flow invariant form a
closed group, which therefore contains a line \(\R \bm v_0\), and this has been excluded.
\end{proof}

\begin{proof}[Proof of Theorem~\ref{thm:main}]
Proposition~\ref{prop:solution} gives, for \(0<|\varepsilon|<\varepsilon_0\), the smooth solution
\(Z_\varepsilon\in\mathcal U_\varepsilon\) of \(\Fop(Z)=0\), its uniqueness among the states in \(\mathcal U_\varepsilon\) with the top trace \(\varepsilon b\), and the
expansion~\eqref{eq:expansion}. Proposition~\ref{S6:prop:flow} gives the flow and its properties.
\end{proof}

\section{The linearised water wave problem}\label{sec:wavelinear}
In this section we invert the linearisation of the water wave problem~\eqref{it:eq:map} at states near the approximate
waves of Proposition~\ref{it:prop:formal}, with tame estimates; the result is Theorem~\ref{he:thm:fixed}. The
linearisation couples the operator \(D\Fop(Z)\), which was inverted in Section~\ref{sec:linear} under Dirichlet
conditions, to an operator on the top surface. Recall from Section~\ref{sec:dispersion} that at the shear flow the latter is the Fourier multiplier \(-\disp_{\mu_0}(\bm k)\). It
vanishes on \(\mathcal K_0\), and elsewhere it is invertible, of the order \(\av {\bm k}^2\), but it is negative on the finite set
\(\mathcal K_+\) and positive on \(\mathcal K_-\). Thus the second variation of \(\mathscr J_\mu\) is indefinite, in contrast to
the wall problem. We proceed as follows. A variation is split into a function with zero top trace and an explicit
extension of its trace, defined by means of the shear flow in the straight coordinates of the state. In these variables the
two parts are coupled only through terms of size \(\varepsilon\). Moreover, the second variation in the interior loses
control only near the flat wall, at the rate of the weight \(\varepsilon^2s\) in~\eqref{S6:eq:Bform}, whereas the extension of
a surface variation of high frequency is concentrated near the surface. For this reason the coupling is small in the
energy norms (Lemma~\ref{he:lem:low}), and the equation on the surface is a small perturbation of an invertible Fourier
multiplier, so that the signs play no role. The interior and the surface are then estimated separately, for every order of
angular regularity. The kernel modes \(\pm \bm k_1,\pm \bm k_2\) are handled by a Lyapunov--Schmidt reduction in which the
parameters \(\mu=(\mathfrak g,\mathfrak s)\) are unknowns.

\subsection{The setting}\label{sec:wavesetting}

Throughout the section \textup{(H1)}, \textup{(H2)}, \textup{(F1)} and \textup{(F2)} hold, \(\beta\in\R\setminus\frac\pi2\Z\) is such that
\(\Qw(b_\beta)<1\), where \(b_\beta=\cos\beta\,\mathsf c_1+\sin\beta\,\mathsf c_2\) as in~\eqref{it:eq:LS}, and all functions are even
in the angles. We write \(\la\cdot,\cdot\ra\) for the inner product of \(L^2(\T^2\times I)\),
\(\la\cdot,\cdot\ra_\T\) for the inner product of \(L^2(\T^2)\), and
\(\n v_{(t)}=\n v_{L^2(I;H^t(\T^2))}\). We fix a constant \(C_0\) and a family \(Z^\sharp(\varepsilon)\) as
in~\eqref{eq:family} with \(b=b_\beta\), and consider pairs \((Z,\mu)\) with the following properties.
\begin{description}[leftmargin=13mm,labelwidth=11mm,style=sameline,font=\normalfont]
\item[(W1)] \(Z\) is even and belongs to the neighbourhood \(\mathcal U_\varepsilon=\mathcal U_\varepsilon[Z^\sharp]\) of
Proposition~\ref{prop:Ueps}, with \(0<|\varepsilon|<\varepsilon_2\).
\item[(W2)] \(\mu=(\mathfrak g,\mathfrak s)\) satisfies \(|\mu-\mu_0|\le C_0|\varepsilon|\).
\item[(W3)] \(\eta_Z=\varepsilon\,b_\beta+\varepsilon^2\varrho_Z\) with \(\n{\varrho_Z}_{C^2(\T^2)}\le C_0\).
\end{description}
By Proposition~\ref{prop:Ueps} and Section~\ref{sec:angularinput}, the linear theory of Section~\ref{sec:linear} is
available at such states: the top trace of the state plays no role there. Condition~\textup{(W1)} gives more
than~\textup{(W3)}. Indeed, \(Z=Z^\sharp(\varepsilon)+\varepsilon^2w\) with \(\n w_{10}\le c_*\), so that, by~\eqref{S7:eq:embed},
\(\varrho_Z\) is bounded in \(H^{45}(\T^2)\) by a constant which depends only on the family and on \(c_*\). Thus
\(\eta_Z=\varepsilon b_\beta+O(\varepsilon^2)\) in \(H^{45}(\T^2)\), and similarly \(\bm\Theta(\cdot,s_*)-\mathrm{id}\) and
\(Z_s(\cdot,s_*)-U(0)^{-1}\) are \(O(\varepsilon)\) in \(H^{30}(\T^2)\), by Proposition~\ref{S7:prop:chain}. We use
these bounds in the low norms below. In particular \textup{(W3)} follows from \textup{(W1)}, with a constant which depends
only on the family and on \(c_*\); we keep it in the list for clarity.

The constants below depend on \(C_0\) and \(\beta\), but not on \(\varepsilon\) or on the pair \((Z,\mu)\).

\begin{remark}[Uniformity in the direction]\label{rem:uniformbeta}
Let \(\mathcal I\) be a compact subset of \(\R\setminus\frac\pi2\Z\) on which \(\Qw(b_\beta)\) is bounded away from one, and suppose
that the families \(Z^\sharp\) are bounded uniformly in \(\beta\in\mathcal I\) in the sense of
Lemma~\ref{lem:uniformwall}; this is the case for the approximate waves, by Proposition~\ref{it:prop:formal}. Then the
constants of this section, and the numbers below which \(|\varepsilon|\) is required to lie, can be chosen independently of
\(\beta\in\mathcal I\). Indeed,
\(N_{b_\beta}=\cos^2\beta\,N_{\mathsf c_1}+\sin^2\beta\,N_{\mathsf c_2}\), so that
\(N_{b_\beta}'\ge\min\{N_{\mathsf c_1}',N_{\mathsf c_2}'\}\ge c\,(z+d)\) by
Lemma~\ref{lem:Qbasic}, and the walls \(b_\beta\), \(\beta\in\mathcal I\), form a set as in Lemma~\ref{lem:uniformwall}. Hence the constants of
Proposition~\ref{prop:Ueps} and Corollary~\ref{S7:cor:coefZ} are uniform in \(\beta\in\mathcal I\). The estimates of
Section~\ref{sec:linear} depend on the wall and on the family only through these constants, by
Section~\ref{sec:angularinput}, and those of the present section depend in addition only on \(C_0\) and on a lower bound for
\(|\sin\beta\cos\beta|\), which is positive on \(\mathcal I\) and enters through the inverse of the matrix \(\mathsf M_Z\) in
the proof of Proposition~\ref{he:thm:base}.
\end{remark}

\emph{Parity.} Let \(R_0\) denote the reflection of a function in the angles, \(R_0v=v(-\,\cdot\,,s)\). The functional
\(\Ared\) is invariant under \(Z\mapsto R_0Z\), the corresponding potential being \(-R_0\check\alpha[Z]\), and so is
\(\Sf_\mu\). Hence, at an even state \(Z\), the second variations \(\Qh_Z\) and \(\Hh_Z\) below are invariant under the
simultaneous reflection of their two arguments. Moreover \(\chi[Z]\) is odd, and
the maps \(\bm\Theta(\cdot,s)\) of Proposition~\ref{prop:straightening} are odd, so that
\(\Cz\), \(\Cz^*\) and the map \(\Tt_Z\) below commute with \(R_0\); so does the extension \(\Gext\), which is a Fourier
multiplier with an even symbol. Consequently all the bilinear forms of this section are invariant under the
simultaneous reflection of their arguments: they vanish when one argument is even and the other one is odd.
Thus, for even data, an equation for even unknowns which holds for all even test functions holds for all test functions,
and we shall use this without further mention. We note that the components of \(\Phi w\) do not all have the parity of \(w\), and that accordingly the individual entries of the coefficient operator \(\Op\)
need not commute with \(R_0\): for an even function \(w\), the function \(\partial_1w\) and the part \(|\nabla_{\bm\theta}|^{-1}\partial_1Q_0w_s\) of
\(Bw_s\) are odd.

We write \(f_{\rm top}=f(\cdot,s_*)\) for a function \(f\) on \(\T^2\times I\), and \(\mathfrak e_{\rm top}(Z)\) for the value at \(s=s_*\) of the kinetic term
\(\mathfrak e\) of~\eqref{SE:eq:graphvelocity} at the constrained state \(Z\), so that
\(\Ber(Z;\mu)=\mathfrak e_{\rm top}(Z)+\mathfrak g\eta_Z-\mathfrak s\curv(\eta_Z)-H(s_*)\).

\begin{lemma}[The second variation with a free top surface]\label{te:lem:green}
Let \(Z\) be a constrained state, and let \(\Qh_Z=D^2\Ared(Z)\), as a bilinear form on the smooth functions which
vanish at \(s=0\). Then \(\Qh_Z\) is symmetric,
\begin{equation}\label{te:eq:green}
\Qh_Z(\zeta,\varphi)=\la D\Fop(Z)\zeta,\varphi\ra-\la D\mathfrak e_{\rm top}(Z)\zeta,\varphi_{\rm top}\ra_\T ,
\end{equation}
and \(\Qh_Z(\zeta,\varphi)=\qf_Z(\Cz\zeta,\Cz\varphi)\) if \(\zeta\) and \(\varphi\) are Dirichlet functions, where
\(\qf_Z(\cdot,\cdot)\) is the polarisation of the form~\eqref{SE:eq:approxsquares}. The second variation of
\(\mathscr J_\mu\) is
\[
\Hh_Z(\zeta,\varphi)=\Qh_Z(\zeta,\varphi)-\Sf_\mu''(\eta_Z)[\zeta_{\rm top},\varphi_{\rm top}],\qquad
\Sf_\mu''(\eta)[\phi,\vartheta]=\int_{\T^2}\bigl(\mathfrak g\,\phi\vartheta+\mathfrak s\grad\phi\cdot \mathsf H_\eta\grad\vartheta\bigr)\dd \bm a,
\]
where \(\mathsf H_\eta=(1+|\grad\eta|^2)^{-1/2}I_2-(1+|\grad\eta|^2)^{-3/2}\grad\eta\otimes\grad\eta\), and
\begin{equation}\label{te:eq:greenH}
\Hh_Z(\zeta,\varphi)=\la D\Fop(Z)\zeta,\varphi\ra-\la D_Z\Ber(Z;\mu)\zeta,\varphi_{\rm top}\ra_\T .
\end{equation}
\end{lemma}

\begin{proof}
Both forms are second derivatives, hence symmetric. Differentiating the two formulas of Lemma~\ref{te:lem:first} in
the direction \(\varphi\) gives~\eqref{te:eq:green} and~\eqref{te:eq:greenH}. For Dirichlet functions the boundary term
vanishes, and the identity with \(\qf_Z\) is~\eqref{eq:secondvar}. The formula for \(\Sf_\mu''\) is a direct computation.
\end{proof}

Let \(\mathfrak F(Z,\mu)=(\Fop(Z),\Ber(Z;\mu))\) as in Section~\ref{sec:formalwaves}. By Lemma~\ref{it:lem:mode}, its
linearisation is
\[
\LL(\zeta,\varpi)=D\mathfrak F(Z,\mu)(\zeta,\varpi)=\bigl(D\Fop(Z)\zeta,\ D_Z\Ber(Z;\mu)\zeta+\varpi\cdot\Gamma_Z\bigr),\qquad
\Gamma_Z=\bigl(\eta_Z,-\curv(\eta_Z)\bigr),
\]
for \(\zeta\) with \(\zeta(\cdot,0)=0\) and \(\varpi\in\R^2\). By~\eqref{te:eq:greenH}, the equation
\(\LL(\zeta,\varpi)=(f,h)\) is equivalent to
\begin{equation}\label{te:eq:weaklin}
\Hh_Z(\zeta,\varphi)-\varpi\cdot\la\Gamma_Z,\varphi_{\rm top}\ra_\T=\la f,\varphi\ra-\la h,\varphi_{\rm top}\ra_\T
\end{equation}
for all smooth even \(\varphi\) with \(\varphi(\cdot,0)=0\). The two components of \(\varpi\) compensate for a normalisation
of the component in \(W_0=\operatorname{span}\{\mathsf c_1,\mathsf c_2\}\) of the top trace of \(\zeta\).

\subsection{The block form}\label{he:sec:block}

We use the notation of Section~\ref{sec:linear}: the straightening \(\bm\Theta\) and the map \(\Cz\) of
Lemma~\ref{S4:lem:congruence}, the multipliers \(B\), \(\partial_1\), \(|\nabla_{\bm\theta}|\), the map \(\Phi w=(Bw_s,\partial_1w,w)\), and the decay norms
of Section~\ref{S3a:sec:decay}. For functions \(g,w\) on \(\T^2\times I\) which vanish at \(s=0\) put
\[
\qf_Z(g,w)=\Qh_Z(\Cz^{-1}g,\Cz^{-1}w) .
\]
By Lemma~\ref{te:lem:green} and~\eqref{S3a:eq:three}, this agrees with the previous definition for Dirichlet functions, for
which \(\qf_Z(g,w)=\la\Op\,\Phi g,\Phi w\ra\) and \(S_Z=\Phi^*\Op\Phi\). Let \(\Op_0\) be the coefficient operator at the
shear flow. It is a matrix of Fourier multipliers, and under~\textup{(W1)}, by the proof of
Corollary~\ref{S7:cor:coefZ},
\begin{equation}\label{he:eq:O0}
\nrm{\Op-\Op_0}{8}\le C|\varepsilon|;\qquad\text{in particular}\quad\nrm\Op{8}^\circ=\nrm{\Op-\Op_0}{8}^\circ\le C|\varepsilon| .
\end{equation}
The \emph{straight trace} of a variation \(\zeta\) with \(\zeta(\cdot,0)=0\) is \(\xi=(\Cz\zeta)(\cdot,s_*)\). Thus
\[
\zeta_{\rm top}=\Tt_Z\xi:=-(Z_s)_{\rm top}\,\xi\circ\bm\Theta_{\rm top}.
\]
At the shear flow,
\(\Tt_0=-U(0)^{-1}\).

\begin{lemma}[The form with one Dirichlet argument]\label{he:cor:channel}
If \(w(\cdot,0)=0\) and \(u\) is a Dirichlet function, that is, \(u=0\) at \(s=0\) and at \(s=s_*\), then
\(\qf_Z(w,u)=\la\Op\,\Phi w,\Phi u\ra\).
\end{lemma}

\begin{proof}
Both sides are integrals over \(s\) of bilinear forms in \((w,w_s)\) and \((u,u_s)\) on the leaves, and they agree when both
arguments are Dirichlet functions, by~\eqref{S3a:eq:three} and polarisation. Suppose first that \(u\) vanishes for \(s\) near
\(s_*\), and let \(\chi\) be a smooth function of \(s\) which is equal to one on the support of \(u\) and vanishes near
\(s_*\). Replacing \(w\) by \(\chi w\) changes neither side, and \(\chi w\) is a Dirichlet function. The general case follows
by approximation, since both sides are continuous in \(u\) with respect to the norm of \(H^1(\T^2\times I)\).
\end{proof}

\emph{The reference extension.} Let \(E_0\) be the extension operator of Section~\ref{sec:dispersion}, and put
\[
\Gext\xi=\mathcal C_{Z_0}E_0\Tt_0\xi=\frac{U(Z_0(s))}{U(0)}\,E_0\xi .
\]
Then \(\Gext\xi\) is the solution of \(S_0w=0\) in the straight coordinates with the boundary values \(0\) at
\(s=0\) and \(\xi\) at \(s=s_*\), where \(S_0=\Phi^*\Op_0\Phi\). It is defined mode by mode by the functions
\(h_{|\bm k|}\), which do not depend on \(k_1\): the factor \(k_1^2\) in~\eqref{eq:L0} multiplies the whole
operator and drops out of the homogeneous equation. By~\eqref{he:eq:E0},
\begin{equation}\label{he:eq:G}
\n{\partial_s^j\Gext\xi}_{(t)}\le C_{j,t}\n\xi_{H^{t+j-1/2}},\qquad
\n{\Phi \Gext\xi}_{(t)}+\n{\Xi \Gext\xi}_{(t)}\le C_t\n\xi_{H^{t+1/2}},
\end{equation}
where \(\Xi w=(w_s,\nabla_{\bm\theta} w,w)\) consists of \(w\) and its full gradient. The extension gains half a derivative: by
Lemma~\ref{te:lem:E0}(ii), the mode \(\bm k\) of \(\Gext\xi\) has \(L^2(I)\)-norm at most \(C\av {\bm k}^{-1/2}|\hat\xi_{\bm k}|\), since
\(\int_{-d}^0|h_k|^2\dd z\le C\av k^{-1}\). This gain is essential below: in the interpolation
arguments it lets the surface data enter the interior estimates half a derivative lower than the interior unknown.
Moreover \(\Gext\), \(\Phi\) and
\(\Xi\) commute with every angular Fourier multiplier which does not depend on \(s\), in particular with the
powers \(\Ls^r\) of the weight of Section~\ref{sec:angular}.

\begin{lemma}[The form in terms of the full gradient]\label{rp:lem:fullgrad}
Let \(Z\) be a constrained state as in Proposition~\ref{prop:straightening} with \(\n{Z-Z_0}_7\le\delta\).
\begin{enumerate}[label=(\alph*)]
\item \emph{The Hessian density.} Let \(A=A_Z\) be the matrix~\eqref{SE:eq:Ag} and \(\mathfrak e\) the kinetic term~\eqref{SE:eq:graphvelocity}, and write \(\nabla=\nabla_{\bm a}\). For every \(v\) with
\(v(\cdot,0)=0\),
\begin{equation}\label{rp:eq:density}
\begin{aligned}
\Qh_Z[v]={}&\iint\Bigl\{\frac{(\nabla v\cdot\mathsf R\nabla\check\alpha)^2}{Z_s}
-\frac{2\,(\nabla Z\cdot\mathsf R\nabla\check\alpha)\,(\nabla v\cdot\mathsf R\nabla\check\alpha)\,v_s}{Z_s^2}
+\frac{2\mathfrak e}{Z_s}\,v_s^2\Bigr\}\dd \bm a\dd s\\
&-\iint\nabla\omega_v\cdot A\nabla\omega_v\dd \bm a\dd s .
\end{aligned}
\end{equation}
Here \(\omega_v\) is the leafwise periodic mean-zero solution of \(-\nabla\cdot(A\nabla\omega_v)=\nabla\cdot(\mathsf R^T\bm\beta_v)\), with
\[
\bm\beta_v=\frac{(\nabla v\cdot\mathsf R\nabla\check\alpha)\,\nabla Z+(\nabla Z\cdot\mathsf R\nabla\check\alpha)\,\nabla v}{Z_s}
-\frac{v_s\,\bigl(\mathsf R\nabla\check\alpha+(\nabla Z\cdot\mathsf R\nabla\check\alpha)\,\nabla Z\bigr)}{Z_s^2} .
\]
Thus
\(\Qh_Z[v]=\int_I\la\Xi_{\bm a}v,\MM_Z\Xi_{\bm a}v\ra_\T\dd s\), with \(\Xi_{\bm a}v=(v_s,\nabla_{\bm a}v)\) and
\(\MM_Z=\MM^{\rm loc}-\mathcal B^*K_A\mathcal B\). Here \(\MM^{\rm loc}\) and \(\mathcal B\) are multiplications by
smooth functions of \((\nabla_{\bm a}\check\alpha,\nabla_{\bm a}Z,Z_s)\), and \(K_A\), given by \(K_A\bm b=\nabla(\nabla\cdot A\nabla)^{-1}(\nabla\cdot\bm b)\) for vector fields \(\bm b\), acts on each leaf.
\item \emph{Straight frame.} For functions \(g,w\) which vanish at \(s=0\), and with \(v=\Cz^{-1}g=-Z_s\,g\circ\bm\Theta\), the form of~\textup{(a)} becomes
\[
\qf_Z(g,w)=\la\OO\,\Xi g,\Xi w\ra ,
\]
where \(\OO\) is given by~\eqref{rp:eq:OXi}; at each \(s\) its entries are angular operators of order zero.
\item \emph{Decay norms.} Let \(\mathbf c^{\rm fg}\) be the tuple of smooth functions of
\((D^{\le2}\bm X,\nabla_{\bm a}\chi\circ\bm\Theta^{-1})\) entering~\eqref{rp:eq:OXi}, and \(\mathbf c^{\rm fg}_0\) its value at the shear flow. Then
\(\n{\mathbf c^{\rm fg}-\mathbf c^{\rm fg}_0}_\sigma\le C_\sigma\n{Z-Z_0}_{\sigma+3}\). If, in addition, \(\n{Z-Z_0}_8\le\delta_1\) for a sufficiently
small \(\delta_1>0\), then
\[
\sup_s\nrm{\OO}{N}\le C_N\bigl(1+\n{Z-Z_0}_{\sigma^{\rm fg}(N)}\bigr),\qquad
\sup_s\nrm{\OO-\OO_0}{N}\le C_N\n{Z-Z_0}_{\sigma^{\rm fg}(N)},
\]
with \(\sigma^{\rm fg}(N)=4+\lceil(N+4)/5\rceil\) and constants depending on \(\delta_1\).
Here \(\OO_0\) is a matrix of Fourier multipliers. In particular, under \textup{(W1)} and for small \(|\varepsilon|\), \(\sup_s\nrm{\OO-\OO_0}{N}\le C|\varepsilon|\) for \(N\le26\), since then \(\sigma^{\rm fg}(N)\le10\),
and \(\sigma^{\rm fg}(N)=\sigma(0,N)-2\) with \(\sigma(i,N)\) as in Corollary~\ref{S7:cor:coefZ}.
\end{enumerate}
\end{lemma}

\begin{proof}
(a) In this part of the proof we write \(\bm p=\nabla Z\), \(\bm w=\mathsf R\nabla\check\alpha\) and \(t=\bm p\cdot \bm w\), so that \(|\bm w|^2+t^2=2Z_s^2\mathfrak e\). By~\eqref{SE:eq:graphaction} the graph action has density \(f(\bm w,\bm p,Z_s)+H(s)Z_s\), with \(f=(|\bm w|^2+(\bm p\cdot \bm w)^2)/(2Z_s)\). The term \(H Z_s\) is linear,
so the second variation in the direction \((\omega,v)\), in which \(\bm w\), \(\bm p\) and \(Z_s\) have the variations \(\dot{\bm w}=\mathsf R\nabla\omega\), \(\dot{\bm p}=\nabla v\) and \(\dot Z_s=v_s\),
is \(D^2f\):
\[
D^2f=\frac{|\dot{\bm w}|^2+\dot t^{\,2}+2t\,\dot{\bm p}\cdot\dot{\bm w}}{Z_s}-\frac{2(\bm w\cdot\dot{\bm w}+t\,\dot t)\,\dot Z_s}{Z_s^2}
+\frac{(|\bm w|^2+t^2)\,\dot Z_s^{\,2}}{Z_s^3},
\]
where \(\dot t=\dot{\bm p}\cdot \bm w+\bm p\cdot\dot{\bm w}\).
This follows from \(D^2(N/(2Z_s))=D^2N/(2Z_s)-DN\,\dot Z_s/Z_s^2+N\dot Z_s^{\,2}/Z_s^3\), with \(N=|\bm w|^2+t^2\), and \(\ddot t=2\,\dot{\bm p}\cdot\dot{\bm w}\).
Collect the terms in \(\dot{\bm w}\). The quadratic part is \(\dot{\bm w}\cdot(I_2+\bm p\otimes\bm p)\dot{\bm w}/Z_s\), and the linear part is
\(2\,\dot{\bm w}\cdot\bm\beta_v\), where \(\bm\beta_v=[(\nabla v\cdot \bm w)\bm p+t\nabla v]/Z_s-v_s(\bm w+t\bm p)/Z_s^2\) is the vector field of the statement. Since \(\delta_{\check\alpha}\mathscr A=0\) at \(\check\alpha[Z]\), the Hessian of the reduced action is the minimum over leafwise periodic
\(\omega\) of the integral of \(D^2f\), as in~\eqref{eq:step1}. The argument which leads to~\eqref{eq:step1} contains no
integration by parts in \(s\), so it applies to variations \(v\) which do not vanish at \(s=s_*\). The minimiser solves the
stated equation, and the minimum is~\eqref{rp:eq:density}.

(b) Differentiate \(v(\bm a,s)=-Z_s(\bm a,s)g(\bm\Theta(\bm a,s),s)\). Then
\(\nabla_{\bm a}v=-(\nabla_{\bm a}Z_s)g\circ\bm\Theta-Z_s\,D_{\bm a}\bm\Theta^T(\nabla_{\bm\theta} g)\circ\bm\Theta\), and
\(v_s=-Z_{ss}g\circ\bm\Theta-Z_s\bigl(g_s\circ\bm\Theta+(\nabla_{\bm\theta} g)\circ\bm\Theta\cdot\bm\Theta_s\bigr)\). Thus
\(\Xi_{\bm a}v=\mathfrak T\,(\Xi g)\circ\bm\Theta\), where \(\mathfrak T\) is a \(3\times4\) matrix of smooth functions of
\((Z_s,\nabla_{\bm a}Z_s,Z_{ss},D_{\bm a}\bm\Theta,\bm\Theta_s)\). In this proof a tilde denotes composition with \(\bm\Theta^{-1}\) on each leaf; put
\(\mathsf P=\widetilde{D_{\bm a}\bm\Theta}\), \(j=|\det\mathsf P|^{-1}\), \(A_{\bm\theta}=j\,\mathsf P\widetilde A\,\mathsf P^T\) and
\(K_{A_{\bm\theta}}\bm b=\nabla_{\bm\theta}(\nabla_{\bm\theta}\cdot A_{\bm\theta}\nabla_{\bm\theta})^{-1}(\nabla_{\bm\theta}\cdot\bm b)\). Change variables
\(\bm\theta=\bm\Theta(\bm a,s)\) on each leaf, so that \(\mathrm d\bm a=j\dd\bm\theta\) and
\(\nabla_{\bm a}\omega=D_{\bm a}\bm\Theta^T(\nabla_{\bm\theta}\widetilde\omega)\circ\bm\Theta\) for a function \(\omega\) on the leaf. The local term acquires the factor \(j\). For the nonlocal
term, recall that for a vector field \(\bm b\) on a leaf
\[
\la \bm b,K_A\bm b\ra_\T=\max_\omega\Bigl\{2\int \bm b\cdot\nabla_{\bm a}\omega\dd \bm a-\int\nabla_{\bm a}\omega\cdot A\nabla_{\bm a}\omega\dd \bm a\Bigr\},
\]
and that
\[
\int\nabla_{\bm a}\omega\cdot A\nabla_{\bm a}\omega\dd \bm a=\int\nabla_{\bm\theta}\widetilde\omega\cdot A_{\bm\theta}\nabla_{\bm\theta}\widetilde\omega\dd\bm\theta,\qquad
\int \bm b\cdot\nabla_{\bm a}\omega\dd \bm a=\int\bigl(j\mathsf P\widetilde {\bm b}\bigr)\cdot\nabla_{\bm\theta}\widetilde\omega\dd\bm\theta .
\]
Hence \(\la \bm b_1,K_A\bm b_2\ra_{L^2(\mathrm d\bm a)}=\la j\mathsf P\widetilde {\bm b}_1,K_{A_{\bm\theta}}(j\mathsf P\widetilde {\bm b}_2)\ra_{L^2(\mathrm d\bm\theta)}\) for two vector fields \(\bm b_1\), \(\bm b_2\): both vector
factors are transformed, and the Jacobian does not appear outside the operator. Together with the formula for \(\Xi_{\bm a}v\) this gives
\(\qf_Z(g,w)=\la\OO\,\Xi g,\Xi w\ra\) with
\begin{equation}\label{rp:eq:OXi}
\OO=\widetilde{\mathfrak T}^T\Bigl(j\,\widetilde\MM^{\rm loc}-\bigl(j\mathsf P\widetilde{\mathcal B}\bigr)^*K_{A_{\bm\theta}}\bigl(j\mathsf P\widetilde{\mathcal B}\bigr)\Bigr)\widetilde{\mathfrak T} .
\end{equation}

(c) \emph{Levels.} The entries of \(\mathfrak T\), \(\MM^{\rm loc}\), \(\mathcal B\), \(A\), \(\mathsf P\) and the function \(j\) are smooth
functions of \((Z_s,\nabla_{\bm a}Z,\nabla_{\bm a}Z_s,Z_{ss},D_{\bm a}\bm\Theta,\bm\Theta_s,\nabla\chi)\). By Proposition~\ref{S7:prop:chain}:
\((Z_s,\nabla_{\bm a}Z)\) cost one level, \(\nabla\chi\) none beyond that, and \((\nabla_{\bm a}Z_s,Z_{ss})\) two; \(\bm\Theta-\mathrm{id}\) costs two, and \(D_{\bm a}\bm\Theta\), \(\bm\Theta_s\) three; composition with \(\bm\Theta^{-1}\) costs nothing. So \(\mathbf c^{\rm fg}\) is three levels above \(Z-Z_0\).

\emph{Decay norms.} At fixed \(s\), \(\OO\) is a finite sum of products of operators of order zero: multiplications by entries of
\(\mathbf c^{\rm fg}\), which are bounded in \(\nrm\cdot{N}\) by \(C\n\cdot_{H^{N+2}}\) (Lemma~\ref{S3a:lem:basic}(b)), and \(K_{A_{\bm\theta}}\). Proposition~\ref{S3a:prop:G} applies to \(K_{A_{\bm\theta}}\), with \(M=A_{\bm\theta}\),
with \(\lambda_*\) bounded below (note that \(A_{\bm\theta,0}=U(Z_0(s))I_2\), \(\min U>0\)) and \(A_{\bm\theta}^\circ\) of the order \(\n{Z-Z_0}_8\) in \(H^5(\T^2)\); this is where the
smallness of \(\delta_1\) is used, and under~\textup{(W1)} it is \(O(\varepsilon)\). It gives
\(\nrm{K_{A_{\bm\theta}}-K_{\bar A_{\bm\theta}}}{N}\le C\n{A_{\bm\theta}^\circ}_{H^{N+4}}\), where \(\bar A_{\bm\theta}\) is the angular mean of \(A_{\bm\theta}\). The estimate for products in Lemma~\ref{S3a:lem:basic}(c) and \(\sup_s\n v_{H^{N+4}}\le C\n v_{1+\lceil(N+4)/5\rceil}\)~\eqref{S7:eq:embed} give
\(\sup_s\nrm{\OO}{N}\le C(1+\n{\mathbf c^{\rm fg}-\mathbf c^{\rm fg}_0}_{1+\lceil(N+4)/5\rceil})\le C(1+\n{Z-Z_0}_{4+\lceil(N+4)/5\rceil})\). At the shear flow 
all coefficients are angle-independent, so \(\OO_0\) is a multiplier. For the difference, write
\(K_{A_{\bm\theta}}-K_{A_{\bm\theta,0}}=(K_{A_{\bm\theta}}-K_{\bar A_{\bm\theta}})+(K_{\bar A_{\bm\theta}}-K_{A_{\bm\theta,0}})\). The second term is a multiplier whose symbol is at most
\(C|\bar A_{\bm\theta}-A_{\bm\theta,0}|\), so that \(\nrm{K_{A_{\bm\theta}}-K_{A_{\bm\theta,0}}}{N}\le C\n{A_{\bm\theta}-A_{\bm\theta,0}}_{H^{N+4}}\). Every term in the expansion of
\(\OO-\OO_0\) contains this difference or the multiplication by an entry of \(\mathbf c^{\rm fg}-\mathbf c^{\rm fg}_0\), and the estimates above give the second bound.
\end{proof}

\noindent The operator \(\OO\) costs two levels less than the coefficient operator \(\Op\) of Section~\ref{sec:linear}: the latter involves
\(D^{\le3}\bm X\) through the curvature terms of the squares identities, whereas the form of Lemma~\ref{rp:lem:fullgrad} involves only
\(D^{\le2}\bm X\).

\emph{The surface form.} The surface part of the second variation is \(\Sf''[\Tt_Z\xi,\Tt_Z\vartheta]\), where \(\Sf''=\Sf''_\mu(\eta_Z)\) is the form of Lemma~\ref{te:lem:green}, that is,
\(\Sf''[\phi,\vartheta]=\mathfrak g\la\phi,\vartheta\ra_\T+\mathfrak s\int_{\T^2}\nabla\phi\cdot \mathsf H_\eta\nabla\vartheta\dd \bm a\) with
\(\eta=\eta_Z\).

\begin{lemma}[The surface form in the straight coordinates]\label{rp:lem:surfform}
\(\Sf''[\Tt_Z\xi,\Tt_Z\vartheta]=\int_{\T^2}\bigl\{\nabla\xi\cdot\cA\nabla\vartheta+(\cB\cdot\nabla\xi)\vartheta+\xi\,(\cB\cdot\nabla\vartheta)+\cC\xi\vartheta\bigr\}\dd\bm\theta\),
with
\begin{gather*}
\cA=\mathfrak s (Z_s)_{\rm top}^2\,D\bm\Theta_{\rm top}\mathsf H_\eta D\bm\Theta_{\rm top}^T\,j_{\rm top},\qquad
\cB=\mathfrak s (Z_s)_{\rm top}\,D\bm\Theta_{\rm top}\mathsf H_\eta\nabla (Z_s)_{\rm top}\,j_{\rm top},\\
\cC=\bigl(\mathfrak g(Z_s)_{\rm top}^2+\mathfrak s\nabla (Z_s)_{\rm top}\cdot \mathsf H_\eta\nabla (Z_s)_{\rm top}\bigr)j_{\rm top} .
\end{gather*}
All are composed with \(\bm\Theta_{\rm top}^{-1}\), and \(j_{\rm top}=|\det D\bm\Theta_{\rm top}|^{-1}\). At the shear flow with \(\mu=\mu_0\),
\(\cA_0=\mathfrak s_0U(0)^{-2}I_2\), \(\cB_0=0\) and \(\cC_0=\mathfrak g_0U(0)^{-2}\). Since \(|\mathfrak g-\mathfrak g_0|+|\mathfrak s-\mathfrak s_0|=O(\varepsilon)\), the
differences \((\cA,\cB,\cC)-(\cA_0,\cB_0,\cC_0)\) are \(O(\varepsilon)\) in \(H^{10}(\T^2)\), and hence in \(C^1(\T^2)\), under
\textup{(W1)} and \textup{(W2)}, by the bounds stated after \textup{(W3)}.
\end{lemma}

\begin{proof}
Insert \(\nabla_{\bm a}(\Tt_Z\xi)=-(\nabla (Z_s)_{\rm top})\,\xi\circ\bm\Theta_{\rm top}-(Z_s)_{\rm top}\,D\bm\Theta_{\rm top}^T(\nabla\xi)\circ\bm\Theta_{\rm top}\) into \(\Sf''\) and change
variables \(\bm\theta=\bm\Theta_{\rm top}(\bm a)\). For the last statement, note that the coefficients are \(\mathfrak g\) and
\(\mathfrak s\) times functions which do not depend on \(\mu\): smooth functions of \((Z_s)_{\rm top}\), \(\nabla(Z_s)_{\rm top}\),
\(D\bm\Theta_{\rm top}\) and \(\nabla\eta_Z\), composed with \(\bm\Theta_{\rm top}^{-1}\). By the bounds stated
after~\textup{(W3)}, these four functions differ from their values at the shear flow by \(O(\varepsilon)\) in
\(H^{29}(\T^2)\). Hence, by the estimates~\textup{(I1)} for products and compositions and~\textup{(I3)} for the composition
with \(\bm\Theta_{\rm top}^{-1}\), the same holds in \(H^{10}(\T^2)\) for the functions of them. Together with
\(|\mu-\mu_0|\le C_0|\varepsilon|\) this gives the statement.
\end{proof}

\begin{proposition}[Block form]\label{he:prop:block}
Every smooth \(\zeta\) with \(\zeta(\cdot,0)=0\) can be written uniquely as \(\zeta=\Cz^{-1}(\Gext\xi+u)\), where
\(\xi\) is its straight trace and \(u\) is a Dirichlet function. For two such variations,
\begin{equation}\label{he:eq:block}
\Hh_Z(\zeta,\varphi)=\qf_Z(u,\psi)+\la\Rc\xi,\psi\ra+\la\Rc\vartheta,u\ra-\df_Z(\xi,\vartheta),
\qquad \varphi=\Cz^{-1}(\Gext\vartheta+\psi),
\end{equation}
where
\[
\la\Rc\xi,u\ra:=\la(\Op-\Op_0)\Phi \Gext\xi,\Phi u\ra,\qquad
\df_Z(\xi,\vartheta):=\Sf''[\Tt_Z\xi,\Tt_Z\vartheta]-\la\OO\,\Xi \Gext\xi,\Xi \Gext\vartheta\ra,
\]
with \(\Sf''=\Sf''_{\mu}(\eta_Z)\). At the shear flow with \(\mu=\mu_0\), \(\df_0(\xi,\vartheta)=\area\,U(0)^{-2}\sum_{\bm k}(-\disp_{\mu_0}(\bm k))\hat\xi_{\bm k}\overline{\hat\vartheta_{\bm k}}\).
In general we write \(\df^\bullet=\df_Z-\df_0\), and
\begin{equation}\label{he:eq:d1}
|\df^\bullet(\xi,\vartheta)|\le C|\varepsilon|\,\n\xi_{H^1}\n\vartheta_{H^1}.
\end{equation}
\end{proposition}

\begin{proof}
The decomposition is uniquely determined by \(\xi=(\Cz\zeta)(\cdot,s_*)\), \(u=\Cz\zeta-\Gext\xi\).

Expand \(\Hh_Z=\Qh_Z-\Sf''\). The terms \(\qf_Z(\Gext\xi,\psi)\) and \(\qf_Z(u,\Gext\vartheta)\) are given by
Lemma~\ref{he:cor:channel}, and \(\la\Op_0\Phi \Gext\xi,\Phi \psi\ra=\la S_0\Gext\xi,\psi\ra=0\). The term
\(\qf_Z(\Gext\xi,\Gext\vartheta)\) is given by Lemma~\ref{rp:lem:fullgrad}. At the shear flow, \(\mathcal C_{Z_0}^{-1}\Gext=E_0\Tt_0\) with \(\Tt_0=-U(0)^{-1}\), so that
\(\df_0(\xi,\vartheta)=U(0)^{-2}\bigl(\Sf''_{\mu_0}(0)[\xi,\vartheta]-\Qh_0(E_0\xi,E_0\vartheta)\bigr)\). By Lemma~\ref{te:lem:green}, \(\Lop E_0\xi=0\)
and Lemma~\ref{it:lem:mode}, \(\Qh_0(E_0\xi,E_0\vartheta)=-\la D\mathfrak e_{\rm top}(Z_0)E_0\xi,\vartheta\ra_\T\) has the symbol \(N_0(\bm k)\), which gives the formula for \(\df_0\).

For~\eqref{he:eq:d1}, note that \(\Tt_Z-\Tt_0\) is not small as an operator on \(H^1(\T^2)\), because it contains a
composition; the two arguments of \(\Sf''\) must be transformed together. By Lemma~\ref{rp:lem:surfform},
\(\Sf''[\Tt_Z\xi,\Tt_Z\vartheta]\) is a form in \(\xi\) and \(\vartheta\) whose coefficients differ from their values at \((Z_0,\mu_0)\) by
\(O(\varepsilon)\) in \(L^\infty\), so that the difference of the two forms is at most
\(C|\varepsilon|\n\xi_{H^1}\n\vartheta_{H^1}\). Moreover \(|\la(\OO-\OO_0)\Xi \Gext\xi,\Xi \Gext\vartheta\ra|\le C|\varepsilon|\n\xi_{H^{1/2}}\n\vartheta_{H^{1/2}}\)
by~\eqref{he:eq:G}.
\end{proof}

\noindent The form \(\df^\bullet\) has order two and size \(O(\varepsilon)\); it comes from the change of variables on the top
surface. This is harmless, since \(|\disp_{\mu_0}(\bm k)|\ge c\av {\bm k}^2\) for \(\bm k\notin\mathcal K_0\), by~\eqref{eq:dpm}.

\subsection{The coupling and the surface operator}\label{he:sec:energy}

The interior energy \(\qf_Z\) controls the three components of \(\Phi w\) in the weak norms of Lemma~\ref{RP:lem:weak}, uniformly in
\(\varepsilon\). Away from the flat wall it controls them in \(L^2\), at the cost of a factor \(|\varepsilon|^{-1}\), by the
weighted term in~\eqref{S6:eq:Bform}. Near the flat wall, on the other hand, the extension \(\Gext\vartheta\) is smooth, whatever
the regularity of \(\vartheta\). We therefore split \(I\) into
\[
I_{\rm bot}=\bigl[0,\tfrac12s_*\bigr],\qquad I_{\rm top}=\bigl[\tfrac12s_*,s_*\bigr],
\]
and write \(\n v_{(t),J}=\n v_{L^2(J;H^t(\T^2))}\) for an interval \(J\subset I\).

\begin{lemma}[Bounds near the surface and near the wall]\label{he:lem:strips}
Assume \textup{(W1)}.
\begin{enumerate}[label=\textup{(\roman*)}]
\item \(\n{\Phi w}_{(0),I_{\rm top}}\le C|\varepsilon|^{-1}\qf_Z[w]^{1/2}\) for every smooth Dirichlet function \(w\).
\item \(\n{\Phi\Gext\vartheta}_{(t),I_{\rm bot}}\le C_{t,N}\n\vartheta_{H^{-N}}\) for all \(t,N\ge0\).
\end{enumerate}
\end{lemma}

\begin{proof}
(i) By~\eqref{S6:eq:Bform}, which holds at \(Z\) by Proposition~\ref{prop:Ueps},
\(\qf_Z[w]\ge c\bigl(\n{B\Ns w}_{(0)}^2+\n{\partial_1w}_{(0)}^2+\varepsilon^2\n{\sqrt s\,w}_{(0)}^2\bigr)\). Since \(s\ge\frac12s_*\) on
\(I_{\rm top}\), this gives \(\n w_{(0),I_{\rm top}}\le C|\varepsilon|^{-1}\qf_Z[w]^{1/2}\). The identity~\eqref{RP:eq:Bws} and the
estimate~\eqref{RP:eq:BV} with \(t=0\) hold on each leaf, so that
\(\n{(Bw)_s}_{(0),I_{\rm top}}\le\n{B\Ns w}_{(0)}+C\bigl(\n{\partial_1w}_{(0)}+\n w_{(0),I_{\rm top}}\bigr)\).

(ii) The Fourier coefficients of \(\Gext\vartheta\) are \(\hat\vartheta_{\bm k}\,U(z)h_{|\bm k|}(z)/U(0)\), with \(z=Z_0(s)\). Let \(k>0\). By
Proposition~\ref{prop:length-one}(ii), \(h_k'/h_k=1/T_k\ge k\) on \((-d,0]\), so that \(0\le h_k(z)\le e^{kz}\). Moreover
\(h_k''=k^2h_k+2\rate_Uh_k'\ge0\), so that \(h_k'\) is nondecreasing and \(\delta\,h_k'(z)\le h_k(z+\delta)\) whenever
\(\delta>0\) and \(z+\delta\le0\). With \(z_{\rm bot}=Z_0(\frac12s_*)<0\) and \(\delta=-\frac12z_{\rm bot}\) we get
\(h_k(z)+h_k'(z)\le Ce^{-\delta k}\) for \(-d\le z\le z_{\rm bot}\). Since \(\partial_s=U^{-1}\partial_z\), the Fourier coefficients
of the three components of \(\Phi\Gext\vartheta\) at \(\bm k\ne\bm 0\) are therefore bounded on \(I_{\rm bot}\) by
\(C\av {\bm k} e^{-\delta|\bm k|}|\hat\vartheta_{\bm k}|\), and those at \(\bm k=\bm 0\) by \(C|\hat\vartheta_{\bm 0}|\).
\end{proof}

Let
\[
\mathfrak k_N=\sup_s\nrm{\Op-\Op_0}{N},
\]
so that \(\mathfrak k_8\le C|\varepsilon|\) by~\eqref{he:eq:O0}. For a Dirichlet function \(u\) we write \(\Rc^*u\) for the linear
functional \(\vartheta\mapsto\la\Rc\vartheta,u\ra\) on functions on \(\T^2\), and we measure it in the norms of \(H^t(\T^2)\) by duality with
respect to \(\la\cdot,\cdot\ra_\T\). As in Section~\ref{sec:angular}, \(\Ew_r(u)=\qf_Z[\Ls^ru]\), with the weight
\(\Ls\) of Lemma~\ref{lem:sharp}. By~(\(\Lambda\)3), \(\Ls\) is symmetric and preserves the parity and the Dirichlet
conditions.

\begin{lemma}[Bounds for the coupling]\label{he:lem:low}
Assume \textup{(W1)}, let \(u\) be a smooth Dirichlet function, and write \(\Ew_r=\Ew_r(u)\).
\begin{enumerate}[label=\textup{(\roman*)}]
\item \(\n{\Rc^*u}_{H^{-\tau_D-1/2}}\le C|\varepsilon|\,\Ew_0^{1/2}\) and
\(\n{\Rc^*u}_{H^{-1}}\le C|\varepsilon|^{1/(2\tau_D)}\,\Ew_0^{1/2}\).
\item For \(r\ge1\) and every smooth \(\vartheta\),
\[
|\la\Rc\vartheta,\Ls^{2r}u\ra|\le C_r\,\Ew_r^{1/2}\Bigl(\n\vartheta_{H^{r+1/2}}+\bigl(1+|\varepsilon|^{-1}\mathfrak k_{r+\tau_D}\bigr)\n\vartheta_{H^{1/2}}\Bigr).
\]
\item For \(r\ge1\) and \(\varkappa>0\),
\(\n{\Rc^*u}_{H^{r-1}}\le\varkappa\,\Ew_r^{1/2}+C_{r,\varkappa}\bigl(1+|\varepsilon|^{-1}\mathfrak k_r\bigr)\Ew_0^{1/2}\).
\end{enumerate}
\end{lemma}

\begin{proof}
Write \(\Op^\bullet=\Op-\Op_0\), so that \(\la\Rc\vartheta,u\ra=\int_I\la \Op^\bullet\,\Phi\Gext\vartheta,\Phi u\ra_\T\dd s\). By Lemma~\ref{S3a:lem:basic}(d),(e),
for \(t\ge0\) and at each \(s\),
\begin{equation}\label{he:eq:Ktame}
\n{\Op^\bullet\,y}_{H^t}+\n{(\Op^\bullet)^*y}_{H^t}\le C_t\bigl(\mathfrak k_0\n y_{H^t}+\mathfrak k_t\n y_{L^2}\bigr),
\end{equation}
and \(\mathfrak k_t\le C|\varepsilon|\) for \(t\le8\). By Lemma~\ref{RP:lem:weak}, \(\n{\Phi u}_{(-\tau_D)}\le C\Ew_0^{1/2}\).

(i) By~\eqref{he:eq:Ktame} and~\eqref{he:eq:G}, \(\n{\Op^\bullet\,\Phi\Gext\vartheta}_{(\tau_D)}\le C|\varepsilon|\n\vartheta_{H^{\tau_D+1/2}}\), and the pairing with
\(\n{\Phi u}_{(-\tau_D)}\) gives the first bound. Next, on \(I_{\rm bot}\) we pair in the same way and use
Lemma~\ref{he:lem:strips}(ii); the contribution is at most \(C|\varepsilon|\n\vartheta_{L^2}\Ew_0^{1/2}\). On \(I_{\rm top}\) we pair in \(L^2\)
and use Lemma~\ref{he:lem:strips}(i); the contribution is at most
\(C|\varepsilon|\n\vartheta_{H^{1/2}}\cdot|\varepsilon|^{-1}\Ew_0^{1/2}\). Hence \(\n{\Rc^*u}_{H^{-1/2}}\le C\Ew_0^{1/2}\). The second bound
follows by interpolation between the indices \(-\frac12\) and \(-\tau_D-\frac12\): the index \(-1\) is the convex combination
with the weight \(1/(2\tau_D)\) on the latter.

(ii) Since \(\Ls\) is symmetric and commutes with \(\Phi\),
\(\la\Rc\vartheta,\Ls^{2r}u\ra=\int_I\la\Ls^r\Op^\bullet\,\Phi\Gext\vartheta,\Phi\Ls^ru\ra_\T\dd s\). On \(I_{\rm top}\) this is at most
\[
C_r\n{\Op^\bullet\,\Phi\Gext\vartheta}_{(r)}\n{\Phi\Ls^ru}_{(0),I_{\rm top}}\le C_r\bigl(|\varepsilon|\n\vartheta_{H^{r+1/2}}+\mathfrak k_r\n\vartheta_{H^{1/2}}\bigr)\,|\varepsilon|^{-1}\Ew_r^{1/2},
\]
by~(\(\Lambda\)1), \eqref{he:eq:Ktame}, \eqref{he:eq:G} and Lemma~\ref{he:lem:strips}(i) for \(w=\Ls^ru\). On \(I_{\rm bot}\) it is at most
\[
C_r\n{\Op^\bullet\,\Phi\Gext\vartheta}_{(r+\tau_D),I_{\rm bot}}\n{\Phi\Ls^ru}_{(-\tau_D)}\le C_r\bigl(|\varepsilon|+\mathfrak k_{r+\tau_D}\bigr)\n\vartheta_{L^2}\Ew_r^{1/2},
\]
by~(\(\Lambda\)1), \eqref{he:eq:Ktame}, Lemma~\ref{he:lem:strips}(ii) and Lemma~\ref{RP:lem:weak} for \(\Ls^ru\).

(iii) Let \(\n\vartheta_{H^{1-r}}\le1\). By~\eqref{he:eq:G} and~\eqref{he:eq:Ktame},
\begin{align*}
\Bigl|\int_{I_{\rm top}}\la\Phi\Gext\vartheta,(\Op^\bullet)^*\Phi u\ra_\T\dd s\Bigr|&\le\n{\Phi\Gext\vartheta}_{(1/2-r)}\n{(\Op^\bullet)^*\Phi u}_{(r-1/2),I_{\rm top}}\\
&\le C_r\bigl(|\varepsilon|\n{\Phi u}_{(r-1/2),I_{\rm top}}+\mathfrak k_r\n{\Phi u}_{(0),I_{\rm top}}\bigr).
\end{align*}
By interpolation in the angular index, by~(\(\Lambda\)1), and by Lemma~\ref{he:lem:strips}(i) for \(\Ls^ru\) and \(u\),
\begin{align*}
|\varepsilon|\n{\Phi u}_{(r-1/2),I_{\rm top}}&\le C_r|\varepsilon|\,\n{\Phi\Ls^ru}_{(0),I_{\rm top}}^{1-1/(2r)}\n{\Phi u}_{(0),I_{\rm top}}^{1/(2r)}\\
&\le C_r\,\Ew_r^{(2r-1)/(4r)}\Ew_0^{1/(4r)}\le\varkappa\,\Ew_r^{1/2}+C_{r,\varkappa}\Ew_0^{1/2},
\end{align*}
and \(\mathfrak k_r\n{\Phi u}_{(0),I_{\rm top}}\le C|\varepsilon|^{-1}\mathfrak k_r\Ew_0^{1/2}\). On \(I_{\rm bot}\) we pair
\(\n{\Op^\bullet\,\Phi\Gext\vartheta}_{(\tau_D),I_{\rm bot}}\le C|\varepsilon|\n\vartheta_{H^{1-r}}\) with \(\n{\Phi u}_{(-\tau_D)}\le C\Ew_0^{1/2}\).
\end{proof}

\noindent Thus an \(H^1\) surface variation acts on the interior energy space with a norm of the order
\(|\varepsilon|^{1/(2\tau_D)}\). In (ii) and (iii) the coefficients enter in a tame way, and no commutator of \(\Ls^r\) with
the coupling is needed. The factors \(|\varepsilon|^{-1}\) multiply \(\mathfrak k_N\), which vanishes at the shear flow.

\emph{The surface operator.} Let \(W_{\perp}\) be the orthogonal complement of \(W_0\) in the even functions of \(L^2(\T^2)\),
that is, the closed span of the functions \(\cos(\bm k\cdot\bm\theta)\) with \(\bm k\notin\mathcal K_0\), let \(\Pi_{\perp}\) be the Fourier multiplier with the symbol \(1_{\bm k\notin\mathcal K_0}\), which on the even functions is the orthogonal
projection onto \(W_{\perp}\), and let \(P_n\) be the projection onto the Fourier modes with \(|\bm k|\le n\), where \(n\le\infty\). Let
\(\Dop_Z\) be the symmetric operator of the form \(\df_Z\), so that \(\df_Z(\xi,\vartheta)=\la\Dop_Z\xi,\vartheta\ra_\T\), and let
\(\Dop^\bullet=\Dop_Z-\Dop_0\). By Proposition~\ref{he:prop:block}, \(\Dop_0\) is the Fourier multiplier \(-U(0)^{-2}\disp_{\mu_0}(\bm k)\). Put
\[
\mathfrak c^{\rm s}_N=\n{(\cA,\cB,\cC)-(\cA_0,\cB_0,\cC_0)}_{H^{N+2}(\T^2)},\qquad
\mathfrak c_N=\mathfrak c^{\rm s}_N+\sup_s\nrm{\OO-\OO_0}{N+3},
\]
with the coefficients of Lemma~\ref{rp:lem:surfform}.

\begin{lemma}[The surface operator]\label{he:lem:surface}
Assume \textup{(W1)--(W3)}.
\begin{enumerate}[label=\textup{(\roman*)}]
\item The operator \(\widetilde{\Dop}^\bullet=\Lambda^{-1}\Pi_{\perp}\Dop^\bullet\Pi_{\perp}\Lambda^{-1}\) satisfies \(\nrm{\widetilde{\Dop}^\bullet}{N}\le C_N\mathfrak c_N\) for every \(N\ge0\), and
\(\mathfrak c_N\le C|\varepsilon|\) for \(N\le8\).
\item There is \(\varepsilon_3\in(0,\varepsilon_2]\) such that the following holds for \(0<|\varepsilon|<\varepsilon_3\), \(n\le\infty\) and
\(r\ge0\). If \(\xi\in P_nW_{\perp}\cap H^1(\T^2)\) and \(\gamma\in H^{r-1}(\T^2)\) satisfy \(\df_Z(\xi,\vartheta)=\la\gamma,\vartheta\ra_\T\) for all
\(\vartheta\in P_nW_{\perp}\cap H^1(\T^2)\), then
\[
\n\xi_{H^{r+1}}\le C_r\bigl(\n{\Pi_{\perp}\gamma}_{H^{r-1}}+\mathfrak c_r\n{\Pi_{\perp}\gamma}_{H^{-1}}\bigr).
\]
\end{enumerate}
\end{lemma}

\begin{proof}
(i) By Proposition~\ref{he:prop:block}, \(\Dop^\bullet\) is the sum of the operator of the form
\(\Sf''[\Tt_Z\cdot,\Tt_Z\cdot]-\Sf''_{\mu_0}(0)[\Tt_0\cdot,\Tt_0\cdot]\) and of \(-(\Xi\Gext)^*(\OO-\OO_0)\,\Xi\Gext\), where the adjoint
includes the integration over \(s\). By Lemma~\ref{rp:lem:surfform}, the first operator is a sum of terms
\(\partial_i^*a\,\partial_j\), \(\partial_i^*a\), \(a\,\partial_j\) and \(a\), where \(a\) is an entry of
\((\cA,\cB,\cC)-(\cA_0,\cB_0,\cC_0)\). The multipliers \(\Lambda^{-1}\partial_i\) and \(\Lambda^{-1}\) have order zero and norm at most
one, so that, by Lemma~\ref{S3a:lem:basic}(b),(c), each term contributes at most \(\nrm a{N}\le C\n a_{H^{N+2}}\) to
\(\nrm{\widetilde{\Dop}^\bullet}{N}\). For the second operator, \(\Xi\Gext\) acts on the Fourier mode \(\bm k\) as the multiplication by a vector
\(\bm g_{\bm k}(s)\) with \(\int_I|\bm g_{\bm k}|^2\dd s\le C\av {\bm k}\), by~\eqref{he:eq:G}. By the Cauchy--Schwarz inequality in \(s\), the
entry \((\bm k,\bm l)\) of the matrix of \(\Lambda^{-1}(\Xi\Gext)^*(\OO-\OO_0)\,\Xi\Gext\Lambda^{-1}\) is therefore at most
\(C\sup_s|(\OO-\OO_0)_{\bm k,\bm l}(s)|\), and
\[
\sum_{\bm q}\av {\bm q}^N\sup_s a_{\bm q}\bigl(\OO(s)-\OO_0\bigr)\le\Bigl(\sum_{\bm q}\av {\bm q}^{-3}\Bigr)\sup_s\nrm{\OO-\OO_0}{N+3} .
\]
The projection \(\Pi_{\perp}\) is a multiplier of norm one. The bound for \(N\le8\) follows from Lemmas~\ref{rp:lem:surfform}
and~\ref{rp:lem:fullgrad}(c).

(ii) By~\eqref{eq:dpm}, the multiplier \(\widetilde{\Dop}_0=\Lambda^{-1}\Dop_0\Lambda^{-1}\) satisfies \(|\widetilde{\Dop}_0(\bm k)|\ge c_{\perp}>0\) for
\(\bm k\notin\mathcal K_0\). The hypothesis says that \(y=\Lambda\xi\in P_nW_{\perp}\) solves
\((\widetilde{\Dop}_0+\widetilde{\Dop}^\bullet_n)y=P_n\Lambda^{-1}\Pi_{\perp}\gamma\), where \(\widetilde{\Dop}^\bullet_n=P_n\widetilde{\Dop}^\bullet P_n\); the decay norms of \(\widetilde{\Dop}^\bullet_n\) are at most those of \(\widetilde{\Dop}^\bullet\). On \(W_{\perp}\),
\(\widetilde{\Dop}_0+\widetilde{\Dop}^\bullet_n=\widetilde{\Dop}_0(1+\widetilde{\Dop}_0^{-1}\widetilde{\Dop}^\bullet_n)\), and \(\nrm{\widetilde{\Dop}_0^{-1}\widetilde{\Dop}^\bullet_n}{N}\le c_{\perp}^{-1}\nrm{\widetilde{\Dop}^\bullet}{N}\). By~(i),
\(\nrm{\widetilde{\Dop}_0^{-1}\widetilde{\Dop}^\bullet_n}{0}\le\frac12\) for small \(|\varepsilon|\). Then Lemma~\ref{S3a:lem:neumann} gives
\(\nrm{(1+\widetilde{\Dop}_0^{-1}\widetilde{\Dop}^\bullet_n)^{-1}}{N}\le C_N(1+\mathfrak c_N)\), and Lemma~\ref{S3a:lem:basic}(d) with \(t=r\) gives
\(\n y_{H^r}\le C_r\bigl(\n{\Lambda^{-1}\Pi_{\perp}\gamma}_{H^r}+(1+\mathfrak c_r)\n{\Lambda^{-1}\Pi_{\perp}\gamma}_{L^2}\bigr)\).
Here \(\n{\Lambda^{-1}\Pi_{\perp}\gamma}_{L^2}\le\n{\Lambda^{-1}\Pi_{\perp}\gamma}_{H^r}\), so that the term without the factor \(\mathfrak c_r\) is
absorbed by the first one. Since \(\n y_{H^r}=\n\xi_{H^{r+1}}\) and \(\n{\Lambda^{-1}v}_{H^t}=\n v_{H^{t-1}}\), this is the claim.
\end{proof}

\noindent The condition on \(\varepsilon\) in (ii) does not depend on \(r\), because of the polynomial bound in
Lemma~\ref{S3a:lem:neumann}. The sign of \(\disp_{\mu_0}(\bm k)\) plays no role.

\subsection{Angular estimates}\label{he:sec:levels}

By Proposition~\ref{he:prop:block}, in terms of \(\zeta=\Cz^{-1}(\Gext\xi+u)\) and of test functions
\(\varphi=\Cz^{-1}(\Gext\vartheta+\psi)\), the problem~\eqref{te:eq:weaklin} reads as follows: find a Dirichlet function \(u\), an
even \(\xi\) and \(\varpi\in\R^2\) such that
\begin{align}
\qf_Z(u,\psi)+\la\Rc\xi,\psi\ra&=\la\tilde f,\psi\ra&&\text{for all Dirichlet }\psi,\label{he:eq:B1}\\
\df_Z(\xi,\vartheta)-\la\Rc\vartheta,u\ra+\varpi\cdot\la\widetilde\Gamma,\vartheta\ra_\T&=\la\tilde h,\vartheta\ra_\T&&\text{for all even }\vartheta,\label{he:eq:B2}
\end{align}
with
\[
\tilde f=\Cz^{-*}f,\qquad\widetilde\Gamma=\Tt_Z^*\Gamma_Z,\qquad\tilde h=\Tt_Z^*h-\Gext^*\tilde f .
\]
Here \(\n{\Gext^*\tilde f}_{H^{t}}\le C\n{\tilde f}_{(t-1/2)}\) by~\eqref{he:eq:G}. We first normalise the solution by
\(\Pi_0\xi=0\), that is, \(\xi\in W_{\perp}\); the normalisation \(\Pi_0\bigl[\zeta(\cdot,s_*)\bigr]=0\) of the nonlinear problem
is restored in Theorem~\ref{he:thm:fixed}. By a \emph{Galerkin solution} we mean a solution
of~\eqref{he:eq:B1}--\eqref{he:eq:B2} in which \(u\), \(\psi\), \(\xi\in W_{\perp}\) and \(\vartheta\) are restricted to the frequencies
\(|\bm k|\le n\), for some \(n\ge\max\{|\bm k_1|,|\bm k_2|\}\); such solutions exist by the proof of Theorem~\ref{he:thm:tame} below, and
they are as smooth in \(s\) as the state and the data allow.

\begin{proposition}[Energy estimate]\label{he:thm:base}
Under \textup{(W1)--(W3)} and for \(0<|\varepsilon|<\varepsilon_3\), with a possibly smaller \(\varepsilon_3>0\), every Galerkin solution satisfies
\[
\qf_Z[u]+\n\xi^2_{H^1}+\varepsilon^2|\varpi|^2\le C\bigl(\n{\tilde f}^2_{(\tau_D)}+\n{\tilde h}^2_{H^{-1}}\bigr).
\]
\end{proposition}

\begin{proof}
Write \(\Ew_0=\qf_Z[u]\). Taking \(\psi=u\) in~\eqref{he:eq:B1} and using
Lemmas~\ref{RP:lem:weak} and~\ref{he:lem:low}(i), we get
\[
\Ew_0=\la\tilde f,u\ra-\la\Rc\xi,u\ra\le C\bigl(\n{\tilde f}_{(\tau_D)}+|\varepsilon|^{1/(2\tau_D)}\n\xi_{H^1}\bigr)\Ew_0^{1/2}.
\]
Testing~\eqref{he:eq:B2} with \(\vartheta=\mathsf c_i\), \(i=1,2\), and using \(\df_0(\xi,\mathsf c_i)=0\), gives
\(\mathsf M_Z\varpi=(\la\tilde h,\mathsf c_i\ra_\T-\df^\bullet(\xi,\mathsf c_i)+\la\Rc\mathsf c_i,u\ra)_{i=1,2}\), where
\(\mathsf M_Z=(\la\widetilde\Gamma,\mathsf c_i\ra_\T)_{i=1,2}\). By~\textup{(W1)--(W3)}, \(\mathsf M_Z\) is \(-\varepsilon U(0)^{-1}\)
times the matrix~\eqref{eq:transversality} plus \(O(\varepsilon^2)\). That matrix is invertible, since
\(\sin\beta\cos\beta\ne0\), so that \(|\mathsf M_Z^{-1}|\le C|\varepsilon|^{-1}\) for small \(|\varepsilon|\).
By~\eqref{he:eq:d1} and Lemma~\ref{he:lem:low}(i),
\[
|\varpi|\le C|\varepsilon|^{-1}\bigl(\n{\tilde h}_{H^{-1}}+|\varepsilon|\n\xi_{H^1}+|\varepsilon|\Ew_0^{1/2}\bigr).
\]
Finally, for \(\vartheta\in P_nW_{\perp}\) the equation~\eqref{he:eq:B2} reads
\(\df_Z(\xi,\vartheta)=\la\tilde h-\varpi\cdot\widetilde\Gamma+\Rc^*u,\vartheta\ra_\T\). Here \(\Pi_{\perp}\widetilde\Gamma=O(\varepsilon^2)\) in
\(H^{-1}\), by~\textup{(W3)} for \(\Gamma_Z\) and by~\textup{(W1)} for the adjoint \(\Tt_Z^*\). By
Lemma~\ref{he:lem:surface}(ii) with \(r=0\) and Lemma~\ref{he:lem:low}(i),
\[
\n\xi_{H^1}\le C\bigl(\n{\tilde h}_{H^{-1}}+\varepsilon^2|\varpi|+|\varepsilon|^{1/(2\tau_D)}\Ew_0^{1/2}\bigr).
\]
For small \(|\varepsilon|\) the three inequalities give the claim.
\end{proof}

The coefficients enter the estimates of higher order through the factor
\begin{equation}\label{he:eq:Aw}
\mathfrak f^{\rm w}_r=\nrm\Op{r+2\tau_D}^\circ+\mathfrak c_r+\frac{\mathfrak k_{r+\tau_D}}{|\varepsilon|}
+\frac{\n{\Pi_{\perp}\widetilde\Gamma}_{H^{r-1}}}{|\varepsilon|}\,.
\end{equation}
The two terms which carry the factor \(|\varepsilon|^{-1}\) vanish at the shear flow, and the following lemma bounds
them by norms of \(Z-Z_0\).

\begin{lemma}[Bounds for \(\mathfrak k_N\), \(\Pi_{\perp}\widetilde\Gamma\) and \(\mathfrak f^{\rm w}_r\)]\label{rp:prop:levels}
Assume \textup{(W1)--(W3)}.
\begin{enumerate}[label=\textup{(\alph*)}]
\item \(\mathfrak k_N\le C_N\n{Z-Z_0}_{\sigma(0,N)}\) for \(N\ge0\), with \(\sigma(0,N)=6+\lceil(N+4)/5\rceil\) as in
Corollary~\ref{S7:cor:coefZ}.
\item \(\n{\Pi_{\perp}\widetilde\Gamma}_{H^{r-1}}\le C_r\bigl(\n{Z-Z_0}_{1+\lceil(r+1)/5\rceil}+|\varepsilon|\n{Z-Z_0}_{3+\lceil(r+1)/5\rceil}\bigr)\)
for \(r\ge1\).
\item \(\mathfrak f^{\rm w}_r\le C_r\bigl(1+|\varepsilon|^{-1}\n{Z-Z_0}_{\sigma(0,r+2\tau_D)}\bigr)\) for \(r\ge1\). In particular
\(\mathfrak f^{\rm w}_r\le C_r\) if \(r+2\tau_D\le16\), and
\[
\mathfrak f^{\rm w}_{5m+\tau_D}\le C_m\bigl(1+|\varepsilon|^{-1}\n{Z-Z_0}_{m+8}\bigr)\qquad(m\ge0).
\]
\end{enumerate}
\end{lemma}

\begin{proof}
(a) At fixed \(s\) write \(\Op-\Op_0=(\Op-\bar\Op)+(\bar\Op-\Op_0)\), with the multiplier \(\bar\Op\) of
Proposition~\ref{S3a:prop:O}. Since the shear values \(\mathbf c_0\) do not depend on the angles,
\(\mathbf c-\bar{\mathbf c}=Q_0(\mathbf c-\mathbf c_0)\). By Proposition~\ref{S3a:prop:O}, whose hypotheses hold by
Corollary~\ref{S7:cor:coefZ}, and since \(\n{\mathbf c-\mathbf c_0}_{H^4}\le C\),
\[
\nrm{\Op-\bar\Op}{N}\le C_N\n{\mathbf c-\mathbf c_0}_{H^{N+4}} .
\]
The symbols of \(\bar\Op\) and \(\Op_0\) are the same smooth function of the tuples \(\bar{\mathbf c}(s)\) and
\(\mathbf c_0(s)\), respectively, and of the unit vector \(\bm l/|\bm l|\); the tuples lie in a compact set on which the
smallest eigenvalue of the matrix \(\bar M\) is bounded from below. Hence, by Lemma~\ref{S3a:lem:basic}(a),
\(\nrm{\bar\Op-\Op_0}{N}\le C\sup_{\bm l}|\bar\Op(\bm l)-\Op_0(\bm l)|\le C|\bar{\mathbf c}-\mathbf c_0|\le C\n{\mathbf c-\mathbf c_0}_{L^2(\T^2)}\).
Taking the supremum over \(s\) and using~\eqref{S7:eq:embed} and Proposition~\ref{S7:prop:chain}(ii), we get
\[
\mathfrak k_N\le C_N\sup_s\n{\mathbf c-\mathbf c_0}_{H^{N+4}}\le C_N\n{\mathbf c-\mathbf c_0}_{1+\lceil(N+4)/5\rceil}
\le C_N\n{Z-Z_0}_{6+\lceil(N+4)/5\rceil}.
\]

(b) The levels for \(r\le3\) are the same as for \(r=3\), so we may assume that \(r\ge3\). The function
\(\widetilde\Gamma=\Tt_Z^*\Gamma_Z\) is a constant multiple of \(\Gamma_Z\circ\bm\Theta_{\rm top}^{-1}\), with
\(\Gamma_Z=(\eta_Z,-\curv(\eta_Z))\). Write \(\bm\Theta_{\rm top}^{-1}=\mathrm{id}+\tilde{\bm\beta}\) and
\[
\Gamma_Z\circ\bm\Theta_{\rm top}^{-1}=\Gamma_Z+\int_0^1(\nabla\Gamma_Z)\circ(\mathrm{id}+t\tilde{\bm\beta})\cdot\tilde{\bm\beta}\dd t .
\]
Here \(\eta_Z\) is the top trace of \(Z-Z_0\), and \(\Pi_{\perp}\) is a multiplier of norm one. Moreover
\(\curv(\eta)-\Delta\eta=\nabla\cdot(g(\nabla\eta)\nabla\eta)\) with a smooth function \(g\) which vanishes to the second order at
\(0\), and \(\n{\eta_Z}_{H^6}\le C|\varepsilon|\) by the bounds after~\textup{(W3)}. So~\textup{(I1)} gives
\[
\n{\Pi_{\perp}\Gamma_Z}_{H^{r-1}}\le C\n{\Pi_{\perp}\eta_Z}_{H^{r+1}}+C\varepsilon^2\n{\eta_Z}_{H^{r+1}}
\le C\n{\eta_Z}_{H^{r+1}}\le C\n{Z-Z_0}_{1+\lceil(r+1)/5\rceil},
\]
by~\eqref{S7:eq:embed}. By~\textup{(I1)} and~\textup{(I3)}, the integral is bounded in \(H^{r-1}\) by
\(C(\n{\eta_Z}_{H^{r+2}}\n{\tilde{\bm\beta}}_{H^3}+\n{\eta_Z}_{H^6}\n{\tilde{\bm\beta}}_{H^{r-1}})\). Here
\(\n{\tilde{\bm\beta}}_{H^3}+\n{\eta_Z}_{H^6}\le C|\varepsilon|\), by the bounds after~\textup{(W3)} and~\textup{(I3)}, and, by~\eqref{S7:eq:embed},
Proposition~\ref{S7:prop:chain}(i) and~\textup{(I3)},
\(\n{\eta_Z}_{H^{r+2}}\le C\n{Z-Z_0}_{1+\lceil(r+2)/5\rceil}\) and \(\n{\tilde{\bm\beta}}_{H^{r-1}}\le C\n{Z-Z_0}_{3+\lceil(r-1)/5\rceil}\). Both
levels are at most \(3+\lceil(r+1)/5\rceil\).

(c) Since \(\Op_0\) is a matrix of Fourier multipliers, \(\nrm\Op{r+2\tau_D}^\circ=\nrm{\Op-\Op_0}{r+2\tau_D}^\circ\le\mathfrak k_{r+2\tau_D}\),
and by~(a) this is at most \(C_r\n{Z-Z_0}_{\sigma(0,r+2\tau_D)}\); also \(\mathfrak k_{r+\tau_D}\le C_r\n{Z-Z_0}_{\sigma(0,r+\tau_D)}\). The
coefficients of Lemma~\ref{rp:lem:surfform} are smooth functions of the traces at \(s=s_*\) of \(Z_s\), \(\nabla_{\bm a}Z_s\),
\(D_{\bm a}\bm\Theta\) and \(\nabla_{\bm a}Z\), composed with \(\bm\Theta_{\rm top}^{-1}\), and they are estimated by~\eqref{S7:eq:embed} and
Proposition~\ref{S7:prop:chain}(i); they depend linearly on \(\mu\). With Lemma~\ref{rp:lem:fullgrad}(c) this gives
\(\mathfrak c_r\le C_r(|\mu-\mu_0|+\n{Z-Z_0}_\ell)\) with \(\ell=\max\{3+\lceil(r+3)/5\rceil,\,4+\lceil(r+7)/5\rceil\}\). All the
levels which occur, including those in~(b), are at most \(\sigma(0,r+2\tau_D)\), and \(|\mu-\mu_0|\le C|\varepsilon|\le C\)
by~\textup{(W2)}. This gives the first bound. If \(r+2\tau_D\le16\), then
\(\sigma(0,r+2\tau_D)\le10\), and \(\n{Z-Z_0}_{10}\le C|\varepsilon|\) by Proposition~\ref{prop:Ueps}(i). If \(r=5m+\tau_D\), then
\(r+2\tau_D+4\le5m+\frac{17}2\), so that \(\sigma(0,r+2\tau_D)\le m+8\).
\end{proof}

\noindent For the angular order \(r=5m+\tau_D\), which is used in the recovery of the normal derivatives, the state enters the terms of
\(\mathfrak f^{\rm w}_r\) at the following levels. In each case the maximum of the level minus \(m\) is taken over \(m\ge0\)
and \(\tau_D\in[1,\frac32]\).
\begin{center}\small
\begin{tabular}{lll}
\toprule
term & level of \(Z-Z_0\) & \(\max(\text{level}-m)\)\\
\midrule
\(\mathfrak k_{r+\tau_D}\) (coupling, Lemma~\ref{he:lem:low}) & \(\sigma(0,r+\tau_D)\) & \(8\)\\
\(\nrm\Op{r+2\tau_D}^\circ\) (commutator, Lemma~\ref{lem:sharpcomm}) & \(\sigma(0,r+2\tau_D)\) & \(8\)\\
\(\sup_s\nrm{\OO-\OO_0}{r+3}\) (Lemma~\ref{rp:lem:fullgrad}) & \(4+\lceil(r+7)/5\rceil\) & \(6\)\\
\(\mathfrak c^{\rm s}_r\) (Lemma~\ref{rp:lem:surfform}) & \(3+\lceil(r+3)/5\rceil\) & \(4\)\\
\(\Pi_{\perp}\widetilde\Gamma\) in \(H^{r-1}\) (bordering) & \(3+\lceil(r+1)/5\rceil\) & \(4\)\\
\bottomrule
\end{tabular}
\end{center}

\begin{proposition}[Angular estimates of every order]\label{he:prop:allevel}
Assume \textup{(W1)--(W3)} and \(0<|\varepsilon|<\varepsilon_3\). Every Galerkin solution
of~\eqref{he:eq:B1}--\eqref{he:eq:B2} satisfies, for every real \(r\ge1\),
\begin{equation}\label{he:eq:allevel}
\Ew_r(u)^{1/2}+\n\xi_{H^{r+1}}\le C_r\Bigl(\n{\tilde f}_{(r+\tau_D)}+\n{\tilde h}_{H^{r-1}}
+\bigl(1+\mathfrak f^{\rm w}_r\bigr)\bigl(\n{\tilde f}_{(\tau_D)}+\n{\tilde h}_{H^{-1}}\bigr)\Bigr).
\end{equation}
The constants depend on \(r\), \(\beta\), \(\mathsf d_\pm\) and fixed low norms, but not on \(\varepsilon\) and not on the
truncation.
\end{proposition}

\begin{proof}
Write \(\Ew_r=\Ew_r(u)\) and \(H_0=\n{\tilde f}_{(\tau_D)}+\n{\tilde h}_{H^{-1}}\), and let
\(0<\varkappa\le\frac14\). By Proposition~\ref{he:thm:base}, \(\Ew_0^{1/2}+\n\xi_{H^1}+|\varepsilon||\varpi|\le CH_0\). The
constants \(C_r\) below do not depend on \(\varkappa\).

\emph{The surface.} As in the proof of Proposition~\ref{he:thm:base},
\(\df_Z(\xi,\vartheta)=\la\gamma,\vartheta\ra_\T\) for \(\vartheta\in P_nW_{\perp}\), with \(\gamma=\tilde h-\varpi\cdot\widetilde\Gamma+\Rc^*u\), and
\(\n{\Pi_{\perp}\gamma}_{H^{-1}}\le CH_0\). In the norm of \(H^{r-1}\) we use \(|\varpi|\le C|\varepsilon|^{-1}H_0\) and
Lemma~\ref{he:lem:low}(iii). By Lemma~\ref{he:lem:surface}(ii),
\begin{equation}\label{he:eq:surfr}
\n\xi_{H^{r+1}}\le C_r\varkappa\,\Ew_r^{1/2}+C_r\n{\tilde h}_{H^{r-1}}
+C_{r,\varkappa}\Bigl(1+\mathfrak c_r+\frac{\mathfrak k_r}{|\varepsilon|}+\frac{\n{\Pi_{\perp}\widetilde\Gamma}_{H^{r-1}}}{|\varepsilon|}\Bigr)H_0 .
\end{equation}

\emph{The interior.} Take \(\psi=\Ls^{2r}u\) in~\eqref{he:eq:B1}, which is admissible for Galerkin solutions, since \(\Ls\)
commutes with \(P_n\). By~\eqref{RP:eq:identity}, and since \(\la S_Zu,\psi\ra=\qf_Z(u,\psi)\),
\begin{equation}\label{he:eq:identity}
\Ew_r=\la\tilde f,\Ls^{2r}u\ra-\tfrac12\la u,[\Ls^r,[\Ls^r,S_Z]]u\ra-\la\Rc\xi,\Ls^{2r}u\ra .
\end{equation}
We bound the three terms. By~(\(\Lambda\)1) and~\eqref{RP:eq:weak-r},
\[
|\la\tilde f,\Ls^{2r}u\ra|=|\la\Ls^r\tilde f,\Ls^ru\ra|\le\n{\Ls^r\tilde f}_{(\tau_D)}\n{\Ls^ru}_{(-\tau_D)}
\le C_r\n{\tilde f}_{(r+\tau_D)}\Ew_r^{1/2}.
\]
The bound~\eqref{RP:eq:Xbound} holds for every smooth Dirichlet function, under the standing assumptions of
Section~\ref{sec:angularinput}; hence the second term is at most
\(\frac12\varkappa\,\Ew_r+C_{r,\varkappa}(1+\nrm\Op{r+2\tau_D}^\circ)^2\Ew_0\). By Lemma~\ref{he:lem:low}(ii) with \(\vartheta=\xi\), and by
the interpolation inequality \(\n\xi_{H^{r+1/2}}\le\varkappa\,\n\xi_{H^{r+1}}+C_{r,\varkappa}\n\xi_{H^1}\),
\[
|\la\Rc\xi,\Ls^{2r}u\ra|\le C_r\,\Ew_r^{1/2}\Bigl(\varkappa\,\n\xi_{H^{r+1}}+C_{r,\varkappa}\bigl(1+|\varepsilon|^{-1}\mathfrak k_{r+\tau_D}\bigr)\n\xi_{H^1}\Bigr).
\]
Insert the three bounds into~\eqref{he:eq:identity}, and use \(ab\le\frac18a^2+2b^2\) for the three products which contain
\(\Ew_r^{1/2}\). Since \(\varkappa\le\frac14\), the terms with \(\Ew_r\) on the right add up to at most \(\frac12\Ew_r\), and
we obtain
\begin{equation}\label{he:eq:int}
\Ew_r\le C_r\n{\tilde f}_{(r+\tau_D)}^2+C_r\varkappa^2\n\xi_{H^{r+1}}^2
+C_{r,\varkappa}\Bigl(1+\nrm\Op{r+2\tau_D}^\circ+\frac{\mathfrak k_{r+\tau_D}}{|\varepsilon|}\Bigr)^2H_0^2 .
\end{equation}

\emph{Conclusion.} Square~\eqref{he:eq:surfr} and insert it into~\eqref{he:eq:int}. The term with \(\Ew_r\) on the right is
\(C_r'\varkappa^4\Ew_r\), with a constant \(C_r'\) which does not depend on \(\varkappa\). Choose \(\varkappa\), depending on \(r\), such
that \(C_r'\varkappa^4\le\frac12\). Since \(\mathfrak k_r\le\mathfrak k_{r+\tau_D}\), this gives the bound for \(\Ew_r\)
in~\eqref{he:eq:allevel}, and then~\eqref{he:eq:surfr} gives the bound for \(\n\xi_{H^{r+1}}\).
\end{proof}

\noindent As in Section~\ref{sec:angular}, no smallness condition depending on \(r\) is needed: the commutator is absorbed
by interpolation between the weighted norms, the coupling by interpolation in the interior equation, and the perturbation
of the surface operator by the Neumann series. No power of \(\varepsilon\) is lost for the higher orders, beyond the
factors \(|\varepsilon|^{-1}\) in \(\mathfrak f^{\rm w}_r\).

\subsection{Normal derivatives and the tame inverse}\label{he:sec:tame}

Let \((u,\xi,\varpi)\) be a Galerkin solution, and put
\[
w=u+\Gext\xi .
\]
By Lemma~\ref{he:cor:channel} and \(S_0\Gext\xi=0\), \(\la\Op\Phi w,\Phi \psi\ra=\qf_Z(u,\psi)+\la\Rc\xi,\psi\ra\) for every
Dirichlet function \(\psi\), so that~\eqref{he:eq:B1} is the weak form of the equation
\begin{equation}\label{he:eq:SW}
S_Zw=\tilde f\qquad\text{in }\T^2\times(0,s_*),
\end{equation}
projected to the frequencies \(|\bm k|\le n\). Thus the coupling does not appear in the equation for \(w\). The function
\(w\) vanishes at \(s=0\) and has the top trace \(\xi\), so it is not a Dirichlet function. However, the recovery of the
normal derivatives in the proof of Proposition~\ref{S7:prop:S} uses the boundary conditions only through the angular
estimates at the steps \(j=0,1\). We therefore recover the normal derivatives of \(w\), and not those of \(u\). Each
\(s\)-derivative of \(\Gext\xi\) costs one angular derivative, by~\eqref{he:eq:G}, while in the scale \(\X m\) it counts as five, so
that
\begin{equation}\label{he:eq:GX}
\n{\Gext\xi}_m\le C_m\n\xi_{H^{5m-1/2}} .
\end{equation}
Put
\begin{equation}\label{he:eq:Rw}
R^{\rm w}_m=\n{\tilde f}_{m+1}+\n{\tilde h}_{H^{5m+\tau_D-1}}
+\bigl(1+|\varepsilon|^{-1}\n{Z-Z_0}_{m+8}\bigr)\bigl(\n{\tilde f}_3+\n{\tilde h}_{H^{9+\tau_D}}\bigr).
\end{equation}

\begin{proposition}[Recovery of the normal derivatives]\label{he:prop:recovery}
Under \textup{(W1)--(W3)} and for \(0<|\varepsilon|<\varepsilon_3\), every Galerkin solution satisfies, for every integer
\(m\ge0\),
\[
\n u_m+\n w_m+\n\xi_{H^{5m+\tau_D+1}}\le C_mR^{\rm w}_m ,
\]
with constants which do not depend on \(\varepsilon\) or on the truncation.
\end{proposition}

\begin{proof}
We follow the proof of Proposition~\ref{S7:prop:S}, with \(w\) in place of \(g\) and \(\tilde f\) in place of \(h\), and
use Lemma~\ref{rp:prop:levels} for the factor \(\mathfrak f^{\rm w}_r\) of Proposition~\ref{he:prop:allevel}. Write
\(R^{\rm w}_{\rm low}=\n{\tilde f}_3+\n{\tilde h}_{H^{9+\tau_D}}\) for the low norm of the data, and recall that
\(\n w_m=\sum_{j\le m}\n{\partial_s^jw}_{(5(m-j))}\).

\emph{The steps \(j=0,1\).} Let \(m\ge0\) and \(r=5m+\tau_D\). By Proposition~\ref{he:prop:allevel} and
Lemma~\ref{rp:prop:levels}(c),
\begin{align*}
\Ew_r(u)^{1/2}+\n\xi_{H^{5m+\tau_D+1}}&\le C_m\Bigl(\n{\tilde f}_{(5m+2\tau_D)}+\n{\tilde h}_{H^{5m+\tau_D-1}}
+\bigl(1+|\varepsilon|^{-1}\n{Z-Z_0}_{m+8}\bigr)H_0\Bigr)\\
&\le C_mR^{\rm w}_m ,
\end{align*}
because \(5m+2\tau_D\le5(m+1)\), so that \(\n{\tilde f}_{(5m+2\tau_D)}\le\n{\tilde f}_{m+1}\), and
\(H_0=\n{\tilde f}_{(\tau_D)}+\n{\tilde h}_{H^{-1}}\le R^{\rm w}_{\rm low}\). By~\eqref{RP:eq:weak-r}, and since \(r-\tau_D=5m\) and
\(r-\ell_D=5m-1\),
\[
\n u_{(5m)}+\n{u_s}_{(5m-1)}\le C_m\Ew_r(u)^{1/2}.
\]
By~\eqref{he:eq:G}, \(\n{\Gext\xi}_{(5m)}+\n{\partial_s\Gext\xi}_{(5m-1)}\le C\n\xi_{H^{5m-1/2}}\). Hence
\begin{equation}\label{he:eq:j01}
\n w_{(5m)}+\n\xi_{H^{5m+\tau_D+1}}\le C_mR^{\rm w}_m\quad(m\ge0),\qquad\n{w_s}_{(5(m-1))}\le C_mR^{\rm w}_m\quad(m\ge1).
\end{equation}
This proves the claim for \(w\) and \(\xi\) when \(m\le1\).

\emph{The steps \(j\ge2\).} Let \(m\ge2\). The identity~\eqref{S4:eq:recovery} is a consequence of the equation in the
interior alone, and by~\eqref{he:eq:SW} it holds for \(w\) with the source \(\tilde f\); for a Galerkin solution every
operator is compressed by \(P_n\), which is harmless, as in the proof of Proposition~\ref{S4:prop:galerkin}, because \(w\)
is band-limited together with \(u\) and \(\xi\). The terms \(\tau\) and \(\tau_h\), the estimate~\eqref{S7:eq:three} and
Lemma~\ref{S7:lem:levels} are therefore unchanged, with \(\partial_s^bw\) in place of \(\partial_s^bg\): every term of
\(\partial_s^jw\) in \(L^2(I;H^{5(m-j)})\) is bounded by
\[
C\bigl(1+\n{Z-Z_0}_A\bigr)\n w_a\qquad\text{or}\qquad C\bigl(1+\n{Z-Z_0}_A\bigr)\n{\tilde f}_{a_h},
\]
with the levels of that lemma. We induct on \(m\), and within the level \(m\) on \(j\); the levels \(m\le1\) and the steps
\(j\le1\) are covered by~\eqref{he:eq:j01}.

\emph{Terms with \(a=m\).} Then \(A=10\), and \(\n{Z-Z_0}_{10}\le1\). The factor is \(\partial_s^bw\) with \(b<j\) at an
angular index at most \(5(m-b)\), or, when \(j=m\), \(\partial_s^{m-1}w\) at an angular index at most \(4\). These are parts
of \(\n w_m\) which were bounded at the previous steps in \(j\) by \(C_mR^{\rm w}_m\).

\emph{Terms with \(3\le a\le m-1\).} Then \(A\le m+8\) and \(A+a\le m+9\), and the induction hypothesis gives
\(\n w_a\le C_aR^{\rm w}_a\). We show that \((1+\n{Z-Z_0}_A)R^{\rm w}_a\le CR^{\rm w}_m\). By Lemma~\ref{S7:lem:count} for
\(Z-Z_0\) on the levels \([10,m+8]\) and \(\tilde f\) on \([3,m+1]\), with the common length \(m-2\) and the excess
\((A-10)+(a-2)\le m-3\),
\[
\n{Z-Z_0}_A\n{\tilde f}_{a+1}\le C\bigl(\n{Z-Z_0}_{m+8}\n{\tilde f}_3+\n{Z-Z_0}_{10}\n{\tilde f}_{m+1}\bigr)\le CR^{\rm w}_m .
\]
The same count in the scale \(H^{5\sigma+\tau_D-1}(\T^2)\), \(\sigma\in[2,m]\), which is log-convex in \(\sigma\), gives
\(\n{Z-Z_0}_A\n{\tilde h}_{H^{5a+\tau_D-1}}\le C(\n{Z-Z_0}_{m+8}\n{\tilde h}_{H^{9+\tau_D}}+\n{\tilde h}_{H^{5m+\tau_D-1}})\le CR^{\rm w}_m\).
For the coefficient term of \(R^{\rm w}_a\), Lemma~\ref{S7:lem:count} for two copies of \(Z-Z_0\) on \([10,A+a-2]\), with
the excess \((A-10)+(a-2)\), gives \(\n{Z-Z_0}_A\n{Z-Z_0}_{a+8}\le C\n{Z-Z_0}_{10}\n{Z-Z_0}_{A+a-2}\le C\n{Z-Z_0}_{m+7}\). Hence
\begin{align*}
&\bigl(1+\n{Z-Z_0}_A\bigr)\bigl(1+|\varepsilon|^{-1}\n{Z-Z_0}_{a+8}\bigr)R^{\rm w}_{\rm low}\\
&\qquad\le C\bigl(1+\n{Z-Z_0}_{m+8}+|\varepsilon|^{-1}\n{Z-Z_0}_{m+8}\bigr)R^{\rm w}_{\rm low}\le CR^{\rm w}_m .
\end{align*}

\emph{Terms with \(a\le2\).} By Proposition~\ref{prop:Ueps}(i), \(\n{Z-Z_0}_{10}\le C|\varepsilon|\), so that the factor
\(1+|\varepsilon|^{-1}\n{Z-Z_0}_{a+8}\) of \(R^{\rm w}_a\) is bounded, and \(R^{\rm w}_a\le CR^{\rm w}_{\rm low}\). For \(m=2\) only the
levels \(a\le1\) occur here, which are covered by~\eqref{he:eq:j01}; for \(m\ge3\) the level \(a=2\) occurs as well, and it
is covered by the induction hypothesis. In both cases \(\n w_a\le CR^{\rm w}_a\le CR^{\rm w}_{\rm low}\), and
\((1+\n{Z-Z_0}_A)\n w_a\le C(1+\n{Z-Z_0}_{m+8})R^{\rm w}_{\rm low}\le CR^{\rm w}_m\). This is the reason for the index
\(9+\tau_D=5\cdot2+\tau_D-1\) in the low norm of \(\tilde h\).

\emph{The terms \(\tau_h\).} Here \(1\le a_h\le m-1\) and \(A+a_h\le m+9\), and Lemma~\ref{S7:lem:count}, as above, gives
\((1+\n{Z-Z_0}_A)\n{\tilde f}_{a_h}\le C(\n{\tilde f}_{m+1}+\n{Z-Z_0}_{m+8}\n{\tilde f}_3)\le CR^{\rm w}_m\).

This proves the bound for \(w\). Finally \(u=w-\Gext\xi\), and~\eqref{he:eq:GX} and~\eqref{he:eq:j01} give
\(\n{\Gext\xi}_m\le C\n\xi_{H^{5m-1/2}}\le C_mR^{\rm w}_m\).
\end{proof}

\noindent The factor \(|\varepsilon|^{-1}\) passes through the induction for two reasons. It multiplies the state, so that
the count for the products \(\n{Z-Z_0}_A\n{Z-Z_0}_{a+8}\) applies. And at the levels \(a\le2\), where the count is not
available, it is compensated by \(\n{Z-Z_0}_{10}\le C|\varepsilon|\).

\begin{theorem}[Tame inverse with the normalisation \(\Pi_0\xi=0\)]\label{he:thm:tame}
Assume \textup{(W1)--(W3)} and \(0<|\varepsilon|<\varepsilon_3\), and let \(Z-Z_0\in\X{\tilde m+8}\) with \(\tilde m\ge2\).
For even \(f\in\X{\tilde m+1}\) and even \(h\in H^{5\tilde m+\tau_D-1}(\T^2)\),
the problem~\eqref{te:eq:weaklin} has a solution \((\zeta,\varpi)\) with
\(\zeta=\Cz^{-1}(\Gext\xi+u)\), \(\xi\in W_{\perp}\) and \(u\in\E{\tilde m}\). It is the only solution of this form for which
\(\xi\in W_{\perp}\cap H^1(\T^2)\) and \(u\) is a Dirichlet function with \(u,u_s\in L^2(I;H^1(\T^2))\). For \(0\le m\le\tilde m\) it satisfies
\[
\begin{aligned}
&\n\zeta_m+\n\xi_{H^{5m+\tau_D+1}}+|\varepsilon||\varpi|\\
&\qquad\le C_m\Bigl(\n f_{m+1}+\n h_{H^{5m+\tau_D-1}}
+\bigl(1+|\varepsilon|^{-1}\n{Z-Z_0}_{m+8}\bigr)\bigl(\n f_3+\n h_{H^{9+\tau_D}}\bigr)\Bigr).
\end{aligned}
\]
\end{theorem}

\begin{proof}
\emph{Galerkin approximation.} Let \(n\ge\max\{|\bm k_1|,|\bm k_2|\}\), and let \(V_n\) be the space of the even functions in
\(P_nL^2(\T^2)\otimes H^1_0(I)\). On \(V_n\) the form \(\qf_Z\) is coercive, by the proof of
Proposition~\ref{S4:prop:galerkin}, and for \(\xi\in P_nW_{\perp}\) the functional \(\psi\mapsto\la\Rc\xi,\psi\ra\) is bounded on \(V_n\).
Hence, for every \(\xi\in P_nW_{\perp}\), the equation~\eqref{he:eq:B1} with \(\psi\in V_n\) has a unique solution \(u\in V_n\), which is an
affine function of \(\xi\). Inserting it into~\eqref{he:eq:B2}, with the test functions \(\mathsf c_1\), \(\mathsf c_2\) and the
elements of \(P_nW_{\perp}\), we obtain a linear system for \((\xi,\varpi)\in P_nW_{\perp}\times\R^2\) with as many equations as unknowns. The
lemmas of Section~\ref{he:sec:energy} extend to \(V_n\) by density, so that the proof of Proposition~\ref{he:thm:base}
applies: if \(\tilde f=0\) and \(\tilde h=0\), then \(\xi=0\) and \(\varpi=0\). The system is therefore uniquely solvable.
For the solution,~\eqref{he:eq:B1} is the projected equation \(P_nS_Zw=P_n\tilde f\), with \(w=u+\Gext\xi\). It is a system of
ordinary differential equations of the second order in \(s\) with the invertible leading matrix \(B^*(P_nTP_n)B\), as in
Proposition~\ref{S4:prop:galerkin}, so that \(u\) is as smooth in \(s\) as the state and the data allow.

\emph{Uniform bounds.} The estimates of Sections~\ref{he:sec:energy} and~\ref{he:sec:levels} hold for Galerkin solutions,
with constants which do not depend on \(n\), and so do those of Section~\ref{sec:angular}, by density, as in the proof of
Proposition~\ref{S4:prop:galerkin}. So Propositions~\ref{he:thm:base}, \ref{he:prop:allevel}, and~\ref{he:prop:recovery} hold
uniformly in~\(n\).

\emph{Limit.} A subsequence converges weakly, with the same bounds. Testing the Galerkin equations with fixed band-limited
functions and passing to the limit, we see that the limit satisfies~\eqref{he:eq:B1}--\eqref{he:eq:B2} for band-limited test
functions, and by density for all test functions; hence it solves~\eqref{te:eq:weaklin}. Moreover
\(\n{\Cz^{-1}(\Gext\xi+u)}_m\) is bounded by Lemma~\ref{S4:lem:congruence} and~\eqref{he:eq:GX}. The data transform tamely:
\(\tilde f=\Cz^{-*}f\) and \(\tilde h=\Tt_Z^*h-\Gext^*\tilde f\), with
\(\n{\Gext^*\tilde f}_{H^{9+\tau_D}}\le C\n{\tilde f}_{(17/2+\tau_D)}\le C\n{\tilde f}_3\). The state enters
\(\Tt_Z^*h\) in \(H^{5m+\tau_D-1}\) at the level \(3+\lceil(5m+\tau_D-1)/5\rceil\le m+4\), and \(\Cz^{-1}(\Gext\xi)\) in
\(\X m\) at the level \(m+2\). The products which arise are
reduced by Lemma~\ref{S7:lem:count}, as in the proof of Theorem~\ref{S4:thm:Hlin}. One of them contains the factor
\(|\varepsilon|^{-1}\): for \(m\ge6\), Lemma~\ref{S4:lem:congruence} gives
\(\n\zeta_m\le C(\n w_m+\n{Z-Z_0}_{m+2}\n w_5)\) for \(w=\Gext\xi+u\), and the bound \(\n w_5\le CR^{\rm w}_5\) contains
\(|\varepsilon|^{-1}\n{Z-Z_0}_{13}\). By Lemma~\ref{S7:lem:count} for two copies of \(Z-Z_0\) on the levels \([10,m+8]\),
with the excess \((m-8)^++3\le m-2\), and by Proposition~\ref{prop:Ueps}(i),
\[
|\varepsilon|^{-1}\n{Z-Z_0}_{m+2}\n{Z-Z_0}_{13}\le C|\varepsilon|^{-1}\n{Z-Z_0}_{10}\n{Z-Z_0}_{m+8}\le C\n{Z-Z_0}_{m+8},
\]
so that this product carries no negative power of \(\varepsilon\). The bound for \(\varpi\) is the one of
Proposition~\ref{he:thm:base}.

\emph{Uniqueness.} Let \((u,\xi,\varpi)\) solve~\eqref{he:eq:B1}--\eqref{he:eq:B2} with \(\tilde f=0\) and \(\tilde h=0\), for
all smooth test functions, where \(\xi\in W_{\perp}\cap H^1(\T^2)\) and \(u\) is a Dirichlet function with
\(u,u_s\in L^2(I;H^1(\T^2))\). Every term of~\eqref{he:eq:B1} is continuous in \(\psi\) with respect to
\(\n{\Phi \psi}_{(0)}\), and every term of~\eqref{he:eq:B2} is continuous in \(\vartheta\) with respect to the norm of
\(H^1(\T^2)\). Indeed, \(\Op\) and \(\Op-\Op_0\) are bounded on \(L^2\), \(\n{\Phi\Gext\vartheta}_{(0)}\le C\n\vartheta_{H^{1/2}}\)
by~\eqref{he:eq:G}, and \(\n{\Phi u}_{(0)}\le C(\n u_{(1)}+\n{u_s}_{(1)})\). By density,~\eqref{he:eq:B1} holds with \(\psi=u\),
\eqref{he:eq:B2} holds for all \(\vartheta\in H^1(\T^2)\), and Lemmas~\ref{RP:lem:weak} and~\ref{he:lem:low}(i) hold for \(u\).
Hence the three inequalities in the proof of Proposition~\ref{he:thm:base} hold, with \(n=\infty\) and without the data, and
they give \(\xi=0\), \(\varpi=0\) and \(\qf_Z[u]=0\). Then \(u=0\) by Theorem~\ref{SE:thm:coercivity}. In particular the whole
sequence of Galerkin solutions converges.
\end{proof}

\noindent In Proposition~\ref{he:prop:recovery} and Theorem~\ref{he:thm:tame} the state enters at most at the level
\(m+8\): in the factor \(\mathfrak f^{\rm w}_r\) by Lemma~\ref{rp:prop:levels}, and in the interior terms of the recovery of the normal derivatives by
Lemma~\ref{S7:lem:levels}. The recovery is applied to \(w=u+\Gext\xi\), which satisfies~\eqref{he:eq:SW} without a
coupling source, so that the coupling contributes no further terms. Thus the coefficient shift is \(8\), as in
Theorem~\ref{S4:thm:Hlin}. The low data of the angular estimates are \(\n{\tilde f}_{(\tau_D)}\le C\n f_1\) and
\(\n{\tilde h}_{H^{-1}}\). The recovery uses in addition the bound at the level \(m=2\), which contains \(\n{\tilde f}_3\)
and \(\n{\tilde h}_{H^{9+\tau_D}}\); so the low level of the data is \(3\) in the interior, and on the surface it is the
level \(2\) of the scale \(H^{5\sigma+\tau_D-1}(\T^2)\).

\begin{theorem}[Tame inverse of the linearised water wave problem]\label{he:thm:fixed}
Assume \textup{(W1)--(W3)} and \(0<|\varepsilon|<\varepsilon_3\), with a possibly smaller \(\varepsilon_3>0\), and let
\(Z-Z_0\in\X{\tilde m+8}\) with \(\tilde m\ge2\). For even \(f\in\X{\tilde m+1}\) and even
\(h\in H^{5\tilde m+\tau_D-1}(\T^2)\) there is a unique even pair \((\zeta,\varpi)\in\X{\tilde m}\times\R^2\) with
\begin{equation}\label{he:eq:fixedproblem}
\LL(\zeta,\varpi)=(f,h),\qquad\zeta(\cdot,0)=0,\qquad\Pi_0\,\zeta(\cdot,s_*)=0 .
\end{equation}
For \(0\le m\le\tilde m\) it satisfies
\begin{equation}\label{he:eq:fixedbound}
\begin{aligned}
\n\zeta_m+|\varepsilon||\varpi|
\le C_m\Bigl(&\n f_{m+1}+\n h_{H^{5m+\tau_D-1}}\\
&+\bigl(1+|\varepsilon|^{-1}\n{Z-Z_0}_{m+8}\bigr)\bigl(\n f_3+\n h_{H^{9+\tau_D}}\bigr)\Bigr).
\end{aligned}
\end{equation}
If \(\tilde m<7\), where Proposition~\ref{it:prop:direct} does not apply, the equation \(\LL(\zeta,\varpi)=(f,h)\) is understood in the weak form~\eqref{te:eq:weaklin}.
\end{theorem}
\begin{proof}
Theorem~\ref{he:thm:tame} solves the problem with the normalisation \(\Pi_0\xi=0\) of the straight trace in
place of the last condition in~\eqref{he:eq:fixedproblem}; we write \((\zeta,\varpi)=\LL_1^{-1}(f,h)\) for its solution.
The two normalisations differ by a perturbation of rank two and of size \(O(\varepsilon)\).

\emph{Two null solutions.} Let \(e_j=E_0\mathsf c_j\), \(j=1,2\), with the extension operator \(E_0\) of
Section~\ref{sec:dispersion}. These are fixed smooth functions which vanish at \(s=0\) and have the top trace
\(\mathsf c_j\), and \(\LL_0(e_j,0)=0\) by Lemma~\ref{it:lem:mode}, where \(\LL_0\) is the linearisation at \((Z_0,\mu_0)\). Hence
\(\LL(e_j,0)=(\LL-\LL_0)(e_j,0)\) is an integral of second derivatives of \(\mathfrak F\) along the line segment from
\((Z_0,\mu_0)\) to \((Z,\mu)\), and the direct estimates of Proposition~\ref{it:prop:direct} give
\[
\n{\LL(e_j,0)}_\sigma\le C_\sigma\bigl(\n{Z-Z_0}_{\sigma+2}+|\mu-\mu_0|\bigr)\qquad(\sigma\ge5).
\]
With \(\sigma=\max\{m+1,5\}\), the state enters here at the level \(\max\{m+3,7\}\le m+8\).
For \(\sigma=5\) the right-hand side is at most \(C|\varepsilon|\), by~\textup{(W1)} and~\textup{(W2)}, and the norm of \(\Rs5\)
controls \(\n f_3+\n h_{H^{9+\tau_D}}\) and the norms of Proposition~\ref{he:thm:base}. Put
\(y_j=(e_j,0)-\LL_1^{-1}\LL(e_j,0)=(e_j-\zeta_j,-\varpi_j)\). Then \(\LL y_j=0\). We apply Proposition~\ref{he:thm:base}
(upon passage to the Galerkin limit) and Theorem~\ref{he:thm:tame} at the level \(m\) to the data
\((f,h)=\LL(e_j,0)\), whose norms are bounded by the display above with \(\sigma=\max\{m+1,5\}\). This gives
\begin{gather*}
\n{\xi_j}_{H^1}\le C|\varepsilon|,\qquad|\varpi_j|\le C,\\
\n{\zeta_j}_m\le C_m\Bigl(|\varepsilon|+\n{Z-Z_0}_{m+8}+\bigl(1+|\varepsilon|^{-1}\n{Z-Z_0}_{m+8}\bigr)|\varepsilon|\Bigr)
\le C_m\bigl(|\varepsilon|+\n{Z-Z_0}_{m+8}\bigr),
\end{gather*}
where \(\xi_j\in W_{\perp}\) is the straight trace of \(\zeta_j\).

\emph{Two matrices.} Since \(\det D_{\bm a}\bm\Theta=\nu Z_s\) by Proposition~\ref{prop:straightening}, the adjoint of \(\Tt_Z\) is
\(\Tt_Z^*\phi=-\nu(s_*)^{-1}\,\phi\circ\bm\Theta_{\rm top}^{-1}\), and \(\Tt_0^*=-U(0)^{-1}\), so that
\(\n{(\Tt_Z^*-\Tt_0^*)\mathsf c_i}_{L^2}\le C|\varepsilon|\), \(i=1,2\). The top trace of \(e_j-\zeta_j\) is \(\mathsf c_j-\Tt_Z\xi_j\), and
\(\la\Tt_Z\xi_j,\mathsf c_i\ra_\T=\la\xi_j,(\Tt_Z^*-\Tt_0^*)\mathsf c_i\ra_\T=O(\varepsilon^2)\), because \(\xi_j\in W_{\perp}\). Hence the
matrix \(\mathsf M'\) of the coefficients of \(\mathsf c_i\) in the top traces of the functions \(e_j-\zeta_j\) is
\(I_2+O(\varepsilon^2)\). The straight trace of \(e_j-\zeta_j\) is \(\Tt_Z^{-1}\mathsf c_j-\xi_j\), where
\(\Tt_Z^{-1}\phi=-(\phi/(Z_s)_{\rm top})\circ\bm\Theta_{\rm top}^{-1}\), so that the matrix \(\mathsf M''\) of the coefficients of \(\mathsf c_i\) in these
straight traces is \(-U(0)I_2+O(\varepsilon)\). Both matrices are invertible for small \(|\varepsilon|\).

\emph{Solution and uniqueness.} Given \((f,h)\), let \((\zeta^1,\varpi^1)=\LL_1^{-1}(f,h)\), with straight trace
\(\xi^1\in W_{\perp}\), let \(t\in\R^2\) be the solution of \(\mathsf M't=\) (the coefficients of \(\mathsf c_1,\mathsf c_2\) in
\(\Pi_0\Tt_Z\xi^1\)), and put \((\zeta,\varpi)=(\zeta^1,\varpi^1)-\sum_jt_jy_j\). This is a solution
of~\eqref{he:eq:fixedproblem}. Conversely, let \((\zeta,\varpi)\) solve~\eqref{he:eq:fixedproblem} with \(f=0\) and
\(h=0\), and let \(t\in\R^2\) be such that \(\mathsf M''t\) is the vector of the coefficients of the component in \(W_0\) of
the straight trace of \(\zeta\). Then
\((\zeta,\varpi)-\sum_jt_jy_j\) is a solution of the homogeneous problem with the normalisation \(\Pi_0\xi=0\). For
\(\zeta\in\X2\) the straight trace \(\xi\) belongs to \(H^{15/2}(\T^2)\), and \(u=\Cz\zeta-\Gext\xi\) satisfies
\(u,u_s\in L^2(I;H^1(\T^2))\) by~\eqref{he:eq:G}. So the uniqueness part of Theorem~\ref{he:thm:tame} applies: the difference
is zero. The component in \(W_0\) of the top trace of \(\zeta\) then has the coefficients \(\mathsf M't\), so that
\(\mathsf M't=0\) and \(t=0\).

\emph{Bounds.} Since \(\xi^1\in W_{\perp}\), the coefficients of \(\mathsf c_i\) in \(\Pi_0\Tt_Z\xi^1\) are multiples of
\(\la\xi^1,(\Tt_Z^*-\Tt_0^*)\mathsf c_i\ra_\T\). Hence, by Proposition~\ref{he:thm:base},
\(|t|\le C|\varepsilon|\n{\xi^1}_{L^2}\le C|\varepsilon|(\n f_3+\n h_{H^{9+\tau_D}})\). It follows that the correction \(\sum_jt_jy_j\) is
bounded in \(\X m\) by \(C_m(1+\n{Z-Z_0}_{m+8})(\n f_3+\n h_{H^{9+\tau_D}})\), and its parameter component, multiplied by
\(|\varepsilon|\), by \(C\varepsilon^2(\n f_3+\n h_{H^{9+\tau_D}})\). Together with
Theorem~\ref{he:thm:tame}, this gives~\eqref{he:eq:fixedbound}.
\end{proof}

\noindent Compared with Theorem~\ref{S4:thm:Hlin}, the state enters the coefficient term divided by \(|\varepsilon|\), and
the parameters are controlled with the weight \(|\varepsilon|\). Both factors disappear in the rescaled variables of
Section~\ref{sec:waves}: there the state is \(Z=\Zw^{[N]}+\varepsilon^2w\), so that
\(|\varepsilon|^{-1}\n{Z-Z_0}_{m+8}\le C_m+|\varepsilon|\n w_{m+8}\), and the increment of the parameters is
\(\varepsilon\varpi\).

\section{Water waves}\label{sec:waves}

In this section we prove Theorem~\ref{thm:waves}. We assume \textup{(H1)}, \textup{(H2)}, \textup{(F1)} and
\textup{(F2)}, and fix \(\beta\in\R\setminus\frac\pi2\Z\) with \(\Qw(b_\beta)<1\), where \(b_\beta=\cos\beta\,\mathsf c_1+\sin\beta\,\mathsf c_2\). Let
\((\Zw^{[N]},\muw^{[N]})\) be the approximate waves of Proposition~\ref{it:prop:formal}. The family \(\Zw^{[2]}\)
satisfies~\eqref{eq:family} with \(b=b_\beta\), and we let \(c_*\), \(\varepsilon_2\) and
\[
\mathcal U_\varepsilon=\mathcal U_\varepsilon[\Zw^{[2]}]
\]
be as in Proposition~\ref{prop:Ueps}. The states of \(\mathcal U_\varepsilon\) have a flat bottom and an arbitrary top
trace. All functions are even in the angles.
We recall that the problem to be solved is~\eqref{it:eq:map}, that is,
\[
\Fop(Z)=0\quad\text{in }\T^2\times I,\qquad\Ber(Z;\mu)=0\quad\text{on }\T^2,
\]
for a constrained state \(Z\) and parameters \(\mu=(\mathfrak g,\mathfrak s)\), together with the
normalisation~\eqref{it:eq:LS}, \(\Pi_0\eta_Z=\varepsilon\,b_\beta\), which fixes the components
of the surface along \(\mathsf c_1\) and \(\mathsf c_2\). As in Section~\ref{sec:formalwaves} we write
\(\mathfrak F(Z,\mu)=(\Fop(Z),\Ber(Z;\mu))\).

\subsection{The assumptions of the iteration scheme}\label{it:sec:scales}

We use the scales of Section~\ref{sec:wavescale}. The increments of the unknowns \((Z,\mu)\) lie in
\begin{gather*}
\Ys\sigma=\bigl\{(w,\varpi):\ w\in\X\sigma\text{ even},\ w(\cdot,0)=0,\ \Pi_0w(\cdot,s_*)=0,\ \varpi\in\R^2\bigr\},\\
\n{(w,\varpi)}_\sigma=\n w_\sigma+|\varpi| ,
\end{gather*}
where the condition on the top trace of \(w\) preserves the normalisation~\eqref{it:eq:LS}, and the residuals lie in
the space \(\Rs\sigma\) of pairs \((f,h)\) of even functions with \(\n{(f,h)}_\sigma=\n f_\sigma+\n h_{H^{5\sigma-4}(\T^2)}\).
By Lemma~\ref{it:lem:smoothing}, the first scale has the smoothing property~\textup{(S)}. By
Proposition~\ref{it:prop:direct}, the map \(\mathfrak F\) satisfies tame direct estimates, and the
parameters enter its derivative only through~\eqref{it:eq:Gammabound}.

Let \(c_*\) be as in Proposition~\ref{prop:Ueps} for the family \(\Zw^{[2]}\). Fix \(N\ge2\). In the scheme of
Section~\ref{sec:ingredients} we take
\begin{gather*}
E_\sigma=\Ys\sigma,\qquad F_\sigma=\Rs\sigma,\qquad
\mathscr G(w,\varpi)=\varepsilon^{-2}\,\mathfrak F\bigl(\Zw^{[N]}+\varepsilon^2w,\muw^{[N]}+\varepsilon\varpi\bigr),\\
\mathsf r=\min\bigl\{1,\tfrac12c_*\bigr\},\qquad\mathsf e=|\varepsilon|^{N-1} .
\end{gather*}
Thus the increment of the state is measured in units of \(\varepsilon^2\), as in the wall problem, and the increment
of the parameters in units of \(\varepsilon\). The radius \(\mathsf r\) does not depend on \(\varepsilon\), and
\(\mathsf e\le c\,\mathsf r\) for small \(|\varepsilon|\), already for \(N=2\).

\begin{proposition}\label{it:thm:inverse}
There is \(\varepsilon_*\in (0,1]\) such that, for \(0<|\varepsilon|<\varepsilon_*\), the assumptions \textup{(I)--(III)} of
Section~\ref{sec:ingredients} hold for these data, with constants which do not depend on \(\varepsilon\). The constants and
\(\varepsilon_*^{-1}\) are bounded for \(\beta\) in a compact set \(\mathcal I\) as in Remark~\ref{rem:uniformbeta}.
\end{proposition}

\begin{proof}
Let \(y=(w,\varpi)\in\mathcal V\), \(Z=\Zw^{[N]}+\varepsilon^2w\) and \(\mu=\muw^{[N]}+\varepsilon\varpi\). We first show
that \((Z,\mu)\) satisfies \textup{(W1)--(W3)} for small \(|\varepsilon|\). Since
\(\n{\Zw^{[N]}-\Zw^{[2]}}_{10}\le C|\varepsilon|^3\) and \(\n w_{10}\le\frac12c_*\), \(Z\) lies in
\(\mathcal U_\varepsilon\) for small \(|\varepsilon|\); it is even and satisfies~\eqref{it:eq:LS} exactly. Moreover
\(|\mu-\mu_0|\le|\muw^{[N]}-\mu_0|+|\varepsilon||\varpi|\le C|\varepsilon|\),
and \(\eta_Z=\eta_{\Zw^{[N]}}+\varepsilon^2w(\cdot,s_*)=\varepsilon b_\beta+O(\varepsilon^2)\) in \(C^2(\T^2)\),
by~\eqref{eq:Zw}, in which \(v_1=E_0b_\beta\) has the top trace \(b_\beta\), and Lemma~\ref{it:lem:smoothing}(ii). Thus \textup{(W1)--(W3)} hold, with a
constant \(C_0\) depending on \(N\). Moreover
\begin{equation}\label{it:eq:zetalevels}
\n{Z-Z_0}_\sigma\le C_{N,\sigma}|\varepsilon|+\varepsilon^2\n w_\sigma\qquad(\sigma\ge1),
\end{equation}
and in particular \(\n{Z-Z_0}_{10}\le C|\varepsilon|\).

\textup{(I)} is Lemma~\ref{it:lem:smoothing}(i).

\textup{(II)} By the chain rule and~\eqref{it:eq:Gammabound},
\begin{align*}
D\mathscr G(y)(\varrho,\nu)&=D\mathfrak F(Z,\mu)(\varrho,0)+\varepsilon^{-1}\bigl(0,\nu\cdot\Gamma_Z\bigr),\\
D^2\mathscr G(y)[(\varrho,\nu),(\varrho,\nu)]&=\varepsilon^{-2}D^2\mathfrak F(Z,\mu)\bigl[(\varepsilon^2\varrho,\varepsilon\nu),(\varepsilon^2\varrho,\varepsilon\nu)\bigr].
\end{align*}
By Proposition~\ref{it:prop:direct} and~\eqref{it:eq:zetalevels}, for \(\sigma\ge5\),
\begin{equation}\label{it:eq:DG}
\begin{aligned}
\n{D\mathscr G(y)(\varrho,\nu)}_\sigma&\le C\bigl(\n\varrho_{\sigma+2}+\n{Z-Z_0}_{\sigma+2}\n\varrho_7+|\varepsilon|^{-1}|\nu|\n{Z-Z_0}_{\sigma+2}\bigr)\\
&\le C\bigl(\n{(\varrho,\nu)}_{\sigma+2}+|\varepsilon|\n w_{\sigma+2}\n{(\varrho,\nu)}_7\bigr).
\end{aligned}
\end{equation}
For \(\sigma=5\) this is the bound for the first derivative in~\eqref{NM:eq:direct}, since \(\n w_7\le1\). The second
derivative is bounded at \(\sigma=5\) by
\(C\varepsilon^{-2}(\varepsilon^2\n\varrho_7+|\varepsilon||\nu|)^2\le C\n{(\varrho,\nu)}_7^2\). For the first line
of~\eqref{NM:eq:direct}, write
\(\mathscr G(y)=\varepsilon^{-2}\mathfrak F(\Zw^{[N]},\muw^{[N]})+\int_0^1D\mathscr G(ty)y\dd t\). The first term is
\(O(|\varepsilon|^{N-1})\) at every level, by Proposition~\ref{it:prop:formal}, and~\eqref{it:eq:DG} with
\((\varrho,\nu)=y\) and \(\n y_7\le1\) bounds the second one by \(C\n y_{\sigma+2}\).

\textup{(III)} Let \(y\in\mathcal V\cap\Ys\infty\) and \((f,h)\in\Rs\infty\). Since
\(D\mathscr G(y)(\varrho,\nu)=D\mathfrak F(Z,\mu)(\varrho,\varepsilon^{-1}\nu)\), the first step and
Theorem~\ref{he:thm:fixed} show that the
equation \(D\mathscr G(y)(\varrho,\nu)=(f,h)\) has a unique solution \((\varrho,\nu)\in\Ys\infty\), and
by~\eqref{he:eq:fixedbound}, applied to \((\varrho,\varepsilon^{-1}\nu)\), and~\eqref{it:eq:zetalevels}, for every \(m\ge0\),
\begin{align*}
\n \varrho_m+|\nu|&\le C_m\Bigl(\n f_{m+1}+\n h_{H^{5m+\tau_D-1}}+\bigl(1+|\varepsilon|^{-1}\n{Z-Z_0}_{m+8}\bigr)\bigl(\n f_3+\n h_{H^{9+\tau_D}}\bigr)\Bigr)\\
&\le C_m\Bigl(\n{(f,h)}_{m+1}+\bigl(1+\n w_{m+8}\bigr)\n{(f,h)}_5\Bigr),
\end{align*}
since \(\tau_D\le2\).
This
is~\eqref{NM:eq:inverse}. The weight \(|\varepsilon|\) on the parameters in~\eqref{he:eq:fixedbound} is exactly the one
which the rescaling removes. The statement about the constants follows from the corresponding
statements in Proposition~\ref{it:prop:formal} and Remark~\ref{rem:uniformbeta}.
\end{proof}

\subsection{Local uniqueness}\label{sec:waveuniq}

The functional \(\mathscr J_\mu\) is not convex, and hence we cannot use the argument in Proposition~\ref{prop:uniq}.
Instead we use the second variation along the line segment between two solutions. Since the
straight coordinates change along the segment, we work in the original variables, 
with the extension \(E_0\) in place of the reference extension \(\Gext\) of
Section~\ref{he:sec:block}. 
In these variables we do not estimate the coupling between the interior and the surface in terms
of the energy, as in Section~\ref{he:sec:energy}. Instead we use that it enters the
equation in the interior and the equation on the surface with opposite signs: when the first is
tested with the interior part \(u\) of the difference of two solutions, and the second with the
surface part \(\xi\), the coupling terms cancel. Since the form on the surface may be indefinite, we
test with the reflection \(\Jr\xi\) defined below in place of \(\xi\); the coupling then cancels up
to finitely many modes, which are estimated in Lemma~\ref{lem:physlow}.

Recall from Section~\ref{sec:dispersion} that \(\mathcal K_0=\{\pm \bm k_1,\pm \bm k_2\}\), and that
\(\mathcal K_+\) and \(\mathcal K_-\) are the sets of the \(\bm k\in\Perd\) with \(\disp_{\mu_0}(\bm k)>0\) and
\(\disp_{\mu_0}(\bm k)<0\), respectively; the set \(\mathcal K_+\) is finite. Let \(W_{\perp}\) be the closed span in
\(L^2(\T^2)\) of the functions \(\cos(\bm k\cdot\bm\theta)\), \(\bm k\notin\mathcal K_0\), as in
Section~\ref{he:sec:energy}, and let \(W_\pm\) be the closed spans of the functions
\(\cos(\bm k\cdot\bm\theta)\), \(\bm k\in\mathcal K_\pm\), so that \(W_{\perp}=W_+\oplus W_-\), with the orthogonal
projections \(\Pi_\pm\). The space \(W_+\) has finite dimension.
We put
\[
\Jr=1-2\Pi_+,\qquad k_+=\max\{|\bm k|:\bm k\in\mathcal K_0\cup\mathcal K_+\}.
\]
We recall from Lemma~\ref{te:lem:green} that \(\Qh_Z=D^2\Ared(Z)\) is the second variation of the
reduced functional, a symmetric bilinear form on the functions which vanish at \(s=0\); we write
\(\Qh_Z[u]=\Qh_Z(u,u)\). The second variation of \(\mathscr J_\mu\) is
\(\Hh_Z(\zeta,\varphi)=\Qh_Z(\zeta,\varphi)-\Sf_\mu''(\eta_Z)[\zeta_{\rm top},\varphi_{\rm top}]\), where \(\zeta_{\rm top}=\zeta(\cdot,s_*)\) as in Section~\ref{sec:wavelinear}, and
\(\Qh_Z[u]=\qf_Z[\Cz u]\) for Dirichlet functions \(u\), by the same lemma; for \(Z\in\mathcal U_\varepsilon\) this is nonnegative, by Proposition~\ref{prop:Ueps}.

\begin{lemma}\label{lem:physlow}
Let \(Z\in\mathcal U_\varepsilon\) be even, with \(0<|\varepsilon|<\varepsilon_2\). For \(\xi,\vartheta\in H^1(\T^2)\), for
trigonometric polynomials \(\vartheta_0\) of degree at most \(k_+\), and for Dirichlet functions \(u\in\X8\),
\begin{align}
\bigl|\Qh_Z(E_0\xi,E_0\vartheta)-\Qh_{Z_0}(E_0\xi,E_0\vartheta)\bigr|&\le C|\varepsilon|\,\n\xi_{H^{1/2}}\n\vartheta_{H^{1/2}},\label{eq:phys1}\\
\bigl|\Qh_Z(E_0\vartheta_0,u)\bigr|&\le C|\varepsilon|\n{\vartheta_0}_{L^2}\Qh_Z[u]^{1/2}.\label{eq:phys2}
\end{align}
The constant in~\eqref{eq:phys2} depends on \(k_+\).
\end{lemma}

\begin{proof}
By Lemma~\ref{rp:lem:fullgrad}(a), \(\Qh_Z(\zeta,\varphi)=\int\la(\zeta_s,\grad_{\bm a}\zeta),\MM_Z(\varphi_s,\grad_{\bm a}\varphi)\ra\dd \bm a\dd s\), where \(\MM_Z\)
is composed of multiplications by smooth functions of \((\nabla_{\bm a}\chi,\nabla_{\bm a}Z,Z_s)\) and of the operator
\(K_{A_Z}\) of that lemma on each surface. 
On \(\mathcal U_\varepsilon\) these functions are within \(C|\varepsilon|\) of their values at the shear
flow, uniformly. The same holds for the operator, in the operator norm of \(L^2(\T^2)\): we have
\(K_{A_Z}-K_{A_{Z_0}}=K_{A_Z}(A_{Z_0}-A_Z)K_{A_{Z_0}}\), and \(K_{A_Z}\) is bounded on \(L^2(\T^2)\) by the inverse of the
ellipticity constant of \(A_Z\).
Hence \(\n{\MM_Z-\MM_{Z_0}}_{L^2\to L^2}\le C|\varepsilon|\),
and~\eqref{eq:phys1} follows from~\eqref{he:eq:E0}. For~\eqref{eq:phys2}, the identity~\eqref{te:eq:green} gives
\(\Qh_Z(E_0\vartheta_0,u)=\la f,u\ra\) 
with \(f=D\Fop(Z)E_0\vartheta_0=(D\Fop(Z)-\Lop)E_0\vartheta_0\), where \(\Lop=D\Fop(Z_0)\) is the linearisation at
the shear flow, since \(u\) vanishes at the top and \(\Lop E_0\vartheta_0=0\).
By Proposition~\ref{S7:prop:R4}, 
\(\n f_5\le C\n{Z-Z_0}_7\n{E_0\vartheta_0}_7\le C|\varepsilon|\n{\vartheta_0}_{L^2}\), since all norms are equivalent on the
trigonometric polynomials of degree at most \(k_+\). By
Lemmas~\ref{S4:lem:congruence} and~\ref{RP:lem:weak},
\[
|\la f,u\ra|=|\la\Cz^{-*}f,\Cz u\ra|\le\n{\Cz^{-*}f}_{(\tau_D)}\n{\Cz u}_{(-\tau_D)}\le C\n f_5\,\qf_Z[\Cz u]^{1/2},
\]
and \(\qf_Z[\Cz u]=\Qh_Z[u]\).
\end{proof}

\begin{proposition}[Local uniqueness]\label{prop:waveuniq}
There are \(\delta_0>0\) and \(\varepsilon_4\in(0,\varepsilon_2]\) such that, for \(0<|\varepsilon|<\varepsilon_4\), the
problem \(\mathfrak F(Z,\mu)=0\)
has at most one solution \((Z,\mu)\) with \(Z\in\mathcal U_\varepsilon\)
even, \(\Pi_0\eta_Z=\varepsilon\,b_\beta\) and \(|\mu-\mu_0|\le\delta_0\).
\end{proposition}

\begin{proof}
Let \((Z,\mu)\) and \((\widetilde Z,\widetilde\mu)\) be two such solutions, and put \(Z^\bullet=\widetilde Z-Z\),
\(\varpi=\widetilde\mu-\mu\), \(Z_t=Z+tZ^\bullet\) and \(\mu_t=\mu+t\varpi\), \(0\le t\le1\). The states \(Z_t\) lie in the convex set
\(\mathcal U_\varepsilon\), and \(\Pi_0\eta_{Z_t}=\varepsilon b_\beta\). Let \(\xi=Z^\bullet(\cdot,s_*)\), which is
even with \(\Pi_0\xi=0\), and \(u=Z^\bullet-E_0\xi\), which is a Dirichlet function. By Lemma~\ref{te:lem:first}, for every
smooth even \(\varphi\) with \(\varphi(\cdot,0)=0\), the function
\(t\mapsto\la\Fop(Z_t),\varphi\ra-\la\Ber(Z_t;\mu_t),\varphi_{\rm top}\ra_\T\) vanishes at \(t=0\) and \(t=1\), and its derivative
is \(\Hh_{Z_t}(Z^\bullet,\varphi)-\varpi\cdot\la\Gamma_{Z_t},\varphi_{\rm top}\ra_\T\), 
where \(\Gamma_Z=(\eta_Z,-\curv(\eta_Z))\) is the derivative of \(\Ber(Z;\mu)\) with respect to \(\mu\), as in
Section~\ref{sec:wavesetting}, and \(\Hh_{Z_t}\) is formed with \(\mu_t\).
Hence
\begin{equation}\label{eq:avweak}
\int_0^1\bigl\{\Hh_{Z_t}(Z^\bullet,\varphi)-\varpi\cdot\la\Gamma_{Z_t},\varphi_{\rm top}\ra_\T\bigr\}\dd t=0 .
\end{equation}
Put
\begin{align*}
\df_t(\xi,\vartheta)&=\Sf_{\mu_t}''(\eta_{Z_t})[\xi,\vartheta]-\Qh_{Z_t}(E_0\xi,E_0\vartheta),\\
\df_*(\xi,\vartheta)&=\Sf_{\mu_0}''(\eta_{Z_0})[\xi,\vartheta]-\Qh_{Z_0}(E_0\xi,E_0\vartheta)=\area\sum_{\bm k}\bigl(-\disp_{\mu_0}(\bm k)\bigr)\hat\xi_{\bm k}\overline{\hat\vartheta_{\bm k}},
\end{align*}
where the last identity follows from Lemmas~\ref{it:lem:mode} and~\ref{te:lem:green}.
By~\eqref{eq:phys1},
\begin{equation}\label{eq:dstar}
|(\df_t-\df_*)(\xi,\vartheta)|\le C\bigl(|\mu_t-\mu_0|+|\varepsilon|\bigr)\n\xi_{H^1}\n\vartheta_{H^1},\qquad
|\df_t(\xi,\mathsf c_i)|\le C|\varepsilon|\,\n\xi_{H^1}\quad(i=1,2),
\end{equation}
where the constants \(C\) are independent of \(\varepsilon\), \(t\) and the two solutions.
For the second bound, note that
\(\Sf_{\mu_t}''(0)[\xi,\mathsf c_i]=(\mathfrak g_t+\mathfrak s_t|\bm k_i|^2)\la\xi,\mathsf c_i\ra_\T=0\) and
\(\Qh_{Z_0}(E_0\xi,E_0\mathsf c_i)=0\), because \(\xi\) is orthogonal to \(\mathsf c_i\). The remaining
terms are \(\mathfrak s_t\int\grad\xi\cdot(\mathsf H_\eta-I_2)\grad\mathsf c_i\dd \bm a\) with \(\eta=\eta_{Z_t}\), where
\(\mathsf H_\eta-I_2=O(\varepsilon^2)\) (see Lemma~\ref{te:lem:green}), and the difference estimated in~\eqref{eq:phys1}.
Since \(Z^\bullet\in\X{10}\), we have \(\xi\in H^{45}(\T^2)\) and \(u\in\X8\),
by~\eqref{S7:eq:embed} and~\eqref{he:eq:E0}, and by approximation~\eqref{eq:avweak} holds for \(\varphi=u\) and for
\(\varphi=E_0\vartheta\) with \(\vartheta\in H^1(\T^2)\).
We insert \(Z^\bullet=u+E_0\xi\) and use the formula for \(\Hh_{Z_t}\).
For \(\varphi=u\) the terms on the surface vanish, since \(u_{\rm top}=0\). For \(\varphi=E_0\vartheta\) we have
\(\varphi_{\rm top}=\vartheta\) and
\(\Hh_{Z_t}(Z^\bullet,E_0\vartheta)=\Qh_{Z_t}(E_0\vartheta,u)-\df_t(\xi,\vartheta)\), by the symmetry of \(\Qh_{Z_t}\) and the
definition of \(\df_t\). Thus, denoting averages over \(t\in[0,1]\) by bars, this gives
\begin{align}
\overline{\Qh}[u]+\overline{\Qh}(E_0\xi,u)&=0,\label{eq:av1}\\
\overline\df(\xi,\vartheta)-\overline{\Qh}(E_0\vartheta,u)+\varpi\cdot\la\overline\Gamma,\vartheta\ra_\T&=0\qquad\text{for all even }\vartheta .\label{eq:av2}
\end{align}
The coupling term enters~\eqref{eq:av1} and~\eqref{eq:av2} with opposite signs.
Take \(\vartheta=\Jr\xi=\xi-2\Pi_+\xi\) in~\eqref{eq:av2} and add~\eqref{eq:av1}:
\[
\overline{\Qh}[u]+\overline\df(\xi,\Jr\xi)+2\,\overline{\Qh}(E_0\Pi_+\xi,u)+\varpi\cdot\la\overline\Gamma,\Jr\xi\ra_\T=0 .
\]
For \(\xi\in W_{\perp}\) the Fourier coefficients of \(\Jr\xi\) are \(-\hat\xi_{\bm k}\) for \(\bm k\in\mathcal K_+\) and
\(\hat\xi_{\bm k}\) for \(\bm k\in\mathcal K_-\), so that
\(\df_*(\xi,\Jr\xi)=\area\sum_{\bm k\notin\mathcal K_0}|\disp_{\mu_0}(\bm k)||\hat\xi_{\bm k}|^2\ge c\n\xi_{H^1}^2\),
by~\eqref{eq:dpm}, with \(c=\min\{\mathsf d_+\av{k_+}^{-2},\mathsf d_-\}\).
By~\eqref{eq:dstar} the same holds for
\(\overline\df\), with \(c/2\), if \(\delta_0\) and \(|\varepsilon|\) are small. 
Using~\eqref{eq:phys2} and the Cauchy--Schwarz
inequality in \(t\), \(|\overline{\Qh}(E_0\Pi_+\xi,u)|\le C|\varepsilon|\n\xi_{L^2}\overline{\Qh}[u]^{1/2}\). Since
\(\Jr\xi\in W_{\perp}\) and \(\Pi_{\perp}\Gamma_{Z_t}=O(\varepsilon^2)\) in \(L^2(\T^2)\), the last term is at most
\(C\varepsilon^2|\varpi|\n\xi_{L^2}\). Here we have used that \(\eta_{Z_t}=\varepsilon b_\beta+\varepsilon^2\varrho_t\), where \(\varrho_t\) is
bounded in \(C^2(\T^2)\) and orthogonal to \(W_0\), and that \(\curv(\eta_{Z_t})-\Delta\eta_{Z_t}=O(\varepsilon^3)\) uniformly. For
the same reason,~\eqref{eq:av2} with \(\vartheta=\mathsf c_i\) is a linear system for \(\varpi\), whose
matrix is \(\varepsilon\) times the invertible matrix~\eqref{eq:transversality} plus \(O(\varepsilon^3)\), and
by~\eqref{eq:dstar} and~\eqref{eq:phys2} its right-hand side is at most \(C|\varepsilon|(\n\xi_{H^1}+\overline{\Qh}[u]^{1/2})\). Thus
\(|\varpi|\le C(\n\xi_{H^1}+\overline{\Qh}[u]^{1/2})\), and altogether
\[
\overline{\Qh}[u]+\tfrac c2\n\xi_{H^1}^2\le C|\varepsilon|\bigl(\n\xi_{H^1}^2+\overline{\Qh}[u]\bigr).
\]
For small \(|\varepsilon|\) we get \(\xi=0\) and \(\overline{\Qh}[u]=0\). By Proposition~\ref{prop:Ueps} and
Theorem~\ref{SE:thm:coercivity}, \(\Qh_{Z_t}[u]=\qf_{Z_t}[\mathcal C_{Z_t}u]>0\) for every \(t\) unless \(u=0\). Hence \(Z^\bullet=0\), and then
\(\varpi=0\).
\end{proof}

\subsection{Existence, regularity and the expansion}

\begin{proposition}[The wave]\label{it:prop:solution}
There is \(\varepsilon_0>0\) such that, for \(0<|\varepsilon|<\varepsilon_0\), the problem \(\mathfrak F(Z, \mu)=0\)
has an even solution \((Z_\varepsilon,\mu_\varepsilon)\) with \(Z_\varepsilon\in\mathcal U_\varepsilon \cap C^\infty(\T^2\times I)\),  \(\Pi_0\eta_{Z_\varepsilon}=\varepsilon\,b_\beta\) and \(|\mu_\varepsilon-\mu_0|\le\delta_0\). It is the only solution with
these properties. For every \(L\ge1\) and \(m\ge0\) there is \(C_{L,m}\)  such that
\begin{equation}\label{eq:waveexpansion}
\bigl\|Z_\varepsilon-\Zw^{[L]}\bigr\|_{C^m(\T^2\times I)}+\bigl|\mu_\varepsilon-\muw^{[L+1]}\bigr|\le C_{L,m}|\varepsilon|^{L+1}
\qquad(0<|\varepsilon|<\varepsilon_0).
\end{equation}
If \(\mathcal I\) is a compact subset of \(\R\setminus\frac\pi2\Z\) with \(\sup_{\beta\in\mathcal I}\Qw(b_\beta)<1\), then
\(\varepsilon_0\) and \(C_{L,m}\) can be chosen independently of \(\beta\in\mathcal I\), and the map
\((\varepsilon,\beta)\mapsto(Z_\varepsilon,\mu_\varepsilon)\) is continuous from
\(((-\varepsilon_0,\varepsilon_0)\setminus\{0\})\times\mathcal I\) to \(C^m(\T^2\times I)\times\R^2\), for every \(m\).
\end{proposition}

\begin{proof}
\emph{Existence.} Take \(N=2\) in the scheme of Section~\ref{it:sec:scales}, so that \(\mathsf e=|\varepsilon|\). By
Proposition~\ref{it:thm:inverse}, the assumptions of Proposition~\ref{NM:prop:closing} hold for
\(0<|\varepsilon|<\varepsilon_*\), and \(\mathsf e\le c\,\mathsf r\) if \(|\varepsilon|\le c\,\mathsf r\). Hence there is
\(\varepsilon_0>0\) such that, for \(0<|\varepsilon|<\varepsilon_0\), the scheme converges to
\(y_\infty=(w_\infty,\varpi_\infty)\in\mathcal V\cap\Ys\infty\) with \(\mathscr G(y_\infty)=0\). Then
\((Z_\varepsilon,\mu_\varepsilon)=(\Zw^{[2]}+\varepsilon^2w_\infty,\muw^{[2]}+\varepsilon\varpi_\infty)\) is a smooth even solution
of \(\mathfrak F(Z, \mu)=0\), it satisfies \(\Pi_0\eta_{Z_\varepsilon}=\varepsilon\,b_\beta\) by the definition of
\(\Ys\sigma\), and \(Z_\varepsilon\in\mathcal U_\varepsilon\), by the first step of the proof of
Proposition~\ref{it:thm:inverse}. Since \(\mu^{(1)}=0\), we have \(\muw^{[2]}=\mu_0\), and~\eqref{NM:eq:linear} gives
\(|\varpi_\infty|\le C\mathsf e\), so that \(|\mu_\varepsilon-\mu_0|\le C\varepsilon^2\le\delta_0\). Uniqueness is
Proposition~\ref{prop:waveuniq}, after decreasing \(\varepsilon_0\).

\emph{The expansion.} This is proved as in Proposition~\ref{prop:solution}.
Given \(L\ge1\) and \(m\ge0\), let \(N=L+1\); here we need \(N\ge L+1\) because
\(\muw^{[N]}\) contains the terms up to the order \(N-1\) only.
For small \(|\varepsilon|\), the scheme with this \(N\) gives a solution with
\(\n{y_\infty}_{m+2}\le C\mathsf e=C|\varepsilon|^{N-1}\), by~\eqref{NM:eq:linear}. By uniqueness it is the solution of the
first step, so that
\[
\n{Z_\varepsilon-\Zw^{[N]}}_{m+2}\le C|\varepsilon|^{N+1},\qquad|\mu_\varepsilon-\muw^{[N]}|\le C|\varepsilon|^{N},
\]
and \(\Zw^{[N]}-\Zw^{[L]}\) is \(O(|\varepsilon|^{L+1})\) while \(\muw^{[N]}-\muw^{[L+1]}=0\). For the remaining values of
\(\varepsilon\) the left-hand side of~\eqref{eq:waveexpansion} is bounded, by~\eqref{NM:eq:linear} for the scheme of the first
step.

\emph{Dependence on \(\beta\).} For \(\beta\in\mathcal I\) the constants in \textup{(I)--(III)} are bounded, by
Proposition~\ref{it:thm:inverse}, and so are \(c_*^{-1}\) and the constants of Proposition~\ref{prop:waveuniq}. Hence the
thresholds and the constants above are uniform.
Moreover, by~\eqref{NM:eq:linear}, the norms \(\n{y_\infty}_\sigma\) are bounded,
for each \(\sigma\), uniformly for \(0<|\varepsilon|<\varepsilon_0\) and
\(\beta\in\mathcal I\).
Let \((\varepsilon_n,\beta_n)\to(\varepsilon,\beta)\) in \(((-\varepsilon_0,\varepsilon_0)\setminus\{0\})\times\mathcal I\).
Then the corresponding solutions are bounded in every
norm. By compactness, a subsequence of them converges in every \(C^m\).
The limit is an even solution of \(\mathfrak F(Z, \mu)=0\) with \(\Pi_0\eta_Z=\varepsilon\,b_\beta\);
it lies in \(\mathcal U_\varepsilon\), because
\(\n{Z_{\varepsilon_n}-\Zw^{[2]}}_{10}\le C|\varepsilon_n|^3\) by~\eqref{NM:eq:linear}, where \(\Zw^{[2]}\) is
formed with \((\varepsilon_n,\beta_n)\), and \(\Zw^{[2]}\) depends continuously on \((\varepsilon,\beta)\) by
Proposition~\ref{it:prop:formal}; here we decrease \(\varepsilon_0\), if necessary, so that
\(C\varepsilon_0\le c_*\). Its parameters satisfy \(|\mu-\mu_0|\le\delta_0\), as those of the sequence do. By Proposition~\ref{prop:waveuniq} the limit is therefore the
solution for \((\varepsilon,\beta)\), and hence the whole sequence converges to it.
\end{proof}

\subsection{The flow: proof of Theorem~\ref{thm:waves}}\label{sec:waveflow}

Let \((Z_\varepsilon,\mu_\varepsilon)\) be as in Proposition~\ref{it:prop:solution}, with
\(\mu_\varepsilon=(\mathfrak g_\varepsilon,\mathfrak s_\varepsilon)\), and let \(\eta_\varepsilon=Z_\varepsilon(\cdot,s_*)\).

\emph{The choice of \(\varepsilon_0\).} The trace of \(\Zw^{[1]}\) at \(s=s_*\) is \(\varepsilon b_\beta\), and
\(\muw^{[2]}=\mu_0\), since \(\mu^{(1)}=0\). Hence~\eqref{eq:waveexpansion} with \(L=1\) gives, for
\(0<|\varepsilon|<\varepsilon_0\) and every \(m\ge0\),
\begin{equation}\label{eq:etaclose}
\|\eta_\varepsilon-\varepsilon b_\beta\|_{C^m(\T^2)}\le C_m\varepsilon^2,\qquad|\mu_\varepsilon-\mu_0|\le C\varepsilon^2 .
\end{equation}
In particular \(\sup|\eta_\varepsilon|\le2|\varepsilon|+C_0\varepsilon^2\). Since \(\mathfrak g_0\) and \(\mathfrak s_0\) are
positive by~\textup{(F1)}, we can decrease \(\varepsilon_0\), keeping the constants, so that for
\(0<|\varepsilon|<\varepsilon_0\)
\begin{equation}\label{eq:eps0waves}
\mathfrak g_\varepsilon>0,\qquad\mathfrak s_\varepsilon>0,\qquad\sup_{\T^2}\eta_\varepsilon\le1 .
\end{equation}
This is the number \(\varepsilon_0\) of Theorem~\ref{thm:waves}. 
If \(\mathcal I\) is a compact set as in Proposition~\ref{it:prop:solution}, then the constants
in~\eqref{eq:etaclose} do not depend on \(\beta\in\mathcal I\). Hence \(\varepsilon_0\) can still be chosen independently of \(\beta\in\mathcal I\).
By Proposition~\ref{prop:reductionwaves}, the functions \(\psi_\varepsilon\), \(\bm u_\varepsilon\) and
\(p_\varepsilon\) obtained from \(Z_\varepsilon\) are smooth and solve~\eqref{eq:waterwaves} in \(\Omega_{\eta_\varepsilon}\), and
the potential \(\alpha_\varepsilon\) is smooth on the covering of the closure of this domain, as in
Theorem~\ref{thm:main}\textup{(ii)}.

\emph{Surface and parameters.} The normalisation~\eqref{it:eq:LS} gives~\eqref{eq:wavenormalisation}, and the
estimate in~\textup{(i)} is the first part of~\eqref{eq:etaclose}. The bound for
\(\mu_\varepsilon-\mu_0\) in~\textup{(ii)} is the second part of~\eqref{eq:etaclose}, and \(\mu_\varepsilon\) is an even function
of \(\varepsilon\) by Proposition~\ref{prop:landau}.

\emph{Properties \textup{(i)--(v)} of Theorem~\ref{thm:main} and the vertical velocity.} The proofs in Proposition~\ref{S6:prop:flow} use only
that \(Z_\varepsilon\) is a smooth constrained state in a neighbourhood \(\mathcal U_\varepsilon\) with
\(\Fop(Z_\varepsilon)=0\), and the estimate \(\n{Z_\varepsilon-Z_0}_{m+2}\le C_m|\varepsilon|\) for
\(0<|\varepsilon|<\varepsilon_0\). The latter follows here from~\eqref{eq:waveexpansion} with \(L=1\), since
\(\n v_\sigma\le C\n v_{C^{5\sigma}}\). 
The proof of~\eqref{eq:verticalvelocity} uses in addition that
\(\n{Z_\varepsilon-\Zw^{[1]}}_3\le C\varepsilon^2\), which is again~\eqref{eq:waveexpansion} with \(L=1\).
The proofs apply without change, with
\(H(\psi_\varepsilon)=\frac12|\bm u_\varepsilon|^2+p_\varepsilon+\mathfrak g_\varepsilon z\), and with \(v_{b_\beta}\) in place of
\(v_b\) in~\eqref{eq:verticalvelocity}. In~\textup{(v)}, the bound \(\sup\eta_\varepsilon\le1\) of~\eqref{eq:eps0waves}
takes the place of the condition \(|\varepsilon|<(1+\sup|b|)^{-1}\), which was used for the extension of \(U\).

\emph{The half-turn.} Since \(Z_\varepsilon\) is even, \(\chi[Z_\varepsilon]\) is odd, so that
\(\psi_\varepsilon\circ R=\psi_\varepsilon\) and \(\alpha_\varepsilon\circ R=-\alpha_\varepsilon\) for \(R(x,y,z)=(-x,-y,z)\). Hence
\(\bm u_\varepsilon\circ R=-R\,\bm u_\varepsilon\), which is the first identity in~\eqref{eq:halfturn}; the second one
follows from \(p_\varepsilon=H(\psi_\varepsilon)-\frac12|\bm u_\varepsilon|^2-\mathfrak g_\varepsilon z\).

\emph{Periods and continuous symmetries.} The Fourier coefficients of \(\eta_\varepsilon\) at \(\pm \bm k_1\) and
\(\pm \bm k_2\) are \(\frac12\varepsilon\cos\beta\) and \(\frac12\varepsilon\sin\beta\), by~\eqref{it:eq:LS}, and they do not vanish.
If \(\eta_\varepsilon(\bm a+\bm v)=\eta_\varepsilon(\bm a)\) for all \(\bm a\in\R^2\), then
\(e^{i\bm k_j\cdot \bm v}=1\) for \(j=1,2\), and hence \(\bm k\cdot \bm v\in2\pi\Z\) for every \(\bm k\in\Perd\), because \(\bm k_1,\bm k_2\) form a basis of
\(\Perd\); that is, \(\bm v\in\Per\). Thus the group of periods of \(\eta_\varepsilon\), and of the wave, is \(\Per\). There is no
\(\bm v_0\in\R^2\setminus\{\bm 0\}\) with \((\bm v_0\cdot\grad)\bm u_\varepsilon\equiv0\): otherwise the argument in the
proof of Proposition~\ref{S6:prop:flow} which shows that \((\bm v_0\cdot\grad)\bm u_\varepsilon\equiv0\) implies
\(\bm v_0\cdot\grad b\equiv0\), applied to
\(H(\psi_\varepsilon)=p_\varepsilon+\frac12|\bm u_\varepsilon|^2+\mathfrak g_\varepsilon z\), in which the derivative of
the last term along \(\bm v_0\) vanishes, would give \(\bm v_0\cdot\grad\eta_\varepsilon\equiv0\). This
contradicts the fact that the group of periods of \(\eta_\varepsilon\) is \(\Per\). As in the last
paragraph of that proof, where the argument for vectors with a vertical component applies as well, after decreasing \(\varepsilon_0\) if necessary, it follows that the wave has no continuous Euclidean symmetry.

\emph{Uniqueness, expansion and continuity} are contained in Proposition~\ref{it:prop:solution}. This completes the
proof of Theorem~\ref{thm:waves}. \qed

\subsection{The parameters}\label{sec:landau}

It is convenient to use the two amplitudes
\[
(\varepsilon_1,\varepsilon_2)=(\varepsilon\cos\beta,\varepsilon\sin\beta).
\]
The pairs \((\varepsilon,\beta)\) and \((-\varepsilon,\beta+\pi)\) give the same amplitudes. They also give the same
normalisation~\eqref{it:eq:LS}, since \(b_{\beta+\pi}=-b_\beta\), and hence the same approximate waves, by the uniqueness in
Proposition~\ref{it:prop:formal}. We choose the constants \(c_*\), \(\delta_0\) and \(\varepsilon_0\) uniformly for the
directions \(\pm\beta\) and \(\pm\beta+\pi\), which is possible by Remark~\ref{rem:uniformbeta} and
Proposition~\ref{it:prop:solution}; the wall quotient is the same for these four directions, by~\eqref{eq:Qconvex}. Then
the solutions of Proposition~\ref{it:prop:solution} for \((\varepsilon,\beta)\) and \((-\varepsilon,\beta+\pi)\) coincide,
by the uniqueness in that proposition, and we write \((Z,\mu)(\varepsilon_1,\varepsilon_2)\) for the solution.

\begin{proposition}[Symmetry of the parameters]\label{prop:landau}
\(\mu(\pm\varepsilon_1,\pm\varepsilon_2)=\mu(\varepsilon_1,\varepsilon_2)\) for all four combinations of signs. In particular, \(\mu_\varepsilon\) is an even
function of \(\varepsilon\).
\end{proposition}

\begin{proof}
Let \(\bm v_1,\bm v_2\in\R^2\) be the vectors with \(\bm k_i\cdot \bm v_j=\pi\delta_{ij}\), so that \(2\bm v_j\in\Per\), as in the proof of
Proposition~\ref{it:prop:formal}, and let \(\mathcal T_j\) be the translation by \(\bm v_j\), \(j=1,2\). Then \(\mathcal T_j\) preserves the even functions and commutes with
\(\mathfrak F\), and \(\mathcal T_j\mathsf c_i=(-1)^{\delta_{ij}}\mathsf c_i\). It also preserves the norms and maps
the approximate waves with the amplitudes \((\varepsilon_1,\varepsilon_2)\) to those with one sign reversed, by the argument at the end of the proof of
Proposition~\ref{it:prop:formal}, applied to \(\mathcal T_j\) instead of \(\mathcal T\). By Proposition~\ref{it:prop:solution}, \(\mathcal T_jZ(\varepsilon_1,\varepsilon_2)\) is therefore the
solution for the reversed sign, with the same \(\mu\). This proves the first statement, and the second follows, since
\(-\varepsilon\) gives the amplitudes \((-\varepsilon_1,-\varepsilon_2)\).
\end{proof}

\begin{remark}[Variational character]\label{rem:saddle}
Let \((Z_\varepsilon,\mu_\varepsilon)\) be a wave of Theorem~\ref{thm:waves}. Among the states in \(\mathcal U_\varepsilon\) with the same top
trace \(\eta_\varepsilon\), \(Z_\varepsilon\) is the unique minimiser of \(\Ared\), by the proof of
Proposition~\ref{prop:uniq}. Thus the velocity field \(\bm u_\varepsilon\), with the pressure \(p_\varepsilon+\mathfrak g_\varepsilon z\),
is a solution of the wall problem~\eqref{SE:eq:euler} under the surface, regarded as a rigid wall, and it is singled out
by the same variational property as the flows of Theorem~\ref{thm:main}.  In the larger class of states with a free top surface and the
normalisation~\eqref{it:eq:LS}, \(Z_\varepsilon\) is a critical point of \(\mathscr J_{\mu_\varepsilon}\), but not an extremum: for
\(\bm k\in\mathcal K_-\setminus\{\bm 0\}\) and \(\xi=\cos(\bm k\cdot \bm a)\),
\(\Hh_{Z_\varepsilon}[E_0\xi]=-\df_*(\xi,\xi)+O(\varepsilon)=\frac12\area\,\disp_{\mu_0}(\bm k)+O(\varepsilon)<0\), by~\eqref{eq:dstar}, while
\(\Hh_{Z_\varepsilon}\) is positive on Dirichlet functions.
\end{remark}

\section{Examples}\label{sec:examples}

We collect examples for the two problems. Section~\ref{sec:exwall} concerns the wall condition~\textup{(H3)}.
Section~\ref{sec:exwaves} gives data for which the hypotheses \textup{(F1)--(F3)} of Theorem~\ref{thm:waves} hold, and
shows that suitable wave vectors exist for every lattice, every profile and almost every direction.

\subsection{The wall condition}\label{sec:exwall}

By Corollary~\ref{cor:wallcondition}, \textup{(H3)} holds for every lattice without a period parallel to the flow, every depth and all nonconstant walls if the
profile is convex. The following examples show that this is not the case for all profiles.

\begin{figure}
\centering
\includegraphics[width=0.95\textwidth]{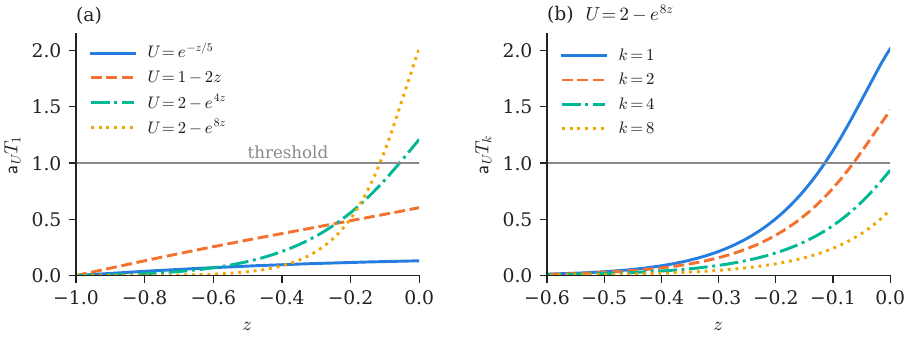}
\caption{The wall condition for \(d=1\) and the square lattice. (a) The function \(\rate_UT_1\) for four shear profiles. Its
maximum is \(\Qw(\cos x)\), and \textup{(H3)} holds for every nonconstant wall if and only if the
maximum is less than one. The maxima are \(0.131\), \(0.604\), \(1.21\) and \(2.02\); the last two are computed
numerically. (b) The functions \(\rate_UT_k\) for \(U(z)=2-e^{8z}\), computed numerically. Numerically,
the condition fails for the walls \(b=\cos(\bm k\cdot\bm a)\) with \(0<|\bm k|\le\sqrt{13}\), the maximum being \(1.004\) for
\(|\bm k|=\sqrt{13}\), and holds for walls all of whose frequencies satisfy \(|\bm k|\ge4\); the square lattice has no
frequencies with \(\sqrt{13}<|\bm k|<4\). See Example~\ref{ex:shears}.}\label{fig:wallcondition}
\end{figure}

\begin{example}\label{ex:shears}
The wall quotient depends on \(U\) only through \(\rate_U\).

(a) \emph{Exponential shear.} Let \(U(z)=e^{-\rate z}\) with \(\rate>0\). Then \(\rate_U\equiv\rate\), and
by~\eqref{eq:Riccati} \(T_k\) increases and stays below the positive root of \(k^2T^2+2\rate T=1\). Hence, for every such lattice, every
nonconstant wall \(b\) and every depth \(d\),
\[
\Qw(b)\le\frac{\rate}{\sqrt{\rate^2+\Kmin^2}+\rate}<\frac12 .
\]
For instance, for the square lattice, \(d=1\) and \(\rate=\frac15\), as in the examples of Section~\ref{sec:intronumerics},
\(\Qw(\cos x)=\rate/(\rate+\kappa\coth\kappa)\approx0.131\) with \(\kappa=(1+\rate^2)^{1/2}\).
In the remaining two examples the lattice is the square one, so that \(\Kmin=1\).

(b) \emph{Linear shear.} Let \(d=1\) and \(U(z)=1-2z\). Then \(h_1(z)=\sinh(z+1)/((1-2z)\sinh1)\), and
\[
\rate_U(z)T_1(z)=\frac{2}{2+(1-2z)\coth(z+1)}\quad(-1<z\le0),\qquad
\max_{[-1,0]}\rate_UT_1=\frac{2}{2+\coth1}\approx0.604 .
\]
Here \(\rate_+\tanh d\approx1.52\), but \(U''=0\), in accordance with
Proposition~\ref{prop:length-one}(iii).

(c) \emph{A steep shear.} Let \(d=1\) and \(U(z)=2-e^{Mz}\) with \(M\ge1\). Then \(\rate_U(0)=M\).
Since \(0\le T_1\le1\) by Proposition~\ref{prop:length-one}(ii),
\(T_1'+(1+2\rate_U)T_1=1+T_1(1-T_1)\ge1\); multiplying by the integrating factor \(e^zU^{-2}\) and using
\(U<2\), \(U(0)=1\), we get \(T_1(0)\ge\frac14(1-e^{-1})\). Hence
\[
\Qw(\cos x)\ge\frac M4\,(1-e^{-1}),
\]
which exceeds one for \(M\ge7\). For such shears the wall condition fails for \(b=\cos x\), but by
Corollary~\ref{cor:wallcondition} it holds for all walls whose frequencies satisfy \(|\bm k|>M\). A numerical
solution of~\eqref{eq:Riccati} gives \(\Qw(\cos x)\approx1.21\) for \(M=4\) and \(\Qw(\cos x)\approx2.02\)
for \(M=8\), and in the latter case \(\max\rate_UT_4\approx0.94\); see Figure~\ref{fig:wallcondition}.
\end{example}

\subsection{Water waves}\label{sec:exwaves}

The conditions \textup{(F1)} and \textup{(F2)} are easy to check in examples, by means of the bounds of Lemma~\ref{te:lem:E0}(i). Recall from Section~\ref{sec:introwaves} that \(\Fr_0=(d\,\mathfrak g_0)^{-1/2}\) and \(\Bo_0=\mathfrak s_0/(d^2\mathfrak g_0)\) are the Froude and Bond numbers which
correspond to \(\mu_0\).
\begin{proposition}[A class of shear flows]\label{prop:band}
Let \(\Per=(2\pi\Z)^2\), with the flow in the direction \((1,-\sqrt2)\), let \(d=1\), \(\bm k_1=(1,-1)\) and \(\bm k_2=(2,-3)\), and
let \(U\) satisfy~\textup{(H1)}, \eqref{eq:normalisation} and
\begin{equation}\label{eq:band}
\frac7{50}\le\rate_U(z)\le\frac{11}{50}\qquad\text{for }-1\le z\le0 .
\end{equation}
Then \textup{(H2)}, \textup{(F1)} and \textup{(F2)} hold, \(\mathcal K_+=\{\pm(1,-2),\pm(2,-2)\}\), and
\(\Qw(b)<1\) for every nonconstant \(b\in C^\infty(\T^2)\). Moreover \(1.296<\mathfrak g_0<1.413\) and
\(0.179<\mathfrak s_0<0.196\), and correspondingly \(0.841<\Fr_0<0.879\) and \(0.127<\Bo_0<0.151\).
\end{proposition}
\begin{proof}
Here \(\Perd=\Z^2\) and \(\Kmin=1\). Since \(\sqrt2\) is a quadratic irrational, \textup{(H2)} holds with \(\tau_D=1\), and
\(\rate_+\tanh d<1\), so the statement about \(\Qw\) follows from Corollary~\ref{cor:wallcondition}. Moreover
\(\det(\bm k_1,\bm k_2)=-1\), \(|\bm k_1|^2=2\) and \(|\bm k_2|^2=13\). Recall from Section~\ref{sec:introwallproblem} that
\(k_1^2=(m-\sqrt2\,n)^2/3\) for \(\bm k=(m,n)\). By
Lemma~\ref{te:lem:E0}(i), each \(N_0(\bm k)\) lies in the interval with the endpoints
\(k_1^2|\bm k|^{-2}m_\rate(|\bm k|^2)\), \(\rate\in\{\frac7{50},\frac{11}{50}\}\), for \(\bm k\ne\bm 0\), and
\(m_\rate(0)\) for \(\bm k=\bm 0\). This gives
\[
1.687<N_0(\bm k_1)<1.773,\qquad 3.750<N_0(\bm k_2)<3.835,
\]
and hence the stated bounds for \(\mathfrak s_0=(N_0(\bm k_2)-N_0(\bm k_1))/11\) and \(\mathfrak g_0=(13N_0(\bm k_1)-2N_0(\bm k_2))/11\); these bounds, and those for
\(\Fr_0=\mathfrak g_0^{-1/2}\) and \(\Bo_0=\mathfrak s_0/\mathfrak g_0\), are obtained from the intervals for \(N_0(\bm k_1)\) and \(N_0(\bm k_2)\) before rounding. For
\(|\bm k|^2\ge13\) we have \(\mathfrak g_0+\mathfrak s_0|\bm k|^2=N_0(\bm k_2)+\mathfrak s_0(|\bm k|^2-13)\ge1.412+0.179\,|\bm k|^2\). Let
\(k=|\bm k|\ge4\), \(\rate=\frac{11}{50}\) and \(\varsigma=\sqrt{k^2+\rate^2}\). Then \(\varsigma-k\le\rate^2/(2k)<0.0061\) and
\(\varsigma(\coth\varsigma-1)=2\varsigma/(e^{2\varsigma}-1)<0.0027\), so that \(m_{11/50}(k^2)\le k+0.23\). Since \(k_1^2\le|\bm k|^2\),
this gives
\[
\disp_{\mu_0}(\bm k)\le k+0.23-1.412-0.179\,k^2<0\qquad(k\ge4).
\]
There remain the \(\bm k\) with \(|\bm k|^2<16\). For these we enclose \(\disp_{\mu_0}(\bm k)\) by interval arithmetic, using the
intervals for \(N_0(\bm k)\), \(N_0(\bm k_1)\) and \(N_0(\bm k_2)\). The result is that \(\disp_{\mu_0}(\bm k)\ge0.041\) for
\(\bm k=\pm(1,-2)\), \(\disp_{\mu_0}(\bm k)\ge0.008\) for \(\bm k=\pm(2,-2)\), and
\[
\disp_{\mu_0}(\bm k)\le-0.060,\ -0.460,\ -1.635,\ -0.525,\ -0.293,\ -2.724,\ -0.838,\ -0.071,\ -0.408
\]
for all other \(\bm k\notin\mathcal K_0\) with \(|\bm k|^2=0,1,2,4,5,8,9,10,13\), respectively. The script that
performs this check is described in Appendix~\ref{app:numerics}.
\end{proof}

\noindent The condition~\eqref{eq:band} is satisfied, for instance, by the exponential profiles
\(U(z)=e^{-\rate z}\) with \(\frac7{50}\le\rate\le\frac{11}{50}\), and by the affine profile
\(U(z)=1-z/5\), for which \(\rate_U(z)=1/(5-z)\in[\frac16,\frac15]\). In the latter case the
vorticity of the shear flow is constant, \(Uh_k\) solves \(y''=k^2y\), and
\(h_k'(0)=k\coth k+\frac15\) for \(k>0\). This gives \(\mathfrak g_0\approx1.3648\) and
\(\mathfrak s_0\approx0.1879\), that is, \(\Fr_0\approx0.856\) and \(\Bo_0\approx0.138\). The profiles which satisfy~\eqref{eq:band} with strict inequalities form an open set in the \(C^1\) topology among the profiles with~\eqref{eq:normalisation},
and the reference vorticity is in general not constant. For the affine profile, only the shear flow has constant
vorticity, not the waves; see the comments after Theorem~\ref{thm:waves}.

The same wave vectors cannot be used for every shear flow. For the square lattice with the flow in the direction \((1,-\sqrt2)\),
\(U(z)=e^{-\rate z}\) and \(d=1\), the explicit formulas show that \(\disp_{\mu_0}(\bm 0)\) changes sign between \(\rate=\frac32\) and
\(\rate=2\), so that for some intermediate \(\rate\) the two waves resonate with the mean flow.
However, suitable wave vectors exist for every profile and almost every rotation of every lattice.

\begin{proposition}[Choice of the wave vectors]\label{prop:general}
Let \(\Per\) be a lattice, let \(d>0\), let \(U\) satisfy~\textup{(H1)} and~\eqref{eq:normalisation}, and for
\(\phi\in\R\) let \(\Per_\phi\) be the lattice \(\Per\) turned by the angle \(\phi\). There is a countable set
\(\Sigma\subset\R\) such that for every \(\phi\notin\Sigma\) there are \(\bm k_1,\bm k_2\in\Perd_\phi\) for which \textup{(F1)}
and \textup{(F2)} hold with the lattice \(\Per_\phi\), and \(\min\{|\bm k_1|,|\bm k_2|\}>\rate_+\), where \(\rate_+=\max\rate_U\). In
particular, for almost every \(\phi\) the lattice \(\Per_\phi\) satisfies \textup{(H2)} as well, and then the wave vectors
\(\bm k_1,\bm k_2\) above satisfy \(\Qw(b_\beta)<1\) for every \(\beta\in\R\), with \(b_\beta\) as in~\textup{(F3)}.
\end{proposition}
\begin{proof}
The wave vectors of \(\Per_\phi\) are the vectors \(\mathsf R_\phi \bm k\), \(\bm k\in\Perd\), where \(\mathsf R_\phi\) is the rotation
by \(\phi\), and \(|\mathsf R_\phi \bm k|=|\bm k|\) and \((\mathsf R_\phi\bm k)_1=\bm e_\phi\cdot \bm k\), with
\(\bm e_\phi=(\cos\phi,-\sin\phi)\). We may therefore work with \(\Perd\) and the unit vector \(\bm e_\phi\). The
functions \(\rate_U\) and \(h_k\) do not depend on \(\phi\). Put
\begin{equation*}
  A_{\bm k}=\frac{h'_{|\bm k|}(0)}{|\bm k|^2}\,\bm k\otimes\bm k
  \quad (\bm k\ne\bm 0),\qquad A_{\bm 0}=h'_0(0)\,I_2,
\end{equation*}
so that \(N_0(\mathsf R_\phi \bm k)=\bm e_\phi^T A_{\bm k}\bm e_\phi\) for every \(\bm k\in\Perd\), by \eqref{eq:normalisation}.
Here \(h'_k(0)>0\) for every \(k\ge0\), by Lemma~\ref{te:lem:E0}\textup{(i)}, since
\(\rate_U\) is bounded from below by a positive constant.
Let \(\bm k_1,\bm k_2\in\Perd\) be linearly independent with
\(|\bm k_1|\ne|\bm k_2|\), and for \(\bm k\in\Perd\) put
\(t=(|\bm k|^2-|\bm k_1|^2)/(|\bm k_2|^2-|\bm k_1|^2)\) and \(B_{\bm k}=A_{\bm k}-(1-t)A_{\bm k_1}-tA_{\bm k_2}\).
With \(\mathfrak g_0\) and \(\mathfrak s_0\) defined by the linear system in (F1) for \(\mathsf R_\phi \bm k_1\), \(\mathsf R_\phi \bm k_2\),
\begin{equation*}
  \disp_{\mu_0}(\mathsf R_\phi \bm k)=\bm e_\phi^T B_{\bm k}\bm e_\phi
  =(B_{\bm k})_{11}\cos^2\phi-2(B_{\bm k})_{12}\cos\phi\sin\phi+(B_{\bm k})_{22}\sin^2\phi.
\end{equation*}

We claim that \(B_{\bm k}\ne0\) for \(\bm k\notin\{\pm \bm k_1,\pm \bm k_2\}\).
If \(|\bm k|^2\notin\{0,|\bm k_1|^2,|\bm k_2|^2\}\), then \(t\notin\{0,1\}\), and
\begin{equation*}
  \det\bigl((1-t)A_{\bm k_1}+tA_{\bm k_2}\bigr)
  =t(1-t)\frac{h'_{|\bm k_1|}(0)\,h'_{|\bm k_2|}(0)}{|\bm k_1|^2|\bm k_2|^2}
    \det(\bm k_1,\bm k_2)^2\ne0,
\end{equation*}
whereas \(A_{\bm k}\) has rank one. Hence, \(B_{\bm k}\ne 0\). If \(\bm k=\bm 0\), then \(t(1-t)<0\), so that
\((1-t)A_{\bm k_1}+tA_{\bm k_2}\) is indefinite, whereas \(A_{\bm 0}\) is positive
definite. Again, \(B_{\bm 0}\ne 0\). If \(|\bm k|=|\bm k_j|\) and \(\bm k\ne\pm \bm k_j\), then
\(B_{\bm k}=h'_{|\bm k_j|}(0)\,|\bm k_j|^{-2}(\bm k\otimes\bm k-\bm k_j\otimes\bm k_j)\ne0\). Hence, for
each \(\bm k\neq \pm \bm k_j\), the equation \(\disp_{\mu_0}(\mathsf R_\phi \bm k)=0\) holds for at most four values
of \(\phi\) modulo \(2\pi\), since a nonzero quadratic form on \(\R^2\) vanishes on at most two lines. Let \(\Sigma\) be the
set of all these values, for all \(\bm k_1,\bm k_2\) and \(\bm k\) in \(\Perd\). It is countable, and if \(\phi\notin\Sigma\), then
(F2) holds for every pair \(\mathsf R_\phi \bm k_1,\mathsf R_\phi \bm k_2\) as above.

It remains to find, for a given \(\phi\), a pair with (F1) and large
lengths. Let \(\bm v,\bm w\) be a basis of \(\Perd\) with \(\bm v\cdot\bm e_\phi\ne0\);
this can be achieved by interchanging the two vectors. For \(n\ge1\) put
\begin{equation*}
  \bm k_1=n\bm v+\bm w,\qquad \bm k_2=2\bm k_1+\bm v.
\end{equation*}
Then \(\det(\bm k_1,\bm k_2)=\det(\bm k_1,\bm v)=\det(\bm w,\bm v)\), so that \(\bm k_1,\bm k_2\) form
a basis of \(\Perd\). As \(n\to\infty\), we have
\(|\bm k_1|\to\infty\) and \(|\bm k_2|=2|\bm k_1|+O(1)\),
and
\begin{equation*}
  \frac{(\bm k_j\cdot\bm e_\phi)^2}{|\bm k_j|^2}
  =c_{\bm v}+O(|\bm k_1|^{-1}),\qquad
  c_{\bm v}=\frac{(\bm v\cdot\bm e_\phi)^2}{|\bm v|^2}>0.
\end{equation*}
By Lemma~\ref{te:lem:E0}(i), \(N_0(\mathsf R_\phi \bm k_j)=c_{\bm v} |\bm k_j|+O(1)\), and therefore
\begin{align*}
  \mathfrak s_0
  &=\frac{N_0(\mathsf R_\phi \bm k_2)-N_0(\mathsf R_\phi \bm k_1)}{|\bm k_2|^2-|\bm k_1|^2}
    =\frac{c_{\bm v}}{|\bm k_1|+|\bm k_2|}+O(|\bm k_1|^{-2}),\\
  \mathfrak g_0
  &=N_0(\mathsf R_\phi \bm k_1)-\mathfrak s_0 |\bm k_1|^2
    =\frac{c_{\bm v} |\bm k_1||\bm k_2|}{|\bm k_1|+|\bm k_2|}+O(1).
\end{align*}
Both are positive for large \(n\), and then also \(|\bm k_1|\ne |\bm k_2|\)
and \(|\bm k_1|>\rate_+\). The last statement follows
from \eqref{SE:eq:budget}, and from the fact that \textup{(H2)} holds for \(\Per_\phi\) for almost every \(\phi\)
(Section~\ref{sec:introwallproblem}).
\end{proof}

\begin{example}\label{ex:waves}
Let \(\Per=(2\pi\Z)^2\), with the flow in the direction \((1,-\sqrt2)\), and let \(U(z)=e^{-z/5}\), \(d=1\),
\(\bm k_1=(1,-1)\) and \(\bm k_2=(2,-3)\). By
Proposition~\ref{prop:band}, \textup{(H2)}, \textup{(F1)} and \textup{(F2)} hold, and \(\Qw(b_\beta)<1\) for every
\(\beta\), since \(\Qw(b)<1\) for every nonconstant \(b\). Here \(\mathfrak g_0\approx1.37589\) and \(\mathfrak s_0\approx0.18751\),
so that \(\Fr_0\approx0.853\) and \(\Bo_0\approx0.136\). The approximate waves for these data are described in Section~\ref{sec:intronumerics}
and Appendix~\ref{app:numerics}.
\end{example}

\appendix
\section{The explicit expansions and the interval computations}\label{app:numerics}

We describe how the expansions in Section~\ref{sec:intronumerics} were computed, and the
computer-assisted part of the proof of Proposition~\ref{prop:band}. None of the other
results depends on computations. All computations are for the square lattice \(\Per=(2\pi\Z)^2\), in the coordinates along
its periods, in which the shear flow has the direction \((1,-\rho)\). They use the formulation of Section~\ref{sec:formulation}
written for this direction: with \(c=(1+\rho^2)^{1/2}\), we take \(\alpha=(\rho x+y)/c+\alpha_{\rm per}\) in~\eqref{SE:eq:clebsch}, so that
\(\check\alpha=(\rho a_1+a_2)/c+\chi\), and replace \(\bm e_1\) and
\(\bm e_2\) by the unit vectors \((1,-\rho)/c\) and \((\rho,1)/c\). This is the formulation of
Section~\ref{sec:formulation} in rotated coordinates.

\subsection{The wall problem}
The computations were made with \(U(z)=e^{-\rate z}\), \(\rate=\frac15\). They use the formulation of Section~\ref{SE:sec:graph}, but the potential \(\chi\) is not
eliminated: the unknowns are the functions \(\chi(\bm a,s)\) and \(Z(\bm a,s)\) on \(\T^2\times I\), and the
equations are \(\delta_{\check\alpha}\mathscr A=0\) and \(\delta_Z\mathscr A=0\), with \(\delta_{\check\alpha}\mathscr A\) and \(\delta_Z\mathscr A\) given by~\eqref{SE:eq:Epsi}
and~\eqref{SE:eq:EZ}, together with the boundary conditions~\eqref{eq:Zbc}, with \(\eta=\varepsilon b\), and the normalisation
\(\av\chi_{\bm a}=0\).

\emph{The variable \(\sigma\).} For this profile the label of the shear flow is \(s=\rate^{-1}(e^{\rate d}-e^{-\rate z})\), so that
\[
\sigma=U(Z_0(s))=e^{\rate d}-\rate s
\]
is an affine function of \(s\), which decreases from \(e^{\rate d}\) on the bottom to \(1\) on the top wall. The shear flow has the velocity \(\sigma\,(1,-\rho,0)/c\), so that its Bernoulli function is \(\sigma^2/2\). Moreover,
\(Z_0=-\rate^{-1}\log\sigma\), \(\partial_sZ_0=\sigma^{-1}\) and \(\partial_s=-\rate\,\partial_\sigma\), so that the
coefficients of the linearisation at the shear flow are powers of \(\sigma\).

\emph{The expansion.} We insert \(Z=Z_0+\sum_{j\ge1}\varepsilon^jv_j\) and \(\chi=\sum_{j\ge1}\varepsilon^j\chi_j\) into the
equations and the boundary conditions and compare the coefficients of \(\varepsilon^j\). This gives the linearisation at
the shear flow, applied to \((\chi_j,v_j)\), with a right-hand side which is a polynomial in \(\sigma\), in the terms of
lower order and in their derivatives, and the boundary values \(v_1=b\), \(v_j=0\) for \(j\ge2\) on the top wall and
\(v_j=0\) on the bottom. As in Lemma~\ref{S6:lem:L}, the linear problem decouples into one problem for each Fourier mode
\(e^{i\bm k\cdot\bm a}\). After the elimination of \(\chi_j\), the Fourier coefficient \(\zeta\) of \(v_j\) solves an
equation of Euler type,
\[
\partial_\sigma(\sigma^3\partial_\sigma\zeta)-\frac{|\bm k|^2}{\rate^2}\,\sigma\zeta=F,
\]
whose homogeneous solutions are \(\sigma^{-1\pm s_{\bm k}}\) with \(s_{\bm k}=(1+|\bm k|^2/\rate^2)^{1/2}\). For
\(F=\sigma^p\) a solution is \(\sigma^{p-1}/(p^2-s_{\bm k}^2)\), unless \(p=\pm s_{\bm k}\), in which case a solution
contains a logarithm. As long as this exceptional case does not occur, all \(v_j\) and \(\chi_j\) are therefore finite sums of
terms
\[
c_p\,e^{i\bm k\cdot\bm a}\sigma^p,
\]
where each exponent \(p\) is the sum of an integer and of finitely many of the numbers \(\pm s_{\bm k}\). For \(\rate=\frac15\)
the numbers \(s_{\bm k}=(1+25|\bm k|^2)^{1/2}\) are square roots of integers. The exponents were therefore represented exactly,
as integer combinations of square roots of squarefree integers, so that it can be decided exactly whether two exponents
are equal, and the coefficients \(c_p\) were computed in floating-point arithmetic with \(50\) digits. The products,
the derivatives and the solutions of the equations of Euler type with their two boundary conditions are then finite operations on such sums.

\begin{figure}
\centering
\includegraphics{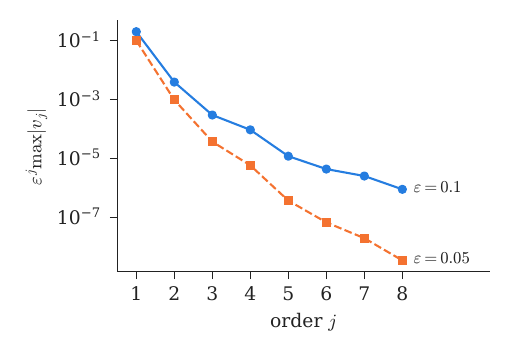}
\caption{The size of the terms of the expansion for the wall problem in
Section~\ref{sec:intronumerics}: the maximum of \(\varepsilon^j|v_j|\) over a grid
with \(21\times21\times33\) points, for \(j=1,\dots,8\) and two values of \(\varepsilon\).}\label{fig:terms}
\end{figure}

\emph{Results.} We computed the terms with \(j\le8\). The exceptional case does not occur: \(|p^2-s_{\bm k}^2|\ge8.09\cdot10^{-3}\) for
all terms of the right-hand sides, so that there are no logarithms. The number of terms \(c_p\,e^{i\bm k\cdot\bm a}\sigma^p\) in \(v_j\) grows from \(8\)
for \(j=1\) to \(52\,269\) for \(j=8\). We checked the result in two ways. The first term agrees with the explicit formula
\[
v_1(\bm a,s)=e^{\rate Z_0(s)}\,\frac{\sinh(\kappa(Z_0(s)+d))}{\sinh(\kappa d)}\,b(\bm a),\qquad\kappa=(1+\rate^2)^{1/2},
\]
up to rounding errors, which are smaller than \(10^{-50}\). Secondly, we inserted the partial sums into the two equations and the boundary conditions and
expanded again, by the same operations on finite sums: the coefficients of \(\varepsilon^j\), \(j\le8\), of the two
equations are sums of terms as above whose coefficients are at most \(4\cdot10^{-44}\) in absolute value, and those of the boundary conditions are at most \(5\cdot10^{-46}\). This is a check of the coefficients of the expansion; the residual of a partial sum at a given
\(\varepsilon\) consists of the terms of higher order, and we have not estimated it.
Table~\ref{tab:convergence} contains the size of the terms; Figure~\ref{fig:terms} shows it for \(\varepsilon=0.1\) and \(\varepsilon=0.05\).

For Figures~\ref{fig:domain} and~\ref{fig:coordinates} we also computed the straight angles of
Proposition~\ref{prop:straightening}. This is the only step in which an equation is solved numerically. We evaluate \(\Zapp^{[8]}\) and the partial sum \(\sum_{j\le8}\varepsilon^j\chi_j\), which agrees with \(\chi[\Zapp^{[8]}]\) up to terms of the order \(\varepsilon^9\), on the product of
a uniform grid with \(21\times21\) points on \(\T^2\) and the \(33\) Chebyshev--Gauss--Lobatto points on \(I\).
On a torus with label \(s\), let \(\tilde{\mathfrak h}=\mathfrak h\circ \bm Y\). By~\eqref{SE:eq:straightcohomology}, \(\tilde{\mathfrak h}\) solves the transport equation
\(\mathsf R\grad_{\bm a}\check\alpha\cdot\grad_{\bm a}\tilde{\mathfrak h}=\nu Z_s-1-c^{-1}(\rho\,\partial_{a_1}+\partial_{a_2})\chi\), and
\(\bm\Theta(\bm a,s)=\bm a+c^{-1}\tilde{\mathfrak h}\,(1,-\rho)+c^{-1}\chi\,(\rho,1)\).
We solve the transport equation, discretised on this grid, in the least-squares sense. For \(\varepsilon=0.1\), on the top wall, the resulting map satisfies
the identity \(Z_s^{-1}(\mathsf R\grad_{\bm a}\check\alpha\cdot\grad_{\bm a})\bm\Theta=\nu\,(1,-\rho)/c\), which corresponds to~\eqref{SE:eq:straight}, at the grid points up to an error of
\(4\cdot10^{-15}\). The frequency on the top wall is \(\nu(s_*)\approx0.991\), compared with
\(U(0)=1\) for the shear flow, and each component of \(\bm\Theta-\mathrm{id}\) is at most \(0.17\) in absolute value.

\begin{table}
\centering
\begin{tabular}{@{}ccccc@{}}
\toprule
\(j\) & \(\max|v_j|\) & \(\varepsilon=0.1\) & \(\varepsilon=0.05\) & \(\varepsilon=0.025\)\\
\midrule
\(1\) & \(2\) & \(2.0\cdot10^{-1}\) & \(1.0\cdot10^{-1}\) & \(5.0\cdot10^{-2}\)\\
\(2\) & \(0.392\) & \(3.9\cdot10^{-3}\) & \(9.8\cdot10^{-4}\) & \(2.4\cdot10^{-4}\)\\
\(3\) & \(0.301\) & \(3.0\cdot10^{-4}\) & \(3.8\cdot10^{-5}\) & \(4.7\cdot10^{-6}\)\\
\(4\) & \(0.946\) & \(9.5\cdot10^{-5}\) & \(5.9\cdot10^{-6}\) & \(3.7\cdot10^{-7}\)\\
\(5\) & \(1.21\) & \(1.2\cdot10^{-5}\) & \(3.8\cdot10^{-7}\) & \(1.2\cdot10^{-8}\)\\
\(6\) & \(4.43\) & \(4.4\cdot10^{-6}\) & \(6.9\cdot10^{-8}\) & \(1.1\cdot10^{-9}\)\\
\(7\) & \(25.8\) & \(2.6\cdot10^{-6}\) & \(2.0\cdot10^{-8}\) & \(1.6\cdot10^{-10}\)\\
\(8\) & \(91.2\) & \(9.1\cdot10^{-7}\) & \(3.6\cdot10^{-9}\) & \(1.4\cdot10^{-11}\)\\
\bottomrule
\end{tabular}
\medskip
\caption{The size of the terms of the expansion for the wall problem in
Section~\ref{sec:intronumerics}: the maximum over the grid of \(|v_j|\), and of \(\varepsilon^j|v_j|\) for three values of \(\varepsilon\).}\label{tab:convergence}
\end{table}

\subsection{Water waves}
For the water waves of Section~\ref{sec:intronumerics} we computed the approximate waves
\((\Zw^{[N]},\muw^{[N]})\) of Proposition~\ref{it:prop:formal} in the same way, for a fixed ratio \(\varepsilon_2/\varepsilon_1=\tan\beta\) of
the amplitudes, as expansions in powers of \(\varepsilon_1\). The equations in the fluid are those of the wall problem, and
they are solved as there, with the trace \(\eta_j\) of the term of order \(j\) in place of the wall; in the notation of Proposition~\ref{it:prop:formal}, \(\eta_j=v_j(\cdot,s_*)/\cos^j\beta\). At the order \(j\), the
condition \(\Ber=0\) on the surface gives the equation \(\disp_{\mu_0}(\bm k)\hat\eta_j(\bm k)=R_j(\bm k)\) for the Fourier coefficients of \(\eta_j\), where
\(R_j\) is known from the terms of lower order, except that it contains \(\mu^{(j-1)}\) linearly on the modes
\(\pm\bm k_1\) and \(\pm\bm k_2\), on which \(\disp_{\mu_0}\) vanishes and \(\hat\eta_j=0\) for \(j\ge2\). The two conditions \(R_j(\bm k_1)=R_j(\bm k_2)=0\) determine
\(\mu^{(j-1)}\); compare~\eqref{eq:transversality}.

We computed the approximate waves to the order \(N=7\) for \(\varepsilon_2=0.7\,\varepsilon_1\) and to the order \(N=5\) for
\(\varepsilon_2=0.35\,\varepsilon_1\) and \(\varepsilon_2=1.4\,\varepsilon_1\). Again there are no logarithms, and the
coefficients of \(\varepsilon_1^j\), \(j\le N\), of the equations in the fluid and of the condition on the surface, expanded as above, are at most \(10^{-40}\) in absolute value, while
the largest of the terms which cancel in them is of size \(5\cdot10^{9}\).
We write \(\mu^{(j)}=(\mathfrak g^{(j)},\mathfrak s^{(j)})\). Since \(\varepsilon=\varepsilon_1/\cos\beta\), the coefficient of
\(\varepsilon_1^j\) in the expansion of \(\mu_\varepsilon=(\mathfrak g_\varepsilon,\mathfrak s_\varepsilon)\) is \(\mu^{(j)}/\cos^j\beta\).
Table~\ref{tab:waves} contains these coefficients for \(j=2\) and \(j=4\); recall that \(\mu^{(j)}=0\) for odd \(j\), and that
\(\mathfrak g_0\approx1.37589\) and \(\mathfrak s_0\approx0.18751\). For \(\varepsilon_2=0.7\,\varepsilon_1\) the next coefficients are
\(\mathfrak g^{(6)}/\cos^6\beta\approx-1.254\cdot10^{9}\) and \(\mathfrak s^{(6)}/\cos^6\beta\approx-7.288\cdot10^{6}\).
The expansion is useful only for very small amplitudes, since its coefficients grow quickly: for
\(\varepsilon_2=0.7\,\varepsilon_1\) the terms of the fourth and sixth order in \(\mathfrak g_\varepsilon\) are equal in absolute value for \(\varepsilon_1\approx0.017\), and for
\(\varepsilon_1=0.006\) the term of the fourth order is, in absolute value, \(23\) per cent of the term of the second order. This reflects the small values of the dispersion function at the modes \(\bm k_2-\bm k_1=(1,-2)\) and \(2\bm k_1=(2,-2)\),
which are generated by the quadratic interaction of the two basic waves: \(\disp_{\mu_0}(1,-2)\approx0.125\) and
\(\disp_{\mu_0}(2,-2)\approx0.092\). For the wave of Figure~\ref{fig:example}(b), with \(\varepsilon_1=0.004\) and \(\varepsilon_2=0.0028\), the
maxima of the terms \(\varepsilon_1^j|\eta_j|\) of the surface over a uniform grid with \(64\times64\) points are \(6.8\cdot10^{-3}\), \(9.7\cdot10^{-4}\), \(3.1\cdot10^{-5}\), \(2.5\cdot10^{-5}\),
\(1.4\cdot10^{-6}\), \(1.3\cdot10^{-6}\) and \(7.7\cdot10^{-8}\) for \(j=1,\dots,7\).

\begin{table}
\centering
\begin{tabular}{@{}ccccc@{}}
\toprule
\(\varepsilon_2/\varepsilon_1=\tan\beta\) & \(\mathfrak g^{(2)}/\cos^2\beta\) & \(\mathfrak s^{(2)}/\cos^2\beta\) & \(\mathfrak g^{(4)}/\cos^4\beta\) & \(\mathfrak s^{(4)}/\cos^4\beta\)\\
\midrule
\(0.35\) & \(-35.767\) & \(2.1476\) & \(1.8319\cdot10^{5}\) & \(7.4073\cdot10^{3}\)\\
\(0.7\) & \(-58.006\) & \(8.2934\) & \(3.6640\cdot10^{5}\) & \(3.7202\cdot10^{3}\)\\
\(1.4\) & \(-146.96\) & \(32.877\) & \(1.4986\cdot10^{6}\) & \(-2.5933\cdot10^{4}\)\\
\bottomrule
\end{tabular}
\medskip
\caption{The approximate water waves of Section~\ref{sec:intronumerics}: the coefficients of \(\varepsilon_1^2\) and \(\varepsilon_1^4\) in the expansions of
\(\mathfrak g_\varepsilon\) and \(\mathfrak s_\varepsilon\), for three ratios of the amplitudes.}\label{tab:waves}
\end{table}

\subsection{The interval computations}
The enclosures in the proof of Proposition~\ref{prop:band} only involve the explicit functions
\(m_\rate(q)\) of Lemma~\ref{te:lem:E0} at \(\rate=\frac7{50}\) and \(\rate=\frac{11}{50}\), the numbers
\(k_1^2/|\bm k|^2\), and the chord through the two resonant points. They were evaluated in interval arithmetic with
\(30\) digits, for the \(21\) wave vectors \(\bm k\notin\mathcal K_0\) with \(|\bm k|^2<16\), up to sign.
The bounds stated for these wave vectors hold with a margin of at least \(10^{-4}\); the script verifies each of them, as well as the
inequality \(m_{11/50}(16)<4.23\) and the other numerical inequalities used for \(|\bm k|\ge4\), and the bounds for \(\Fr_0\) and \(\Bo_0\), which are computed from the intervals for
\(\mathfrak g_0\) and \(\mathfrak s_0\) before rounding. The two elementary bounds \(0.0061\) and \(0.0027\) in that part of the proof, which the script does not check separately, hold with the smaller margins \(5\cdot10^{-5}\) and \(4\cdot10^{-5}\).

The expansions above and the interval computations are carried out in Python with the library \texttt{mpmath}~\cite{mpmath}, version 1.3.0, and the
scripts are part of the supplementary material. Of the interval functions of this library we use only the four
arithmetic operations, which are performed exactly on integers and then rounded outwards, and the square root, each value
of which the scripts verify by squaring its endpoints in rational arithmetic. The interval exponential of the library
is obtained by directed rounding of an approximation, which does not guarantee an enclosure. We therefore compute the
exponential from its Taylor polynomial with an explicit bound for the remainder, after halving the argument until its
modulus is at most \(\frac12\), using only the arithmetic operations.

\subsection*{Acknowledgements} EW acknowledges funding from the European Research Council (ERC) under the European Union's Horizon 2020 research and innovation programme (grant agreement no.~678698) and the Swedish Research Council (grant no.~2020-00440). JW acknowledges funding from the Austrian Science Fund (FWF) [10.55776/ESP8360524]. For open access purposes, the authors have applied a CC BY public copyright license to any author-accepted manuscript version arising from this submission. We are grateful for helpful discussions with T.~Alazard, P.~Baldi, M.~Berti, B.~Buffoni, J.~Burby, M.~D.~Groves and P.~Helander.

\subsection*{Declaration on the use of AI} This project started several years ago without AI. The authors came up with the approach of using a Nash--Moser scheme based on the Clebsch representation with the assumptions of constant Diophantine rotation number and fixed Bernoulli function, and the reduction to a single equation for the flux potential, together with the straightening of the flow, inspired by the papers \cite{BuffoniWahlen19, Weitzner14}. During the autumn of 2026, the authors used both OpenAI GPT Astra and Claude Opus and Fable to finish the project. These tools were used both in the research and in the writing process. The authors formulated questions, proposed approaches, and assessed and developed the resulting suggestions. This concerns in particular uncovering the positivity property of the second variation of the energy, deriving higher regularity estimates for the linearised problem and implementing a suitable Nash--Moser scheme, as well as suggesting how to handle the coupling between the free surface and the interior equations in the water wave problem. In terms of writing, an initial draft of the paper, made using Claude Fable, was then extensively revised by the authors. The authors have checked  the mathematical results and proofs in the paper and take full responsibility for its content.

\bibliographystyle{abbrv}
\bibliography{references}

\end{document}